\documentclass[11pt,oneside,openany]{book}
\usepackage[T1]{fontenc}
\usepackage[utf8]{inputenc}
\usepackage[a4paper,margin=25mm]{geometry}
\usepackage{amsmath,amssymb,amsthm,mathtools,multicol}
\usepackage[all]{xy}
\usepackage[hidelinks]{hyperref}
\hypersetup{pdftitle={Riemann Relations},pdfauthor={Eberhard Freitag and Riccardo Salvati Manni}}
\usepackage{etoolbox}
\makeatletter
\patchcmd{\l@chapter}{1.5em}{2em}{}{}
\makeatother
\newcommand{\thc}[2]{\vartheta\!\left[\begin{smallmatrix}#1\\#2\end{smallmatrix}\right]}

\allowdisplaybreaks
\DeclareUnicodeCharacter{2032}{\ensuremath{\prime}}
\DeclareUnicodeCharacter{2113}{\ensuremath{\ell}}
\DeclareUnicodeCharacter{2212}{\ensuremath{-}}
\DeclareUnicodeCharacter{03C7}{\ensuremath{\chi}}
\begin{document}
\frontmatter
\begin{titlepage}
\centering
\vspace*{30mm}
{\Large Eberhard Freitag\\[5pt]Riccardo Salvati Manni\par}
\vspace{25mm}
{\Huge\bfseries Riemann Relations\par}
\vfill
%{\large Self-Publishing, 2026\par}
\end{titlepage}
\noindent Eberhard Freitag\hfill Riccardo Salvati Manni\par
\noindent Mathematisches Institut\hfill Dipartimento di Matematica\par
\noindent Im Neuenheimer Feld 205\hfill Piazzale Aldo Moro, 2\par
\noindent D-69120 Heidelberg\hfill I-00185 Roma, Italy\par
\noindent\texttt{freitag@mathi.uni-heidelberg.de}\par
\noindent\texttt{salvati@mat.uniroma1.it}\par
\vfill
%\noindent This work is subject to copyright. All rights are reserved.\par
%\noindent\copyright\ Self-Publishing, Eberhard Freitag, Riccardo Salvati Manni
\tableofcontents

\chapter*{Preface}
\addcontentsline{toc}{chapter}{Preface}

We invite the reader to join us on a guided tour through the world of Riemann
theta functions, their rich interrelations, and their profound significance for
abelian and modular varieties.

The exposition begins with elementary and largely self-contained material,
starting from the transformation theory of theta functions. From Chapter IV
onward, when abelian and modular varieties enter the picture, increasingly
deeper methods and more sophisticated techniques become necessary. At several points we make use of important results from the literature without proof
whenever complete derivations would lead too far afield.

Our aim is not to develop the theory in full generality. Rather, we seek
to guide the reader toward some of its central ideas, beautiful structures, and
selected gems.

The present exposition is also the result of a long mathematical development. It combines classical ideas originating with Riemann and their later
refinement by Igusa, Mumford, and others with more recent developments, including work of the authors and their collaborators. In particular, we aim to
place a number of important results, often scattered throughout the literature,
into a coherent and unified perspective.
Artificial intelligence tools were used exclusively for language editing and proofreading. T
he mathematical content, theorems, and proofs are entirely the original work of the authors.

\chapter*{Introduction}
\addcontentsline{toc}{chapter}{Introduction}

The theory of theta functions and their relations was founded by Bernhard
Riemann in his fundamental paper \cite{Ri}, Theorie der Abelschen Functionen.
Subsequent new presentations of the theory and important further developments are due to Jun-ichi Igusa and David Mumford. Many of their ideas are
presented in Igusa’s monograph Theta Functions \cite{Ig1} and in Mumford’s Tata
Lectures \cite{Mu1}, \cite{Mu2}, \cite{Mu3}.

The classical Riemann theta function is given by
\[
\vartheta [m](\tau ,z)=\sum _{p\in \mathbb{Z}^{g}}\exp\bigl(\pi i(\tau[p+a]+2(p+a)^{\prime}(z+b))\bigr),m=\left( \begin{matrix}a \\ b\end{matrix}\right).
\]

Usually one introduces a level $r\in \mathbb{N}$, that is, one considers only those $m$ for
which $rm$ is integral. The corresponding theta functions then generate a finite-dimensional vector space. Mumford uses a variant: he considers the functions
\[
f_a^{(\ell)}(\tau,z)=\vartheta\left[\begin{matrix}a/\ell\\0\end{matrix}\right](\ell\tau,\ell z),\qquad a\in\mathbb Z^g.
\]

with indices taken modulo $\ell$. These functions likewise span a finite-dimensional vector
space. In fact, after replacing $z$ by $rz$ in the Riemann functions, the two vector spaces coincide when $\ell=r^2$. Thus, both
constructions describe essentially two aspects of the same phenomenon.

The variable $\tau $ is an element of the Siegel upper half-plane $\mathcal{H}_{g}$. Thus, it
is a symmetric complex $g\times g$ matrix with positive definite imaginary part. It
determines an abelian variety
\[
A_{\tau }=\mathbb{C}^{g}/L_{\tau },L_{\tau }=\mathbb{Z}^{g}+\mathbb{Z}^{g}\tau .
\]

A deep result of Mumford states that, for even $\ell \ge $ 4, the theta functions
$f_a^{(\ell)}(\tau,z)$ define an embedding of $A_{\tau }$ into a projective space as an algebraic
variety, such that the defining equations of the image are given by quadratic
relations arising from the Riemann relations. The coefficients of these relations
are polynomials in theta nullwerte
\[
f_a^{(\ell)}(\tau):=f_a^{(\ell)}(\tau,0).
\]

This implies that these nullwerte serve as moduli for the abelian varieties $A_{\tau }$ .

To make this precise, we consider, for even $\ell $, the graded algebra
\[
B=B_{g}(\ell ,2\ell )=\mathbb{C}[...f_a^{(\ell)}(\tau)...].
\]

The homogeneous elements of this algebra are Siegel modular forms of half-integral weight $r/2$ with respect to Igusa’s congruence subgroup $\Gamma _{g}[\ell ,2\ell ]$, which

are described in detail in the Appendix. This means that $B_{g}(\ell ,2\ell )$ is a graded
subalgebra of the algebra of modular forms
\[
A=A_{g}(\ell ,2\ell )=\bigoplus _{r\in \mathbb{Z}}[\Gamma _{g}[\ell ,2\ell ],r/2,v_{\Theta }^{r}].
\]

Igusa’s fundamental lemma states that $A$ is the normalization of $B$.

It is not the aim of this book to prove these structure theorems. Instead, we
describe them and explain their meaning in detail. The main purpose of this
book is to discuss several aspects and special cases of these modular varieties.

Now we describe the content of this book in more detail. In Chapt. I we
introduce and study the Riemann theta function for fixed $m\in \mathbb{C}^{2g}$ as a function
on $\mathcal{H}_{g}\times \mathbb{C}^{g}$.
\[
\vartheta [m](\tau ,z)=\sum _{p\in \mathbb{Z}^{g}}\exp\bigl(\pi i(\tau[p+a]+2(p+a)^{\prime}(z+b))\bigr)
\]

We assume that the reader is acquainted with the action of the real symplectic
group Sp$(g,\mathbb{R})$, in particular of the Siegel modular group $\Gamma _{g}$ = Sp$(g,\mathbb{Z})$ on $\mathcal{H}_{g}$.
For the convenience of the reader, we have included an Appendix in which we
explain some basic group-theoretic properties of the Siegel modular group. The
main result of Sect. 1 in Chapt. I is the theta transformation formula
\[
\begin{gathered}\vartheta [\sigma \{ m\} ]\left( \sigma (\tau ),(C\tau +D)^{\prime - 1}z\right) \\ =v(\sigma ,m)\operatorname{exp}\left( \pi i((C\tau +D)^{- 1}C)[z]\right)\sqrt{\operatorname{det}(C\tau +D)}\vartheta [m](\tau ,z)\end{gathered}
\]

for $\sigma $ = $\left( \begin{matrix}A&B\\C&D\end{matrix}\right)\in \Gamma _{g}$. Here $v(\sigma ,m)$, $\sigma \in \Gamma _{g}$, $m\in \mathbb{C}^{2g}$, is a system of non-zero
complex numbers.

In the next Sect. 2 we investigate the $m-$dependency of $v(\sigma ,m)$. We prove
that there exists a system of complex numbers $\kappa (\sigma )$, $\sigma \in \Gamma _{g}$, such that
\[
- 2v(\sigma ,m)=\kappa (\sigma )\left( (B^{\prime }D)[a]+(A^{\prime }C)[b]- 2a^{\prime }B^{\prime }Cb- (Da- Cb)^{\prime }(AB^{\prime })_{0}\right).
\]

The multipliers $\kappa (\sigma )$ are independent of $m$. But they depend on the choice of
the square root of det$(C\tau +D)$, which makes them very involved.

In Sect. 3 of the first chapter we prove some properties of $\kappa (\sigma )$. We prove
that they are 8th roots of unity; even more,
\[
\kappa (\sigma )^{4}=(- 1)^{\operatorname{tr}(B^{\prime }C)}.
\]

We are mainly interested in the restriction of $\kappa $ to the theta group $\Gamma _{g,\theta }$. This
is the subgroup of $\Gamma _{g}$ that fixes the characteristic 0 mod 1. The restriction of
$\kappa $ to the theta group receives a new name:
\[
v_{\vartheta }=\kappa :\Gamma _{g,\vartheta }\longrightarrow  S^{1}.
\]

This is the so-called theta multiplier system. We will see that its square is
a character on the theta group. On the principal subgroup of level $\Gamma _{g}[2]$ we
obtain the explicit formula
\[
v_{\vartheta }(\sigma )^{2}=\kappa (\sigma )^{2}=(- 1)^{(\operatorname{tr}D- g)/2}.
\]

This formula implies that $v_{\vartheta }(\sigma )^{2}$ is trivial on Igusa’s group $\Gamma _{g}[4,8]$.

In Sect. 4 we describe the group $H_{g}$ = $\Gamma _{g}[2]/\Gamma _{g}[4,8]$. It is a finite abelian
group, and the values of its characters can be determined on generators of
$\Gamma _{g}[2]$. Such characters also occur when one considers the functions (nullwerte)
$\vartheta [m/2]/\vartheta [0]$ for even $m$. Their multipliers are characters $\chi _{m}$ on $H_{g}$. They can
also be defined for odd $m$ if one includes the variable $z$. It turns out that the
$\chi _{m}$ generate the full character group of $H_{g}$.

In Sect. 5 we prove the classical Riemann relations following a method of
Mumford, who realized that these and other relations can be derived from a
simple relation between theta series with respect to positive definite quadratic
forms. Mumford associates such a relation in a simple way to each solution of
$S$ = $T[U]$. Here $T,S$ are rational positive definite symmetric $g\times g$ matrices
and $U$ is a rational matrix.

In the next chapter we study half-integral characteristics. They are governed by the field with two elements $\mathbb{F}_{2}$. Instead of Sp$(g,\mathbb{R})$, we now consider
Sp$(g,\mathbb{F}_{2})$, and instead of half-integral characteristics we now consider elements
of $\mathbb{F}_{2}^{2g}$. We associate to each $m\in \mathbb{F}_{2}^{2g}$ the half-integral characteristic $\iota (m)$,
where $\iota $ sends $0_{\mathbb{F}_{2}}$ to 0 $\in \mathbb{Q}$ and $1_{\mathbb{F}_{2}}$ to $1/2\in \mathbb{Q}$. In this context we also call the
elements of $\mathbb{F}_{2}^{2g}$ characteristics. There is an action
\[
\operatorname{Sp}(g,\mathbb{F}_{2})\times \mathbb{F}_{2}^{2g}\longrightarrow  \mathbb{F}_{2}^{2g}
\]

that is compatible with that of $\Gamma _{g}$ on $\mathbb{C}^{2g}$. In what follows in this section, all
theta characteristics are considered over $\mathbb{F}_{2}$, and we use the following notation
\[
\vartheta [m]=\vartheta [\iota (m)],m\in \mathbb{F}_{2}^{2g}.
\]

We will rewrite the Riemann relations for these modified theta functions. At
this point, great care is required when dealing with signs.

In Sect. 3 we consider the two actions (linear or affine) of Sp$(g,\mathbb{F}_{2})$ on
$\mathbb{F}_{2}^{2g}$. We are interested in their transitivity properties. This means that we
determine when, for two sequences $(m_{1},...,m_{k})$ and $(n_{1},...,n_{k})$ of elements,
there exists $\sigma $ such that $m_{i}\mapsto  n_{i}$. The linear case is rather easy, whereas the
affine case is more involved. From now on we consider the affine action. We
can extend it in an obvious way to an action of the group Sp$(g,\mathbb{F}_{2})\times S_{k}$. We
work this out in the case $k$ = 4. Here we will see that, in the case $g>$ 2, there
are 9 orbits.

There is a certain duality between the linear and the affine action. The
elements of $\mathbb{F}_{2}^{2g}$ are called periods if we consider the linear action, and characteristics if we consider the affine action. Both actions can be combined into
a single action of Sp$(g,\mathbb{F}_{2})$. We conclude this section with its description, but
we will not make use of it later.

In the last section, Sect. 4 of Chapt. II, we construct an exceptional
isomorphism from the symplectic group Sp$(g,\mathbb{F}_{2})$ to the orthogonal group
O($2g$ + $1,\mathbb{F}_{2})$. In this book we will not work in the orthogonal setting, but
we feel that this is a result of independent interest, since it is closely related to
the theory of characteristics.

In Chapt. IV we treat some results on finite-dimensional representations of
Sp$(g,\mathbb{F}_{2})$ which are related to modular forms of small weight and level. These
have been investigated by Frame \cite{Fr} in the orthogonal setting.

In the first section we give a small introduction to finite-dimensional representations of finite groups in characteristic 0. What we need is Frobenius
reciprocity, and we formulate this without proof.

In Sect. 2 we consider the theta subgroup $H\subset G$. It admits a certain
quadratic character $\varepsilon _{H}$ , and we are interested in the induced representation
$\operatorname{Ind}_{H}^{G}(\varepsilon _{H})$. Frame showed that this representation decomposes into two irreducible components, and he determined their dimensions. He used the orthogonal group O($2g$ + $1,\mathbb{F}_{2})$. We reprove his result here using the symplectic
language.

In Sect. 3 we study the matrix $M$ = $(e(m,n))$ where $m,n$ run through $\mathbb{F}_{2}^{2g}$.
Here $e(m,n)\in \{ \pm 1\} $ is the symplectic pairing written in multiplicative form.
One can consider submatrices $M^{+},M^{- },M^{0}$ by restricting $m$ and $n$ to even or
odd characteristics. Fay determines the eigenspaces and eigenvalues of these
matrices.

In the next section Fay uses these matrices to obtain a simplified version of
the Riemann relations in the case of half-integral characteristics.

Section 5 is central. Van Geemen considered the space $T_{g}$ generated by
fourth powers $\vartheta [m]^{4}$ with respect to half-integral characteristics $m$. The group
$G$ = Sp$(g,\mathbb{F}_{2})$ acts on $T_{g}$. Van Geemen proved that this representation is
irreducible and that it is isomorphic to one of the two components of $\operatorname{Ind}_{H}^{G}(\varepsilon _{H})$.
In this way he determined the dimension of the space $T_{g}$.

In the rest of this chapter we prove several extensions of van Geemen’s
result. The theta constants $\vartheta [m]$ vanish for odd $m$. But it is possible to
associate to odd $m$ also nonvanishing vector-valued modular forms. In Sect. 6
we introduce them and prove for them a result analogous to van Geemen’s.
Sections 7 and 8 contain the theory of the second author that extends the
result of van Geemen to arbitrary 4-products of theta nullwerte.

In the last 4 sections we give a short introduction to the theory of singular
modular forms of the first author. It allows, for example, one to prove that for
$g>$ 3 the space $T_{g}$ equals the full space [$\Gamma _{g}[2],2]$ of modular forms.

The first 4 chapters have been kept very elementary. From Chapt. IV on
there is a methodological change. We will introduce methods of algebraic geometry in a gradual, step-by-step manner, presenting the necessary definitions
precisely at the point where they are needed. In this way, the subject develops
naturally within the present context. We will keep the treatment as elementary
as possible and provide complete definitions, but of course no proofs.

In Sect. 1 we introduce complex tori and polarizations. For us a complex
torus is always a pair $(\mathbb{C}^{g},L)$ with a lattice $L\subset \mathbb{C}^{g}$. Even if we write $\mathbb{C}^{g}/L$ we
mean such a pair. We introduce the notion of a divisor on a complex torus and
the notion of a Riemann form $H$ on it. This is a semipositive Hermitian form
on $\mathbb{C}^{g}$ whose imaginary part $A$ is integral on $L\times L$. There is the notion of an
$A-$character $\chi $ : $\mathbb{C}^{g}\to S^{1}$. To the pair $(H,\chi )$ we can associate a space $[H,\chi ]$ of
functions which are abstract versions of theta functions.

In Sect. 2 we consider a point $\tau \in \mathcal{H}_{g}$ in the Siegel upper half-plane. We
associate to it the complex torus $\mathbb{C}^{g}/L_{\tau }$ , $L_{\tau }$ = $\mathbb{Z}^{g}$ + $\mathbb{Z}^{g}\tau $ . We introduce a
certain Riemann form $H_{\tau }$ and an $A-$character $\chi $. Then we consider the spaces
$[\ell H,\ell \chi ]$. The point is that their elements can be expressed by Riemann theta
functions. These theta functions are of the form $\vartheta \left[ \begin{matrix}a/\ell  \\ 0\end{matrix}\right](\ell \tau ,\ell z)$ with integral $a$.
They span a space $R_{\ell }$ isomorphic to $[\ell H,\ell \chi ]$. These spaces can be collected
into a graded algebra
\[
R=\bigoplus _{\ell \in \mathbb{Z}}R_{\ell }.
\]

A fundamental result states that $R$ is finitely generated. Now we are led a bit
deeper into algebraic geometry. To every finitely generated graded algebra one
can associate a projective variety proj$(R)$. In our case this projective variety
can be identified with the torus $X_{\tau }$ . Concretely this means that the torus can
be embedded into projective space by means of theta functions and appears
there as an algebraic variety.

Now one has the task of determining the structure of the algebra $R$. Here
the deep theory of Mumford, together with extensions due to Kempf, comes
into play. From general finitely generated graded algebras one knows that for
suitable $\ell $ the algebra
\[
R^{(\ell )}=\bigoplus _{r\in \mathbb{Z}}R_{r\ell }
\]

is generated by $R_{\ell }$. Due to a deep result of Mumford and Kempf this is true
for $\ell \ge _{a/\ell }3$in our case. In Sect. 3 we prove the Mumford theta relations between
the $\vartheta \left[ 0\right](\ell \tau ,\ell z)$. This is a variant of the Riemann theta relations. These are
quadratic equations whose coefficients can be expressed by means of the theta
nullwerte. In Sect. 4 we formulate the famous theorem of Mumford and Kempf
that for even $\ell \ge $ 4 the Mumford relations in $R_{\ell }$ are defining relations for the
ring $R^{(\ell )}$. Geometrically this means that the torus appears as the intersection
of explicit quadrics in projective space.

From Sect. 5 on we study, instead of single polarized abelian varieties
$(X_{\tau },\ell H_{\tau })$, the moduli space of all of them. This can be identified with
\[
\mathcal{H}_{g}/\Gamma _{g}[\ell ,2\ell ].
\]

Similar to the case of individual abelian varieties, one can try to use a basis
of $R_{\ell }$ to map $\mathcal{H}_{g}/\Gamma _{g}[\ell ,2\ell ]$ into projective space. This works in the case $\ell \ge $ 2,
since then the theta functions in $R_{\ell }$ have no common zeros. A much better
result holds. For even $\ell \ge $ 4 this map is injective and
\[
\mathcal{H}_{g}/\Gamma _{g}[\ell ,2\ell ]
\]

appears as a quasiprojective variety. This means that its closure and its boundary are projective varieties. If one specializes the Mumford theta relations to
$z$ = 0, one obtains quartic relations for the image. But now the situation becomes more difficult. The projective variety defined by these quartic relations
has several components if $\ell $ is not a power of 2. A deep theorem of Mumford
states that the closure of the image of
\[
\mathcal{H}_{g}/\Gamma _{g}[\ell ,2\ell ]
\]

is an irreducible component. In Sect. 6 we prove, in the case $\ell $ = $r^{2}$, that
the quartic Riemann relations define (in the strong ideal theoretic sense) the
same projective variety as the quartic Mumford relations. In Sect. 7 this result
will be improved. The fibrations by abelian varieties that one obtains in both
cases by means of the Riemann or Mumford theta functions are in both cases
the same. In this context we describe a bigraded algebra that describes this
fibration.

In Chap. V we discuss some low-dimensional examples of modular varieties
of low level and determine their structure. For example we determine the rings
of modular forms for the groups $A_{g}(2,4)$ in the cases $g\le $ 3 and for $A_{g}(4,8)$ in
the cases $g\le $ 2.

In Sect. 4 we give examples of congruence groups of the Siegel modular group
of genus two that admit a Calabi-Yau manifold. This extends results about
congruence groups of the elliptic modular group whose associated modular
curve is an elliptic curve.

In Sect. 5 we construct for all $g\ge $ 4 a polynomial in the theta nullwerte
that vanishes on the Jacobian locus.

The last Chap. VI (appendices) contains two sections on the structure of
congruence subgroups of the Siegel modular group.

\section*{Notation conventions}
For a symmetric matrix $T$, write $T[x]=x'Tx$; a prime or superscript $t$
denotes transpose. Characteristics in Chapters I--II are actual vectors
$m=(a,b)$, often half-integral. In the binary convention used from
Chapter III onward, $[\varepsilon;\delta]$ denotes
$[\varepsilon/2;\delta/2]$ in the original theta series.
Thus $(-1)^{\langle m,n\rangle}$ uses the binary pairing, whereas
$(-1)^{4\langle m,n\rangle}$ uses half-integral representatives.
For level $\ell$, Mumford indices are integral modulo $\ell$:
$f_a^{(\ell)}(\tau,z)=\vartheta[a/\ell;0](\ell\tau,\ell z)$.
The Fourier comparison with Riemann level $r$ uses $\ell=r^2$
and the argument $rz$ on the Riemann side.

\mainmatter
\chapter{Riemann theta functions}

\section{The action of the modular group on theta nullwerte}
\phantomsection\label{idx:200}

\phantomsection\label{idx:136}
\phantomsection\label{idx:177}
\phantomsection\label{idx:185}
We recall that the Siegel upper half-plane, denoted by $\mathcal{H}_{g}$, consists of all complex symmetric $g\times g$ matrices $\tau $ whose imaginary parts are positive definite.
The real symplectic group Sp$(g,\mathbb{R})$ acts on $\mathcal{H}_{g}$ by
\[
\sigma (\tau )=(A\tau +B)(C\tau +D)^{- 1}.
\]

The action of the following three special elements
\[
\left( \begin{matrix}E & S \\ 0 & E\end{matrix}\right),\left( \begin{matrix}U^{\prime } & 0 \\ 0 & U^{- 1}\end{matrix}\right),I=\left( \begin{matrix}0 & E \\ - E & 0\end{matrix}\right)
\]

is given by
\[
\tau \mapsto  \tau +S,\tau \mapsto  \tau [U]=U^{\prime }\tau U,\tau \mapsto  - \tau ^{- 1}.
\]

\phantomsection\label{idx:85}
\phantomsection\label{idx:108}
\phantomsection\label{idx:116}
We recall the notion of a modular form of weight $r/2$, where $r$ is an integer.
For each $\sigma \in $ Sp$(g,\mathbb{R})$ we choose a holomorphic square root of det$(C\tau $ + $D)$.
Let $\Gamma \subset \Gamma _{g}$ be a subgroup of finite index. A multiplier system of weight $r/2$
on $\Gamma $ is a map $v$ : $\Gamma \to S^{1}$ such that
\[
j(\sigma ,\tau )=v(\sigma )\sqrt{\operatorname{det}(C\tau +D)^{r}}
\]

is an automorphy factor, that is,
\[
j(\sigma _{1}\sigma _{2},\tau )=j(\sigma _{1},\sigma _{2}(\tau ))j(\sigma _{2},\tau ).
\]

We assume that a suitable power of $v$ is trivial.*) A modular form of weight
$r/2$ with multiplier system $v$ is a holomorphic function
\[
f:\mathcal{H}_{g}\longrightarrow  \mathbb{C}
\]

satisfying
\[
f(\sigma (\tau ))=v(\sigma )\sqrt{\operatorname{det}(C\tau +D)}^{r}f(\tau ),\sigma \in \Gamma .
\]

*) By a theorem of Mennicke this is always the case in the case $g>$ 1.

\phantomsection\label{idx:157}
In the case $g$ = 1, one additionally imposes the usual regularity condition at
the cusps. We denote the space of such forms by
\[
[\Gamma ,r/2,v].
\]

Next we introduce theta functions. The prototype of all theta functions is
\[
\vartheta (\tau )=\sum _{p\in \mathbb{Z}^{g}}\operatorname{exp}(\pi i\tau [p]).
\]

Here $p\in \mathbb{Z}^{g}$ is regarded as a column vector. This function is the nullwert (that
is, the value at $z$ = 0) of
\[
\vartheta (\tau ,z)=\sum _{p\in \mathbb{Z}^{g}}\operatorname{exp}(\pi i(\tau [p]+2p^{\prime }z)),
\]

where $z\in \mathbb{C}^{g}$ is also viewed as a column vector. Thus
\[
\vartheta (\tau )=\vartheta (\tau ,0)
\]

\phantomsection\label{idx:194}
\phantomsection\label{idx:199}
is called a theta nullwert (or theta constant).

A generalization is obtained by introducing characteristics. These are column vectors $m\in \mathbb{C}^{2g}$, written
\[
m=\left( \begin{matrix}a \\ b\end{matrix}\right),a,b\in \mathbb{C}^{g}.
\]

\phantomsection\label{idx:16}
\phantomsection\label{idx:163}
\phantomsection\label{idx:195}
The Riemann theta function with characteristic $m$ is defined by
\[
\vartheta [m](\tau ,z)=\sum _{p\in \mathbb{Z}^{g}}\operatorname{exp}\left( \pi i(\tau [p+a]+2(p+a)^{\prime }(z+b))\right)
\]

In this general setting, the variable $z$ appears to be unnecessary, since
\[
\vartheta [m](\tau ,z)=\vartheta \left[ \begin{matrix}a \\ b+z\end{matrix}\right](\tau ,0).
\]

However, this changes once we restrict to half-integral $m$. In that case it
becomes natural to consider the nullwert
\[
\vartheta [m](\tau ):=\vartheta [m](\tau ,0).
\]

\phantomsection\label{idx:202}
\phantomsection\label{idx:206}
We now study the action of $\Gamma _{g}$ on the theta nullwerte. We begin with the
transformation $\tau \mapsto  - \tau ^{- 1}$. The basic theta transformation formula is as
follows.

\phantomsection\label{stmt:I:1.1}
\textbf{1.1 Proposition.} The formula
\[
\vartheta (- \tau ^{- 1})=\sqrt{\operatorname{det}\left( \frac{\tau }{i}\right)}\vartheta (\tau )
\]

holds, where the (holomorphic) branch of the square root is defined by
\[
\sqrt{\operatorname{det}\left( \frac{\tau }{i}\right)}=+1\text{if }\tau =iE.
\]

Proof. We begin with the function
\[
f(z)=\sum _{p\in \mathbb{Z}^{g}}\operatorname{exp}(\pi i\tau [p+z])
\]

for fixed $\tau $ with Im $\tau >$ 0.

\phantomsection\label{idx:57}
\phantomsection\label{idx:97}
The series is absolutely convergent. Moreover, $f$ is periodic with period
lattice $\mathbb{Z}^{g}$ and hence admits a Fourier expansion
\[
f(z)=\sum _{q\in \mathbb{Z}^{g}}a_{q}\operatorname{exp}(2\pi iq^{\prime }z),
\]

where
\[
a_{q}=\int _{[0,1]^{g}}f(z)\operatorname{exp}(- 2\pi iq^{\prime }z)dx(z=x+iy).
\]

Since the defining series converges absolutely, summation and integration may
be interchanged. Thus
\[
a_{q}=\sum _{p\in \mathbb{Z}^{g}}\int _{[0,1]^{g}}\operatorname{exp}(\pi i\tau [p+z])\operatorname{exp}(- 2\pi iq^{\prime }z)dx.
\]

For fixed $p$ we substitute $w$ = $p+z$. Then $w$ ranges over $p$ + [$0,1]^{g}$, and we
obtain
\[
a_{q}=\sum _{p\in \mathbb{Z}^{g}}\int _{p+[0,1]^{g}}\operatorname{exp}(\pi i\tau [w])\operatorname{exp}(- 2\pi iq^{\prime }(w- p))du.
\]

Since $q\in \mathbb{Z}^{g}$, we have exp($2\pi $i$q^{\prime }p)$ = 1. Hence
\[
a_{q}=\sum _{p\in \mathbb{Z}^{g}}\int _{p+[0,1]^{g}}\operatorname{exp}(\pi i\tau [w])\operatorname{exp}(- 2\pi iq^{\prime }w)du(w=u+iv).
\]

The translates $p+[0,1]^{g}$ form a partition of $\mathbb{R}^{g}$. Therefore
\[
a_{q}=\int _{\mathbb{R}^{g}}\operatorname{exp}(\pi i\tau [w])\operatorname{exp}(- 2\pi iq^{\prime }w)du.
\]

\phantomsection\label{idx:208}
The identity needed in the integral is
\[\tau[w]-2q'w=\tau[w-\tau^{-1}q]-q'\tau^{-1}q.\]
Translation of the integration contour is legitimate by Gaussian decay;
one may first take real $z$ and then use holomorphic continuation. Thus
\[
a_q=e^{-\pi iq'\tau^{-1}q}\int_{\mathbb R^g}e^{\pi i\tau[u]}\,du
=\frac{e^{-\pi iq'\tau^{-1}q}}{\sqrt{\det(-i\tau)}}.
\]
The square root is normalized to be positive at $\tau=iE$. Substitution in
the Fourier expansion gives
\[f(z)=\frac1{\sqrt{\det(-i\tau)}}\sum_{q\in\mathbb Z^g}
e^{-\pi iq'\tau^{-1}q+2\pi iq'z}.\]
Here the exact completion of the square is
\[-\pi iq'\tau^{-1}q+2\pi iq'z
=\pi i(-\tau^{-1})[q-\tau z]+\pi i\tau[z].\]
Consequently
\[\sum_{p\in\mathbb Z^g}e^{\pi i\tau[p+z]}
=\frac{e^{\pi i\tau[z]}}{\sqrt{\det(-i\tau)}}
\sum_{q\in\mathbb Z^g}e^{\pi i(-\tau^{-1})[q-\tau z]}.\]
One may replace the minus sign in the last sum by a plus sign by changing
$q$ to $-q$; this is a reindexing of the sum, not an equality of its individual
exponents. Taking $z=0$ proves Proposition 1.1.\hfill$\square$

\phantomsection\label{idx:15}
\phantomsection\label{idx:89}
\phantomsection\label{idx:197}
\medskip\textbf{1.2 Proposition.} The theta inversion formula is
\[
\thc{a}{b}(-\tau^{-1})=
 e^{2\pi ia'b}\sqrt{\det(\tau/i)}\,\thc{-b}{a}(\tau).
\]
It follows from the same Fourier calculation with a shifted summation
variable and the linear character included.\hfill$\square$

This is a special case of the transformation law under arbitrary modular
substitutions, which we formulate next.

For $\sigma=\left(\begin{smallmatrix}A&B\\C&D\end{smallmatrix}\right)\in\Gamma_g$
and $m\in\mathbb C^{2g}$ put
\[\sigma\{m\}=(\sigma')^{-1}m+
\frac12\binom{(CD')_0}{(AB')_0}.\]
Here $S_0$ denotes the column of diagonal entries of $S$. One has
$E\{m\}=m$ and $(\sigma\rho)\{m\}\equiv\sigma\{\rho\{m\}\}\pmod1$.

\phantomsection\label{stmt:I:1.3}
\textbf{1.3 Lemma.} For every $\sigma\in\Gamma_g$,
\[\vartheta[\sigma\{m\}](\sigma(\tau))
=v(\sigma,m)\sqrt{\det(C\tau+D)}\,\vartheta[m](\tau),\]
where the multiplier is independent of $\tau$. Changing the chosen square
root changes the multiplier by the inverse sign, so their product is unchanged.
We choose the multipliers by the explicit transformation formulas; in
particular they are holomorphic functions of the complex characteristic.

\emph{Proof.} It suffices to use translations, integral changes of basis,
and inversion, which generate $\Gamma_g$. For a symmetric integral $S$,
\[S[p+a]=S[p]+2p'Sa+S[a],\qquad S[p]\equiv p'S_0\pmod2.\]
Comparison with the defining theta series gives the exact identity
\[
\thc{a}{b}(\tau+S)=
e^{-\pi i(S[a]+a'S_0)}
\thc{a}{b+Sa+S_0/2}(\tau).
\]
The phase includes the contribution of the characteristic in the shifted
lower row; it cannot be replaced by $e^{\pi iS[a]}$.

\phantomsection\label{idx:65}
For an integral unimodular $U$, changing the summation variable proves
\[\thc{a}{b}(\tau[U])=\thc{Ua}{U^{-t}b}(\tau).\]
For inversion use Proposition 1.2:
\[\thc{a}{b}(-\tau^{-1})=
 e^{2\pi ia'b}\sqrt{\det(\tau/i)}\,\thc{-b}{a}(\tau).\]
Together with the characteristic shift rule of Lemma 1.5, these formulas
prove the assertion for the generators and their products.\hfill$\square$

\phantomsection\label{idx:44}
\phantomsection\label{stmt:I:1.4}
\textbf{1.4 Lemma.} For every $\tau\in\mathcal H_g$, the entire function
$z\mapsto\vartheta[m](\tau,z)$ is not identically zero.

\emph{Proof.} After removing the nonzero exponential contributed by the
characteristic, its Fourier expansion has nonzero coefficients.\hfill$\square$

\phantomsection\label{stmt:I:1.5}
\textbf{1.5 Lemma.} If $\widetilde m\equiv m\pmod1$, where
$m=\binom ab$ and $\widetilde m=\binom{\widetilde a}{\widetilde b}$, then
\[\vartheta[\widetilde m](\tau,z)
=e^{2\pi ia'(\widetilde b-b)}\vartheta[m](\tau,z).\]
This follows by an integral change of summation variable.

\phantomsection\label{idx:67}
\phantomsection\label{stmt:I:1.6}
\textbf{1.6 Theorem.} For $\sigma=\left(\begin{smallmatrix}A&B\\C&D\end{smallmatrix}\right)$,
\[
\vartheta[\sigma\{m\}](\sigma(\tau),(C\tau+D)^{-t}z)
=e^{\pi i((C\tau+D)^{-1}C)[z]}
v(\sigma,m)\sqrt{\det(C\tau+D)}\,\vartheta[m](\tau,z).
\]
\emph{Proof.} We derive the formula from theta nullwerte in genus $g+1$.
For $\tau\in\mathcal H_g$, $z\in\mathbb C^g$, and sufficiently large
$\operatorname{Im}t$, put
\[
\widetilde\tau=\begin{pmatrix}\tau&z\\z'&t\end{pmatrix},\qquad
\widetilde\sigma=\begin{pmatrix}A&0&B&0\\0&1&0&0\\C&0&D&0\\0&0&0&1\end{pmatrix}.
\]
Choose $0<\alpha<1/2$. For $m=\binom ab\in\mathbb C^{2g}$ define
\[\widetilde a=\binom a\alpha,\qquad
\widetilde b=\binom b0,\qquad \widetilde m=\binom{\widetilde a}{\widetilde b}.\]
The additional coordinate isolates a unique leading term in the Fourier
expansion as $\operatorname{Im}t\to\infty$. We compute that term on both
sides of the genus-$g+1$ transformation formula.

\phantomsection\label{idx:121}
Set $z_\sigma=(C\tau+D)^{-t}z$ and
$Q=((C\tau+D)^{-1}C)[z]$. Block multiplication gives
\[\widetilde\sigma(\widetilde\tau)=
\begin{pmatrix}\sigma(\tau)&z_\sigma\\z_\sigma'&t-Q\end{pmatrix}.\]
The transformed characteristic is the extension of $\sigma\{m\}$ with
additional upper entry $\alpha$ and lower entry $0$.
Writing the last summation coordinate as $n\in\mathbb Z$, we have
\[\widetilde\tau[\widetilde p+\widetilde a]
=t(n+\alpha)^2+\tau[p+a]+2z'(p+a)(n+\alpha).\]
Since $0<\alpha<1/2$, the least value of $(n+\alpha)^2$ is uniquely
attained at $n=0$. Normal convergence gives
\[\lim_{\operatorname{Im}t\to\infty}
e^{-\pi i\alpha^2t}\vartheta[\widetilde m](\widetilde\tau)
=\vartheta[m](\tau,\alpha z).\]
For the transformed period matrix the last period is $t-Q$, and hence
\[
\lim_{\operatorname{Im}t\to\infty}
e^{-\pi i\alpha^2t}e^{+\pi i\alpha^2Q}
\vartheta[\widetilde\sigma\{\widetilde m\}](\widetilde\sigma(\widetilde\tau))
=\vartheta[\sigma\{m\}](\sigma(\tau),\alpha z_\sigma).
\]
Furthermore $\det(\widetilde C\widetilde\tau+\widetilde D)=\det(C\tau+D)$.
Applying the nullwert transformation formula and taking these limits gives
\[
\vartheta[\sigma\{m\}](\sigma(\tau),\alpha z_\sigma)
=e^{\pi i\alpha^2Q}v(\widetilde\sigma,\widetilde m)
\sqrt{\det(C\tau+D)}\,\vartheta[m](\tau,\alpha z).
\]
Choose compatible square roots. At $z=0$, cancellation identifies the
multiplier with $v(\sigma,m)$ whenever the nullwert is nonzero. The identity
then extends to all complex characteristics by holomorphic continuation,
using the multipliers constructed from the generator formulas in Lemma 1.3.
This avoids cancelling an identically zero odd theta nullwert. Replacing
$\alpha z$ by $z$ proves Theorem 1.6.\hfill$\square$

For later use write
\[\sigma(\tau,z)=(\sigma(\tau),(C\tau+D)^{-t}z).\]
This is an action in the following sense.

\phantomsection\label{stmt:I:1.7}
\textbf{1.7 Lemma.} The modular group acts on the space $\mathcal{H}_{g}\times \mathbb{C}^{g}$ in the following
sense.
\[
(\sigma _{1}\sigma _{2})(\tau ,z)=\sigma _{1}(\sigma _{2}(\tau ,z)).
\]

The prood is straightforward and can be omitted. $\square $

We also introduce the notation
\[
J(\sigma ,(\tau ,z))=\operatorname{exp}\left\{ 2\pi i(((C\tau +D)^{- 1}C)[z]\right\}\operatorname{det}(C\tau +D).
\]

\phantomsection\label{stmt:I:1.8}
\textbf{1.8 Lemma.} The function $J$ is an automorphy factor in the sense
\[
J(\sigma _{1}\sigma _{2},(\tau ,z))=J(\sigma _{2},(\tau ,z))J(\sigma _{1},\sigma _{2}(\tau ,z)).
\]

Proof. Let
\[
\sigma _{i}=\left( \begin{matrix}A_{i} & B_{i} \\ C_{i} & D_{i}\end{matrix}\right)\in \operatorname{Sp}(2g,\mathbb{Z}),i=1,2.
\]

One checks
\[
C\tau +D=(C_{1}(\sigma _{2}\tau )+D_{1})(C_{2}\tau +D_{2}),
\]

so that
\[
\operatorname{det}(C\tau +D)=\operatorname{det}(C_{1}\sigma _{2}(\tau )+D_{1})\operatorname{det}(C_{2}\tau +D_{2}).
\]

Now we treat the exponential factor. We set
\[
z_{1}=(C_{2}\tau +D_{2})^{\prime - 1}z.
\]

Then one checks
\[
z^{\prime }(C\tau +D)^{- 1}Cz=z_{1}^{\prime }(C_{1}(\sigma _{2}\cdot \tau )+D_{1})^{- 1}C_{1}z_{1}+z^{\prime }(C_{2}\tau +D_{2})^{- 1}C_{2}z,
\]

Exponentiating of this relation and combining both relations gives the proof of
the Lemma. $\square $
\section{The multiplier as function of the characteristic}

It is natural to ask how $v(\sigma ,m)$ depends on $m$.

\phantomsection\label{stmt:I:2.1}
\textbf{2.1 Definition.} For $\sigma \in \Gamma _{g}$ and $m\in \mathbb{C}^{2g}$ we define
\[
- 2\Phi _{m}(\sigma )=(B^{\prime }D)[a]+(A^{\prime }C)[b]- 2a^{\prime }B^{\prime }Cb- (Da- Cb)^{\prime }(AB^{\prime })_{0}.
\]

\phantomsection\label{stmt:I:2.2}
\textbf{2.2 Theorem.} For $\sigma \in \Gamma _{g}$ and $m\in \mathbb{C}^{2g}$ we have
\[
v(\sigma ,m)=\kappa (\sigma )\operatorname{exp}\left( 2\pi i\Phi _{m}(\sigma )\right).
\]

Here $\kappa (\sigma )$, $\sigma \in \Gamma _{g}$, denotes a system of complex numbers independent of $m$ and
$\tau $ . It depends only on the choice of the holomorphic square root of det$(C\tau +D)$.

\phantomsection\label{idx:48}
\phantomsection\label{idx:187}
\emph{Proof.} Put $K=C\tau+D$, $\widehat\tau=\sigma(\tau)$,
$c=(CD')_0$, $d=(AB')_0$, and $q=(\widehat\tau c+d)/2$.
We first take $m=(0,w)$. Removing the phase in Definition 2.1 gives
\[
G(w):=e^{-2\pi i\Phi_{(0,w)}(\sigma)}
\vartheta[\sigma\{(0,w)\}](\widehat\tau)
=C_0e^{\pi i(-w'K^{-1}Cw+w'K^{-1}c)}
\vartheta(\widehat\tau,q+K^{-t}w),
\]
where $C_0=\exp\bigl(\pi i(\widehat\tau[c]/4+c'd/2)\bigr)$ is independent
of $w$. The symplectic identities give
\[
K^{-t}=A-\widehat\tau C,\qquad K^{-t}\tau=\widehat\tau D-B.
\]
Applying the elementary quasi-periodicity of $\vartheta(\widehat\tau,z)$
to these two identities yields, for $h\in\mathbb Z^g$,
\[
\begin{aligned}
G(w+h)&=e^{\pi i(-h'A'Ch+h'A'c+h'C'd)}G(w)=G(w),\\
G(w+\tau h)&=e^{-\pi i(\tau[h]+2h'w)}
 e^{-\pi i(h'D'Bh+h'B'c+h'D'd)}G(w)\\
&=e^{-\pi i(\tau[h]+2h'w)}G(w).
\end{aligned}
\]
The extra integer exponents are even: the diagonal identities modulo $2$
are
\[
(A'C)_0+A'c+C'd=0,\qquad (B'D)_0+B'c+D'd=0.
\]
They follow by taking diagonals in the symplectic relations. Equivalently,
they express $\sigma^{-1}\{\sigma\{0\}\}\equiv0\pmod1$.

An entire function with these two quasi-periodicities is a constant multiple
of $\vartheta(\tau,w)$. Indeed, its $\mathbb Z^g$-periodic Fourier expansion
has coefficients $a_h=a_0e^{\pi i\tau[h]}$. Thus $G(w)/\vartheta(\tau,w)$
is independent of $w$ wherever the quotient is defined, and the resulting
identity extends across its zeros.

For general $m=(a,b)$ set $w=b+\tau a$ and use
\[
\vartheta[a;b](\tau)=e^{\pi i(\tau[a]+2a'b)}\vartheta[0;w](\tau).
\]
Expanding the transformed upper and lower characteristics and using
$\widehat\tau(C\tau+D)=A\tau+B$ gives the identity
\[
\frac{\vartheta[\sigma\{(a,b)\}](\widehat\tau)}
 {e^{2\pi i\Phi_{(a,b)}(\sigma)}\vartheta[a;b](\tau)}
=
\frac{\vartheta[\sigma\{(0,w)\}](\widehat\tau)}
 {e^{2\pi i\Phi_{(0,w)}(\sigma)}\vartheta[0;w](\tau)}.
\]
Hence this quotient is independent of the characteristic. Lemma 1.3
identifies it with $\kappa(\sigma)\sqrt{\det K}$, with $\kappa(\sigma)$
independent of $\tau$. The identities extend holomorphically to all complex
characteristics.\hfill$\square$

\section{Some results about the multipliers}

We recall (Theorem 2.2)
\[
v(\sigma ,m)=\kappa (\sigma )\operatorname{exp}\left( 2\pi i\Phi _{m}(\sigma )\right)
\]

where
\[
- 2\Phi _{m}(\sigma )=(B^{\prime }D)[a]+(A^{\prime }C)[b]- 2a^{\prime }B^{\prime }Cb- (Da- Cb)^{\prime }(AB^{\prime })_{0}.
\]

The system of numbers $\kappa (\sigma )$ is very difficult. One reason is that it depends
on the choice of a square root of det$(C\tau +D)$. Easier, but still complicated is
$\kappa (\sigma )^{2}$. This section is devoted to derive some properties of it. Since $\Phi _{m}(\sigma )$ = 0
for $m$ = 0, this system is characterized by the formula
\[
\vartheta [\sigma \{ 0\} ](\sigma (\tau ))^{2}=\kappa (\sigma )^{2}\operatorname{det}(C\tau +D)\vartheta [0](\tau )^{2}.
\]

Notice that we use here only theta nullwerte.

\phantomsection\label{stmt:I:3.1}
\textbf{3.1 Lemma.} Let $\sigma \in \Gamma _{g}$ with the property $C$ = 0 or $B$ = 0, then
\[
\kappa (\sigma )^{2}=\operatorname{det}D.
\]

\phantomsection\label{idx:210}
Proof. This formula is trivial for unimodular transformations $\tau \mapsto  \tau [U]$. For
translations $\tau \mapsto  \tau +S$ it follows from
\[
\vartheta \left[ \begin{matrix}0 \\ (1/2)S_{0}\end{matrix}\right](\tau +S)=\sum _{p}\operatorname{exp}\left( \pi i((\tau +S)[p]+p^{\prime }S_{0})\right)=\vartheta [0](\tau ).
\]

Here one has to use $S[p]+S_{0}^{\prime }p\equiv $ 0 mod 2. This proves the Lemma in the case
$C$ = 0. In the case $B$ = 0 we use the formula
\[
\left( \begin{matrix}A & 0 \\ C & D\end{matrix}\right)=I\left( \begin{matrix}- D & C \\ 0 & - A\end{matrix}\right)I.
\]

By using twice the inversion formula one can reduce this case to the first one.
\[
\square 
\]

The substitutions in the Lemma generate the modular group. Hence one
needs a formula for $\kappa (\sigma _{1}\sigma _{2})^{2}$ in terms of $\kappa (\sigma _{1})^{2}$, $\kappa (\sigma _{2})^{2}$.

\phantomsection\label{stmt:I:3.2}
\textbf{3.2 Lemma.} Let $\sigma _{1},\sigma _{2}\in \Gamma _{g}$. Then
\[
\kappa (\sigma _{1}\sigma _{2})^{2}=\kappa (\sigma _{1})^{2}\kappa (\sigma _{2})^{2}\operatorname{exp}\left( 4\pi i\Phi _{\sigma _2\{0\}}(\sigma _1)\right).
\]

Proof. Set $\sigma _{3}$ = $\sigma _{1}\sigma _{2}$. We know
\[
\vartheta [\sigma _{3}\{ 0\} ](\sigma _{3}(\tau ))^{2}=\kappa (\sigma _{3})^{2}\det(C_3\tau+D_3)\vartheta [0](\tau )^2.
\]

On the other hand, the two characteristics differ by an integral vector.
Since they are half-integral, their theta squares agree:
\[
\vartheta[\sigma_3\{0\}](\sigma_3\tau)^2
=\vartheta[\sigma_1\{\sigma_2\{0\}\}](\sigma_1(\sigma_2\tau))^2.
\]

This equals
\[
\kappa (\sigma _{1})^{2}\operatorname{exp}\left( 4\pi i\Phi _{\sigma _2\{0\}}(\sigma _1)\right)\det(C_1\sigma_2(\tau)+D_1)\vartheta [\sigma _{2}\{ 0\} ](\sigma _{2}(\tau ))^{2}.
\]

The claim now immediately follows. $\square $

From Lemma 3.2 we obtain the following result.

\phantomsection\label{idx:165}
\phantomsection\label{stmt:I:3.3}
\textbf{3.3 Lemma.} The numbers $\kappa (\sigma )$ are 8th roots of unity.

Proof. We know that $\kappa ^{8}$ is a character (Lemma 3.2). Hence it is sufficient to
prove that it is trivial on generators. We know from the appendices that $\Gamma_g$
is generated by matrices with $C$ = 0 or $B$ = 0. For them we can apply Lemma
\[
3.1.\square 
\]

Another application of the Lemmas 3.1 and 3.2 gives the following result.

\phantomsection\label{stmt:I:3.4}
\textbf{3.4 Lemma.} For $\sigma \in \Gamma _{g}$ we have
\[
\kappa (\sigma )^{4}=(- 1)^{\operatorname{tr}(B^{\prime }C)}.
\]

Proof. We consider
\[
\chi (\sigma )=\kappa (\sigma )^{4}(- 1)^{trB^{\prime }C}.
\]

We have to show that $\chi $ = 1. In a first step we show that $\chi $ is a character on
$\Gamma _{g}$. This means $\chi (\sigma _{3})$ = $\chi (\sigma _{1})\chi (\sigma _{2})$ for $\sigma _{3}$ = $\sigma _{1}\sigma _{2}$. In obvious notation we
have
\[
\chi (\sigma _{i})=\kappa (\sigma _{i})^4(- 1)^{\operatorname{tr}(B_{i}^{\prime }C_{i})}.
\]

The claim is
\[
\kappa (\sigma _{3})^{4}(- 1)^{\operatorname{tr}(B_{3}^{\prime }C_{3})}=\kappa (\sigma _{1})^{4}\kappa (\sigma _{2})^{4}(- 1)^{\operatorname{tr}(B_{1}^{\prime }C_{1}+B_{2}^{\prime }C_{2})}.
\]

Now we apply Lemma 3.2. The claim gets now
\[
\operatorname{exp}(8\pi i\Phi _{\sigma _{2}\{ 0\} }(\sigma _{1}))=(- 1)^{\operatorname{tr}(B_{1}^{\prime }C_{1}+B_{2}^{\prime }C_{2}+B_{3}^{\prime }C_{3})}.
\]

From the definition of $\Phi $ follows
\[
4\Phi _{m}(\sigma )\equiv 2(B^{\prime }D)[a]+2(A^{\prime }C)[b]\bmod 2.
\]

This implies
\[
8\Phi _{\sigma _{2}\{ 0\} )}(\sigma _{1})\equiv (B_{1}^{\prime }D_{1})[(C_{2}D_{2}^{\prime })_{0}]+(A_{1}^{\prime }C_{1})[(A_{2}B_{2}^{\prime })_{0}]\bmod 2.
\]

\phantomsection\label{idx:155}
So the statement has been reduced to
\[
(B_{1}^{\prime }D_{1})[(C_{2}D_{2}^{\prime })_{0}]+(A_{1}^{\prime }C_{1})[(A_{2}B_{2}^{\prime })_{0}]\equiv \operatorname{tr}(B_{1}^{\prime }C_{1}+B_{2}^{\prime }C_{2}+B_{3}^{\prime }C_{3}))\bmod 2.
\]

We replace $B_{3}$ = $A_{1}B_{2}+B_{1}D_{2}$ and $C_{3}$ = $C_{1}A_{2}+D_{1}C_{2}$. Then
\[
\begin{gathered}\operatorname{tr}(B_{3}^{\prime }C_{3})=\operatorname{tr}(B_{2}^{\prime }A_{1}^{\prime }C_{1}A_{2}+B_{2}^{\prime }A_{1}^{\prime }D_{1}C_{2}+D_{2}^{\prime }B_{1}^{\prime }C_{1}A_{2}+D_{2}^{\prime }B_{1}^{\prime }D_{1}C_{2}) \\ =\operatorname{tr}(B_{1}^{\prime }D_{1}C_{2}D_{2}^{\prime }+A_{1}^{\prime }C_{1}A_{2}B_{2}^{\prime }+B_{2}^{\prime }A_{1}^{\prime }D_{1}C_{2}+D_{2}^{\prime }B_{1}^{\prime }C_{1}A_{2}).\end{gathered}
\]

Now we use the following simple rule for symmetric integral matrices $X,Y$ of
the same size.
\[
\operatorname{tr}(XY)\equiv X[Y_{0}]\bmod 2.
\]

This reduces the claim to
\[
\begin{gathered}\operatorname{tr}(B_{1}^{\prime }C_{1}+B_{2}^{\prime }C_{2})\equiv \operatorname{tr}(B_{2}^{\prime }A_{1}^{\prime }D_{1}C_{2}+D_{2}^{\prime }B_{1}^{\prime }C_{1}A_{2})\bmod 2 \\ \equiv \operatorname{tr}(A_{1}^{\prime }D_{1}C_{2}B_{2}^{\prime }+A_{2}D_{2}^{\prime }B_{1}^{\prime }C_{1})\bmod 2.\end{gathered}
\]

Finally we use the symplectic relations
\[
A_{1}^{\prime }D_{1}=E+C_{1}^{\prime }B_{1},A_{2}D_{2}^{\prime }=E+B_{2}C_{2}^{\prime }.
\]

Now the claim reduces to
\[
\operatorname{tr}(C_{1}^{\prime }B_{1}C_{2}B_{2}^{\prime }+B_{2}C_{2}^{\prime }B_{1}^{\prime }C_{1})\equiv 0\bmod 2
\]

which is clearly true, This completes the proof of Lemma 3.4. $\square $

\phantomsection\label{idx:84}
\phantomsection\label{idx:139}
Besides the principal congruence group we will use Igusa’s subgroup see
Appendix)
\[
\Gamma _{g}[q,2q]=\left\{ \sigma \in \Gamma _{g}[q];(AB^{\prime })_{0}\equiv (CD^{\prime })_{0}\equiv 0\bmod 2q\right\}.
\]

\phantomsection\label{idx:196}
The special case $q$ = 1 gives the theta group
\[
\Gamma _{g,\vartheta }=\Gamma _{g}[1,2].
\]

This group can be characterized by
\[
\sigma \{ 0\} \equiv 0\bmod 1.
\]

For $\sigma \in \Gamma _{g,\vartheta }$ we have $\vartheta [0]$ = $\vartheta [\sigma \{ 0\} ]$.

\phantomsection\label{idx:198}
We denote by $v_{\vartheta }(\sigma )$, $\sigma \in \Gamma _{g,\vartheta }$, the restriction of $\kappa $ to the theta group. This
is the so called theta multiplier system. So we have
\[
v_{\vartheta }(\sigma )=v(\sigma ,0)=\kappa (\sigma )(\sigma \in \Gamma _{g,\vartheta }).
\]

This is an 8th root of unity. The transformation formula can be simplified
considerably if $\sigma $ is contained in the theta group.

\phantomsection\label{stmt:I:3.5}
\textbf{3.5 Theorem.} The modified theta series
\[
\widetilde{\vartheta }[m]=e^{- \pi ia^{\prime }b}\vartheta [m]
\]

satisfies for all $\sigma \in \Gamma _{g,\vartheta }$ the transformation formula
\[
\widetilde{\vartheta }[\sigma ^{\prime - 1}\cdot m](\sigma (\tau ))=v_{\vartheta }(\sigma )\operatorname{det}(C\tau +D)^{1/2}\widetilde{\vartheta }[m](\tau ).
\]

Proof.
Warning. If $\sigma $ is contained in the theta group, then
\[
\sigma \{ m\} \equiv \sigma ^{\prime - 1}m\pmod1.
\]

Both sides are not equal. Hence $\vartheta [\sigma \{ m\} ]$ and $\vartheta [\sigma ^{\prime - 1}m]$ may be different. An
easy calculation shows
\[
\vartheta [\sigma \{ m\} ]=\vartheta [\sigma ^{\prime - 1}m]\cdot \operatorname{exp}(\pi i(Da- Cb)^{\prime }(AB^{\prime })_{0}).\square 
\]

\phantomsection\label{stmt:I:3.6}
\textbf{3.6 Definition.} A column $m$ = $\left( \begin{matrix}a \\ b\end{matrix}\right)\in \mathbb{Z}^{2g}$ is called even (as characteristic) if
$a^{\prime }b$ is even and odd else.

The suffix “as characteristic” just indicates that “even” does not mean that
$m/2$ is integral.

Now we assume that $m$ is half integral, $2m\in \mathbb{Z}^{2g}$.

\phantomsection\label{stmt:I:3.7}
\textbf{3.7 Remark.} Let $m$ be half integral. The theta constant $\vartheta [m]$ vanishes identically if and only if $2m$ is odd.

In particular $\vartheta $ = $\vartheta [0]$ is non-zero. Hence $v_{\vartheta }$ is determined by the transformation formula
\[
\vartheta (\sigma \tau )=v_{\vartheta }(\sigma )\sqrt{\operatorname{det}(C\tau +D)}\vartheta (\tau ),\sigma \in \Gamma _{g,\vartheta }.
\]

This formula implies.

\phantomsection\label{stmt:I:3.8}
\textbf{3.8 Lemma.} The square $v_{\vartheta }^{2}$ is a character on $\Gamma _{g,\vartheta }$.

We restrict this character to $\Gamma _{g}[2]$.

\phantomsection\label{stmt:I:3.9}
\textbf{3.9 Theorem.} For $\sigma \in \Gamma _{g}[2]$ one has
\[
v_{\vartheta }(\sigma )^{2}=\kappa (\sigma )^{2}=(- 1)^{(\operatorname{tr}D- g)/2}.
\]

Proof. We denote the right hand side by $\varepsilon (\sigma )$. In a first step we show that this
is a character on $\Gamma $, i.e. $\varepsilon (\sigma _{1}\sigma _{2})$ = $\varepsilon (\sigma _1)\varepsilon (\sigma _2)$. One has
\[
\sigma _{1}\sigma _{2}=\left( \begin{matrix}\ast  & \ast  \\ \ast  & C_{1}B_{2}+D_{1}D_{2}\end{matrix}\right).
\]

\[
\begin{gathered}\varepsilon (\sigma _{1}\sigma _{2})=(- 1)^{(\operatorname{tr}(C_{1}B_{2}+D_{1}D_{2})- g)/2}. \\ \varepsilon (\sigma _{1})=(- 1)^{(\operatorname{tr}D_{1}- g)/2},\varepsilon (\sigma _{2})=(- 1)^{(\operatorname{tr}D_{2}- g)/2},\end{gathered}
\]

Since $C_1B_2\equiv0\pmod4$ we get
\[
\varepsilon (\sigma _{1}\sigma _{2})=(- 1)^{(\operatorname{tr}(D_{1}D_{2})- g)/2}.
\]

The claim is
\[
\operatorname{tr}(D_{1})- g+\operatorname{tr}(D_{2})- g\equiv \operatorname{tr}(D_{1}D_{2})- gmod4.
\]

We write $D_{1}$ = $E$ + $2X_{1}$, $D_{2}$ = $E$ + $2X_{2}$ with integral $X_{1},X_{2}$. Then we get
\[
\operatorname{tr}(D_{1}D_{2})\equiv g+2\operatorname{tr}(X_{1})+2\operatorname{tr}(X_{2})
\]

and the claim follows.

Now we make use of the fact that $\Gamma _{g}[2]$ is generated by the matrices where
$C$ = 0 or $B$ = 0. It is enough to verify the formula in Theorem 3.9 for the
generators. We start with $C$ = 0. We use
\[
\left( \begin{matrix}A & B \\ 0 & D\end{matrix}\right)=\left( \begin{matrix}U & 0 \\ 0 & U^{\prime - 1}\end{matrix}\right)\left( \begin{matrix}E & S \\ 0 & E\end{matrix}\right),U=A,S=A^{- 1}B.
\]

Both factors are in $\Gamma _{g}[2]$. It is clear that $\vartheta (\tau )$ is invariant under both transformations. So this is case is clear.

\phantomsection\label{idx:32}
Now we come to the case $B$ = 0. A similar decomposition as above reduces
this case to
\[
\sigma =\left( \begin{matrix}E & 0 \\ S & E\end{matrix}\right).
\]

Here we use
\[
\left( \begin{matrix}E & 0 \\ S & E\end{matrix}\right)=\left( \begin{matrix}0 & E \\ - E & 0\end{matrix}\right)\left( \begin{matrix}E & -S \\ 0 & E\end{matrix}\right)\left( \begin{matrix}0 & - E \\ E & 0\end{matrix}\right).
\]

For all three factors the transformation formulas for $\vartheta (\tau )$ are known and one
can verify the formula in Theorem 3.9 for $\sigma $. $\square $

A special case of Theorem 3.9 is the following theorem.

\phantomsection\label{stmt:I:3.10}
\textbf{3.10 Theorem.} The square of the theta multiplier system $v_{\vartheta }^{2}$ is trivial on
\[
\Gamma _{g}[4,8].
\]

Corollary. The products $\vartheta [m]\vartheta [n]$, where $m,n$ are half-integral, are modular
forms on $\Gamma _{g}[4,8]$ of weight 1 with respect to the trivial multiplier system.

Actually $v_{\vartheta }^{2}$ is trivial on a subgroup of index two of $\Gamma _{g}[2]$ that does not contain
the diagonal matrix
\[
\left( \begin{matrix}U & 0 \\ 0 & U\end{matrix}\right),U=\operatorname{diag}(-1,1,\ldots,1).
\]

We will not use this.

\section{A group of characters}

We now specialize the theta transformation formula (Theorem 1.6) to the case
where $\sigma $ lies in $\Gamma _{g}[2]$. We recall the action (Lemma 1.7)
\[
\sigma (\tau ,z)=(\sigma (\tau ),(C\tau +D)^{\prime - 1}z).
\]

The function $\vartheta [0](\tau ,z)$ is not identically zero. Hence we may consider the
quotient $\vartheta [m](\tau ,z)/\vartheta [0](\tau ,z)$. The transformation formula then simplifies to
\[
\frac{\vartheta [\sigma \{ m\} ]}{\vartheta [\sigma \{ 0\} ]}(\sigma (\tau ,z))=\frac{v(\sigma ,m)}{v(\sigma ,0)}\frac{\vartheta [m](\tau ,z)}{\vartheta [0](\tau ,z)}.
\]

Now assume that $m$ is half integral and that $\sigma \in \Gamma _{g}[2]$. Then $\sigma \{ m\} \equiv m$ mod 1.
By Lemma 1.5 we obtain
\[
\vartheta [\sigma \{ m\} ]=C(\sigma ,m)\vartheta [m]
\]

with a constant $C(\sigma ,m)$ described there,

\[
C(\sigma,m)=(-1)^{2a'(\widetilde b-b)}\quad\text{where }\widetilde m=\sigma\{m\}=\binom{\widetilde a}{\widetilde b}.
\]

In the case $m$ = 0 this constant equals 1. Hence
\[
\frac{C(\sigma ,m)\vartheta [m]}{\vartheta [0]}(\sigma (\tau ,z))=\frac{v(\sigma ,m)}{v(\sigma ,0)}\frac{\vartheta [m](\tau ,z)}{\vartheta [0](\tau ,z)}.
\]

\phantomsection\label{stmt:I:4.1}
\textbf{4.1 Proposition.} Assume that $m$ is half integral. For $\sigma \in \Gamma _{g}[2]$ one has
\[
\frac{\vartheta [m]}{\vartheta [0]}(\sigma (\tau ,z))=\chi _{m}(\sigma )\frac{\vartheta [m](\tau ,z)}{\vartheta [0](\tau ,z)},
\]

where $\chi _{m}$ : $\Gamma _{g}[2]\to S^{1}$ is a character. Explicitly,
\[
\chi _{m}(\sigma )=C(\sigma ,m)^{- 1}\frac{v(\sigma ,m)}{v(\sigma ,0)}.
\]

The proof is immediate. $\square $

We now use the expression for $v(\sigma ,m)$ from Theorem 2.2,
\[
v(\sigma ,m)=\kappa (\sigma )\operatorname{exp}\left( 2\pi i\Phi _{m}(\sigma )\right).
\]

This yields the following expression for $\chi _{m}$.

\phantomsection\label{stmt:I:4.2}
\textbf{4.2 Remark.} One has
\[
\chi _{m}(\sigma )=C(\sigma ,m)^{- 1}\operatorname{exp}\left( 2\pi i\Phi _{m}(\sigma )\right).
\]

We recall
\[
- 2\Phi _{m}(\sigma )=(B^{\prime }D)[a]+(A^{\prime }C)[b]- 2a^{\prime }B^{\prime }Cb- (Da- Cb)^{\prime }(AB^{\prime })_{0},
\]

and

\[
C(\sigma,m)=(-1)^{2a'(\widetilde b-b)}\quad\text{where }\widetilde m=\sigma\{m\}=\binom{\widetilde a}{\widetilde b}.
\]

\phantomsection\label{idx:49}
The formalism simplifies if one restricts to half integral $m$ such that $2m$ is an
even characteristic. In this case the theta null value $\vartheta [m](\tau )$ := $\vartheta [m](\tau ,0)$ is
not identically zero as a function of $	au$. Hence Proposition 4.1 specializes (for $z$ = 0) to
\[
\frac{\vartheta [m]}{\vartheta [0]}(\sigma (\tau ))=\chi _{m}(\sigma )\frac{\vartheta [m](\tau )}{\vartheta [0](\tau )}.
\]

If we insert
\[
\vartheta [0](\sigma (\tau ))=v_{\vartheta }(\sigma )\sqrt{\operatorname{det}(C\tau +D)}\vartheta [0](\tau ),
\]

we obtain the following result.

\phantomsection\label{stmt:I:4.3}
\textbf{4.3 Proposition.} Assume that $m$ is half integral such that $2m$ is an even
characteristic, and assume $\sigma \in \Gamma _{g}[2]$. Then
\[
\vartheta [m](\sigma (\tau ))=v_{\vartheta }(\sigma )\chi _{m}(\sigma )\sqrt{\operatorname{det}(C\tau +D)}\vartheta [m](\tau ).
\]

From Remark 4.2 it follows that $\chi _{m}(\sigma )$ = 1 for $\sigma \in \Gamma [4,8]$. One also computes

1 in the even case,
\[
\chi _{m}(- E)=\{
\]

$- 1$ in the odd case.

We introduce the groups
\[
H_{g}=\Gamma _{g}[2]/\Gamma _{g}[4,8],H_{g}/\pm =\Gamma _{g}[2]/\pm \Gamma _{g}[4,8].
\]

We obtain the following result.

\phantomsection\label{stmt:I:4.4}
\textbf{4.4 Proposition.} Let $m$ be half integral. Then $\chi _{m}$ may be regarded as a
character $\chi _{m}$ : $H_{g}\to S^{1}$. In the even (odd) case the character is even (odd) in
the sense that $\chi _{m}(- \sigma )$ = $\chi _{m}(\sigma )$ (respectively $\chi _{m}(- \sigma )$ = $- \chi _{m}(\sigma ))$.

Corollary. In the even case the $\vartheta [m]$ are modular forms on $\pm \Gamma _{g}[4,8]$ of weight
$1/2$ with the same multiplier system $v_{\vartheta }$,
\[
\vartheta [m](\sigma (\tau ))=v_{\vartheta }(\sigma )\sqrt{\operatorname{det}(C\tau +D)}\vartheta [m](\tau ).
\]

We may write this as $\vartheta [m]\in [\pm \Gamma _{g}[4,8],1/2,v_{\vartheta }]$. The computation of $v_{\vartheta }$ is a
difficult problem. One would like to express it in terms of Jacobi symbols. In
a certain sense this can be done, but not in a simple way \cite{Sta}, \cite{Sty1}, \cite{Sty2}.
We are content with weaker results.

Our next goal is to describe the group $H_{g}$ and its characters.

\phantomsection\label{idx:24}
\phantomsection\label{stmt:I:4.5}
\textbf{4.5 Lemma.} The commutator subgroup of $\Gamma _{g}[2]$ is contained in $\Gamma _{g}[4,8]$. Hence
$H_{g}$ is a finite abelian group.

Proof. We use the generators
\[
\left( \begin{matrix}E & S \\ 0 & E\end{matrix}\right),\left( \begin{matrix}U & 0 \\ 0 & U^{\prime - 1}\end{matrix}\right),\left( \begin{matrix}E & 0 \\ S & E\end{matrix}\right)
\]

of $\Gamma _{g}[2]$. It suffices to show that the commutator of any two generators is
contained in $\Gamma _{g}[4,8]$. This is straightforward and may be left to the reader.
\[
\square 
\]

\phantomsection\label{idx:188}
We exhibit a finite system of generators. For this we use the notation
\[
T^{S}=\left( \begin{matrix}E & S \\ 0 & E\end{matrix}\right),T_{S}=\left( \begin{matrix}E & 0 \\ S & E\end{matrix}\right),P_{U}=\left( \begin{matrix}U & 0 \\ 0 & U^{\prime - 1}\end{matrix}\right).
\]

Next we give a list of generators. We begin with the case $g$ = 2.
\[
1)T^{S}:S=\left( \begin{matrix}2 & 0 \\ 0 & 0\end{matrix}\right),\left( \begin{matrix}0 & 0 \\ 0 & 2\end{matrix}\right).
\]

2) $T_{S}$ : $S$ as in 1).
\[
3)T^{S}:S=\left( \begin{matrix}0 & 2 \\ 2 & 0\end{matrix}\right).
\]

4) $T_{S}$ : $S$ as in 3).
\[
5)P_{U}:U=\left( \begin{matrix}1 & 0 \\ 0 & - 1\end{matrix}\right),\left( \begin{matrix}- 1 & 0 \\ 0 & 1\end{matrix}\right),\left( \begin{matrix}1 & 2 \\ 0 & 1\end{matrix}\right),\left( \begin{matrix}1 & 0 \\ 2 & 1\end{matrix}\right).
\]

One easily computes the orders of the above elements in the group $H_{2}$. In cases
1) and 2) the order is 4. In all remaining cases the order is 2. Since the group
$H_{g}$ is abelian, we obtain a homomorphism
\[
(\mathbb{Z}/4\mathbb{Z})^{4}\times (\mathbb{Z}/2\mathbb{Z})^{6}\longrightarrow  H_{2}.
\]

This construction generalizes immediately to arbitrary $g$.

1) Take for $S$ matrices with exactly one non-zero diagonal entry, equal to 2.

There are $g$ such matrices.

2) The same as in 1), again $g$ matrices.

3) Take for $S$ symmetric matrices with zero diagonal and exactly one non-zero

entry above (and hence below) the diagonal, equal to 2. There are $g(g- 1)/2$

such matrices.

4) The same as in 3), again $g(g- 1)/2$ matrices.

5) There are two cases.

a) Take $U$ to be diagonal matrices with $g- $ 1 entries equal to 1 and one

entry equal to $- 1$. There are $g$ such matrices.

b) Take $U$ to be matrices with ones on the diagonal and exactly one non-

zero off-diagonal entry equal to 2. There are $g(g- 1)$ such matrices.

The matrices 1) and 2) have order 4 in $H_{g}$. Their number is $2g$. The others
have order 2. Their number is
\[
g(g- 1)+g+g(g- 1)=g(2g- 1).
\]

So we obtain a surjective homomorphism
\[
(\mathbb{Z}/4\mathbb{Z})^{2g}\times (\mathbb{Z}/2\mathbb{Z})^{g(2g- 1)}\longrightarrow  H_{g}.
\]

The order of the group on the left hand side is $2^{2g^{2}+3g}$.

\phantomsection\label{stmt:I:4.6}
\textbf{4.6 Proposition.} The constructed homomorphism
\[
(\mathbb{Z}/4\mathbb{Z})^{2g}\times (\mathbb{Z}/2\mathbb{Z})^{g(2g- 1)}\longrightarrow  H_{g}
\]

is an isomorphism.

Proof. We use well-known index formulas
\[
[\Gamma _{g}[2]:\Gamma _{g}[4]]=2^{g(2g+1)},[\Gamma _{g}[4]:\Gamma _{g}[4,8]]=2^{2g}.
\]

They imply that the order of $H_{g}$ is $2^{g(2g+3)}$. This is the same as the order of
the left hand side. $\square $

We now compute the characters $\chi _{m}$ on the generators.

\phantomsection\label{stmt:I:4.7}
\textbf{4.7 Lemma.} One has
\[
\chi _{m}(T^{S})=e^{\pi iS[a]},\chi _{m}(T_{S})=e^{- \pi iS[b]},\chi _{m}(P_{U})=e^{2\pi ib^{\prime }(U^{\prime - 1}a- a)}.
\]

\emph{Proof.} Work throughout with theta functions in $z$, so that odd
characteristics cause no cancellation of an identically zero nullwert.
For $T^S$ the series and the congruence $S[p+a]\equiv S[a]\pmod2$
give the first formula, with $z$ unchanged. For $T_S$, apply the inversion
formula with its transformed $z$-argument, then the translation formula
for $-S$, and invert again. In the ratio to $\vartheta[0](\tau,z)$ the
determinant and the exponential quadratic in $z$ cancel. The remaining
characteristic factor is $e^{-\pi i S[b]}$.

For $P_U$, the change of summation variable gives
\[
\vartheta[a;b](U\tau U',Uz)
=\vartheta[U'a;U^{-1}b](\tau,z).
\]
Since $U\equiv I\pmod2$, both characteristics differ integrally from
$(a,b)$. Lemma 1.5 gives the factor
$e^{2\pi i a'(U^{-1}b-b)}=e^{2\pi i b'(U^{-t}a-a)}$.
The corresponding factor for the zero characteristic is $1$.
The identities hold as identities of meromorphic ratios in $z$ and
therefore determine the characters for even and odd characteristics alike.
\hfill$\square$

Let $N$ be an integral matrix with $2g$ rows, $N$ = $(n_{1},...,n_{r})$. We set
$m_{i}$ = $n_{i}/2$ and consider the character
\[
\chi ^{N}:=\chi _{m_{1}}...\chi _{m_{r}}.
\]

\phantomsection\label{stmt:I:4.8}
\textbf{4.8 Theorem.} Let $N_{1},N_{2}$ be two integral matrices with $2g$ rows (and maybe
different numbers of columns). Then $\chi ^{N_{1}}$ = $\chi ^{N_{2}}$ if and only if
\[
N_{1}N_{1}^{\prime }\equiv N_{2}N_{2}^{\prime }\bmod 2,\operatorname{diag}(N_{1}N_{1}^{\prime })\equiv \operatorname{diag}(N_{2}N_{2}^{\prime })\bmod 4.
\]

This condition depends only on $N_{1}$ and $N_{2}$ mod 2.

Corollary. The character $\chi ^{N}$ is trivial if and only if
\[
NN^{\prime }\equiv 0\bmod 2,\operatorname{diag}(NN^{\prime })\equiv 0\bmod 4.
\]

\chapter{Theta relations}
\phantomsection\label{idx:201}

\section{Riemann’s theta relations}

There is a generalization of the theta constants involving symmetric positive
definite rational $r\times r$ matrices $S$. An easy example is the series
\[
\vartheta ^{S}(\tau )=\sum _{N\in \mathbb{Z}^{r\times g}}\operatorname{exp}(\pi i\operatorname{tr}(S[N]\tau )),\tau \in \mathcal{H}_{g}.
\]

Notice that
\[
\operatorname{tr}(S[N]\tau )=\operatorname{tr}(\tau [N^{\prime }]S).
\]

In the case of the $1\times 1$ matrix $S$ = (1) we get
\[
\vartheta ^{S}(\tau )=\vartheta (\tau ).
\]

One can also introduce characteristics in this setting,
\[
\vartheta ^{S}\left[ \begin{matrix}A \\ B\end{matrix}\right](\tau )=\sum _{N\in \mathbb{Z}^{r\times g}}\operatorname{exp}(\pi i\operatorname{tr}(S[N+A]\tau +2(N+A)^{\prime }B)),A,B\in \mathbb{C}^{r\times g}.
\]

One can also introduce an extra variable $Z\in \mathbb{C}^{r\times g}$,
\[
\vartheta ^{S}\left[ \begin{matrix}A \\ B\end{matrix}\right](\tau ,Z)=\vartheta ^{S}\left[ \begin{matrix}A \\ B+Z\end{matrix}\right](\tau )
\]

So
\[
\vartheta ^{S}\left[ \begin{matrix}A \\ B\end{matrix}\right](\tau ,Z)=\sum _{N\in \mathbb{Z}^{r\times g}}\operatorname{exp}(\pi i\operatorname{tr}(S[N+A]\tau +2(N+A)^{\prime }(B+Z))).
\]

In this context one usually assumes that $A,B$ are rational (while $Z$ is variable).

\phantomsection\label{stmt:II:1.1}
\textbf{1.1 Lemma.} Assume
\[
S=\left( \begin{matrix}S_{1} & 0 \\ 0 & S_{2}\end{matrix}\right).
\]

Then
\[
\vartheta ^{S}\left[ \begin{matrix}A \\ B\end{matrix}\right](\tau ,Z)=\vartheta ^{S_{1}}\left[ \begin{matrix}A_{1} \\ B_{1}\end{matrix}\right](\tau ,Z_{1})\cdot \vartheta ^{S_{2}}\left[ \begin{matrix}A_{2} \\ B_{2}\end{matrix}\right](\tau ,Z_{2}),
\]

where $A$ = $(A_{1},A_{2})$, $B$ = $(B_{1},B_{2})$, $Z$ = $(Z_{1},Z_{2})$.

The proof is trivial and can be omitted. $\square $

A special case is
\[
\vartheta ^{E}\left[ \begin{matrix}A \\ B\end{matrix}\right](\tau ,Z)=\prod _{\nu =1}^{r}\vartheta \left[ \begin{matrix}a_{\nu } \\ b_{\nu }\end{matrix}\right](\tau ,z_{\nu }).
\]

Here $A^{\prime }$ = $(a_{1},...,a_{r})$ and similarly $B^{\prime },Z^{\prime }$, and $E$ denotes the $r\times r$ unit matrix.

There is a flexible way to express $\vartheta ^{S}\left[ \begin{matrix}A \\ B\end{matrix}\right](\tau )$ for rational $A,B$.

\phantomsection\label{idx:172}
\phantomsection\label{stmt:II:1.2}
\textbf{1.2 Definition.} A function $f$ : $\mathbb{Q}^{r\times g}\to \mathbb{C}$ is called a Schwartz function if
there exists a natural number $\ell $ such that
a) The support of $f$ is contained in ($1/\ell )\mathbb{Z}^{r\times g}$.
b) $f(X+Y)$ = $f(X)$ if $Y\in \ell \mathbb{Z}^{r\times g}$.

If $f$ is a Schwartz function, one can define a theta series
\[
\vartheta ^{S}[f](\tau )=\sum _{N\in \mathbb{Q}^{r\times g}}f(N)\operatorname{exp}(\pi i\operatorname{tr}(S[N]\tau )).
\]

The series $\vartheta \left[ \begin{matrix}A \\ B\end{matrix}\right](\tau )$ for rational $A,B$ are special cases, since
\[
f(N)=f_{A,B}(N)=\begin{cases}\exp(2\pi i\operatorname{tr}(N'B))&\text{if }N\in A+\mathbb Z^{r\times g},\\0&\text{else}\end{cases}
\]

is a Schwartz function. Just take $\ell $ such that $\ell A,\ell B$ are integral. Conversely,
every Schwartz function $f$ is a linear combination of functions $f_{A,B}$. To prove
this consider an $\ell $ as in the definition. Then $f$ can be considered as function
\[
f:(1/\ell )\mathbb{Z}^{r\times g}/\ell \mathbb{Z}^{r\times g}\longrightarrow  \mathbb{C}.
\]

Since a function on a finite abelian group is a linear combination of characters,
we can write $f$ as a linear combination of functions
\[
f(N)=\operatorname{exp}(2\pi i\operatorname{tr}(B^{\prime }N)),B\in (1/\ell )\mathbb{Z}^{r\times g}/\ell \mathbb{Z}^{r\times g}.
\]

We decompose ($1/\ell )\mathbb{Z}^{r\times g}/\ell \mathbb{Z}^{r\times g}$ into cosets mod $\mathbb{Z}^{r\times g}/\ell \mathbb{Z}^{r\times g}$. Then $f$ appears
as a linear combination of functions $f_{A,B}$.

\phantomsection\label{idx:117}
Mumford discovered that the following nearly trivial remark is a general
form of the classical Riemann theta relations.

1.3 Remark (Mumford). Let $S,T$ be symmetric positive definite rational
$r\times r$ matrices and let $S$ = $T[U]$ with a rational matrix $U$ . Then

$\vartheta ^{S}[f]$ = $\vartheta ^{T}[f^{\prime }]$ where $f^{\prime }(N)$ = $f(U^{- 1}N).$

We rewrite these relations for the $\vartheta \left[ \begin{matrix}A \\ B\end{matrix}\right](\tau )$. Consider the finite groups
\[
\begin{gathered}\mathcal{K}_{1}=U\mathbb{Z}^{r\times g}/(U\mathbb{Z}^{r\times g}\cap \mathbb{Z}^{r\times g}), \\ \mathcal{K}_{2}=U^{\prime - 1}\mathbb{Z}^{r\times g}/(U^{\prime - 1}\mathbb{Z}^{r\times g}\cap \mathbb{Z}^{r\times g}).\end{gathered}
\]

\phantomsection\label{stmt:II:1.4}
\textbf{1.4 Proposition.} Let $S,T$ be symmetric positive definite rational $r\times r$ matrices
and let $S$ = $T[U]$ with a rational matrix $U$ . For any two rational $r\times g$ matrices
$A,B$ the relation
\[
\vartheta ^{S}\left[ \begin{matrix}U^{- 1}A \\ U^{\prime }B\end{matrix}\right](\tau ,0)=\frac{1}{\#\mathcal{K}_{2}}\sum _{X\in \mathcal{K}_{1},Y\in \mathcal{K}_{2}}e^{- 2\pi i\operatorname{tr}(A^{\prime }Y)}\vartheta ^{T}\left[ \begin{matrix}A+X \\ B+Y\end{matrix}\right](\tau ,0)
\]

holds.

Proof. We have
\[
\vartheta ^{S}\left[ \begin{matrix}U^{- 1}A \\ U^{\prime }B\end{matrix}\right]=\sum _{N}f(N)\operatorname{exp}(\pi i\operatorname{tr}(S[N]\tau )),
\]

where $f=f_{U^{-1}A,U'B}$. From Remark 1.3 we get
\[
\vartheta ^{S}\left[ \begin{matrix}U^{- 1}A \\ U^{\prime }B\end{matrix}\right]=\vartheta ^{T}[f^{\prime }],
\]

where
\[
f'(N)=f(U^{-1}N)=\begin{cases}\exp(2\pi i\operatorname{tr}(N'B))&\text{if }N\in A+U\mathbb Z^{r\times g},\\0&\text{else}.\end{cases}
\]

\phantomsection\label{idx:31}
\phantomsection\label{idx:123}
We consider the coset decomposition
\[
U\mathbb Z^{r\times g}=\bigcup_{X:U\mathbb Z^{r\times g}/(\mathbb Z^{r\times g}\cap U\mathbb Z^{r\times g})}
(X+\mathbb Z^{r\times g}\cap U\mathbb Z^{r\times g}).
\]

Then we get
\[
f^{\prime }(N)=\sum _{X\in \mathcal{K}_{1}}h_{X}(N),
\]

where
\[
h_X(N)=\begin{cases}\exp(2\pi i\operatorname{tr}(N'B))&\text{if }N\in A+X+(\mathbb Z^{r\times g}\cap U\mathbb Z^{r\times g}),\\0&\text{else}.\end{cases}
\]

We want to compare this with
\[
f_{A+X,B}(N)=\begin{cases}
\exp(2\pi i\operatorname{tr}(N'B))&\text{if }N\in A+X+\mathbb Z^{r\times g},\\
0&\text{else}.
\end{cases}
\]
For this we consider the function
\[
\chi:\mathbb Z^{r\times g}\longrightarrow\mathbb C,\qquad
\chi(N)=\begin{cases}1&\text{for }N\in\mathbb Z^{r\times g}\cap U\mathbb Z^{r\times g},\\0&\text{else}.\end{cases}
\]
This can be written as
\[
\chi(N)=\frac1{\#\mathcal K_2}\sum_{Y\in\mathcal K_2}\exp(2\pi i\operatorname{tr}(Y'N)).
\]
We get
\[
f'(N)=\sum_X h_X(N)=\sum_X f_{A+X,B}(N)\chi(N-A-X).
\]
Here $N-A-X\in\mathbb Z^{r\times g}$ on the support of each summand.
Moreover, $\operatorname{tr}(Y'X)\in\mathbb Z$ for $X\in U\mathbb Z^{r\times g}$
and $Y\in U^{-t}\mathbb Z^{r\times g}$. Expanding the character average
therefore gives the factor $e^{-2\pi i\operatorname{tr}(A'Y)}$ and the
series with characteristic $(A+X,B+Y)$. This proves Proposition 1.4. \(\square\)

We now want to include also the variable $Z$. For this we notice that Proposition 1.4 extends by continuity to all real $A,B$ and by analytic continuation even to all complex $A,B$. In particular, we can apply it for $(A,B+Z)$ instead of $(A,B)$. Then we get

\phantomsection\label{stmt:II:1.5}
\textbf{1.5 Theorem (Mumford).}
\[
\vartheta^S\begin{bmatrix}U^{-1}A\\U'B\end{bmatrix}(\tau,U'Z)
=\frac1{\#\mathcal K_2}\sum_{X\in\mathcal K_1,Y\in\mathcal K_2}
e^{-2\pi i\operatorname{tr}(A'Y)}\vartheta^T\begin{bmatrix}A+X\\B+Y\end{bmatrix}(\tau,Z).
\]
From this general result flow several relations between the functions $\vartheta[m](\tau,z)$. As an outstanding example we treat now the classical Riemann theta relations.
\[
S=T=E\quad(4\times4\text{-unit matrix}),\qquad
U=\frac12\begin{pmatrix}1&1&1&1\\1&1&-1&-1\\1&-1&1&-1\\1&-1&-1&1\end{pmatrix}.
\]
Notice that the matrix $U$ has the property $U=U'=U^{-1}$. One readily verifies that the index of $\mathbb Z^4\cap U\mathbb Z^4$ in $U\mathbb Z^4$ equals two and that a complete system of representatives is given by
\[
(0,0,0,0),\quad(1/2,1/2,1/2,1/2).
\]
Consequently, $\mathcal K_1$ is represented by all matrices $X$ of size $4\times g$ whose columns are either $(0,0,0,0)'$ or $(1/2,1/2,1/2,1/2)'$. Hence $\#\mathcal K_1=2^g$. Notice furthermore that in this case $\mathcal K_1=\mathcal K_2$. We use the notation $A'=(a_1,\ldots,a_4)$

and similarly for $B,Z$. Thus the $a_{i},b_{i},z_{i}$ are columns with $g$ entries. We then
obtain
\[
(U^{- 1}A)^{\prime }=\left( \frac{a_{1}+a_{2}+a_{3}+a_{4}}{2},\frac{a_{1}+a_{2}- a_{3}- a_{4}}{2},\frac{a_{1}- a_{2}+a_{3}- a_{4}}{2},\frac{a_{1}- a_{2}- a_{3}+a_{4}}{2}\right)
\]

and similarly for $U^{\prime }B$ and $U^{\prime }Z$. Notice that $U$ = $U^{\prime }$ = $U^{- 1}$. So we obtain
\[
\begin{gathered}\vartheta ^{S}\left[ \begin{matrix}U^{- 1}A \\ U^{\prime }B\end{matrix}\right](\tau ,U^{\prime }Z)= \\ \vartheta \left[ \begin{matrix}\frac{a_{1}+a_{2}+a_{3}+a_{4}}{2} \\ \frac{b_{1}+b_{2}+b_{3}+b_{4}}{2}\end{matrix}\right](\tau ,\frac{z_{1}+z_{2}+z_{3}+z_{4}}{2})\cdot \cdot \cdot \vartheta \left[ \begin{matrix}\frac{a_{1}- a_{2}- a_{3}+a_{4}}{2} \\ \frac{b_{1}- b_{2}- b_{3}+b_{4}}{2}\end{matrix}\right](\tau ,\frac{z_{1}- z_{2}- z_{3}+z_{4}}{2}).\end{gathered}
\]

Now we obtain Riemann’s theta relation.

1.6 Theorem (Riemann’s theta relations). Let $a_{1},...,a_{4}$, $b_{1},...,b_{4}$ be
arbitrary columns in $\mathbb{Q}^{g}$ and $z_{1},...,z_{4}$ columns in $\mathbb{C}^{g}$. Set
\[
\begin{aligned}
w_1&=(z_1+z_2+z_3+z_4)/2,&w_2&=(z_1+z_2-z_3-z_4)/2,\\
w_3&=(z_1-z_2+z_3-z_4)/2,&w_4&=(z_1-z_2-z_3+z_4)/2.
\end{aligned}
\]

Then
\[
\begin{gathered}\vartheta \left[ \begin{matrix}\frac{a_{1}+a_{2}+a_{3}+a_{4}}{2} \\ \frac{b_{1}+b_{2}+b_{3}+b_{4}}{2}\end{matrix}\right](\tau ,w_{1})\cdot \cdot \cdot \vartheta \left[ \begin{matrix}\frac{a_{1}- a_{2}- a_{3}+a_{4}}{2} \\ \frac{b_{1}- b_{2}- b_{3}+b_{4}}{2}\end{matrix}\right](\tau ,w_{4})= \\ 2^{- g}\sum _{x,y\in \{ 0,1/2\} ^{g}}e^{- 2\pi iy^{\prime }(a_{1}+a_{2}+a_{3}+a_{4})}\vartheta \left[ \begin{matrix}a_{1}+x \\ b_{1}+y\end{matrix}\right](\tau ,z_{1})\cdot \cdot \cdot \vartheta \left[ \begin{matrix}a_{4}+x \\ b_{4}+y\end{matrix}\right](\tau ,z_{4}).\end{gathered}
\]

Of particular interest is the case where $z_{1}$ = $z_{2}$ + $z_{3}$ + $z_{4}$, since in this case
$w_{i}$ = $z_{i}$, for example
\[
w_{1}=(z_{1}+z_{2}+z_{3}+z_{4})/2=z_{2}+z_{3}+z_{4}=z_{1}.
\]

For example, this is the case if
\[
(z_{1},z_{2},z_{3},z_{4})=(z,z,0,0).
\]

We use the notations
\[
\begin{gathered}A=(a_{1},...,a_{4}),B=(b_{1},...,b_{4}), \\ AU=(\alpha _{1},...,\alpha _{4}),BU=(\beta _{1},...,\beta _{4}), \\ m_{i}=\left( \begin{matrix}a_{i} \\ b_{i}\end{matrix}\right),n_{i}=\left( \begin{matrix}\alpha _{i} \\ \beta_{i}\end{matrix}\right).\end{gathered}
\]

Then Riemann’s theta formula reads as follows.

1.7 Corollary of Theorem 1.6.
\[
\begin{gathered}\vartheta \left[ \begin{matrix}\alpha _{1} \\ \beta _{1}\end{matrix}\right](\tau ,z)\vartheta \left[ \begin{matrix}\alpha _{2} \\ \beta _{2}\end{matrix}\right](\tau ,z)\vartheta \left[ \begin{matrix}\alpha _{3} \\ \beta _{3}\end{matrix}\right](\tau ,0)\vartheta \left[ \begin{matrix}\alpha _{4} \\ \beta _{4}\end{matrix}\right](\tau ,0)= \\ 2^{- g}\sum _{x,y\in \{ 0,1/2\} ^{g}}e^{- 2\pi iy^{\prime }(a_{1}+a_{2}+a_{3}+a_{4})} \\ \vartheta \left[ \begin{matrix}a_{1}+x \\ b_{1}+y\end{matrix}\right](\tau ,z)\vartheta \left[ \begin{matrix}a_{2}+x \\ b_{2}+y\end{matrix}\right](\tau ,z)\vartheta \left[ \begin{matrix}a_{3}+x \\ b_{3}+y\end{matrix}\right](\tau ,0)\vartheta \left[ \begin{matrix}a_{4}+x \\ b_{4}+y\end{matrix}\right](\tau ,0).\end{gathered}
\]

The case where all $z_{i}$ are zero is of particular interest.

1.8 Theorem (Riemann’s quartic relations). Let $a_{1},...,a_{4}$, $b_{1},...,b_{4}$ be
arbitrary columns in $\mathbb{Q}^{g}$. Then
\[
\begin{gathered}\vartheta \left[ \begin{matrix}\frac{a_{1}+a_{2}+a_{3}+a_{4}}{2} \\ \frac{b_{1}+b_{2}+b_{3}+b_{4}}{2}\end{matrix}\right](\tau ,0)\cdot \cdot \cdot \vartheta \left[ \begin{matrix}\frac{a_{1}- a_{2}- a_{3}+a_{4}}{2} \\ \frac{b_{1}- b_{2}- b_{3}+b_{4}}{2}\end{matrix}\right](\tau ,0)= \\ 2^{- g}\sum _{x,y\in \{ 0,1/2\} ^{g}}e^{- 2\pi iy^{\prime }(a_{1}+a_{2}+a_{3}+a_{4})}\vartheta \left[ \begin{matrix}a_{1}+x \\ b_{1}+y\end{matrix}\right](\tau ,0)\cdot \cdot \cdot \vartheta \left[ \begin{matrix}a_{4}+x \\ b_{4}+y\end{matrix}\right](\tau ,0).\end{gathered}
\]

Let $m_{1},...,m_{4}$ be rational characteristics. We treat a special case. We take
vectors $m,m_{1},m_{2}$ in $\mathbb{Q}^{2g}$. Then we set
\[
\left( \begin{matrix}a_{1} \\ b_{1}\end{matrix}\right)=2m,\left( \begin{matrix}a_{2} \\ b_{2}\end{matrix}\right)=m_{1},\left( \begin{matrix}a_{3} \\ b_{3}\end{matrix}\right)=m_{2},\left( \begin{matrix}a_{4} \\ b_{4}\end{matrix}\right)=- (m_{1}+m_{2}).
\]

\phantomsection\label{idx:193}
Then the four theta characteristics on the left-hand side of Riemann’s theta
formula are
\[
m,m+m_{1},m+m_{2},m- m_{1}- m_{2}.
\]

Hence the theta formula tells us that $\vartheta [m]\vartheta [m+m_{1}]\vartheta [m+m_{2}]\vartheta [m- m_{1}- m_{2}]$
is a linear combination of $\vartheta [n+2m]\vartheta [n+m_{1}]\vartheta [n+m_{2}]\vartheta [n- m_{1}- m_{2}]$ where
$n$ runs through $\{ 0,1/2\} ^{2g}$.

We modify the notation and write
\[
m=\left( \begin{matrix}a \\ b\end{matrix}\right),m_{1}=\left( \begin{matrix}a_{1} \\ b_{1}\end{matrix}\right),m_{2}=\left( \begin{matrix}a_{2} \\ b_{2}\end{matrix}\right),n=\left( \begin{matrix}\alpha  \\ \beta \end{matrix}\right).
\]

We also use the notation
\[
\langle m,n\rangle =a^{\prime }\beta - b^{\prime }\alpha .
\]

The factor after the sum in Riemann’s relation is, in the new notation,
\[
e^{- 4\pi ia^{\prime }\beta }.
\]

Now assume that $m$ is half-integral. Then we obtain
\[
\vartheta [n+2m]=e^{4\pi i\alpha ^{\prime }b}\vartheta [n].
\]

The product of the two factors is
\[
e^{- 4\pi ia^{\prime }\beta }e^{4\pi i\alpha ^{\prime }b}=e^{- 4\pi i\langle m,n\rangle }.
\]

Then we can rewrite the specialized Riemann relation as follows. We suppress
the variable $\tau $ in the notation.

\phantomsection\label{stmt:II:1.9}
\textbf{1.9 Theorem.} Assume that $m$ is half-integral. Then the following formula
holds.
\[
\begin{gathered}\vartheta [m](w_{1})\vartheta [m+m_{1}](w_{2})\vartheta [m+m_{2}](w_{3})\vartheta [m- m_{1}- m_{2}](w_{4})= \\ 2^{- g}\sum _{n\in \{ 0,1/2\} ^{2g}}e^{- 4\pi i\langle m,n\rangle } \\ \vartheta [n](z_{1})\vartheta [n+m_{1}](z_{2})\vartheta [n+m_{2}](z_{3})\vartheta [n- m_{1}- m_{2}](z_{4}).\end{gathered}
\]

Corollary. Assume
\[
(z_{1},z_{2},z_{3},z_{4})=(z,z,0,0).
\]

Then
\[
\begin{gathered}\vartheta [m](z)\vartheta [m+m_{1}](z)\vartheta [m+m_{2}](0)\vartheta [m- m_{1}- m_{2}](0)= \\ 2^{- g}\sum _{n\in \{ 0,1/2\} ^{2g}}e^{- 4\pi i\langle m,n\rangle } \\ \vartheta [n](z)\vartheta [n+m_{1}](z)\vartheta [n+m_{2}](0)\vartheta [n- m_{1}- m_{2}](0).\end{gathered}
\]

\section{Mumford’s theta relations}

We take in the Riemann theta formula (Corollary 1.7)
\[
a_{1}=a+b,a_{2}=a- b,a_{3}=\alpha +\beta ,a_{4}=\alpha - \beta 
\]

with arbitrary $a,b,\alpha ,\beta $. We also take $b_{i}$ = 0 and $z_{1}$ = $z_{2}$ = $z$, $z_{3}$ = $z_{4}$ = 0.
Then we get
\[
\begin{gathered}\vartheta \left[ \begin{matrix}a+\alpha  \\ 0\end{matrix}\right](\tau ,z)\vartheta \left[ \begin{matrix}a- \alpha  \\ 0\end{matrix}\right](\tau ,z)\vartheta \left[ \begin{matrix}b+\beta  \\ 0\end{matrix}\right](\tau ,0)\vartheta \left[ \begin{matrix}b- \beta  \\ 0\end{matrix}\right](\tau ,0)= \\ 2^{- g}\sum _{x,y\in \{ 0,1/2\} ^{g}}e^{- 4\pi iy^{\prime }(a+\alpha )} \\ \vartheta \left[ \begin{matrix}a+b+x \\ y\end{matrix}\right](\tau ,z)\vartheta \left[ \begin{matrix}a- b+x \\ y\end{matrix}\right](\tau ,z) \\ \vartheta \left[ \begin{matrix}\alpha +\beta +x \\ y\end{matrix}\right](\tau ,0)\vartheta \left[ \begin{matrix}\alpha - \beta +x \\ y\end{matrix}\right](\tau ,0).\end{gathered}
\]

We replace in this formula $a$ by $a+\mu /2$ and $b$ by $b+\mu /2$ for some integral $\mu $.

Then we get
\[
\begin{gathered}\vartheta \left[ \begin{matrix}a+\alpha +\mu /2 \\ 0\end{matrix}\right](\tau ,z)\vartheta \left[ \begin{matrix}a- \alpha +\mu /2 \\ 0\end{matrix}\right](\tau ,z)\cdot  \\ \vartheta \left[ \begin{matrix}b+\beta +\mu /2 \\ 0\end{matrix}\right](\tau ,0)\vartheta \left[ \begin{matrix}b- \beta +\mu /2 \\ 0\end{matrix}\right](\tau ,0)= \\ 2^{- g}\sum _{x,y\in \{ 0,1/2\} ^{g}}e^{- 4\pi iy^{\prime }(a+\alpha +\mu /2)} \\ \vartheta \left[ \begin{matrix}a+b+x \\ y\end{matrix}\right](\tau ,z)\vartheta \left[ \begin{matrix}a- b+x \\ y\end{matrix}\right](\tau ,z) \\ \vartheta \left[ \begin{matrix}\alpha +\beta +x \\ y\end{matrix}\right](\tau ,0)\vartheta \left[ \begin{matrix}\alpha - \beta +x \\ y\end{matrix}\right](\tau ,0).\end{gathered}
\]

We sum along $\mu \in \{ 0,1\} ^{g}$. On the right hand side only terms with $y$ = 0
survive.
\[
\begin{gathered}\sum _{\mu \in \{ 0,1\} ^{g}}\vartheta \left[ \begin{matrix}a+\alpha +\mu /2 \\ 0\end{matrix}\right](\tau ,z)\vartheta \left[ \begin{matrix}a- \alpha +\mu /2 \\ 0\end{matrix}\right](\tau ,z)\cdot  \\ \vartheta \left[ \begin{matrix}b+\beta +\mu /2 \\ 0\end{matrix}\right](\tau ,0)\vartheta \left[ \begin{matrix}b- \beta +\mu /2 \\ 0\end{matrix}\right](\tau ,0)= \\ \sum _{x\in \{ 0,1/2\} ^{g}}\vartheta \left[ \begin{matrix}a+b+x \\ 0\end{matrix}\right](\tau ,z)\vartheta \left[ \begin{matrix}a- b+x \\ 0\end{matrix}\right](\tau ,z) \\ \vartheta \left[ \begin{matrix}\alpha +\beta +x \\ 0\end{matrix}\right](\tau ,0)\vartheta \left[ \begin{matrix}\alpha - \beta +x \\ 0\end{matrix}\right](\tau ,0).\end{gathered}
\]

We write $x$ = $\mu /2$, $\mu \in \{ 0,1\} $.

2.1 Theorem (Mumford’d theta relations). Let $a,b,\alpha ,\beta \in \mathbb{C}^{g}$. Then
\[
\begin{gathered}\sum _{\mu \in \{ 0,1\} ^{g}}\vartheta \left[ \begin{matrix}a+\alpha +\mu /2 \\ 0\end{matrix}\right](\tau ,z)\vartheta \left[ \begin{matrix}a- \alpha +\mu /2 \\ 0\end{matrix}\right](\tau ,z)\cdot  \\ \vartheta \left[ \begin{matrix}b+\beta +\mu /2 \\ 0\end{matrix}\right](\tau ,0)\vartheta \left[ \begin{matrix}b- \beta +\mu /2 \\ 0\end{matrix}\right](\tau ,0)= \\ \sum _{\mu \in \{ 0,1\} ^{g}}\vartheta \left[ \begin{matrix}a+b+\mu /2 \\ 0\end{matrix}\right](\tau ,z)\vartheta \left[ \begin{matrix}a- b+\mu /2 \\ 0\end{matrix}\right](\tau ,z)\cdot  \\ \vartheta \left[ \begin{matrix}\alpha +\beta +\mu /2 \\ 0\end{matrix}\right](\tau ,0)\vartheta \left[ \begin{matrix}\alpha - \beta +\mu /2 \\ 0\end{matrix}\right](\tau ,0)\end{gathered}
\]

We formulate and prove some different versions.

\phantomsection\label{stmt:II:2.2}
\textbf{2.2 Theorem.} If $a,b,\alpha,\beta,d\in\mathbb C^g$ and
$a+b+\alpha+\beta=-2d$, then
{\small
\[
\begin{aligned}
&\sum_{\mu\in\{0,1\}^g}
\thc{a+\mu/2}{0}(\tau,z)\thc{b+\mu/2}{0}(\tau,z)
\thc{\alpha+\mu/2}{0}(\tau,0)\thc{\beta+\mu/2}{0}(\tau,0)\\
={}&\sum_{\mu\in\{0,1\}^g}
\thc{\alpha+d+\mu/2}{0}(\tau,-z)\thc{\beta+d+\mu/2}{0}(\tau,-z)
\thc{a+d+\mu/2}{0}(\tau,0)\thc{b+d+\mu/2}{0}(\tau,0).
\end{aligned}
\]
}
\emph{Proof.} Substitute $(a+b)/2,(a-b)/2,(\alpha-\beta)/2,
(\alpha+\beta)/2$ for the four parameters of Theorem 2.1 in their
respective positions. Use $\vartheta[-u;0](\tau,0)=\vartheta[u;0](\tau,0)$
and the sum condition. The right-hand variable is $-z$; at $z=0$ this distinction disappears.\hfill$\square$

To state the next version without ambiguity, put $G=\{0,1\}^g$ and, for
$c\in G$, define
\[
Q_c(p,q;z)=\sum_{\mu\in G}(-1)^{c'\mu}
\thc{p+\mu/2}{0}(\tau,z)\thc{q+\mu/2}{0}(\tau,z).
\]
Both factors have the same argument $z$; $\tau$ remains fixed.

\phantomsection\label{idx:1}
\phantomsection\label{stmt:II:2.3}
\textbf{2.3 Theorem.} For $a,\alpha,b,\beta\in\mathbb C^g$ and $c\in G$,
\[
Q_c(a+\alpha,a-\alpha;z)Q_c(b+\beta,b-\beta;0)
=Q_c(a+b,a-b;z)Q_c(\alpha+\beta,\alpha-\beta;0).
\]
We give a direct proof from the addition formula. The proof of that formula
in Section 3 uses Theorem 1.5, not Theorem 2.3, so this forward reference
introduces no circularity.

\emph{Proof of Theorem 2.3.} Define
\[U_c(t;w)=\sum_{\nu\in G}(-1)^{c'\nu}
\thc{(t+\nu)/2}{0}(2\tau,w).\]
The addition formula (Theorem 3.4) gives
\[
\thc{p}{0}(\tau,z)\thc{q}{0}(\tau,z)
=\sum_{\nu\in G}\thc{(p+q+\nu)/2}{0}(2\tau,2z)
\thc{(p-q+\nu)/2}{0}(2\tau,0).
\]
Apply this with $p+\mu/2,q+\mu/2$, multiply by $(-1)^{c'\mu}$,
and sum over $\mu$. Reindex $\kappa=\mu+\nu$ modulo 2. Integral shifts
of upper characteristics do not change a theta function with lower
characteristic zero. Consequently
\[\boxed{Q_c(p,q;z)=U_c(p+q;2z)U_c(p-q;0).}\]
The two sides of Theorem 2.3 now both equal
\[U_c(2a;2z)U_c(2\alpha;0)U_c(2b;0)U_c(2\beta;0).\]
This proves the identity with all arguments and phases specified.\hfill$\square$

\medskip There is a fourth useful version. Suppose
\[a+b=\alpha+\beta.\]
Then choose
\[x=(a+b)/2,\quad y=(a-b)/2,\quad
u=(\alpha-\beta)/2,\quad v=x+d.\]
Thus $a=x+y,b=x-y,\alpha=x+u,\beta=x-u,d=v-x$.
The required condition is the equality of the two sums, not
$a+\alpha=b+\beta$.

Applying the factorization just proved shows directly that
\[
Q_c(a,b;z)Q_c(\alpha+d,\beta+d;0)
=Q_c(\alpha,\beta;z)Q_c(a+d,b+d;0).
\]
Indeed, both sides are
\[U_c(a+b;2z)U_c(a-b;0)
U_c(a+b+2d;0)U_c(\alpha-\beta;0).\]
No division by any theta constant is used. In particular, the equality
continues to hold when one or more of the factors vanish.

\phantomsection\label{stmt:II:2.4}
\textbf{2.4 Theorem.} Let $a,b,\alpha,\beta,d\in\mathbb C^g$ satisfy
$a+b=\alpha+\beta$, and let $c\in\{0,1\}^g$. In the notation of Theorem 2.3,
\[
Q_c(a,b;z)Q_c(\alpha+d,\beta+d;0)
=Q_c(\alpha,\beta;z)Q_c(a+d,b+d;0).
\]
The preceding factorization proves the statement.\hfill$\square$

\medskip\setcounter{section}{2}
\section{Addition formula}

\phantomsection\label{idx:128}
The addition formulas can be derived independently from the general theta
transformation formula (Theorem 1.5). For the first version use
\[S=\begin{pmatrix}2&0\\0&2\end{pmatrix},\qquad
T=\begin{pmatrix}1&0\\0&1\end{pmatrix},\qquad
U=\begin{pmatrix}1&1\\1&-1\end{pmatrix},\qquad S=T[U].\]
The substitution separates the sum and difference of the two integer
summation variables. The finite character sum enforces their parity.

\phantomsection\label{idx:119}
More explicitly, put $w_1=(z_1+z_2)/2$, $w_2=(z_1-z_2)/2$. Expanding
\[
\thc{a_1+a_2}{(b_1+b_2+\mu)/2}(\tau,w_1)
\thc{a_1-a_2}{(b_1-b_2+\mu)/2}(\tau,w_2)
\]
with summation variables $p,q\in\mathbb Z^g$ introduces the additional
factor $e^{\pi i(p+q+2a_1)'\mu}$. Multiplication by
$e^{-2\pi ia_1'\mu}$ and averaging over $\mu\in\{0,1\}^g$ forces
$p+q$ to be even. Then $p=n_1+n_2,q=n_1-n_2$ with unique integral
$n_1,n_2$, and the remaining exponent is exactly that of the product
at period $2\tau$ on the next page. This also fixes the normalization
and the phase without ambiguity.

\phantomsection\label{stmt:II:3.1}
\textbf{3.1 Theorem.} Let $m_i=\binom{a_i}{b_i}\in\mathbb R^{2g}$,
$i=1,2$, and $z_i\in\mathbb C^g$. Set $w_1=(z_1+z_2)/2$ and
$w_2=(z_1-z_2)/2$. Then
\[
\begin{aligned}
&\vartheta[m_1](2\tau,z_1)\vartheta[m_2](2\tau,z_2)\\
={}&2^{-g}\sum_{\mu\in\{0,1\}^g}e^{-2\pi ia_1'\mu}
\thc{a_1+a_2}{(b_1+b_2+\mu)/2}(\tau,w_1)
\thc{a_1-a_2}{(b_1-b_2+\mu)/2}(\tau,w_2).
\end{aligned}
\]
\emph{Proof.} The parity calculation on the preceding page transforms the
right-hand side term by term into the left-hand side. Absolute convergence
justifies rearrangement.\hfill$\square$

For $m_1=m_2=\binom ab$, $z_1=z,z_2=0$, this reads
\[
\thc ab(2\tau,z)\thc ab(2\tau,0)
=2^{-g}\sum_\mu e^{-2\pi ia'\mu}
\thc{2a}{b+\mu/2}(\tau,z/2)\thc0{\mu/2}(\tau,z/2).
\]
Both the factor 2 in the upper characteristic and the lower characteristic
$b$ must be retained.

\phantomsection\label{stmt:II:3.2}
\textbf{3.2 Proposition.} For every $\tau\in\mathcal H_g$, some
half-integral characteristic $m$ satisfies $\vartheta[m](\tau,0)\ne0$.

\emph{Proof.} The independently derived formula of Theorem 3.4, applied
at period $\tau/2$ with $a=b=0$ and equal arguments, gives
\[\vartheta[0](\tau/2,z)^2
=\sum_{\mu\in\{0,1\}^g}
\thc{\mu/2}{0}(\tau,2z)\thc{\mu/2}{0}(\tau,0).\]
If all the nullwerte on the right vanished, the left would vanish
identically in $z$, contradicting Lemma \hyperref[stmt:I:1.4]{I.1.4}.\hfill$\square$

\phantomsection\label{stmt:II:3.3}
\textbf{3.3 Proposition.} For half-integral $a,b$,
\[
\thc a0(2\tau,0)\thc b0(2\tau,0)
=2^{-g}\sum_{c\in\{0,1/2\}^g}(-1)^{4a'c}
\thc{a+b}{c}(\tau,0)^2,
\]
\[
\thc ab(\tau,0)^2
=\sum_{c\in\{0,1/2\}^g}(-1)^{4b'c}
\thc c0(2\tau,0)\thc{a+c}{0}(2\tau,0).
\]
\emph{Proof.} The first formula follows from Theorem 3.1, since upper
characteristics $a+b$ and $a-b$ differ by an integer vector. Finite Fourier
inversion gives the second formula; its character uses $b$, not $a$.
\hfill$\square$

For the other version use
\[S=\begin{pmatrix}1&0\\0&1\end{pmatrix},\quad
T=\begin{pmatrix}2&0\\0&2\end{pmatrix},\quad
U=\frac12\begin{pmatrix}1&1\\1&-1\end{pmatrix},\quad S=T[U].\]
Equivalently split a pair of integer summation vectors according to their
common sum/difference parity. This proves, independently of Section 2:

\phantomsection\label{stmt:II:3.4}
\textbf{3.4 Theorem.} For arbitrary characteristics $a,b$ in the upper row,
\[
\thc a0(\tau,z_1)\thc b0(\tau,z_2)=
\sum_{\mu\in\{0,1\}^g}
\thc{(a+b+\mu)/2}{0}(2\tau,z_1+z_2)
\thc{(a-b+\mu)/2}{0}(2\tau,z_1-z_2).
\]
In particular, for $z_1=z_2=z$,
\[
\thc a0(\tau,z)\thc b0(\tau,z)=
\sum_{\mu\in\{0,1\}^g}
\thc{(a+b+\mu)/2}{0}(2\tau,2z)
\thc{(a-b+\mu)/2}{0}(2\tau,0).
\]

\setcounter{section}{3}
\section{Mumford's quartic relations versus Riemann's ones}

Let $r$ be a positive even integer. Associate a variable $X[m]=X[m]^{(r)}$
with each $m=\binom ab\in\mathbb Z^{2g}$ and consider the evaluation
\[\mathbb C[\ldots,X[m],\ldots]\longrightarrow
\mathbb C[\ldots,\vartheta[m/r](\tau),\ldots].\]
The trivial relations are
\[X[m]-X[-m],\qquad
X[n]-e^{2\pi ia'(\beta-b)/r^2}X[m],\]
where $n=\binom\alpha\beta$ and $m\equiv n\pmod r$.
The orientation of the second relation follows from Lemma \hyperref[stmt:I:1.5]{I.1.5}:
the phase multiplies the old characteristic to give the new one.
In particular
\[X[a+ru;b+rv]\equiv e^{2\pi ia'v/r}X[a;b].\]

\phantomsection\label{stmt:II:4.1}
\textbf{4.1 Definition (Riemann's quartic relations).}
Let $m_1,\ldots,m_4$ have even sum and set
\[
\begin{aligned}
2n_1&=m_1+m_2+m_3+m_4,&2n_2&=m_1+m_2-m_3-m_4,\\
2n_3&=m_1-m_2+m_3-m_4,&2n_4&=m_1-m_2-m_3+m_4.
\end{aligned}
\]
Writing $m_1=\binom{a_1}{b_1}$ and $\mu=\binom{\mu^{(1)}}{\mu^{(2)}}$,
the Riemann quartic is
\[
2^g\prod_{i=1}^4X[m_i]
-\sum_{\mu\in\{0,1\}^{2g}}e^{-2\pi ia_1'\mu^{(2)}/r}
\prod_{i=1}^4X[n_i+(r/2)\mu].
\]
These polynomials vanish at theta constants by Theorem 1.8.

\phantomsection\label{stmt:II:4.2}
\textbf{4.2 Definition.} The ideal $J_g^{(r)}$ is generated by the trivial
relations and the Riemann quartics. A second presentation, due to Mumford,
is obtained by changing the sign of one characteristic; we give it next.

\phantomsection\label{stmt:II:4.3}
\textbf{4.3 Theorem.} Let
\[
m_{1}=\left( \begin{matrix}a_{1} \\ b_{1}\end{matrix}\right),...,m_{4}=\left( \begin{matrix}a_{4} \\ b_{4}\end{matrix}\right),n=\left( \begin{matrix}\alpha  \\ \beta \end{matrix}\right)
\]

be integral characteristics such that $m_{1}+\cdot \cdot \cdot m_{4}$ = $- 2n$. Then,
\[
\begin{gathered}2^{g}X[m_{1}]X[m_{2}]X[m_{3}]X[m_{4}]- \sum _{\mu \in \{ 0,1\} ^{2g}}e^{-2\pi i(\alpha+(r/2)\mu^{(1)})'\mu^{(2)}/r} \\ X[m_{1}+n+(r/2)\mu ]X[m_{2}+n+(r/2)\mu ]X[m_{3}+n+(r/2)\mu ]X[m_{4}+n+(r/2)\mu ]\end{gathered}
\]

where $\mu $ = $\left( \begin{matrix}\mu ^{(1)} \\ \mu ^{(2)}\end{matrix}\right)$, is a relation. Even more, it is contained in $\mathcal{J}_{g}$.

Proof. We replace in Riemann’s quartic relation $m_{1}\mapsto  - m_{1}$. Then
\[
\begin{gathered}n_{1}\mapsto  (- m_{1}+m_{2}+m_{3}+m_{4})/2 \\ n_{2}\mapsto  (- m_{1}+m_{2}- m_{3}- m_{4})/2 \\ n_{3}\mapsto  (- m_{1}- m_{2}+m_{3}- m_{4})/2 \\ n_{4}\mapsto  (- m_{1}- m_{2}- m_{3}+m_{4})/2\end{gathered}
\]

Since $X[m_{1}]$ = $X[- m_{1}]$, we obtain the relation
\[
\begin{gathered}2^{g}X[m_{1}]\cdot \cdot \cdot x[m_{4}]- \sum _{\mu \in \{ 0,1\} ^{2g}}e^{2\pi ia_1'\mu^{(2)}/r} \\ X\left[ \frac{- m_{1}+m_{2}+m_{3}+m_{4}}{2}+(r/2)\mu \right] \\ X\left[ \frac{- m_{1}+m_{2}- m_{3}- m_{4}}{2}+(r/2)\mu \right] \\ X\left[ \frac{- m_{1}- m_{2}+m_{3}- m_{4}}{2}+(r/2)\mu \right] \\ X\left[ \frac{- m_{1}- m_{2}- m_{3}+m_{4}}{2}+(r/2)\mu \right]\end{gathered}
\]

which equals
\[
\begin{gathered}2^{g}X[m_{1}]\cdot \cdot \cdot X[m_{4}]- \sum _{\mu \in \{ 0,1\} ^{2g}}e^{2\pi ia_1'\mu^{(2)}/r} \\ X[- m_{1}- n+(r/2)\mu ] \\ X[m_{2}+n+(r/2)\mu ] \\ X[m_{3}+n+(r/2)\mu ] \\ X[m_{4}+n+(r/2)\mu ]\end{gathered}
\]

Now apply the general rule
\[
X[m- (r/2)\mu ]=e^{- 2\pi ia^{\prime }\mu ^{(2)}/r}e^{- \pi i\mu^{(1)'}\mu ^{(2)}}X[m+(r/2)\mu ].
\]

We replace $m$ by $m_{1}+n$ and obtain
\[
\begin{gathered}X[- m_{1}- n+(r/2)\mu ]= \\ X[m_{1}+n- (r/2)\mu ]=e^{- 2\pi i(a_{1}+\alpha )^{\prime }\mu ^{(2)}/r}e^{\pi i\mu^{(1)'}\mu ^{(2)}}X[m_{1}+n+(r/2)\mu ].\end{gathered}
\]

This shows that modulo the trivial relations the Mumford’s version of Riemann’s quartic relation for $(- m_{1},m_{2}m_{3},m_{4})$ equals the Riemann quartic relation for $(m_{1},m_{2},m_{3},m_{4})$.
\[
\square 
\]

\phantomsection\label{stmt:II:4.4}
\textbf{4.4 Proposition.} The ideal $\mathcal{J}_{g}^{(r)}$ is also generated by the trivial relations and
Mumford’s version of Riemann’s relation.
\section{Riemann’s and Mumford’s theta functions}

We consider, for a fixed natural number $r$, the space generated by all theta
functions of the form

$\vartheta [m/r](\tau ,rz),m$ integral$.$

We call them the Riemann theta functions of level $r$. This is a finite-dimensional
vector space. Mumford considers a variant of this space. He considers the space
that, for some integer $\ell $, is generated by all

\[\thc{a/\ell}{0}(\ell\tau,\ell z),\qquad a\text{ integral}.\]

Mumford’s approach is more general.

\phantomsection\label{stmt:II:5.1}
\textbf{5.1 Lemma.} Assume that $a,b$ are integral and $\ell $ = $r^{2}$ is an even square. Then
\[
\begin{gathered}\vartheta \left[ \begin{matrix}a/r \\ b/r\end{matrix}\right](\tau ,rz)=\sum _{\mu \in \{ 0,...,r- 1\} ^{g}}e^{2\pi i(\mu ^{\prime }b/r+a^{\prime }b/\ell )}\vartheta \left[ \begin{matrix}\mu /r+a/\ell  \\ 0\end{matrix}\right](\ell \tau ,\ell z), \\ \vartheta \left[ \begin{matrix}a/\ell  \\ 0\end{matrix}\right](\ell \tau ,\ell z)=\frac{1}{r^{g}}\sum _{b\in \{ 0,...,r- 1\} ^{g}}e^{- 2\pi ia^{\prime }b/\ell }\vartheta \left[ \begin{matrix}a/r \\ b/r\end{matrix}\right](\tau ,rz).\end{gathered}
\]

Proof. We start with the second equation. An easy proof can be given by
means of Theorem 1.5. One applies the theorem to the $1\times 1$ matrices $S$ = $\ell $,
$T$ = 1, $U$ = $r$, and to $A^{\prime }$ = $a/r$, $B^{\prime }$ = 0. Then $\mathcal{K}_{1}$ = 0 and $\mathcal K_2=((1/r)\mathbb Z^g)/\mathbb Z^g$. One
has
\[
\vartheta ^{S}\left[ \begin{matrix}U^{- 1}A \\ U^{\prime }B\end{matrix}\right](\tau ,U^{\prime }Z)]=\vartheta \left[ \begin{matrix}(1/r)a/r \\ 0\end{matrix}\right](\ell \tau ,rZ)=\vartheta \left[ \begin{matrix}a/\ell  \\ 0\end{matrix}\right](\ell \tau ,rZ)
\]

and
\[
\vartheta ^{T}\left[ \begin{matrix}A+X \\ B+Y\end{matrix}\right]=\vartheta \left[ \begin{matrix}a/r \\ y/r\end{matrix}\right](\tau ,Z).
\]

We now apply Theorem 1.5. and then set $Z^{\prime }$ = $rz$. This gives the desired
equation. The first equation is an easy consequence of the second one. $\square $

There is an obvious consequence.

\phantomsection\label{stmt:II:5.2}
\textbf{5.2 Lemma.} Assume $\ell $ = $r^{2}$. Then the functions $\vartheta [m/r](\tau ,rz)$ generate the

same space as $\vartheta \left[ \begin{matrix}a/\ell  \\ 0\end{matrix}\right](\ell \tau ,\ell z)$.

In the rest of this section we consider only theta nullwerte. This means that
we set $z$ = 0. For the sake of simplicity, we omit $z$ from the notation.

From now on we assume
\[
\ell =r^{2},reven.
\]

Setting $z$ = 0 in Lemma 5.2, we obtain the following proposition.

\phantomsection\label{stmt:II:5.3}
\textbf{5.3 Proposition.} The space $V_{\ell }$ has the following two systems of generators:
a) $\vartheta [m/r](\tau )$, $m$ integral, 0 $\le m_{\nu }<r$.

b) $\vartheta \left[ \begin{matrix}a/\ell  \\ 0\end{matrix}\right](\ell \tau ),a$ integral, 0 $\le a_{\nu }<\ell $.

We introduced (Definitions 4.1 and V.4.9) the rings

$\mathbb{C}[...X[m]^{(r)}...],m$ integral and $\mathbb{C}[...Y_{a}^{(\ell )}...],a$ integral

and the ideals
\[
\mathcal{J}_{g}^{(r)}\subset \mathbb{C}[...X[m]^{(r)}...],\mathcal{I}_{g}^{(\ell )}\subset \mathbb{C}[...Y_{a}^{(\ell )}...].
\]

\phantomsection\label{stmt:II:5.4}
\textbf{5.4 Definition.} We consider the homomorphisms
\[
\begin{gathered}\Psi :\mathbb{C}[...X[m]...]\longrightarrow  \mathbb{C}[...Y_{a}...], \\ \Psi ^{\prime }:\mathbb{C}[...Y_{a}...]\longrightarrow  \mathbb{C}[...X[m]...]\end{gathered}
\]

defined by
\[
\begin{aligned}
\Psi(X[m])&=\sum_{\mu\in\{0,\ldots,r-1\}^g}e^{2\pi i(\mu'b/r+a'b/\ell)}Y_{a+r\mu},\\
\Psi'(Y_a)&=\frac1{r^g}\sum_{b\in\{0,\ldots,r-1\}^g}e^{-2\pi ia'b/\ell}X\begin{bmatrix}a\\b\end{bmatrix}.
\end{aligned}
\]

The definition has been made such that the diagrams
\[
\xymatrix@C=28pt{
\mathbb C[\ldots X[m]\ldots]\ar[r]^\Psi\ar[d]&\mathbb C[\ldots Y_a\ldots]\ar[d]\\
\mathbb C[\ldots\vartheta[m/r](\tau)\ldots]\ar@{=}[r]&\mathbb C[\ldots\thc{a/\ell}{0}(\ell\tau)\ldots]
}
\]

The maps of Definition 5.4 commute with theta evaluation. This follows
from Lemma 5.1, including its phases and the factor $r^{-g}$.

\phantomsection\label{stmt:II:5.5}
\textbf{5.5 Lemma.} The maps $\Psi,\Psi'$ preserve the trivial relations
and induce inverse isomorphisms on the polynomial rings modulo those relations.

\emph{Proof.} For $Y_a$, the composite $\Psi\Psi'$ reduces to
\[
r^{-g}\sum_{b\bmod r}\sum_{\mu\bmod r}
e^{2\pi i\mu'b/r}Y_{a+r\mu}=Y_a.
\]
For $X[a;b]$, substitute the formulas of Definition 5.4 and use
$X[a+r\mu;c]=X[a;c]$. Summation over $\mu$ forces $c\equiv b\pmod r$;
the remaining phase converts $X[a;c]$ to $X[a;b]$ by the trivial relations.
The symmetry $Y_a=Y_{-a}$ corresponds to $X[m]=X[-m]$ by reindexing.
The periodicity phases are likewise respected.\hfill$\square$

In sums over residue classes we always choose integral representatives.
The summands must be periodic, or representative-independent modulo the
explicitly specified trivial relations. The theta change-of-basis identities
used here are those of Lemma 5.1, not Definition 5.4 viewed as a lemma.

We will prove
\[\Psi(J_g^{(r)})=I_g^{(\ell)},\qquad
\Psi'(I_g^{(\ell)})=J_g^{(r)},\qquad\ell=r^2,\quad r\text{ \text{even }}.\]
By Lemma 5.5 it suffices to prove the two inclusions. The comparison is
classical (see \cite{Mu4}, Section 3); the following pages give the finite-sum
argument with every normalization specified. Lemmas 5.6--5.7 prove the
inclusion from Riemann relations to Mumford relations. Lemmas 5.8--5.10
prove the reverse inclusion, and Theorem 5.11 collects the conclusions.

\phantomsection\label{stmt:II:5.6}
\textbf{5.6 Lemma.} Write $m_i=\binom{a_i}{b_i}$, $\ell=r^2$, with $r$ even.
Definition 5.4 gives
\[
S:=e^{-2\pi i\sum_i a_i'b_i/\ell}\Psi\left(\prod_{i=1}^4X[m_i]\right)
=\sum_{\mu_1,\ldots,\mu_4\bmod r}
e^{2\pi i\sum_i\mu_i'b_i/r}\prod_iY_{a_i+r\mu_i}.
\]
All residue vectors have dimension $g$.

\phantomsection\label{idx:87}
\phantomsection\label{stmt:II:5.7}
\textbf{5.7 Lemma (corrected ranges).} Assume
$\sum_i a_i=-2\alpha$ and $\sum_i b_i=-2\beta$, with all indices integral.
Then, modulo $I_g^{(\ell)}$,
\[
S\equiv\sum_{\substack{\mu_1,\ldots,\mu_4\bmod r,\ \xi\in\{0,1\}^g\\
\mu_1+\cdots+\mu_4+\xi\equiv0\ (2)}}
 e^{\frac{2\pi i}{r}(\sum_i\mu_i'b_i+\beta'(\sum_i\mu_i+\xi))}
 \prod_iY_{a_i+r\mu_i+\alpha+(r/2)\xi}.
\]
In particular $\xi$ is binary. Extending this index to all residues modulo
$r$ multiplies the sum by $(r/2)^g$ and would require the compensating
factor $(2/r)^g$.

\phantomsection\label{idx:115}
\emph{Proof.} Put $M=\sum_i\mu_i$ and $a_i^*=a_i+r\mu_i$.
The coefficient in Lemma 5.6 is unchanged by simultaneous replacement
$\mu_i\mapsto\mu_i+(r/2)\delta$, since $\sum_i b_i=-2\beta$ is even.
Averaging over $\delta\in\{0,1\}^g$ therefore gives
\[
S=2^{-g}\sum_{\mu_i\bmod r}e^{2\pi i\sum_i\mu_i'b_i/r}
\sum_{\delta\in\{0,1\}^g}\prod_iY_{a_i^*+(\ell/2)\delta}.
\]
The sum of the four $a_i^*$ is $-2\alpha+rM$. If
$rM+2\zeta=0\pmod\ell$, the Mumford relation replaces this inner sum by
\[\sum_\delta\prod_iY_{a_i^*+\alpha+\zeta+(\ell/2)\delta}.\]
We keep track of the multiplicities in this replacement on the next page.

For each $M$, the congruence $rM+2\zeta=0\pmod\ell$ has $2^g$ solutions:
$r$ is even and the kernel of multiplication by 2 on $(\mathbb Z/\ell)^g$
has that order. Average over these solutions. Then absorb the common
$(\ell/2)\delta$ shift into the four $\mu_i$; the phase is unchanged and
the condition $rM+2\zeta=0$ is preserved. This gives
\[
S\equiv2^{-g}\sum_{\mu_i\bmod r}
\sum_{\substack{\zeta\bmod\ell\\rM+2\zeta=0\ (\ell)}}
e^{2\pi i\sum_i\mu_i'b_i/r}
\prod_iY_{a_i+r\mu_i+\alpha+\zeta}.
\]
Use character orthogonality with modulus $\ell$, not $r$:
\[
\mathbf1_{\omega=0\ (\ell)}=
\ell^{-g}\sum_{t\bmod\ell}e^{2\pi it'\omega/\ell}.
\]
Thus
\[
S\equiv(2\ell)^{-g}\sum_{\mu_i\bmod r,\ \zeta,t\bmod\ell}
e^{\frac{2\pi i}{\ell}t'(rM+2\zeta)}
e^{\frac{2\pi i}{r}\sum_i\mu_i'b_i}
\prod_iY_{a_i+r\mu_i+\alpha+\zeta}.
\]
For $\eta\bmod r$, simultaneously change
$\mu_i\mapsto\mu_i+\eta$ and $\zeta\mapsto\zeta-r\eta$.
The product of $Y$'s is unchanged; the phase is multiplied by
\[e^{4\pi i\eta'(t-\beta)/r}.\]
Averaging over $\eta$ removes all $t$ except those satisfying
\[2(t-\beta)\equiv0\pmod r,\qquad
 t\in\beta+(r/2)(\mathbb Z/\ell)^g.\]
The averaging is normalized: it restricts the sum without inserting an
additional factor $r^g$.

Put $\omega=rM+2\zeta$ and
$A=(r/2)(\mathbb Z/\ell\mathbb Z)^g$. Since $\ell=r^2$,
\[|A|=(2r)^g,\qquad A^\perp=2r(\mathbb Z/\ell\mathbb Z)^g.\]
Consequently
\[
\sum_{t\in\beta+A}e^{2\pi it'\omega/\ell}
=(2r)^g e^{2\pi i\beta'\omega/\ell}
\mathbf1_{\omega\in 2r(\mathbb Z/\ell)^g}.
\]
The coefficient $(2\ell)^{-g}$ on the preceding page therefore becomes
$r^{-g}$. We obtain
\[
S\equiv r^{-g}\sum_{\substack{\mu_i\bmod r,\ \zeta\bmod\ell\\
rM+2\zeta\in2r(\mathbb Z/\ell)^g}}
e^{2\pi i\sum_i\mu_i'b_i/r}
e^{2\pi i\beta'(rM+2\zeta)/\ell}
\prod_iY_{a_i+r\mu_i+\alpha+\zeta}.
\]
The condition implies that $\zeta$ is a multiple of $r/2$. There is a unique
$\xi\bmod 2r$ such that $\zeta=(r/2)\xi\pmod\ell$. The remaining condition
is $M+\xi\equiv0\pmod2$. Hence
\[
S\equiv r^{-g}\sum_{\substack{\mu_i\bmod r,\ \xi\bmod 2r\\M+\xi\equiv0\ (2)}}
e^{\frac{2\pi i}{r}(\sum_i\mu_i'b_i+\beta'(M+\xi))}
\prod_iY_{a_i+r\mu_i+\alpha+(r/2)\xi}.
\]
This is a fully normalized form of the identity. The next step reduces
$\xi$ to binary representatives, accounting explicitly for the $r^g$
representatives of each parity class.

Write $\xi=u+2t$, where $u\in\{0,1\}^g$ and $t\bmod r$.
Replace each $\mu_i$ by $\nu_i-t$. Then
\[a_i+r\mu_i+\alpha+(r/2)\xi
=a_i+r\nu_i+\alpha+(r/2)u.\]
Because $\sum_i b_i=-2\beta$, the phase also becomes independent of $t$:
\[
\sum_i(\nu_i-t)'b_i+\beta'(\sum_i\nu_i-4t+u+2t)
=\sum_i\nu_i'b_i+\beta'(\sum_i\nu_i+u).
\]
The parity condition is $\sum_i\nu_i+u\equiv0\pmod2$.
Summing over $t$ gives $r^g$, cancelling $r^{-g}$ and proving Lemma 5.7.
\hfill$\square$

We next prove the other inclusion of ideals. For integral $g\times4$
matrices $A=(a_1,\ldots,a_4)$ and $B=(b_1,\ldots,b_4)$ write
\[Y_A=\prod_iY_{a_i},\qquad X[A;B]=\prod_iX\!\binom{a_i}{b_i}.\]
Definition 5.4 gives
\[
\Psi'(Y_A)=r^{-4g}\sum_{B\bmod r}
e^{-2\pi i\operatorname{tr}(A'B)/\ell}X[A;B].
\]
Here a fixed integral representative is chosen for each entry of $B$.
The expression is independent of that choice modulo the trivial relations,
since
\[X[A;B+rK]\equiv e^{2\pi i\operatorname{tr}(A'K)/r}X[A;B].\]
The phase in the preceding sum cancels this factor. Thus the relevant
period is $r$, not 1.

Let $\Delta_u=(u,u,u,u)$ for a column $u$, and put
\[M(A)=\sum_{\delta\in\{0,1\}^g}Y_{A+(\ell/2)\Delta_\delta}.\]
We will compare $\Psi'(M(A))$ with $\Psi'(M(AU))$ using the normalized
Riemann relation and a sign-reversing involution.

\phantomsection\label{stmt:II:5.8}
\textbf{5.8 Lemma.} Modulo the trivial relations,
\[
\Psi'(M(A))\equiv\frac{2^g}{r^{4g}}
\sum_{\substack{B\bmod r\\\sum_i b_i\equiv0\ (2)}}
e^{-2\pi i\operatorname{tr}(A'B)/\ell}X[A;B].
\]
\emph{Proof.} Upper shifts by $\ell/2=r(r/2)$ do not change $X$ modulo
the trivial relations. The remaining sum is
$\sum_\delta(-1)^{\delta'\sum_i b_i}$, equal to $2^g$ for even column sum
and zero otherwise.\hfill$\square$

Recall
\[U=\frac12\begin{pmatrix}1&1&1&1\\1&1&-1&-1\\
1&-1&1&-1\\1&-1&-1&1\end{pmatrix},\qquad U'=U,\quad U^2=E.\]
Assume $\sum_i a_i$ is even, so $AU$ is integral. Choose representatives
$\mathcal B$ for $B\bmod r$ and put $C=BU$ when $\sum_i b_i$ is even.
The normalized Riemann relation of Definition 4.1 is
\[
X[AU;CU]\equiv2^{-g}\sum_{u,v\in\{0,1\}^g}
e^{-\pi i\operatorname{tr}(A'\Delta_v)/r}
X[A+(r/2)\Delta_u;C+(r/2)\Delta_v].
\]
Applying this to Lemma 5.8 cancels its factor $2^g$ and yields
\[
\begin{aligned}
\Psi'(M(AU))\equiv r^{-4g}
\sum_{\substack{B\in\mathcal B,\ \sum_i b_i\equiv0\ (2)\\u,v\in\{0,1\}^g}}
&e^{-2\pi i\operatorname{tr}(A'(C+(r/2)\Delta_v))/\ell}\\[-2pt]
&\cdot X[A+(r/2)\Delta_u;C+(r/2)\Delta_v].
\end{aligned}
\]
All subsequent congruences are taken modulo $J_g^{(r)}$, unless only the
trivial relations are explicitly used.

Fix an integral representative $H$ modulo $r$, and let
\[
\mathcal M(H)=\left\{(B,v):\begin{array}{l}
 B\in\mathcal B,\quad\sum_i b_i\equiv0\pmod2,\quad v\in\{0,1\}^g,\\
 BU+(r/2)\Delta_v\equiv H\pmod r
\end{array}\right\}.
\]
For $(B,v)\in\mathcal M(H)$ put
\[K=(BU+(r/2)\Delta_v-H)/r.\]
Changing the lower characteristic to $H$ in the preceding formula gives
\[
\begin{aligned}
&e^{-2\pi i\operatorname{tr}(A'(H+rK))/\ell}
 X[A+(r/2)\Delta_u;H+rK]\\
&\qquad\equiv e^{-2\pi i\operatorname{tr}(A'H)/\ell}
 X[A+(r/2)\Delta_u;H],(-1)^{\operatorname{tr}(\Delta_u'K)}.
\end{aligned}
\]
Thus
\[
\Psi'(M(AU))\equiv r^{-4g}\sum_{H\bmod r}\sum_{u\in\{0,1\}^g}
e^{-2\pi i\operatorname{tr}(A'H)/\ell}
X[A+(r/2)\Delta_u;H],s_u(H),
\]
where
\[s_u(H)=\sum_{(B,v)\in\mathcal M(H)}(-1)^{\operatorname{tr}(\Delta_u'K)}.\]
We will prove
\[
s_u(H)=\begin{cases}
2^g,&u=0\text{ and }\sum_i h_i\equiv0\pmod2,\\
0,&\text{otherwise}.
\end{cases}
\]
The parity condition on $H$ is necessary: each row of $BU$ has even sum,
and the common shift by $(r/2)v$ changes that sum by $2rv$.
All counting and cancellation can be carried out row by row. In the next
lemma the row notation has four entries; this avoids confusing the genus
$g$ with the level parameter $r$.

\phantomsection\label{stmt:II:5.9}
\textbf{5.9 Lemma.} If $u\ne0$, then $s_u(H)=0$.

\emph{Proof.} First work with one row and $u=1$. Write $b$ for the chosen
representative and let $b^*$ be the representative satisfying
\[b^*\equiv b+(r/2)(1,1,1,1)\pmod r.\]
There is an integral row $k$ with
$b^*=b+(r/2)(1,1,1,1)-rk$. Let
$p\in\{0,1\}$ be the parity of $\sum_i k_i$, and set
$v^*=v+p\pmod2$, represented in $\{0,1\}$.

Since $(1,1,1,1)U=(2,0,0,0)$,
\[c^*-c=r(1,0,0,0)-rkU,\qquad c=bU.\]
Every entry of $kU$ has fractional part $p/2$. Consequently
\[c^*+(r/2)v^*(1,1,1,1)\equiv
c+(r/2)v(1,1,1,1)\pmod r.\]
The map therefore preserves $\mathcal M(H)$. It is an involution without
fixed points: applying the representative shift twice returns $b$, the
parity $p$ is unchanged on reversal, and the binary $v$ returns as well.

Write $v^*-v=p-2e$ with $e\in\mathbb Z$. For the corresponding rows of
$K^*$ and $K$,
\[K^*-K=(1,0,0,0)-kU+(p/2-e)(1,1,1,1).\]
Its sum is
\[1-2k_1+2p-4e,\]
an odd integer. Thus the signs $(-1)^{\sum_iK_i}$ cancel in pairs.
For general $g$, choose a row $j$ with $u_j=1$ and apply this involution
only in that row; all other rows remain fixed. This proves the lemma.
\hfill$\square$

\emph{Parity convention.} In the older formulation, the relevant parity
is that of $\sum_i(b_i^*-b_i)/r$, not of the same sum divided by $r/2$.
The latter is always even and cannot distinguish the two cases.

For completeness we count $s_0(H)$. Suppose a row $h$ has even sum.
Then $hU$ is integral. Any solution of
$bU+(r/2)v(1,1,1,1)=h+rK$ satisfies
\[b\equiv hU\quad\text{or}\quad
b\equiv hU+(r/2)(1,1,1,1)\pmod r.\]
Indeed multiply by $U$ and note that the entries of $KU$ are either all
integral or all half-integral. There are precisely two possible representatives
$b$. Each has even sum, and for each the fractional parts of
$(bU-h)/r$ determine a unique binary $v$. Thus there are two solutions
per row, and $2^g$ solutions when every row sum of $H$ is even.
Together with Lemma 5.9 this proves the formula for $s_u(H)$ on p. 55.

\phantomsection\label{stmt:II:5.10}
\textbf{5.10 Lemma.} If $A$ is integral with even column sum, then
\[\Psi'(M(AU))\equiv\Psi'(M(A))\pmod{J_g^{(r)}}.\]
\emph{Proof.} Substitute the evaluated $s_u(H)$ into the formula on p. 55.
Only $u=0$ survives, leaving precisely the expression in Lemma 5.8.
\hfill$\square$

\phantomsection\label{stmt:II:5.11}
\textbf{5.11 Theorem.} For even $r$ and $\ell=r^2$,
\[\Psi(J_g^{(r)})=I_g^{(\ell)},\qquad
\Psi'(I_g^{(\ell)})=J_g^{(r)}.\]
The induced homomorphisms on the quotient rings are inverse isomorphisms.

\emph{Proof, first inclusion.} By the trivial relations and the
reparametrization of the Mumford quartics, $I_g^{(\ell)}$ is generated by
$M(AU)-M(A)$ for integral $A$ of even column sum, together with the trivial
relations. For the reparametrization put $D=\operatorname{diag}(-1,1,1,1)$ and
$R=E-\frac12\mathbf1\mathbf1'$. Then $R=DUD$, and the columns of $AR$
are $a_i-\frac12\sum_j a_j$. Also $M(AD)=M(A)$ modulo $Y_{-a}=Y_a$,
since $\ell/2$ equals its negative modulo $\ell$. Thus the generators
$M(AR)-M(A)$ of Definition \hyperref[stmt:V:4.9]{V.4.9} are exactly the same family as
$M(BU)-M(B)$ after $B=AD$.
Lemma 5.10 and Lemma 5.5 therefore give
$\Psi'(I_g^{(\ell)})\subseteq J_g^{(r)}$.

\emph{Proof of Theorem 5.11, second inclusion.}
Use the generators of Theorem 4.3. Write
\[m_i=\binom{a_i}{b_i},\qquad n=\binom\alpha\beta,\qquad
\sum_i m_i=-2n.\]
For binary $u,v$ put
\[\widetilde a_i=a_i+\alpha+(r/2)u,\qquad
\widetilde b_i=b_i+\beta+(r/2)v.\]
The generator is
\[
2^g\prod_iX[m_i]-\sum_{u,v\in\{0,1\}^g}
e^{-2\pi i(\alpha+(r/2)u)'v/r}
\prod_iX\binom{\widetilde a_i}{\widetilde b_i}.
\]
Let $K_0=e^{2\pi i\sum_i a_i'b_i/\ell}$. Direct expansion gives, modulo
$\ell$,
\[\sum_i\widetilde a_i'\widetilde b_i
\equiv\sum_i a_i'b_i+r\alpha'v+r\beta'u.\]
For the inner Fourier variables $\mu_i\bmod r$, put $M=\sum_i\mu_i$.
Then
\[\sum_i\mu_i'\widetilde b_i
=\sum_i\mu_i'b_i+\beta'M+(r/2)v'M.\]
By Lemma 5.6, the image of the sum in the generator, divided by $K_0$, is
\[
\sum_{\substack{u,v\in\{0,1\}^g\\\mu_1,\ldots,\mu_4\bmod r}}
(-1)^{v'(M+u)}
e^{\frac{2\pi i}{r}(\sum_i\mu_i'b_i+\beta'(M+u))}
\prod_iY_{a_i+\alpha+r\mu_i+(r/2)u}.
\]
All factors have been retained: in particular the binary sum over $v$
has not yet been evaluated.

Character orthogonality now gives
\[\sum_{v\in\{0,1\}^g}(-1)^{v'(M+u)}
=2^g\mathbf1_{M+u\equiv0\pmod2}.\]
Therefore the image of that sum is
\[
2^gK_0\sum_{\substack{\mu_i\bmod r,\ u\in\{0,1\}^g\\M+u\equiv0\ (2)}}
e^{\frac{2\pi i}{r}(\sum_i\mu_i'b_i+\beta'(M+u))}
\prod_iY_{a_i+\alpha+r\mu_i+(r/2)u}.
\]
By Lemma 5.7 this is congruent modulo $I_g^{(\ell)}$ to
\[2^g\Psi\left(\prod_iX[m_i]\right).\]
Hence every generator of Theorem 4.3 maps into $I_g^{(\ell)}$.
Proposition 4.4 and Lemma 5.5 yield
\[\Psi(J_g^{(r)})\subseteq I_g^{(\ell)}.\]
We have proved both inclusions. Since $\Psi,\Psi'$ induce inverse
isomorphisms modulo the trivial relations (Lemma 5.5), these inclusions
imply the two equalities of ideals and the asserted inverse quotient
isomorphisms.\hfill$\square$

\medskip\textbf{Normalization checks.}
The proof uses three different finite groups: binary vectors, residues
modulo $r$, and residues modulo $\ell=r^2$. Their orders must not be
interchanged. In particular:
\begin{itemize}
\item the auxiliary index in Lemma 5.7 is binary;
\item the indicator of zero modulo $\ell$ uses $\ell^{-g}$;
\item $(r/2)(\mathbb Z/\ell)^g$ has order $(2r)^g$;
\item Lemma 5.8 contributes $2^g$, whereas the Riemann transformation
contributes $2^{-g}$;
\item the non-cancelling fiber in Lemma 5.10 has size $2^g$.
\end{itemize}
These are identities in the polynomial quotients. Their proofs do not
infer equality of ideals merely from vanishing at theta constants.

\chapter{Half integral theta characteristics}

\section{The field of two elements and its symplectic group}
\phantomsection\label{idx:54}

We are interested in theta constants $\vartheta [m]$, where $m$ is half-integral, $m\in $
($1/2)\mathbb{Z}^{2g}$. These depend, up to a sign, only on the class of $m$ modulo 1. It is
therefore natural to consider the quotient ($1/2)\mathbb{Z}^{2g}/\mathbb{Z}^{2g}$. We denote by $\mathbb{F}_{2}$ the
field of two elements and consider the map
\[
\iota :\mathbb{F}_{2}\longrightarrow  (1/2)\mathbb{Z},0_{\mathbb{F}_{2}}\mapsto  0_{\mathbb{Q}},1_{\mathbb{F}_{2}}\mapsto  1/2\in \mathbb{Q}.
\]

We extend this map componentwise to vectors.

In Chapt. I, Sect. 2 we introduced, for $\sigma \in $ Sp$(g,\mathbb{Z})$ and $m\in \mathbb{C}^{2g}$,
\[
\sigma \{ m\} =(\sigma ^{\prime })^{- 1}\cdot m+\frac{1}{2}\left( \begin{matrix}(CD^{\prime })_{0} \\ (AB^{\prime })_{0}\end{matrix}\right).
\]

We now restrict this map to
\[
\operatorname{Sp}(g,\mathbb{Z})\times (1/2)\mathbb{Z}^{2g}\longrightarrow  (1/2)\mathbb{Z}^{2g},(\sigma ,m)\mapsto  \sigma \{ m\} .
\]

Our aim is to factor this map through
\[
\operatorname{Sp}(g,\mathbb{F}_{2})\times \mathbb{F}_{2}^{2g}\longrightarrow  \mathbb{F}_{2}^{2g}
\]

in such a way that the diagram
\[
\xymatrix@C=32pt{
\operatorname{Sp}(g,\mathbb Z)\times(1/2)\mathbb Z^{2g}\ar[r]&(1/2)\mathbb Z^{2g}\\
\operatorname{Sp}(g,\mathbb F_2)\times\mathbb F_2^{2g}\ar[r]\ar[u]&\mathbb F_2^{2g}\ar[u]
}
\]
becomes commutative, where the vertical arrows are induced by $\iota $. This means
that the second row must be defined as follows.

\phantomsection\label{stmt:III:1.1}
\textbf{1.1 Definition.} The map
\[
\operatorname{Sp}(g,\mathbb{F}_{2})\times \mathbb{F}_{2}^{2g}\longrightarrow  \mathbb{F}_{2}^{2g}
\]

is defined by
\[
\sigma \{ m\} =(\sigma ^{\prime })^{- 1}\cdot m+\left( \begin{matrix}(CD^{\prime })_{0} \\ (AB^{\prime })_{0}\end{matrix}\right).
\]

We use the same formula to define
\[
\operatorname{Sp}(g,\mathbb{Z})\times \mathbb{F}_{2}^{2g}\longrightarrow  \mathbb{F}_{2}^{2g}.
\]

Observe that there is no factor $1/2$.

\phantomsection\label{stmt:III:1.2}
\textbf{1.2 Remark.} The maps
\[
\operatorname{Sp}(g,\mathbb{F}_{2})\times \mathbb{F}_{2}^{2g}\longrightarrow  \mathbb{F}_{2}^{2g},\operatorname{Sp}(g,\mathbb{Z})\times \mathbb{F}_{2}^{2g}\longrightarrow  \mathbb{F}_{2}^{2g}
\]

define actions in the sense that
\[
e\{ m\} =m,(\sigma _{1}\sigma _{2})\{ m\} =\sigma _{1}\{ \sigma _{2}\{ m\} \} .
\]

We now study the symplectic group $G$ = $G_{g}$ = Sp$(g,\mathbb{F}_{2})$ over the field of two
elements. We know that the natural homomorphism
\[
\operatorname{Sp}(g,\mathbb{Z})\longrightarrow  \operatorname{Sp}(g,\mathbb{F}_{2})
\]

is surjective. In this context, the elements of $\mathbb{F}_{2}^{2g}$ are called characteristic. They
are viewed as column vectors. A characteristic is called even (respectively odd)
if $a^{\prime }b$ = 0 (respectively $a^{\prime }b$ = 1). This agrees with Definition \hyperref[stmt:I:3.6]{I.3.6}, where it was
specified when a column in $\mathbb{Z}^{2g}$ is even (as a characteristic).

Recall that $\vartheta [m](\tau ,z)$ has been defined for $m\in \mathbb{Q}^{2g}$. It is natural – and we
shall do so – to define
\[
\vartheta [m]=\vartheta [\iota (m)]form\in \mathbb{F}_{2}^{2g}.
\]

One has to be careful with this notation. When writing $\vartheta [m]$, one must know
whether the components of $m$ lie in $\mathbb{F}_{2}$ or in $\mathbb{Q}$. We illustrate this in the case
\[
\begin{gathered}g=1: \\ \vartheta \left[ \begin{matrix}0_{\mathbb{F}_{2}} \\ 1_{\mathbb{F}_{2}}\end{matrix}\right]=\vartheta \left[ \begin{matrix}0 \\ 1/2\end{matrix}\right]\end{gathered}
\]

where 0 and $1/2$ on the right-hand side are elements of $\mathbb{Q}$.

We know that theta nullwerte depend, up to sign, only on $m$ mod 1. Hence
it is natural to consider only characteristics with entries in $\{ 0,1/2\} ^{2g}$. Let $m$ be

in ($1/2)\mathbb{Z}^{2g}$. We reduce $m$ mod 1 to obtain $\bar{m}\in \{ 0,1/2\} ^{2g}$ with the property
that $m\equiv \bar{m}$ mod 1. Then
\[
\vartheta [m]=\operatorname{cor}(m)\vartheta [\bar{m}],\operatorname{cor}(m)=\pm 1.
\]

The sign cor$(m)$ can be computed with the help of Lemma \hyperref[stmt:I:1.5]{I.1.5} as follows. We
introduce the function
\[
r:(1/2)\mathbb{Z}\longrightarrow  \mathbb{Z},r(x)=2x^{2}- x.
\]

We extend $r$ to vectors $x$ by
\[
r:(1/2)\mathbb{Z}^{g}\longrightarrow  \mathbb{Z}^{g},r(x)=\left( \begin{matrix}r(x_{1}) \\ \vdots \\ r(x_{g})\end{matrix}\right).
\]

\phantomsection\label{stmt:III:1.3}
\textbf{1.3 Lemma.} Let $m$ = $\left( \begin{matrix}a \\ b\end{matrix}\right)$ be in ($1/2)\mathbb{Z}^{2g}$. Then
\[
\vartheta [m]=\operatorname{cor}(m)\vartheta [\bar{m}],\operatorname{cor}(m)=(- 1)^{2a^{\prime }r(b)}.
\]

Proof. From Lemma \hyperref[stmt:I:1.5]{I.1.5} it follows that cor$(m)$ = $(-1)^{2a'(b-\bar b)}$. Hence the
statement is $2a'(b-\bar b)\equiv2a' r(b)\pmod2$, which follows from $b-\bar b\equiv r(b)\pmod2$. Since $r$ is defined
componentwise, we may assume $g$ = 1, i.e. $b\in $ ($1/2)\mathbb{Z}$. Thus the statement
becomes
\[
b- \bar{b}\equiv 2b^{2}- b\pmod2.
\]

It is sufficient to prove this for representatives mod 2, namely $0,1/2,1,3/2$.
This is easy. $\square $

We want to compute
\[
f(m,m_{1},m_{2}):=\operatorname{cor}(m)\operatorname{cor}(m+m_{1})\operatorname{cor}(m+m_{2})\operatorname{cor}(m- m_{1}- m_{2}).
\]

These formulas are rather long and tedious. They simplify considerably if we
assume that $m,m_{1},m_{2}$ are contained in $\{ 0,1/2\} ^{g}$. We start with the case $g$ = 1.
We can use
\[
x^{2}=x/2,2x^{2}- x=0,forx\in \{ 0,1/2\} .
\]

We use our standard notation
\[
m=\left( \begin{matrix}a \\ b\end{matrix}\right),m_{i}=\left( \begin{matrix}a_{i} \\ b_{i}\end{matrix}\right),n=\left( \begin{matrix}\alpha  \\ \beta \end{matrix}\right).
\]

Then one checks
\[
\begin{gathered}r(b)=0, \\ r(b+b_{1})=4bb_{1}, \\ r(b+b_{2})=4bb_{2}, \\ r(b- b_{1}- b_{2})=- 4(bb_{1}+bb_{2})+4b_{1}b_{2}+2(b_{1}+b_{2}).\end{gathered}
\]

\phantomsection\label{idx:30}
We obtain the correction factors:
\[
\begin{gathered}\operatorname{cor}(m)=1, \\ \operatorname{cor}(m+m_{1})=(- 1)^{8(a+a_{1})bb_{1}}, \\ \operatorname{cor}(m+m_{2})=(- 1)^{8(a+a_{2})bb_{2}}, \\ \operatorname{cor}(m- m_{1}- m_{2})=(- 1)^{2(a- a_{1}- a_{2})(- 4bb_{1}- 4bb_{2}+4b_{1}b_{2}+2b_{1}+2b_{2})}.\end{gathered}
\]

It is easy to generalize this to arbitrary $g$. The correction factors in the case of
arbitrary $g$ are
\[
\begin{gathered}\operatorname{cor}(m)=1, \\ \operatorname{cor}(m+m_{1})=(- 1)^{8(a+a_{1})^{\prime }b\cdot b_{1}}, \\ \operatorname{cor}(m+m_{2})=(- 1)^{8(a+a_{2})^{\prime }b\cdot b_{2}}, \\ \operatorname{cor}(m- m_{1}- m_{2})=(- 1)^{2(a- a_{1}- a_{2})^{\prime }(- 4b\cdot b_{1}- 4b\cdot b_{2}+4b_{1}\cdot b_{2}+2b_{1}+2b_{2})}.\end{gathered}
\]

We have to take the product of the 4 terms. Several terms cancel. To simplify notation, we introduce a product for vectors. It is the componentwise
multiplication of vectors $x,y$ of the same size.
\[
x\cdot y=\left( \begin{matrix}x_{1}y_{1} \\ \vdots \\ x_{g}y_{g}\end{matrix}\right),
\]

If $z$ is a third vector of the same size, we can consider
\[
z^{\prime }x\cdot y:=z^{\prime }(x\cdot y)=\sum _{i}x_{i}y_{i}z_{i}.
\]

This is a symmetric trilinear form in $x,y,z$. We use the notation
\[
\langle x,y,z\rangle =z^{\prime }x\cdot y.
\]

\phantomsection\label{idx:127}
We also consider a triple pairing of vectors $m_{1},m_{2},m_{3}$ of size $2g$.
\[
(m_{1},m_{2},m_{3})=(- 1)^{8(\langle a_{1},b_{2},b_{3}\rangle +\langle b_{1},a_{2},b_{3}\rangle +\langle b_{1},b_{2},a_{3}\rangle )}.
\]

In the case $m_{2}$ = $m_{3}$ we get
\[
\begin{gathered}(m_1,m_2,m_2)=(-1)^{4a_1' b_2}. \\ f(m,m_{1},m_{2})= \\ (- 1)^{8((a^{\prime }b_{1}\cdot b_{2}+a_{1}^{\prime }b\cdot b_{2}+a_{1}^{\prime }b_{1}\cdot b_{2}+a_{2}^{\prime }b\cdot b_{1}+a_{2}^{\prime }b_{1}\cdot b_{2}))}(- 1)^{4(a^{\prime }b_{1}+a^{\prime }b_{2}+a_{1}^{\prime }b_{1}+a_{1}^{\prime }b_{2}+a_{2}^{\prime }b_{1}+a_{2}^{\prime }b_{2})}\end{gathered}
\]

We are only interested in terms that contain $a$ or $b$.
\[
f(m,m_{1},m_{2})=(- 1)^{8(a,b_{1},b_{2})+(a_{1},b,b_{2})+(a_{2}^{\prime },b,b_{1})}(- 1)^{4(a^{\prime }b_{1}+a^{\prime }b_{2})}R,
\]

where $R$ is independent of $a$ and $b$. This can be written as
\[
f(m,m_{1},m_{2})=(m,m_{1},m_{2})(m,m_{1},m_{1})(m,m_{2},m_{2})R.
\]

So
\[
f(n,m_{1},m_{2})=(n,m_{1},m_{2})(n,m_{1},m_{1})(n,m_{2},m_{2})R
\]

with the same $R$.

In the following lemma we use the notation
\[
m_1m_2=\overline{m_1+m_2}form_{1},m_{2}\in \{ 0,1/2\} ^{2g}
\]

and
\[
m_{1}m_{2}m_{3}=\overline{m_{1}- m_{2}- m_{3}}form_{1},m_{2},m_{3}\in \{ 0,1/2\} ^{2g}.
\]

\phantomsection\label{stmt:III:1.4}
\textbf{1.4 Proposition.} Assume that $m,m_{1},m_{2}$ are in $\{ 0,1/2\} ^{2g}$. Set
\[
\varphi (m,m_{1},m_{2})=(m,m_{1},m_{2})(m,m_{1},m_{1})(m,m_{2},m_{2}).
\]

Then the following variant of Riemann’s theta relations (Theorem \hyperref[stmt:II:1.9]{II.1.9}) holds.
\[
\begin{gathered}2^{g}\varphi (m,m_{1},m_{2})\vartheta [m](z_{1})\vartheta [mm_{1}](z_{2})\vartheta [mm_{2}](z_{3})\vartheta [mm_{1}m_{2}](z_{4})= \\ \sum _{n\in \{ 0,1/2\} ^{2g}}(- 1)^{4\langle m,n\rangle }\varphi (n,m_{1},m_{2}) \\ \vartheta [n](w_{1})\vartheta [nm_{1}](w_{2})\vartheta [nm_{2}](w_{3})\vartheta [nm_{1}m_{2}](w_{4}).\end{gathered}
\]

We can rewrite this using characteristics $m\in \mathbb{F}_{2}^{2g}$. Remember that we defined
$\vartheta [m]$ = $\vartheta [\iota (m)]$. Similarly, we set
\[
\varphi(m,m_1,m_2)=\varphi(\iota(m),\iota(m_1),\iota(m_2)).
\]

Now we can rewrite Proposition 1.4 as

\phantomsection\label{stmt:III:1.5}
\textbf{1.5 Proposition.} Assume that $m,m_{1},m_{2}$ are in $\mathbb{F}_{2}^{2g}$. Then the following
variant of Riemann’s theta relations (Theorem \hyperref[stmt:II:1.9]{II.1.9}) holds.
\[
\begin{gathered}2^{g}\varphi (m,m_{1},m_{2})\vartheta [m](z_{1})\vartheta [m+m_{1}](z_{2})\vartheta [m+m_{2}](z_{3})\vartheta [m+m_{1}+m_{2}](z_{4})= \\ \sum _{n\in \mathbb{F}_{2}^{2g}}(-1)^{\langle m,n\rangle}\varphi (n,m_{1},m_{2}) \\ \vartheta [n](w_{1})\vartheta [n+m_{1}](w_{2})\vartheta [n+m_{2}](w_{3})\vartheta [n+m_{1}+m_{2}](w_{4}).\end{gathered}
\]

\section{Theta groups}

We introduce, for $m\in $ ($1/2)\mathbb{Z}^{2g}$, the group
\[
\Gamma _{g,m}=\left\{ \sigma \in \Gamma _{g};M\{ m\} \equiv m\pmod1\right\}.
\]

It depends only on the corresponding $\bar{m}$. Hence this group is also defined for
$m\in \mathbb{F}_{2}^{2g}$. Here the formula can be written as
\[
\Gamma _{g,m}=\left\{ \sigma \in \Gamma _{g};M\{ m\} =m\right\}.
\]

\phantomsection\label{idx:64}
The theta group is the special case $\Gamma _{g,\vartheta }$ = $\Gamma _{g,0}$. We call the $\Gamma _{g,m}$ generalized
theta groups.

We recall the general theta transformation formula (Theorem \hyperref[stmt:I:1.6]{I.1.6})
\[
\begin{gathered}\vartheta [\sigma \{ m\} ](\sigma (\tau ),(C\tau +D)^{\prime - 1}z)=\operatorname{exp}\left( \pi i(((C\tau +D)^{- 1}C)[z])\right) \\ . \\ v(\sigma ,m)\sqrt{\operatorname{det}(C\tau +D)}\vartheta [m](\tau ,z)\end{gathered}
\]

We need the transformation formula for the squares. We recall the notations
(Lemmas I.1.7 and I.1.8)
\[
\sigma (\tau ,z)=(\sigma (\tau ),(C\tau +D)^{\prime - 1}z)
\]

and
\[
J(\sigma ,(\tau ,z))=\operatorname{exp}\left\{ 2\pi i((C\tau +D)^{- 1}C)[z]\right\}\operatorname{det}(C\tau +D).
\]

From the general theta transformation formula follows.
\[
\vartheta [\sigma \{ m\} ](\sigma (\tau ,z))^{2}=v(\sigma ,m)^{2}J(\sigma ,(\tau ,z))\vartheta [m](\tau ,z)^{2}.
\]

We apply it now for $m\in $ ($1/2)\mathbb{Z}^{2g}$ and for $\sigma \in \Gamma _{g,m}$. Since $\sigma \{ m\} \equiv m$ mod 1
we get $\vartheta [\sigma \{ m\} ]^{2}$ = $\vartheta [m]^{2}$. This shows
\[
\vartheta [m](\sigma (\tau ,z))^{2}=v(\sigma ,m)^{2}J(\sigma ,(\tau ,z))\vartheta [m](\tau ,z)^{2}.
\]

From this formula it follows that $v(\sigma ,m)^{2}J(\sigma ,(\tau ,z))$ is also an automorphy
factor in the same sense as $J$. Therefore $v(\sigma ,m)^{2}$ is a character on $\Gamma _{g,m}$.

\phantomsection\label{stmt:III:2.1}
\textbf{2.1 Theorem.} Let $m$ be half-integral. Then $v(\sigma ,m)^{2}$ is a character on $\Gamma _{g,m}$.
Its values are 4th roots of unity. It is defined by
\[
\vartheta [m](\sigma (\tau ,z))^{2}=v(\sigma ,m)^{2}J(\sigma ,(\tau ,z))\vartheta [m](\tau ,z)^{2}.
\]

If one is only interested in even characteristics, one can set $z$ = 0, and the
formula simplifies.
\[
\vartheta [m](\sigma (\tau ))^{2}=v(\sigma ,m)^{2}\operatorname{det}(C\tau +D)\vartheta [m](\tau )^{2}.
\]

\section{Orbits of systems of characteristics}
\phantomsection\label{idx:189}

\phantomsection\label{idx:186}
We consider the vector space $P$ = $\mathbb{F}_{2}^{2g}$ with the symplectic pairing
\[
\langle m,n\rangle =a^{\prime }\beta +b^{\prime }\alpha ,m=\left( \begin{matrix}a \\ b\end{matrix}\right),n=\left( \begin{matrix}\alpha  \\ \beta \end{matrix}\right)
\]

We use the notation
\[
I=\left( \begin{matrix}0 & E \\ - E & 0\end{matrix}\right).
\]

Then we can write
\[
\langle m,n\rangle =m^{\prime }In.
\]

\phantomsection\label{idx:88}
The invariance group of the symplectic pairing is Sp$(g,\mathbb{F}_{2})$.

\phantomsection\label{stmt:III:3.1}
\textbf{3.1 Definition.} We set
\[
\begin{gathered}e(m)=(- 1)^{a^{\prime }b}, \\ e(m,n)=(- 1)^{\langle m,n\rangle }=e(m)e(n)e(m+n), \\ e(m_{1},m_{2},m_{3})=e(m_{1})e(m_{2})e(m_{3})e(m_{1}+m_{2}+m_{3}).\end{gathered}
\]

\phantomsection\label{idx:6}
A triplet of characteristics $m_{1},m_{2},m_{3}$ is called azygetic if $e(m_{1},m_{2}.m_{3})$ = 1
otherwise it is called syzygetic.

We consider the following actions of Sp$(g,\mathbb{F}_{2})$ on $\mathbb{F}_{2}^{2g}$.

\phantomsection\label{idx:100}
1) The linear action
\[
\sigma \circ m:=\sigma ^{\prime - 1}m
\]

(multiply the matrix $\sigma ^{\prime - 1}$ by the column $m)$.

\phantomsection\label{idx:2}
2) The affine action
\[
\sigma \{ m\} =\sigma \circ m+\left( \begin{matrix}(CD^{\prime })_{0} \\ (AB^{\prime })_{0}\end{matrix}\right).
\]

Notice that
\[
\sigma \{ m\} =\sigma \circ m+\sigma \{ 0\} .
\]

and
\[
\sigma \{ m\} +\sigma \{ n\} =\sigma \circ m+\sigma \circ n.
\]

\phantomsection\label{stmt:III:3.2}
\textbf{3.2 Lemma.} $e(m)$ and $e(m_{1},m_{2},m_{3})$ are invariant with respect to the affine
action and $e(m,n)$ is invariant with respect to the linear action. In particular,
the set of syzygetic (azygetic) triples is invariant under the affine action.

The proof can be omitted. $\square $
For $t\in\mathbb F_2^{2g}$,
\[
t=\binom\alpha\beta,\qquad\alpha,\beta\in\mathbb F_2^g\quad\text{(columns)},
\]

we consider the map
\[
\sigma _{t}:\mathbb{F}_{2}^{2g}\longrightarrow  \mathbb{F}_{2}^{2g},r\mapsto r+\langle t,r\rangle t=r+tt^{\prime }Ir.
\]

It is easy to check that this map preserves the pairing. Hence it corresponds
to a symplectic matrix $\sigma _{t}$, It is easy to check that $\sigma _{t}$ is an involution; hence
\[
\sigma _{t}^{2}=E.
\]

Simple computations give
\[
\begin{gathered}\sigma _{t}=\left( \begin{matrix}A_{t} & B_{t} \\ C_{t} & D_{t}\end{matrix}\right)=\left( \begin{matrix}E & 0 \\ 0 & E\end{matrix}\right)+\left( \begin{matrix}\alpha \beta ^{\prime } & \alpha \alpha ^{\prime } \\ \beta \beta ^{\prime } & \beta \alpha ^{\prime }\end{matrix}\right), \\ A_{t}B_{t}^{\prime }=\alpha \alpha ^{\prime }+\alpha ^{\prime }\beta \alpha \alpha ^{\prime },C_{t}D_{t}^{\prime }=\beta \beta ^{\prime }+\alpha ^{\prime }\beta \beta \beta ^{\prime }.\end{gathered}
\]

It follows that
\[
\begin{gathered}(A_tB_t')_0=\alpha ,(C_{t}D_{t}^{\prime })_{0}=\beta ife(t)=1, \\ (A_tB_t')_0=(C_{t}D_{t}^{\prime })_{0}=0ife(t)=- 1.\end{gathered}
\]

Besides $\sigma _{t}$ we also need
\[
\sigma _{It}=\sigma _{t}^{\prime }=\left( \begin{matrix}E & 0 \\ 0 & E\end{matrix}\right)+\left( \begin{matrix}\beta \alpha ^{\prime } & \beta \beta ^{\prime } \\ \alpha \alpha ^{\prime } & \alpha \beta ^{\prime }\end{matrix}\right).
\]

\phantomsection\label{stmt:III:3.3}
\textbf{3.3 Remark.} $\sigma _{It}$ has $(A_tB_t')_0$ = $\beta $ and $(CD')_0$ = $\alpha $ if $e(t)$ = 1. When
$e(t)$ = $- 1$, we still have $(AB')_0$ = $(CD')_0$ = 0. Hence
\[
\sigma _{It}\{ r\} =\left( \begin{matrix}E+\alpha \beta ^{\prime } & \alpha \alpha ^{\prime } \\ \beta \beta ^{\prime } & E+\beta \alpha ^{\prime }\end{matrix}\right)\left( \begin{matrix}a \\ b\end{matrix}\right)+(1+\alpha ^{\prime }\beta )\left( \begin{matrix}\alpha  \\ \beta \end{matrix}\right).
\]

\phantomsection\label{stmt:III:3.4}
\textbf{3.4 Theorem.} The following holds.
1) $\alpha ^{\prime }\beta +\langle t,r\rangle $ = 0 implies $\sigma _{It}\{ r\} $ = $r+t$,
2) $\alpha ^{\prime }\beta +\langle t,r\rangle $ = 1 implies $\sigma _{It}\{ r\} $ = $r$.

Proof. From the remark it follows that
\[
\sigma _{It}\{ r\} =r+(1+\alpha'\beta)t+\langle t,r\rangle t=r+t+(\alpha ^{\prime }\beta +\langle t,r\rangle )t.
\]

Plugging in the possible cases, we obtain the proof. $\square $

We are ready to describe the action of the symplectic group on systems of
characteristics. First we consider the linear action. From a general result about
quadratic forms, the following result holds.

\phantomsection\label{stmt:III:3.5}
\textbf{3.5 Proposition.} Two sequences $r_{1},...,r_{m}$ and $s_{1},...,s_{m}$ in $\mathbb{F}_{2}^{2g}$ are conjugate via the linear action of the symplectic group if and only if, under the
map $r_{i}\to s_{i}$, linearly independent subsequences correspond to each other and
if $e(r_{i},r_{j})$ = $e(s_{i},s_{j})$ for all $i,j$.

\phantomsection\label{idx:118}
\emph{Proof.} The necessity is immediate. Over $\mathbb F_2$, a minimal
linear dependence is the sum of the vectors in its support, with every
coefficient equal to $1$. Preservation of independent subsequences thus
preserves every linear relation. Consequently $r_i\mapsto s_i$ induces
a well-defined linear isomorphism between their spans. Equality of the
pairings on the generators makes it an isometry. The symplectic form of
Witt's extension theorem extends this isometry to the whole non-degenerate
symplectic space. The contragredient matrices also run through the full
symplectic group, so this gives the required linear action.
\hfill$\square$

We have a similar statement for the affine action of the symplectic group
acting on sequences in $\mathbb{F}_{2}^{2g}$.

\phantomsection\label{idx:47}
We say that a sequence $m_{1},...,m_{r}$ of characteristics is essentially independent if, for any choice of indices 1 $\le i_{1}<i_{2}<...<i_{2k}\le r$, with $k\ge $ 1, we
have
\[
m_{i_{1}}+m_{i_{2}}+...m_{i_{2k}}\ne 0.
\]

It is easy to check that under the affine action azygetic triplets are mapped to
azygetic triplets and essentially independent sequences are mapped to essentially independent.

\phantomsection\label{stmt:III:3.6}
\textbf{3.6 Proposition.} Two sequences of characteristics, $\alpha _{0},...,\alpha _{r}$ and $\beta _{0},...,\beta _{r}$
are conjugate under the affine action of Sp$(g,\mathbb{F}_{2})$ if and only if essentially
independent sequences correspond to each other and further
\[
e(\alpha _{i})=e(\beta _{i}),e(\alpha _{i},\alpha _{j},\alpha _{k})=e(\beta _{i},\beta _{j},\beta _{k})foralli,j,k.
\]

\phantomsection\label{idx:79}
\phantomsection\label{idx:80}
Proof. Still, we have to prove only the “if” part . We set $\alpha _{i}$ = $m_{i}$ + $\alpha _{0}$ and
$\beta _{i}$ = $n_{i}+\beta _{0}$, $i$ = $1,...r$. Thus we can consider the homogeneous action on the
sequences $m_{1},...m_{r}$, $n_{1},...,n_{r}$ The conditions become

1) Independent sequences correspond to each other.
2) $e(m_{i},m_{j})$ = $e(n_{i},n_{j})$ for all $i,j$.

In fact, it is immediate to check that
\[
e(\alpha _{2}- \alpha _{0},\alpha _{1}- \alpha _{0})=e(\alpha _{1},\alpha _{2})e(\alpha _{0},\alpha _{1})e(\alpha _{0},\alpha _{2})=e(\alpha _{0},\alpha _{1},\alpha _{2})
\]

Thus the two sequences satisfy the conditions of the previous proposition.
Hence there exists a symplectic transformation $\sigma $ such that $\sigma (m_{i})$ = $n_{i}$. Moreover we have $\sigma \{ a_{0}\} $ = $\beta _{0}+t$, hence we have $\sigma (\alpha _{i})$ = $\beta _{i}+t$.

Now we have
\[
e(\beta _{j})=e(\alpha _{j})=e(\sigma (\alpha _{j}))=e(\beta _{j}+t),j=0,...,k- 1,
\]

Hence $\beta _{j}(t)$ = 1 for 1 $\le j\le k$, thus $\sigma _{t}$ sends the $\alpha -$ sequence to the $\beta -$sequence.
\[
\square 
\]

We formulate an important special case of 3.6.

\phantomsection\label{idx:46}
\phantomsection\label{idx:122}
\phantomsection\label{idx:207}
\phantomsection\label{stmt:III:3.7}
\textbf{3.7 Proposition.} The action of $\Gamma _{g}$ on the set of even (odd) characteristics is
doubly transitive. Two triples of pairwise different even or odd characteristic
are equivalent with respect to $\Gamma _{g}$ if and only if both are azygetic or if both are
syzygetic.

We give another example for Proposition 3.6.

\phantomsection\label{stmt:III:3.8}
\textbf{3.8 Proposition.} We consider the set of all 4-tuples of even characteristics.
We consider the natural action of Sp$(g,\mathbb{F}_{2})\times S_{4}$ on this set. There are 4
orbits in the case $g$ = 1, 8 orbits in the case $g$ = 2 and 9 in the case $g>$ 2.
Representatives of each orbit are contained in the following table We use the
notations 0 for the zero-column and $e_{i}$ for the $i$th unit vector both in $\mathbb{F}_{2}^{g}$.
\[
\begin{gathered}1)\left( \begin{matrix}0 & 0 & 0 & 0 \\ 0 & 0 & 0 & 0\end{matrix}\right)2)\left( \begin{matrix}0 & 0 & 0 & e_{1} \\ 0 & 0 & 0 & 0\end{matrix}\right)3)\left( \begin{matrix}0 & 0 & e_{1} & e_{1} \\ 0 & 0 & 0 & 0\end{matrix}\right) \\ 4)\left( \begin{matrix}0 & 0 & e_{1} & 0 \\ 0 & 0 & 0 & e_{1}\end{matrix}\right)5)\left( \begin{matrix}0 & 0 & e_{1} & e_{2} \\ 0 & 0 & 0 & 0\end{matrix}\right)6)\left( \begin{matrix}0 & e_{1} & e_{2} & e_{1}+e_{2} \\ 0 & 0 & 0 & 0\end{matrix}\right) \\ 7)\left( \begin{matrix}0 & e_{1} & 0 & e_{1}+e_{2} \\ 0 & 0 & e_{1} & e_{1}+e_{2}\end{matrix}\right)8)\left( \begin{matrix}0 & e_{1} & 0 & 0 \\ 0 & 0 & e_{1} & e_{1}+e_{2}\end{matrix}\right)9)\left( \begin{matrix}0 & e_{1} & e_{2} & e_{3} \\ 0 & 0 & 0 & 0\end{matrix}\right)\end{gathered}
\]

In the case $g$ = 1 one has to take the first 4, in the case $g$ = 2 the first 8 and
all 9 in the case $g>$ 2.

Proof. In the case that the 4 characteristics are equal we are led to case 1)
since the modular group acts transitively on the set of all even characteristics.
The next case is that the number of different $m_{i}$ is two. Since the modular
group acts doubly transitively, the two occurring $m_{i}$ can be assumed to be $\binom00$,
$\left( \begin{matrix}e_{1} \\ 1\end{matrix}\right)$. This leads to the cases 2) and 3). Now we treat the case that the number
of different $m_{i}$ is 3. Then two are equal and we can assume that the quadruple
is of the form ($0,0,m_{3},m_{4})$. where $m_{3}$ and $m_{4}$ are different and different from
0. There are two cases. depending on whether $m_{3}+m_{4}$ is even or odd. The
odd case leads to 4) and the even case to 5). Next we treat the case where all
$m_{1},...,m_{4}$ are pairwise different but their sum is 0. This leads to 6). Finally
we assume that the $m_{i}$ are pairwise different and their sum is different from 0.
We count the number of the azygetic triples.

Claim. The number of azygetic triples is even (hence 0,2,4). For the proof we
expand
\[
e(m_{1}+m_{2}+m_{3})=\sum _{i\ne 4,j\ne 4}a_{i}^{\prime }b_{j}
\]

and similar for the others triples. Since the $m_{i}$ are even, it follows (because of
“double products”)
\[
e(m_{1}+m_{2}+m_{3})e(m_{1}+m_{2}+m_{4})e(m_{1}+m_{3}+m_{4})e(m_{2}+m_{3}+m_{4})=1.
\]

Hence the number of factors $- 1$ must be even.

The case that all triples are odd leads to 7), the mixed case to 8) and the
even case to 9). $\square $

\phantomsection\label{idx:130}
Period and theta characteristics

We have to consider two actions of Sp($2g,\mathbb{F}_{2})$ on $\mathbb{F}_{2}^{2g}$, the linear action $\sigma \circ m$
and the affine action $\sigma \{ m\} $. There is a formalism that joins the two actions into
one linear action. We will not use this in this book; nevertheless, we include it.

We consider the $\mathbb{F}_{2}$ vector space
\[
X=\mathbb{F}_{2}\times (\mathbb{F}_{2})^{2g}.
\]

The elements of the subgroup $P$ of the form ($0,m)$ are called periods. The set
$T$ of all elements of the form ($1,m)$ is called the set of characteristics. The sum
of two periods is a period, the sum of two characteristics is a period, and the
sum of a characteristic and a period is a characteristic. We define an action of
Sp$(g,\mathbb{F}_{2})$ on $X$.
\[
\sigma (0,m)=(0,\sigma \circ m),\sigma (1,m)=(1,\sigma \{ m\} ).
\]

Thus periods are mapped to periods and characteristics to characteristics. One
checks that this is a linear action of Sp$(g,\mathbb{F}_{2})$ on $X$. For example, one has to
check
\[
\sigma ((1,m)+(1,n))=\sigma (0,m+n)
\]

or
\[
\sigma \{ m\} +\sigma \{ n\} =\sigma \circ (m+n).
\]

Igusa’s uniqueness theorem now states:

There is a unique linear action of Sp$(g,\mathbb{F}_{2})$ on $X$ such that $\sigma (0,m)$ = ($0,\sigma \circ m)$
and that $\sigma (1,m)$ = ($1,\widetilde{m})$ where $\widetilde{m}$ is even (resp. odd) if $m$ is so.

\section{Orthogonal groups over the field of two elements}

\phantomsection\label{idx:148}
Recall that a quadratic form $q$ on a vector space $V$ over a field $K$ is a map
$q$ : $V\to K$ with the two properties:
\[
1)q(tm)=t^{2}q(m).
\]

\phantomsection\label{idx:152}
2) $\langle m,n\rangle $ = $q(m+n)- q(m)- q(n)$ is bilinear. This definition is also valid in
characteristic 2. The radical of a quadratic form is
\[
V_{0}=\{ x\in V;\langle x,y\rangle =0forally\in V.\} 
\]

\phantomsection\label{idx:11}
The bilinear form $\langle \cdot ,\cdot \rangle $ factors through a bilinear form
\[
V/V_{0}\times V/V_{0}\longrightarrow  K
\]

for which we use the same notation $\langle \cdot ,\cdot \rangle $.

\phantomsection\label{idx:126}
\phantomsection\label{idx:149}
A quadratic space $(V,q)$ is a vector space with a distinguished quadratic
form. An isomorphism between two quadratic spaces is a vector space isomorphism that is compatible with the quadratic forms. The orthogonal group
O$(V,q)$ is the group of all automorphisms of $(V,q)$.

From now on we assume that $K$ = $\mathbb{F}_{2}$. A quadratic form over $\mathbb{F}_{2}$ is called
non-degenerate if
\[
x\in V_{0},q(x)=0=\Rightarrow x=0.
\]

This is the case if $V_{0}$ = 0. But this is not necessary. According to our definition,
the quadratic form $q(x)$ = $x^{2}$ is non-degenerate. But the associated bilinear
form is 0.

We consider special cases of non-degenerate quadratic forms. The underlying vector space will be $\mathbb{F}_{2}^{n}$. Remember that endomorphisms of this space
are given by $n\times n$ matrices. Such a matrix acts on $\mathbb{F}_{2}^{n}$ by multiplication from
the left, $x\mapsto  \sigma x$, where in this context the elements of $\mathbb{F}_{2}^{n}$ are considered as
columns.

1) Odd dimension. $V$ = $\mathbb{F}_{2}^{2g+1}$. The quadratic form is
\[
x_{1}x_{g+1}+\cdot \cdot \cdot +x_{g}x_{2g}+x_{2g+1}^{2}.
\]

2) Even dimension. $V$ = $\mathbb{F}_{2}^{2g}$. There are two cases.
\[
a)x_{1}x_{g+1}+\cdot \cdot \cdot +x_{g}x_{2g},
\]

\[\text{b)}\qquad x_1x_{g+1}+\cdots+x_gx_{2g}+x_g^2+x_{2g}^2.\]

One calls a) the even case and b) the odd case. One knows that each nondegenerate quadratic form is isomorphic to precisely one of the three cases. We
denote the orthogonal groups in these cases by
\[
O(2g+1,\mathbb{F}_{2}),O^{+}(2g,\mathbb{F}_{2}),O^{- }(2g,\mathbb{F}_{2}).
\]

We will construct an isomorphism
\[
O(2g+1,\mathbb{F}_{2})\xrightarrow{\sim}  \operatorname{Sp}(g,\mathbb{F}_{2}).
\]

The radical $V_{0}$ is the subspace of $V$ = $\mathbb{F}_{2}^{2g+1}$ that is generated by the column
$e$ = ($0,...,0,1)^{\prime }$. This column is preserved by O($2g$ + $1,\mathbb{F}_{2})$. This means that
the last column for all $\sigma $ in this group is $e$.

\phantomsection\label{stmt:III:4.1}
\textbf{4.1 Lemma.} The elements of O($2g$ + $1,\mathbb{F}_{2})$ are of the form
\[
\left( \begin{matrix}\sigma  & 0 \\ \ast  & 1\end{matrix}\right)
\]

with symplectic $\sigma $.

Proof. The action of O($2g+1,\mathbb{F}_{2})$ on $\mathbb{F}_{2}^{2g+1}$ factors through an action on $V/V_{0}$
and the bilinear form induces a bilinear form on this space. To make this
concrete, we use the isomorphism
\[
\mathbb F_2^{2g}\xrightarrow{\sim}  V/V_{0}
\]

that sends $(x_{1},...,x_{2g})^{\prime }$ to the coset of $(x_{1},...,x_{2g},0)^{\prime }$. The induced bilinear
form on $\mathbb{F}_{2}^{2g}$ is the standard symplectic form
\[
x_{1}x_{g+1}+\cdot \cdot \cdot +x_{g}x_{2g}.
\]

This completes the proof of Lemma 4.1. $\square $

We have constructed a homomorphism
\[
O(2g+1,\mathbb{F}_{2})\longrightarrow  \operatorname{Sp}(g,\mathbb{F}_{2}).
\]

The kernel of this homomorphism consists of all
\[
\left( \begin{matrix}E & 0 \\ \ast  & 1\end{matrix}\right)\in O(2g+1,\mathbb{F}_{2}).
\]

It is easy to check that the star has to be zero for orthogonal matrices. Hence
this homomorphism is injective.

\phantomsection\label{stmt:III:4.2}
\textbf{4.2 Proposition.} The natural homomorphism
\[
O(2g+1,\mathbb{F}_{2})\longrightarrow  \operatorname{Sp}(g,\mathbb{F}_{2}),\left( \begin{matrix}\sigma  & 0 \\ \ast  & 1\end{matrix}\right)\mapsto  \sigma ,
\]

is an isomorphism. Its inverse is given by
\[
\sigma \mapsto  \left( \begin{matrix}\sigma  & 0 \\ \sigma ^{- 1}\{ 0\} ^{\prime } & 1\end{matrix}\right).
\]

Proof. One has to verify that the matrix on the right hand side is orthogonal.
We set $s$ = $\sigma ^{- 1}\{ 0\} $. The quadratic form on $\mathbb{F}_{2}^{2g+1}$ can be written as
\[
q\left( \begin{matrix}m \\ \mu \end{matrix}\right)=a^{\prime }b+\mu ,m=\left( \begin{matrix}a \\ b\end{matrix}\right).
\]

We must prove
\[
q\left( \begin{matrix}\sigma m \\ s^{\prime }m+\mu \end{matrix}\right)=q\left( \begin{matrix}m \\ \mu \end{matrix}\right).
\]

By means of
\[
\sigma m=\left( \begin{matrix}Aa+Bb \\ Ca+Dd\end{matrix}\right)
\]

we obtain for the left hand side
\[
(Aa+Bb)^{\prime }(Ca+Db)+s^{\prime }m+\mu .
\]

With the help of the symplectic relations (Remark \hyperref[stmt:VII:1.1]{VII.1.1}) we get
\[
\begin{gathered}(Aa+Bb)^{\prime }(Ca+Db)=(A^{\prime }C)[a]+(B^{\prime }D)[b]+a^{\prime }(A^{\prime }D+C^{\prime }B)b \\ =a^{\prime }(A^{\prime }C)_{0}+b^{\prime }(B^{\prime }D)_{0}+a^{\prime }b.\end{gathered}
\]

Now the claim is
\[
a^{\prime }(A^{\prime }C)_{0}+b^{\prime }(B^{\prime }D)_{0}=s^{\prime }m.
\]

This follows from
\[
s=\left( \begin{matrix}(A^{\prime }C)_{0} \\ (B^{\prime }D)_{0}\end{matrix}\right)=\sigma ^{- 1}\{ 0\} .\square 
\]

\phantomsection\label{idx:159}
Remember that the last column of a matrix $\sigma \in $ O($2g+1,\mathbb{F}_{2})$ is the unit vector.
Hence the matrix $\sigma ^{\prime }$ leaves the last entry of a vector $m\in \mathbb{F}_{2}^{2g+1}$ invariant. In
particular, the set of vectors with last entry 1 is invariant.
\chapter{A special representation of the modular group}

\section{Some basics about representation theory}
\phantomsection\label{idx:160}

\phantomsection\label{idx:55}
Let $G$ be a finite group. A representation of $G$ is a homomorphism
\[
\pi :G\longrightarrow  \operatorname{GL}(V)
\]

where $V$ is a finite-dimensional complex vector space. It induces a map
\[
G\times V\longrightarrow  V,(g,v)\mapsto  g(v):=(\pi (g))(v)
\]

\phantomsection\label{idx:14}
which is a left action in the sense that $(g_{1}g_{2})(v)$ = $g_{1}(g_{2}(v))$. We then also call
$V$ a $G-$module. We can define the category of $G-$modules in the obvious way.
The set of $G-$linear maps from one $G-$module $V_{1}$ into another $V_{2}$ is denoted by
\[
\operatorname{Hom}_{G}(V_{1},V_{2}).
\]

\phantomsection\label{idx:39}
\phantomsection\label{idx:40}
We denote by $V^{\prime }$ = $\operatorname{Hom}_{\mathbb{C}}(V,\mathbb{C})$ the dual vector space of $V$ . We define the
dual representation $\pi ^{\prime }$ of a representation $\pi $ : $G\to $ GL$(V)$ by
\[
\pi ^{\prime }:G\longrightarrow  \operatorname{GL}(V^{\prime }),(\pi ^{\prime }(g)(L))(v)=L(g^{- 1}(v)).
\]

\phantomsection\label{idx:205}
Notice the exponent $g^{- 1}$. It has the effect that $\pi ^{\prime }$ is a homomorphism, hence
a representation. Let $V_{1}\to V_{2}$ be $G-$linear. Then the dual map $V_{2}^{\prime }\to V_{1}^{\prime }$ is
$G-$linear as well. A fundamental role is played by the trace of a representation.
It is the function
\[
\operatorname{tr}(\pi ):G\longrightarrow  \mathbb{C},(\operatorname{tr}(\pi ))(g):=\operatorname{tr}(\pi (g)).
\]

\phantomsection\label{stmt:IV:1.1}
\textbf{1.1 Theorem.} A representation $\pi $ : $G\to $ GL$(V)$ and its dual are isomorphic
if and only if the trace tr$(\pi )$ is real.

For a proof we refer to \cite{Se}, Chap. II, Sect. 2. $\square $

It follows from the theorem that a representation and its dual are isomorphic
if there exists a basis of $V$ such that the matrices that correspond to $\pi (g)$ are
real.

Let $H\subset G$ be a subgroup. We can restrict the representation $V$ of $G$ to a
representation of $H$. It will be clear from the context whether we consider $V$ as

\phantomsection\label{idx:34}
a representation of $G$ or of $H$. The direct sum of finitely many representations
is defined in the obvious way.

\phantomsection\label{idx:90}
A representation is called irreducible if it is not zero and if there is no
$G-$invariant subspace of $V$ different from $V$ and 0. For every representation
there exists a decomposition $V$ = $V_{1}\oplus \cdot \cdot \cdot \oplus V_{n}$ such that the $V_{i}$ are non-zero
irreducible subspaces.

\phantomsection\label{idx:171}
We are interested in $\operatorname{Hom}_{G}(V,V)$ for a representation $V$ . If $V$ is irreducible,
then $\operatorname{Hom}_{G}(V,V)$ = $\mathbb{C}$ by Schur’s lemma. For a representation $V$ we denote
by $V^{n}$ the direct sum of $n$ copies of $V$ . A generalization of Schur’s lemma
says that for an irreducible representation $V$ , $\operatorname{Hom}_{G}(V^{n},V^{n})$ is isomorphic to
End$(\mathbb{C}^{n},\mathbb{C}^{n})$; hence its dimension is a square.

We are interested in the case $\operatorname{dim}_{G}(V,V)$ = 2. Then $\pi $ cannot be irreducible.
Hence $V$ = $V_{1}\oplus V_{2}$ with non-zero invariant subspaces. We can assume that
$V_{1}$ is irreducible. We claim that $V_{2}$ is irreducible as well. Otherwise we would
obtain $V$ = $V_{1}\oplus V_{2}\oplus V_{3}$ with non-zero invariant subspaces. The space
\[
\operatorname{Hom}_{G}(V_{1},V_{1})\oplus \operatorname{Hom}_{G}(V_{2},V_{2})\oplus \operatorname{Hom}_{G}(V_{3},V_{3})
\]

is naturally embedded as a $G-$module in $\operatorname{Hom}_{G}(V,V)$. This cannot happen since
the dimension is 2. Hence we obtain $\pi $ = $\pi _{1}\oplus \pi _{2}$ with irreducible representations $\pi _{1},\pi _{2}$. The representations cannot be isomorphic, since the dimension of
$\operatorname{Hom}_{G}(V,V)$ in that case would be 4. So we obtain the following simple result.

\phantomsection\label{stmt:IV:1.2}
\textbf{1.2 Remark.} Let $G$ be a representation of a finite group on a finite-dimensional complex vector space $V$ . Then $\operatorname{Hom}_{G}(V,V)$ is two-dimensional
if and only if $V$ is the direct sum of two non-isomorphic irreducible representations.

Let $H\subset G$ be a subgroup and let $\pi $ : $H\to $ GL$(W)$ be a representation. The
induced representation of $G$ is defined as follows. Let
\[
Ind_{H}^{G}(\pi )=\left\{ f:G\longrightarrow  W,f(hg)=\pi (h)f(g)\right\}.
\]

The group $G$ acts on this space by translation from the right: $f(x)\mapsto  f(xg)$.

\phantomsection\label{idx:61}
A useful tool is Frobenius reciprocity (see \cite{Se}, Sect. 7). Let $V$ be an arbitrary $G-$module. Then there is a canonical isomorphism
\[
\operatorname{Hom}_{G}(Ind_{H}^{G}(\pi ),V)=\operatorname{Hom}_{H}(W,V).
\]

\section{A representation of Frame}
\phantomsection\label{idx:59}

Let $G$ = $G_{g}$ = Sp$(g,\mathbb{F}_{2})$ be the symplectic group over the field of two elements.
We recall the affine action of $G$ on $\mathbb{F}_{2}^{2g}$
\[
\sigma \{ m\} =\sigma ^{\prime - 1}m+\left( \begin{matrix}(CD^{\prime })_{0} \\ (AB^{\prime })_{0}\end{matrix}\right).
\]

In this context the elements of $\mathbb{F}_{2}^{2g}$ are also called characteristics. A characteristic
\[
m=\left( \begin{matrix}a \\ b\end{matrix}\right)
\]

is called even if $a^{\prime }b$ = 0, otherwise odd. We denote the subsets of even and odd
characteristics by
\[
(\mathbb{F}_{2}^{2g})_{even},(\mathbb{F}_{2}^{2g})_{odd}.
\]

Their orders are
\[
k_{g}^{\pm }=2^{g- 1}(2^{g}\pm 1).
\]

It is known that the affine action preserves the parity. Moreover, Proposition
III.3.6 implies that the group $G$ acts doubly transitively on the set of all even
(odd) characteristics, and it acts transitively on the set of all pairs $(m,n)$ where
$m$ is even and $n$ is odd.

\phantomsection\label{idx:181}
The stabilizer of a characteristic $m$ is denoted by $G(m)$ = $G_{g}(m)$. So
$G_{g}(m)$ is the image of the group $\Gamma _{g,n}$ that we introduced at the beginning of
the section on theta groups (Chapt. II, Sect. 2). Here $n$ denotes the half-integral
characteristic that corresponds to $m$, $(n$ = $\iota (m))$. We will also write
\[
\Gamma _{g,m}=\Gamma _{g,\iota (m)}.
\]

We recall that we introduced in Lemma \hyperref[stmt:I:1.3]{I.1.3} the system of numbers $v(\sigma ,m)$
where $\sigma \in \Gamma _{g}$ and $m$ is a real characteristic. We apply it here to half-integral
characteristics. Define
\[
\varepsilon _{m}(\sigma ):=v(\widetilde{\sigma },\iota (m))^{4}(\sigma \in \Gamma _{g},m\in \mathbb{F}_{2}^{2g})
\]

where $\widetilde{\sigma }\in \Gamma _{g}$ denotes a preimage of $\sigma $. From Lemma \hyperref[stmt:I:1.4]{I.1.4} we can deduce that
$\varepsilon _{m}(\sigma )$ depends only on the image of $\sigma $ in $G$. So we can define
\[
\varepsilon _{m}(\sigma ):=\varepsilon _{m}(\widetilde{\sigma })
\]

\phantomsection\label{stmt:IV:2.1}
\textbf{2.1 Lemma.} One has
\[
\varepsilon _{m}(\sigma )=(- 1)^{\operatorname{tr}(B^{\prime }C)+(B^{\prime }D)[a]+(A^{\prime }C)[b]}.
\]

Proof. This follows from the formula for $\kappa (\sigma )^{4}$ (Lemma \hyperref[stmt:I:3.4]{I.3.4}). $\square $

\phantomsection\label{stmt:IV:2.2}
\textbf{2.2 Lemma.} For $\sigma ,\tau \in G$ one has
\[
\varepsilon _{m}(\tau \sigma )=\varepsilon _{m}(\sigma )\varepsilon _{\sigma \{ m\} }(\tau ).
\]

\phantomsection\label{idx:147}
As a consequence, $\varepsilon _{m}(\sigma )$ is, for fixed $m$, a non-trivial quadratic character on
\[
G(m).
\]

Proof. We recall the notation (I.1.7)
\[
\sigma (\tau ,z)=(\sigma (\tau ),(C\tau +D)^{\prime - 1}z)(\sigma \in \Gamma _{g}).
\]

where we mentioned that it is an action in the sense
\[
(\sigma _{1}\sigma _{2})(\tau ,z)=\sigma _{1}(\sigma _{2}(\tau ,z)).
\]

For a function $f$ : $\mathcal{H}_{g}\times \mathbb{C}^{g}\to \mathbb{C}$ we define for integral $k$
\[
(f|_k\sigma)(\tau ,z)=\operatorname{exp}\left( - k\pi i((C\tau +D)^{- 1}C)[z]\right)\operatorname{det}(C\tau +D)^{- k}f(\sigma (\tau ,z)).
\]

If it is clear what $k$ means, we write $f| \sigma $ = $f| _{k}\sigma $. The rule $f| (\sigma \tau )$ = $(f| \sigma )| \tau $
holds (Lemma \hyperref[stmt:I:1.8]{I.1.8}). For a characteristic $m\in \mathbb{F}^{2g}$ we define
\[
f_{m}(\tau ,z)=\vartheta [m](\tau ,z)^{4}.
\]

Then the general theta transformation formula (Theorem \hyperref[stmt:I:1.6]{I.1.6}) can be written
as
\[
f_{\sigma\{m\}}|_2\sigma =\varepsilon _{m}(\sigma )f_{m}.
\]

The lemma is an easy consequence: compute $f_{(\tau \sigma )\{ m\} }$ in two ways. First we
have
\[
f_{\tau \sigma \{ m\} }| (\tau \sigma )=\varepsilon _{m}(\tau \sigma )f_{m}.
\]

In the second computation we obtain
\[
f_{\tau \{ \sigma \{ m\} \} }| \tau | \sigma =\varepsilon _{\sigma \{ m\} }(\tau )f_{\sigma \{ m\} }| \sigma =\varepsilon _{\sigma \{ m\} }(\tau )\varepsilon _{m}(\sigma )f_{m}.
\]

Comparison of the two expressions gives the desired result. $\square $

In the proof we had to use that $f_{m}$ is non-zero. For this reason we had
to introduce the variable $z$. If one is only interested in even $m$, one can take
$z$ = 0, and the proof simplifies.

Assume that $\sigma $ is in the theta group $G(0)$. Then $\sigma ^{- 1}$ is also in the theta
group. Hence the diagonals of $B^{\prime }D$ and $A^{\prime }C$ are zero. It follows for arbitrary
$m$ and $\sigma \in G(0)$ that
\[
\varepsilon _{m}(\sigma )=(- 1)^{\operatorname{tr}(B^{\prime }C)}.
\]

This shows that $\varepsilon _{m}(\sigma )$ is independent of $m$ for fixed $\sigma \in G(0)$. It follows that $\varepsilon $
is not only a character on $G(m)$ but also on $G(0)$. We make use of the following
lemma that can be found in \cite{Fr} lemma.

\phantomsection\label{stmt:IV:2.3}
\textbf{2.3 Lemma.} There are two double cosets in $G(0)\setminus G/G(0)$.

\phantomsection\label{idx:38}
We give an alternative proof as in \cite{Fr}. Let $g_{1},g_{2}\in G- G(0)$. It suffices to
show that they lie in the same double coset. Consider the two characteristics
$m_{1}$ = $g_{1}\{ 0\} $, $m_{2}$ = $g_{2}\{ 0\} $. Both are non-zero. The group $G(0)$ acts transitively
on the set of non-zero characteristics (since $G$ acts doubly transitively on the set
of even characteristics). Hence there exists $h_{1}\in G(0)$ such that $h_{1}\{ m_{1}\} $ = $m_{2}$.
This implies that $h_{2}$ := $g_{2}^{- 1}h_{1}g_{1}$ belongs to $G(0)$. Consequently $g_{2}$ = $h_{1}g_{1}h_{2}^{- 1}$.
\[
\square 
\]

Thus there exists a unique non-trivial character $\varepsilon $ : $G(0)\to \{ 1,- 1\} $. Inducing this character to $G$, we obtain the representation $\operatorname{Ind}_{G(0)}^{G}(\varepsilon )$ of $G$.

\phantomsection\label{stmt:IV:2.4}
\textbf{2.4 Lemma.} The following rule holds:
\[
e(\sigma \{ m\} ,\sigma \{ n\} )=e(m,n)\varepsilon _{m}(\sigma )\varepsilon _{n}(\sigma ).
\]

Proof. We adopt the notation
\[
\sigma =\left( \begin{matrix}A & B \\ C & D\end{matrix}\right),\sigma (m):=\sigma ^{\prime - 1}m
\]

and
\[
m=\left( \begin{matrix}a \\ b\end{matrix}\right),n=\left( \begin{matrix}\alpha  \\ \beta \end{matrix}\right),v=\left( \begin{matrix}(CD^{\prime })_{0} \\ (AB^{\prime })_{0}\end{matrix}\right).
\]

In the proof we use
\[
\begin{gathered}(D^{\prime }B)_{0}+D^{\prime }(AB^{\prime })_{0}+B^{\prime }(CD^{\prime })_{0}=0, \\ (A^{\prime }C)_{0}+C^{\prime }(AB^{\prime })_{0}+A^{\prime }(CD^{\prime })_{0}=0.\end{gathered}
\]

These identities follow from $\sigma ^{- 1}\{ \sigma \{ 0\} \} $ = 0. We compute
\[
\begin{gathered}e(\sigma \{ m\} ,\sigma \{ n\} )=e(\sigma (m),\sigma (n))e(\sigma (m),v)e(v,\sigma (n)) \\ =e(m,n)e(\sigma (m+n),v) \\ =e(m,n)(- 1)^{(CD^{\prime })_{0}^{\prime }(B(a+\alpha )+A(b+\beta )- (AB^{\prime })_{0}^{\prime }(D(a+\alpha )+C(b+\beta ))} \\ =e(m,n)(- 1)^{(D^{\prime }B)_{0}^{\prime }(a+\alpha )+(A^{\prime }C)_{0}^{\prime }(b+\beta )} \\ =e(m,n)\varepsilon _{m}(\sigma )\varepsilon _{n}(\sigma )\end{gathered}
\]

which establishes the lemma. $\square $

In the sequel we use the notation
\[
H=G(0),\varepsilon _{H}=\varepsilon _{0}.
\]

Then $H$ is the image of the theta group and $\varepsilon _{H}$ is the associated non-trivial
quadratic character. We induce the character $\varepsilon _{H}$ of $H$ to obtain the $G-$
representation $\operatorname{Ind}_{H}^{G}(\varepsilon _{H})$. Thus $\operatorname{Ind}_{H}^{G}(\varepsilon _{H})$ consists of all functions $f$ : $G\to \mathbb{C}$

satisfying $f(hg)$ = $\varepsilon _{H}(h)f(g)$ for $h\in H$. The group $G$ acts on this space by
translation from the right. This representation was studied by Frame \cite{Fr},
who proved that it decomposes into two irreducible non-isomorphic representations and determined the dimensions of the two components.We rederive this
result using a different method.

We now construct a basis $X(m)$ of $\operatorname{Ind}_{H}^{G}(\varepsilon _{H})$. It is parameterized by even
characteristics. The number of even characteristics equals the index of $H$ in $G$,
which coincides with the dimension of $\operatorname{Ind}_{H}^{G}(\varepsilon _{H})$. Let $m$ be an even characteristic and choose $\sigma \in G$ such that $\sigma \{ m\} $ = 0. Define
\[
X(m):G\longrightarrow  \mathbb{C}.
\]

It vanishes outside the coset $H\sigma $, and on this coset it is given by
\[
X(m)(h\sigma )=\varepsilon _{H}(h)\varepsilon _{m}(\sigma ).
\]

This definition is independent of the choice of $\sigma $. The claim follows immediately
from Lemma 2.2.

To each even $m$ we associate a variable $e_{m}$ and consider the vector space
\[
\sum _{m\text{ even}}\mathbb{C}e_{m}.
\]

Using the basis above, we obtain an isomorphism
\[
Ind_{H}^{G}(\varepsilon _{H})\xrightarrow{\sim}  \sum _{m\text{ even}}\mathbb{C}e_{m}
\]

by mapping $X(m)$ to $e_{m}$.

We next describe an action of $G$ on the right-hand side that makes this
isomorphism $G-$equivariant. To each $\sigma \in G$ we associate an isomorphism
\[
\sigma :\sum _{m\text{ even}}\mathbb{C}e_{m}\xrightarrow{\sim}  \sum _{m\text{ even}}\mathbb{C}e_{m}.
\]

On basis elements it is defined by
\[
\sigma (e_{m})=\varepsilon _{m}(\sigma )e_{\sigma \{ m\} }.
\]

One easily verifies that this defines a representation of $G$ and that the isomorphism
\[
Ind_{H}^{G}(\varepsilon _{H})\xrightarrow{\sim}  \sum _{m\text{ even}}\mathbb{C}e_{m}
\]

is $G-$equivariant.

\phantomsection\label{stmt:IV:2.5}
\textbf{2.5 Lemma.} The representation $\operatorname{Ind}_{H}^{G}(\varepsilon _{H})$ is either irreducible or decomposes
into two non-isomorphic irreducible components.

Proof. The assertion is equivalent to
\[
\operatorname{dim}Hom_{G}(Ind_{H}^{G}(\varepsilon _{H}),Ind_{H}^{G}(\varepsilon _{H}))\le 2.
\]

By Frobenius reciprocity, for any finite-dimensional representation $V$ of $G$, the
evaluation map
\[
\operatorname{Hom}_{G}(V,Ind_{H}^{G}(\varepsilon _{H}))\xrightarrow{\sim}  \operatorname{Hom}_{H}(V,\mathbb{C}(\varepsilon _{H}))
\]

is an isomorphism, where $\mathbb{C}(\varepsilon _{H})$ denotes the one-dimensional vector space $\mathbb{C}$
on which $H$ acts via the character $\varepsilon _{H}$ . Hence it suffices to prove
\[
\operatorname{dim}Hom_{H}(Ind_{H}^{G}(\varepsilon _{H}),\mathbb{C}(\varepsilon _{H}))\le 2.
\]

Since both representations are real, they are isomorphic to their duals. Therefore it is equivalent to show
\[
\operatorname{dim}Hom_{H}(\mathbb{C}(\varepsilon _{H}),Ind_{H}^{G}(\varepsilon _{H}))\le 2.
\]

Such a homomorphism is determined by the image $f$ of 1 $\in \mathbb{C}$, and $f$ must
satisfy
\[
f(hg)=\varepsilon _{H}(h)f(g)andf(gh)=\varepsilon _{H}(h)f(g).
\]

Because $G$ has only two double cosets modulo $H$, the space of all such $f$ has
dimension $\le $ 2. $\square $

\phantomsection\label{idx:53}
In the next section we will determine the dimensions of the two irreducible
components.
\section{An operator of Fay}

We use the notation
\[
\langle m,n\rangle =a^{\prime }\beta +b^{\prime }\alpha ,m=\left( \begin{matrix}a \\ b\end{matrix}\right),n=\left( \begin{matrix}\alpha  \\ \beta \end{matrix}\right)
\]

and
\[
e(m,n)=(- 1)^{\langle m,n\rangle }.
\]

Note that $\langle m,n\rangle $ is the symplectic pairing on $\mathbb{F}_{2}^{2g}$ whose invariance group is
$G$ = Sp$(g,\mathbb{F}_{2})$. We consider the space
\[
\sum _{m\in \mathbb{F}_{2}^{2g}}\mathbb{C}e_{m}
\]

and study the operator
\[
M:\sum _{m\in \mathbb{F}_{2}^{2g}}\mathbb{C}e_{m}\longrightarrow  \sum _{m\in \mathbb{F}_{2}^{2g}}\mathbb{C}e_{m}
\]

defined by
\[
M(e_{m})=\sum _{n}e(m,n)e_{n}.
\]

By the orthogonality relations of characters,
\[
\sum_x e(m,x)e(x,n)=\begin{cases}2^{2g}&\text{for }m=n,\\0&\text{else},\end{cases}
\]

it follows that $M^{2}$ = $2^{2g}$ id. We require a refinement of these orthogonality
relations. We compute
\[
\sum _{xeven}e(m,x)e(x,n).
\]

This equals
\[
\sum _{xall}e(m+n,x)\frac{1+e(x)}{2}.
\]

First consider $\frac12\sum_x e(m+n,x)$. Character orthogonality gives
\[
\frac12\sum_x e(m+n,x)=2^{2g-1}\delta_{mn}.
\]
It remains to evaluate $\frac12\sum_xe(m+n,x)e(x)$. Using
$e(x,y)=e(x)e(y)e(x+y)$, we obtain
\[
e(m+n,x)=e(m+n)e(x)e(m+n+x).
\]
Hence
\[
\sum_xe(m+n,x)e(x)=e(m+n)\sum_xe(m+n+x).
\]

The sum $\sum _{x}e(x+y)$ is easily computed, since $x+y$ runs through all characteristics and $k_{g}^{\pm }$ count the even and odd ones. Thus for all $y$
\[
\sum _{x}e(x+y)=k_{g}^{+}- k_{g}^{- }=2^{g}.
\]

\phantomsection\label{stmt:IV:3.1}
\textbf{3.1 Lemma.} For arbitrary $m$ and $n$ one has
\[
\begin{gathered}\sum _{xeven}e(m,x)e(x,n)=2^{2g- 1}\delta _{mn}+2^{g- 1}e(m)e(n)e(m,n), \\ \sum _{xodd}e(m,x)e(x,n)=2^{2g- 1}\delta _{mn}- 2^{g- 1}e(m)e(n)e(m,n).\end{gathered}
\]

Proof. The first equality was established above; the second is analogous.
\[
\square 
\]

\phantomsection\label{idx:43}
Let $u$ be an eigenvector of $M$ with $Mu$ = $\lambda u$. Then $M^{2}u$ = $\lambda ^{2}u$, hence $\lambda ^{2}$ =
$2^{2g}$ and $\lambda $ = $\pm 2^{g}$. Lemma 3.1 allows us to write down explicit eigenvectors.
Fix $m$ and consider
\[
v_{x}=e(x,m)e(x).
\]

By Lemma 3.1 we have

\[\sum_{x\text{ all}}e(m,x)e(x,n)e(x)=2^g e(m)e(n)e(m,n).\]

\phantomsection\label{idx:42}
This shows that $v_{x}$ = $e(x,m)e(x)$ is an eigenvector of $M$ with eigenvalue $2^{g}$
for even $m$ and with eigenvalue $- 2^{g}$ for odd $m$. These eigenvectors are linearly
independent. We obtain the following result.

\phantomsection\label{idx:41}
\phantomsection\label{stmt:IV:3.2}
\textbf{3.2 Proposition.} The operator $M$ has two eigenspaces. One has dimension
$k_{g}^{+}$ and eigenvalue $2^{g}$. The other has dimension $k_{g}^{- }$ and eigenvalue $- 2^{g}$. Let
$v_{x}$ = $e(x,n)e(x)$. Then the $v_{x}$ for even $n$ form a basis of the eigenspace corresponding to $2^{g}$, and those for odd $n$ form a basis of the eigenspace corresponding
to $- 2^{g}$.

We also consider the subspaces
\[
\sum _{m\text{ even}}\mathbb{C}e_{m},\sum _{m\text{ odd}}\mathbb{C}e_{m}
\]

and the operators
\[
\begin{gathered}M^{+}:\sum _{m\text{ even}}\mathbb{C}e_{m}\longrightarrow  \sum _{m\text{ even}}\mathbb{C}e_{m},m\mapsto  \sum _{n\text{ even}}e(m,n)e_{n} \\ N:\sum _{m\text{ odd}}\mathbb{C}e_{m}\longrightarrow  \sum _{m\text{ even}}\mathbb{C}e_{m},m\mapsto  \sum _{n\text{ even}}e(m,n)e_{n} \\ N^{\prime }:\sum _{m\text{ even}}\mathbb{C}e_{m}\longrightarrow  \sum _{m\text{ odd}}\mathbb{C}e_{m},m\mapsto  \sum _{n\text{ odd}}e(m,n)e_{n} \\ M^{- }:\sum _{m\text{ odd}}\mathbb{C}e_{m}\longrightarrow  \sum _{m\text{ odd}}\mathbb{C}e_{m},m\mapsto  \sum _{n\text{ odd}}e(m,n)e_{n}\end{gathered}
\]

There is a natural decomposition of complex vector spaces
\[
\mathbb C^{\mathbb F_2^{2g}}\simeq
\mathbb C^{\mathbb F_{2,\mathrm{even}}^{2g}}\oplus
\mathbb C^{\mathbb F_{2,\mathrm{odd}}^{2g}}.
\]
Writing an element as $(u,v)$, with $u$ indexed by even and $v$ by odd
characteristics, we have
\[M(u,v)=(M^+u+Nv,N'u+M^-v).\]
From $M^2=2^{2g}\mathrm{id}$ we obtain the following relations.

\phantomsection\label{idx:124}
\phantomsection\label{stmt:IV:3.3}
\textbf{3.3 Lemma.} We have
\[
\begin{aligned}
(M^+)^2+NN'&=2^{2g}\mathrm{id},& (M^-)^2+N'N&=2^{2g}\mathrm{id},\\
M^+N+NM^-&=0,&N'M^++M^-N'&=0.
\end{aligned}
\]
Ordering the even characteristics first, we can write
\[M=\begin{pmatrix}M^+&N\\N'&M^-\end{pmatrix}.\]
Since $M$ is symmetric, $N'$ is the transpose of $N$.

\phantomsection\label{stmt:IV:3.4}
\textbf{3.4 Lemma.} One has
\[
\begin{aligned}
M^+N&=-2^{g-1}N,&M^-N'&=2^{g-1}N',\\
(M^+)^2&=2^{2g-1}\mathrm{id}+2^{g-1}M^+,&
(M^-)^2&=2^{2g-1}\mathrm{id}-2^{g-1}M^-.
\end{aligned}
\]
\emph{Proof.} Apply Lemma 3.1 with the indicated parities of $m,n$:
even--odd and odd--even for the first row, and equal parities for the second.
\hfill$\square$

For an eigenvalue $\lambda$ of $M^+$, Lemma 3.4 gives
$\lambda^2=2^{2g-1}+2^{g-1}\lambda$, whose roots are $2^g,-2^{g-1}$.
For $M^-$ the roots are $-2^g,2^{g-1}$. We now identify the eigenspaces.

\phantomsection\label{stmt:IV:3.5}
\textbf{3.5 Lemma.} The image of $N$ is the eigenspace of $M^+$ with
eigenvalue $-2^{g-1}$, and the image of $N'$ is the eigenspace of $M^-$
with eigenvalue $2^{g-1}$.

Consider $N'v=0$. Lemma 3.3 gives $(M^+)^2v=2^{2g}v$, so Lemma 3.4 yields
\[2^{2g-1}v+2^{g-1}M^+v=2^{2g}v,\qquad M^+v=2^gv.\]
Similarly, $Nv=0$ implies $M^-v=-2^gv$. Together with the rank--nullity
formula these identities identify the images and kernels with the respective
eigenspaces.

\phantomsection\label{stmt:IV:3.6}
\textbf{3.6 Lemma.} The kernel of $N^{\prime }$ is an eigenspace with eigenvalue $2^{g}$ of the
operator $M^{+}$, and the kernel of $N$ is an eigenspace with eigenvalue $- 2^{g}$ of the
operator $M^{- }$.

We now determine the multiplicities of the eigenvalues, beginning with $M^{+}$.
Introduce

$V^{+}$ = image$(N),W^{+}$ = kernel$(N^{\prime }).$

\[\mathbb C^{k_g^+}\supset V^+\oplus W^+.\]

Viewed as matrices, $N^{\prime }$ is the transpose of $N$ , so both operators have the same
rank. Consequently the above inclusion is an equality, and $V^{+}$ and $W^{+}$ exhaust
the eigenspaces. Therefore
\[
\operatorname{tr}(M^{+})=- 2^{g- 1}\operatorname{dim}(V^{+})+2^{g}\operatorname{dim}(W^{+}).
\]

On the other hand, the diagonal entries of $M^{+}$ are equal to one. Thus
\[
\operatorname{tr}(M^{+})=k_{g}^{+}=2^{g- 1}(2^{g}+1).
\]

We obtain the system
\[
\begin{gathered}\operatorname{dim}(V^{+})+\operatorname{dim}(W^{+})=2^{g- 1}(2^{g}+1), \\ - 2^{g- 1}\operatorname{dim}(V^{+})+2^{g}\operatorname{dim}(W^{+})=2^{g- 1}(2^{g}+1).\end{gathered}
\]

Solving these equations yields the following theorem of Fay.

\phantomsection\label{stmt:IV:3.7}
\textbf{3.7 Theorem.} The operator $M^{+}$ has two eigenvalues, namely $- 2^{g- 1}$ and $2^{g}$.
\[
\begin{gathered}Let \\ V^{+}\subset \mathbb{C}^{k_{g}^{+}},W^{+}\subset \mathbb{C}^{k_{g}^{+}}\end{gathered}
\]

be the eigenspaces. Then
\[
\mathbb{C}^{k_{g}^{+}}=V^{+}\oplus W^{+}.
\]

Their dimensions are
\[
\operatorname{dim}V^{+}=(2^{2g}- 1)/3,\operatorname{dim}W^{+}=(2^{g}+1)(2^{g- 1}+1)/3.
\]

The corresponding statement for $M^{- }$ is obtained in the same manner.

\phantomsection\label{stmt:IV:3.8}
\textbf{3.8 Theorem.} The possible eigenvalues of $M^-$ are $2^{g-1}$ and
$-2^g$. Let

\[
V^{- }\subset \mathbb{C}^{k_{g}^{- }},W^{- }\subset \mathbb{C}^{k_{g}^{- }}
\]

be the eigenspaces. Then
\[
\mathbb{C}^{k_{g}^{- }}=V^{- }\oplus W^{- }.
\]

Their dimensions are
\[
\operatorname{dim}V^{- }=(2^{2g}- 1)/3,\operatorname{dim}W^{- }=(2^{g}- 1)(2^{g- 1}- 1)/3.
\]

We have introduced $M,M^{\pm },N,N^{\prime }$ as abstract operators. For certain purposes
it is convenient to represent them by matrices, which requires fixing an ordering of $\mathbb F_2^{2g}$. We proceed inductively. For $g=1$ we use the ordering $\binom00$, $\binom01$, $\binom10$, $\binom11$,
so that even characteristics precede the odd ones. The corresponding matrices
are
\[
\begin{gathered}M(1)=\left( \begin{matrix}1 & 1 & 1 & 1 \\ 1 & 1 & - 1 & - 1 \\ 1 & - 1 & 1 & - 1 \\ 1 & - 1 & - 1 & 1\end{matrix}\right), \\ M^{+}(1)=\left( \begin{matrix}1 & 1 & 1 \\ 1 & 1 & - 1 \\ 1 & - 1 & 1\end{matrix}\right),M^{- }(1)=(1),N(1)=\left( \begin{matrix}1 \\ - 1 \\ - 1\end{matrix}\right).\end{gathered}
\]

Assume that an ordering on $\mathbb{F}_{2}^{2(g- 1)}$ has already been fixed. We define an
ordering on $\mathbb{F}_{2}^{2g}$ as follows. Decompose
\[
\mathbb{F}_{2}^{2g}=\mathbb{F}_{2,\text{even }}^{2g}\cup \mathbb{F}_{2,\text{odd }}^{2g}.
\]

Next decompose $\mathbb{F}_{2,even}^{2g}$ into four blocks $P_{1},...,P_{4}$ according to the four pos-

sibilities for $(a_{1},b_{1})$, ordered as above. Similarly decompose $\mathbb{F}_{2,odd}^{2g}$ into blocks
$Q_{1},...,Q_{4}$. We define orderings on these blocks via the bijections
\[
\mathbb{F}_{2,\text{even }}^{2(g- 1)\sim }\longrightarrow  P_{1},P_{2},P_{3};\left( \begin{matrix}a \\ b\end{matrix}\right)\mapsto  \left( \begin{matrix}0 \\ a \\ 0 \\ b\end{matrix}\right),\left( \begin{matrix}0 \\ a \\ 1 \\ b\end{matrix}\right),\left( \begin{matrix}1 \\ a \\ 0 \\ b\end{matrix}\right)
\]

and analogously
\[
\mathbb{F}_{2,\text{odd }}^{2(g- 1)\sim }\longrightarrow  Q_{1},Q_{2},Q_{3}.
\]

For $P_{4}$ and $Q_{4}$ we have bijections
\[
\mathbb{F}_{2,\text{odd }}^{2(g- 1)\sim }\longrightarrow  P_{4},\mathbb{F}_{2,\text{even }}^{2(g- 1)\sim }\longrightarrow  Q_{4}
\]

given in both cases by
\[
\left( \begin{matrix}a \\ b\end{matrix}\right)\mapsto  \left( \begin{matrix}1 \\ a \\ 1 \\ b\end{matrix}\right).
\]

By the induction hypothesis, $\mathbb{F}_{2}^{2(g- 1)}$ is ordered; restricting this order induces

orderings on $\mathbb{F}_{2,even}^{2(g- 1)}$ and $\mathbb{F}_{2,odd}^{2(g- 1)}$, and hence on each $P_{i}$ and $Q_{i}$. Finally we
order
\[
P_{1},...,P_{4},Q_{1},...,Q_{4}.
\]

This defines an ordering of $\mathbb{F}_{2}^{2g}$ in which even characteristics precede the odd
ones. With respect to this ordering the operator $M:\mathbb C^{\mathbb F_2^{2g}}\to\mathbb C^{\mathbb F_2^{2g}}$ is represented
by the matrix $M(g)$, that is,
\[
M(g)=(e(m_{i},m_{j}))_{1\le i,j\le 2^{2g}}
\]

where $m_{i}$ runs through $\mathbb{F}_{2}^{2g}$ in the prescribed order. The matrices $M^{\pm }(g)$ and
$N(g)$ are defined similarly, and
\[
M(g)=\left( \begin{matrix}M^{+}(g) & N(g) \\ N^{\prime }(g) & M^{- }(g)\end{matrix}\right).
\]

Moreover $N^{\prime }(g)$ is the transpose of $N(g)$.

\phantomsection\label{stmt:IV:3.9}
\textbf{3.9 Lemma.} Let $w$ be a column of $\mathbb C^{2^{2g}}$ and write $w$ = $\left( \begin{matrix}u \\ v\end{matrix}\right)$ where $u$ has $k_{g}^{+}$ and
$v$ has $k_{g}^{- }$ components. Then $w$

a) is an eigenvector of $M(g)$ with eigenvalue $2^{g}$ if and only if
\[
M^{- }(g)v=2^{g- 1}vand2^{g- 1}v=N^{\prime }(g)u.
\]

b) is an eigenvector of $M(g)$ with eigenvalue $- 2^{g}$ if and only if
\[
M^+(g)u=-2^{g-1}u\quad\text{and}\quad N(g)v=-2^{g-1}u.
\]

One verifies
\[
M^{+}(g)=\left( \begin{matrix}M^{+}(g- 1) & M^{+}(g- 1) & M^{+}(g- 1) & N(g- 1) \\ M^{+}(g- 1) & M^{+}(g- 1) & - M^{+}(g- 1) & - N(g- 1) \\ M^{+}(g- 1) & - M^{+}(g- 1) & M^{+}(g- 1) & - N(g- 1) \\ N^{\prime }(g- 1) & - N^{\prime }(g- 1) & - N^{\prime }(g- 1) & M^{- }(g- 1)\end{matrix}\right)
\]

In the following proposition we describe four constructions of eigenvectors with
eigenvalue $- 2^{g- 1}$ of $M^{+}(g)$. Since it is more convenient to write rows instead
of columns, we use the following notation. Assume that $a_{1},...,a_{n}$ are columns.
Then
\[
[a_{1},...,a_{n}]=\left( \begin{matrix}a_{1} \\ \vdots \\ a_{n}\end{matrix}\right).
\]

\phantomsection\label{stmt:IV:3.10}
\textbf{3.10 Proposition.} Inductive construction of eigenvectors of $M^{+}(g)$ with
eigenvalue $- 2^{g- 1}$.

1) Assume that $v$ is an eigenvector of $M^{+}(g- 1)$ with eigenvalue $- 2^{g- 2}$. Then

$[v,v,0,0]$ is an eigenvector of $M^{+}(g)$ with eigenvalue $- 2^{g- 1}$.

2) Assume that $v$ is an eigenvector of $M^{+}(g- 1)$ with eigenvalue $- 2^{g- 2}$. Then

$[v,0,v,0]$ is an eigenvector of $M^{+}(g)$ with eigenvalue $- 2^{g- 1}$.

3) Assume that $v$ is an eigenvector of $M^{+}(g- 1)$ with eigenvalue $2^{g- 1}$. Then

$[v,- v,- v,0]$ is an eigenvector of $M^{+}(g)$ with eigenvalue $- 2^{g- 1}$.

4) Assume that $[u,v]$ is an eigenvector of $M(g- $ 1) with eigenvalue $- 2^{g- 1}$.

Then $[u,0,0,v]$ is an eigenvector of $M^{+}(g)$ with eigenvalue $- 2^{g- 1}$.
Proof. We treat case 1). The claim follows from
\[
M^{+}(g)\left( \begin{matrix}u \\ u \\ 0 \\ 0\end{matrix}\right)=\left( \begin{matrix}2M^{+}(g- 1)u \\ 2M^{+}(g- 1)u \\ 0 \\ 0\end{matrix}\right).
\]

The other cases are analogous. For 4) one needs Lemma 3.9. $\square $

\phantomsection\label{stmt:IV:3.11}
\textbf{3.11 Proposition.} Inductive construction of eigenvectors of $M^{+}(g)$ with
eigenvalue $2^{g}$.

1) Assume that $v$ is an eigenvector of $M^{+}(g- 1)$ with eigenvalue $2^{g- 1}$. Then

$[v,v,0,0]$ is an eigenvector of $M^{+}(g)$ with eigenvalue $2^{g}$.

2) Assume that $v$ is an eigenvector of $M^{+}(g- 1)$ with eigenvalue $2^{g- 1}$. Then

$[v,0,v,0]$ is an eigenvector of $M^{+}(g)$ with eigenvalue $2^{g}$.

3) Assume that $[u,v]$ is an eigenvector of $M(g- 1)$ with eigenvalue $2^{g- 1}$. Then
\[
[u,2^{2- g}M^{+}(g- 1)u,- u,v]
\]

is an eigenvector of $M^{+}(g)$ with eigenvalue $2^{g}$.
Proof. The proof is again straightforward. Case 3) requires Lemma 3.4.
\[
\square 
\]

\phantomsection\label{stmt:IV:3.12}
\textbf{3.12 Remark.} Propositions 3.10 and 3.11 allow an inductive construction of
bases of the eigenspaces of $M^{+}(g)$.

Bases of the eigenspaces of $M(g)$ are known (Proposition 3.2). Hence, for the
induction we require bases of the eigenspaces of $M^{+}(g- 1)$.

To illustrate the procedure we consider the example $g$ = 2. There are ten
even characteristics. They are divided into the four blocks
\[
\left( \begin{matrix}0 & 0 & 0 \\ 0 & 0 & 1 \\ 0 & 0 & 0 \\ 0 & 1 & 0\end{matrix}\right),\left( \begin{matrix}0 & 0 & 0 \\ 0 & 0 & 1 \\ 1 & 1 & 1 \\ 0 & 1 & 0\end{matrix}\right),\left( \begin{matrix}1 & 1 & 1 \\ 0 & 0 & 1 \\ 0 & 0 & 0 \\ 0 & 1 & 0\end{matrix}\right),\left( \begin{matrix}1 \\ 1 \\ 1 \\ 1\end{matrix}\right).
\]

This yields the correct ordering of the ten even characteristics. Thus we obtain
\[
M^{+}(2)=\left( \begin{matrix}1 & 1 & 1 & 1 & 1 & 1 & 1 & 1 & 1 & 1 \\ 1 & 1 & - 1 & 1 & 1 & - 1 & 1 & 1 & - 1 & - 1 \\ 1 & - 1 & 1 & 1 & - 1 & 1 & 1 & - 1 & 1 & - 1 \\ 1 & 1 & 1 & 1 & 1 & 1 & - 1 & - 1 & - 1 & - 1 \\ 1 & 1 & - 1 & 1 & 1 & - 1 & - 1 & - 1 & 1 & - 1 \\ 1 & - 1 & 1 & 1 & - 1 & 1 & - 1 & 1 & - 1 & 1 \\ 1 & 1 & 1 & - 1 & - 1 & - 1 & 1 & 1 & 1 & 1 \\ 1 & 1 & - 1 & - 1 & - 1 & 1 & 1 & 1 & 1 & 1 \\ 1 & - 1 & 1 & - 1 & 1 & - 1 & 1 & 1 & 1 & - 1 \\ 1 & - 1 & - 1 & - 1 & 1 & 1 & - 1 & 1 & 1 & 1\end{matrix}\right).
\]

We construct a basis of the 5-dimensional eigenspace with eigenvalue $- 2$. As
input we use

eigenspace of $M^{+}(1)$ with eigenvalue $- 1$: basis $[- 1,1,1]$.

eigenspace of $M^{+}(1)$ with eigenvalue 2: basis [$1,0,1]$, [$1,1,0]$.

eigenspace of $M(1)$ with eigenvalue $- 2$: basis $[- 1,1,1,1]$.

By Proposition 3.10 we obtain the following basis of the eigenspace with eigenvalue $- 2$ for $M^{+}(2)$.
\[
\begin{gathered}[- 1,1,1,- 1,1,1,0,0,0,0], \\ [-1,1,1,0,0,0,-1,1,1,0], \\ [1,0,1,-1,0,-1,-1,0,-1,0], \\ [1,1,0,-1,-1,0,-1,-1,0,0], \\ [- 1,1,1,0,0,0,0,0,0,1].\end{gathered}
\]

\section{Fay’s theta relations}
\phantomsection\label{idx:52}

We give an application of the Riemann theta relation stated in the corollary to
Theorem \hyperref[stmt:II:1.9]{II.1.9}. Assume $z_{1}$ = $z_{2}+z_{3}+z_{4}$. Then
\[
\begin{gathered}\vartheta [m](\tau ,z_{1})\vartheta [m+m_{1}](\tau ,z_{2})\vartheta [m+m_{2}](\tau ,z_{3})\vartheta [m- m_{1}- m_{2}](\tau ,z_{4})= \\ 2^{- g}\sum _{n\in \{ 0,1/2\} ^{2g}}(- 1)^{4\langle m,n\rangle } \\ \vartheta [n](\tau ,z_{1})\vartheta [n+m_{1}](\tau ,z_{2})\vartheta [n+m_{2}](\tau ,z_{3})\vartheta [n- m_{1}- m_{2}](\tau ,z_{4}).\end{gathered}
\]

In the following we suppress the variable $\tau $ . In the previous section we considered functions $v$ : $\mathbb{F}_{2}^{2g}\to \mathbb{C}$. Here we use the bijection $\iota $ : $\mathbb{F}_{2}^{2g}\to \{ 0,1/2\} ^{2g}$ to
identify $v$ with a function
\[
v:\{ 0,1/2\} ^{2g}\longrightarrow  \mathbb{C}.
\]

Assume that
\[
\sum _{m\in \{ 0,1/2\} ^{2g}}(- 1)^{4\langle m,n\rangle }v_{m}=- 2^{g}v_{n}.
\]

Then $v$ corresponds to an eigenvector with eigenvalue $- 2^{g}$ of Fay’s operator
$M$ . Let $m_{1},m_{2}\in \mathbb{Q}^{2g}$. Consider the expression
\[
2^{g}\sum _{m\in \{ 0,1/2\} ^{2g}}v_{m}\vartheta [m](z_{1})\vartheta [m+m_{1}](z_{2})\vartheta [m+m_{2}](z_{3})\vartheta [m- m_{1}- m_{2}](z_{4}).
\]

Applying the Riemann relation, and writing $F(n)$ for the four-theta
product with characteristic $n$, gives
\[
2^g\sum_m v_mF(m)=\sum_{m,n}v_m(-1)^{4\langle m,n\rangle}F(n).
\]
Both indices range over $\{0,1/2\}^{2g}$.

Interchanging the sums and summing first over $m$ yields
\[
- 2^{g}\sum _{n\in \{ 0,1/2\} ^{2g}}v_{n}\vartheta [n](z_{1})\vartheta [n+m_{1}](z_{2})\vartheta [n+m_{2}](z_{3})\vartheta [n- m_{1}- m_{2}](z_{4}).
\]

Since $2^{g}$ and $- 2^{g}$ are distinct, we obtain the following relation.

\phantomsection\label{stmt:IV:4.1}
\textbf{4.1 Theorem.} Let $z_{1},...z_{4}\in \mathbb{C}^{g}$ and $m_{1},m_{2}\in \mathbb{Q}^{2g}$. Assume $z_{1}$ = $z_{2}+z_{3}+z_{4}$.
Let $v$ : $\mathbb{F}^{2g}\longrightarrow  \mathbb{C}$ be an eigenfunction with eigenvalue $- 2^{g}$ of Fay’s operator
$M$ . Then we have
\[
\sum _{m\in \{ 0,1/2\} ^{2g}}v_{m}\vartheta [m](z_{1})\vartheta [m+m_{1}](z_{2})\vartheta [m+m_{2}](z_{3})\vartheta [m- m_{1}- m_{2}](z_{4})=0.
\]

We consider a variant of this theorem in which only even $m$ occur. Specializing
the Riemann relation to the case $z_{1}$ = 0 and $z_{2}+z_{3}+z_{4}$ = 0, we obtain
\[
\begin{gathered}\vartheta [m](z_{1})\vartheta [m+m_{1}](z_{2})\vartheta [m+m_{2}](z_{3})\vartheta [m- m_{1}- m_{2}](z_{4})= \\ 2^{- g}\sum _{n\in \{0,1/2\}^{2g},\,2n\text{ even}}(- 1)^{4\langle m,n\rangle } \\ \vartheta [n](z_{1})\vartheta [n+m_{1}](z_{2})\vartheta [n+m_{2}](z_{3})\vartheta [n- m_{1}- m_{2}](z_{4}).\end{gathered}
\]

We apply this for even $2m$. Let $v$ : $\mathbb{F}_{2even}^{2g}\to \mathbb{C}$ be an eigenfunction with
eigenvalue $- 2^{g- 1}$. The same argument as in Theorem 4.1 shows

\phantomsection\label{stmt:IV:4.2}
\textbf{4.2 Theorem.} Let $z_{1},...z_{4}\in \mathbb{C}^{g}$ and $m_{1},m_{2}\in \mathbb{Q}^{2g}$. Assume $z_{1}$ = 0 and
$z_{2}$ + $z_{3}$ + $z_{4}$ = 0. Let $v$ be an eigenfunction with eigenvalue $- 2^{g- 1}$ of Fay’s
operator $M^{+}$. Then
\[
\begin{gathered}\sum _{m\in \{0,1/2\}^{2g},\,2m\text{ even}}v_{m} \\ \vartheta [m](z_{1})\vartheta [m+m_{1}](z_{2})\vartheta [m+m_{2}](z_{3})\vartheta [m- m_{1}- m_{2}](z_{4})=0.\end{gathered}
\]

We now treat the odd variant of Theorem 4.1. Let $w$ be an eigenvector with
eigenvalue $- 2^{g}$ of Fay’s operator $M^{- }$. By Fay (Sect. 3) this implies
\[
\sum _{n\text{ odd}}(- 1)^{\langle m,n\rangle }w_{n}=0forevenm.
\]

Assume $z_{1}$ = $z_{2}+z_{3}+z_{4}$ and consider
\[
\begin{gathered}\sum _{m\in \{ 0,1/2\} ^{2g},2m\text{ odd}}w_{m} \\ \vartheta [m](z_{1})\vartheta [m+m_{1}](z_{2})\vartheta [m+m_{2}](z_{3})\vartheta [m- m_{1}- m_{2}](z_{4})\end{gathered}
\]

Writing $F(n)$ for the same four-theta product, the Riemann relation gives
\[
\sum_{\substack{m\in\{0,1/2\}^{2g}\\2m\text{ odd}}}w_mF(m)
=2^{-g}\sum_{n\in\{0,1/2\}^{2g}}
\left(\sum_{\substack{m\in\{0,1/2\}^{2g}\\2m\text{ odd}}}
w_m(-1)^{4\langle m,n\rangle}\right)F(n).
\]
For even $2n$ the inner sum is zero. For odd $2n$ it is $-2^gw_n$.
Thus the original sum equals its negative and is zero.

The same argument as before yields the following theorem.

\phantomsection\label{stmt:IV:4.3}
\textbf{4.3 Theorem.} Let $z_{1},...z_{4}\in \mathbb{C}^{g}$ and $m_{1},m_{2}\in \mathbb{Q}^{2g}$. Assume $z_{1}$ = $z_{2}+z_{3}+z_{4}$.
Let $w$ : $\mathbb{F}_{2,odd}^{2g}\to \mathbb{C}$ be an eigenfunction with eigenvalue $- 2^{g}$ of Fay’s operator
$M^{- }$. Then
\[
\sum _{m\in \{ 0,1/2\} ^{2g},2m\text{ odd}}w_{m}\vartheta [m](z_{1})\vartheta [m+m_{1}](z_{2})\vartheta [m+m_{2}](z_{3})\vartheta [m- m_{1}- m_{2}](z_{4})=0.
\]

We will later need the special case where all $z_{i}$ = 0, i.e. theta nullwerte. We
also assume $m_{1},m_{2}$ = 0.

4.4 Theorem (Fay). Assume $z$ = 0. Let $v$ be an eigenvector of $M^{+}$ with
eigenvalue $- 2^{g- 1}$ (i.e. $v\in V^{+})$. Then
\[
\sum _{m\in \mathbb{F}_{2,\text{even }}^{2g}}v_{m}\vartheta [m]^{4}=0.
\]

Recall that
\[
\vartheta [m]=\vartheta [\iota (m)]form\in \mathbb{F}_{2}^{2g}.
\]

\section{A result of van Geemen}
\phantomsection\label{idx:213}

From Lemma 2.5 we know that the representation $\operatorname{Ind}_{H}^{G}(\varepsilon _{H})$ is either irreducible
or decomposes into two irreducible components. We now show that the latter
case occurs. For this we need the following result.

\phantomsection\label{stmt:IV:5.1}
\textbf{5.1 Lemma.} The operator $M^{+}$ commutes with the action of $G$.

Proof. Use Lemma 2.4. $\square $

As a consequence, the two eigenspaces of $M^{+}$ are $G-$invariant. Hence
$\operatorname{Ind}_{H}^{G}(\varepsilon _{H})$ admits two invariant subspaces, one isomorphic to $V^{+}$ and the other
to $W^{+}$.

We have thus proved the following theorem.

5.2 Theorem (Frame). The representation $\operatorname{Ind}_{H}^{G}(\varepsilon _{H})$ decomposes into two
non-isomorphic representations of dimensions
\[
(2^{2g}- 1)/3,(2^{g}+1)(2^{g- 1}+1)/3.
\]

\phantomsection\label{idx:29}
\phantomsection\label{idx:140}
Let $T_{g}$ be the vector space generated by the fourth powers of the theta nullwerte. These are modular forms of weight 2 with respect to the principal
congruence subgroup of level two and a joint non-trivial quadratic character.

We recall the notation $G$ = Sp$(g,\mathbb{F}_{2})$ and $H$ for the theta subgroup from
the previous section. We construct a $G-$linear map
\[
Ind_{H}^{G}(\varepsilon )\longrightarrow  T_{g}.
\]

We use Frobenius reciprocity, \cite{Se}, Chapt. VII, Sect. 2.

The space of all $G-$linear maps $\operatorname{Ind}_{H}^{G}(\varepsilon )\longrightarrow  T_{g}$ has the same dimension as the
space of all $H-$invariant maps
\[
\mathbb{C}(\varepsilon )\longrightarrow  T_{g}.
\]

The latter space is non-zero. In fact, the map that sends 1 to $\vartheta [0]^{4}$ is in the
image Thus there exists a unique non-zero map $G-$invariant map $\operatorname{Ind}_{H}^{G}(\varepsilon )\longrightarrow  $
$T_{g}$. To understand this map we use van Geemen’s estimate.

\phantomsection\label{stmt:IV:5.3}
\textbf{5.3 Lemma.} One has
\[
\operatorname{dim}T_{g}\le (2^{g}+1)(2^{g- 1}+1)/3.
\]

Proof. This is a consequence of Theorem 4.4. $\square $

This yields van Geemen’s result.

\phantomsection\label{stmt:IV:5.4}
\textbf{5.4 Theorem.} The dimension of $T_{g}$ is ($2^{g}$ + 1)($2^{g- 1}$ + 1$)/3$. The group $G$
acts irreducibly on this space.

\phantomsection\label{idx:214}
In the next section we prove an analogous result for odd characteristics. In this
case one has to consider vector-valued theta constants.
\section{A variant of van Geemen’s result}

Let $f(\tau ,z)$ be a holomorphic function on $\mathcal{H}_{g}\times \mathbb{C}^{g}$. We define the holomorphic
vector-valued function
\[
J(f):\mathcal{H}_{g}\longrightarrow  \mathbb{C}^{g},J(f)=\nabla _{z}f(\tau ,z)| _{z=0}.
\]

We are interested in $J(\vartheta [m])$. This is not identically zero as a function of $\tau$ if and only if the half-integral characteristic $m$ is odd. It may vanish at special period matrices even when $m$ is odd.

\phantomsection\label{stmt:IV:6.1}
\textbf{6.1 Theorem.} For $\sigma \in \Gamma _{g}$ and $m\in(1/2)\mathbb Z^{2g}$ with $2m$ odd the transformation formula
\[
J(\vartheta [\sigma \{ m\} ])(\sigma (\tau ))=v(\sigma,m)\sqrt{\operatorname{det}(C\tau +D)}(C\tau +D)J(\vartheta [m])(\tau )
\]

holds.

This is a consequence of Theorem \hyperref[stmt:I:1.6]{I.1.6} (details can be found, for example in
\cite{SM2}). We omit them. $\square $

\phantomsection\label{idx:190}
We consider the fourth symmetric tensor product $\operatorname{Sym}^{4}(\mathbb{C}^{g})$ and define the
functions
\[
S(\vartheta [m]):\mathcal{H}_{g}\to Sym^{4}(\mathbb{C}^{g}),\tau \mapsto  Sym^{4}J(\vartheta [m])(\tau ).
\]

The space generated by these $k_{g}^{- }$ tensors is denoted by $S_{g}$. A special case of
Theorem 6.1 states
\[
S(\vartheta [\sigma \{ m\} ])(\sigma (\tau ))=\varepsilon _{m}(\sigma )\operatorname{det}(C\tau +D)^{2}Sym^{4}(C\tau +D)S(\vartheta [m])(\tau ).
\]

This shows that the $S(\vartheta [m])$ are vector-valued modular forms on the principal
congruence subgroup of level two with the character $\varepsilon _{0}$ and with respect to the
GL$(n,\mathbb{C})$ representation
\[
\operatorname{det}(CZ+D)^{2}Sym^{4}(CZ+D).
\]

This representation is irreducible and has highest weight ($6,2,...,2)$.

Up to the weight, this is the same transformation formula as for $\vartheta [m]^{4}$ in
the even case.

The tensors $S(\vartheta [m])$ satisfy linear relations similar to those of the $\vartheta [m]^{4}$.
Instead of the theta group $H$ we now use the stabilizer $K$ = $H(n)$ of a fixed
odd characteristic $n$. Concretely, we take
\[
n^{\prime }=(1,0,...,0,1,0,...,0).
\]

We consider the non-trivial character $\varepsilon _{K}$ = $\varepsilon _{n}$. The induced representation
$\operatorname{Ind}_{K}^{G}(\varepsilon _{K})$ then enters the picture. Its dimension equals the number $k_{g}^{- }$ of odd

characteristics. We construct a basis $Y(m)$ of $\operatorname{Ind}_{K}^{G}(\varepsilon _{K})$, parameterized by odd
characteristics. Let $m$ be an odd characteristic and choose $\sigma \in G$ such that
$\sigma \{ m\} $ = $n$. We define the function $Y(m)$ : $G\longrightarrow  \mathbb{C}$ analogously to $X(m)$. It is
defined to be 0 outside the coset $K\sigma $, and on this coset by
\[
X(m)(k\sigma )=\varepsilon _{K}(k)\varepsilon _{m}(\sigma ).
\]

It is independent of the choice of $\sigma $. This follows again from Lemma 2.2.

To each odd $m$ we associate a variable $e_{m}$ and consider the vector space
\[
\sum _{m\text{ odd}}\mathbb{C}e_{m}.
\]

Using the basis above, we obtain an isomorphism
\[
Ind_{K}^{G}(\varepsilon _{K})\xrightarrow{\sim}  \sum _{m\text{ odd}}\mathbb{C}e_{m},
\]

by mapping $Y(m)$ to $e_{m}$.

Besides $M^{+}$, Fay \cite{Fa} defined the operator
\[
M^{- }:\sum _{m\text{ odd}}\mathbb{C}e_{m}\longrightarrow  \sum _{m\text{ odd}}\mathbb{C}e_{m},e_{m}\mapsto  \sum _{n}e(m,n)e_{n}.
\]

6.2 Theorem (Fay). The operator $M^{- }$ has possible eigenvalues $2^{g- 1}$
and $- 2^{g}$. Let
\[
V^{- }\subset \mathbb{C}^{k_{g}^{- }},W^{- }\subset \mathbb{C}^{k_{g}^{- }}
\]

be the eigenspaces. Then
\[
\mathbb{C}^{k_{g}^{- }}=V^{- }\oplus W^{- }.
\]

The dimensions of the eigenspaces are
\[
\operatorname{dim}V^{- }=(2^{2g}- 1)/3,\operatorname{dim}W^{- }=(2^{g}- 1)(2^{g- 1}- 1)/3.
\]

The same proof as in Lemma 5.1 shows that $M^{- }$ commutes with $G$. Hence the
spaces $V^{- }$ and $W^{- }$ are $G-$invariant.

Using the same method, with Fay’s matrix $M^{- }$ instead of $M^{+}$, one obtains
a new proof of the following result of Frame.

6.3 Theorem (Frame). Let $K$ = $H(m)$ be the stabilizer of an odd characteristic $m$. Denote by $\varepsilon _{K}$ the distinguished character of $K$. Then the representation $\operatorname{Ind}_{K}^{G}(\varepsilon _{K})$ decomposes, for $g\ge2$, into two non-isomorphic irreducible representations
of degrees
\[
(2^{2g}- 1)/3,(2^{g}- 1)(2^{g- 1}- 1)/3.
\]

As we have seen, the group Sp$(g,\mathbb{F}_{2})$ acts on the space $S_{g}$. The linear map
\[
Ind_{K}^{G}(\varepsilon _{K})\longrightarrow  S_{g},Y(m)\mapsto  S(\vartheta [m]),
\]

is $G-$linear and surjective. We will show that the summand $W^-$ of dimension
$(2^g-1)(2^{g-1}-1)/3$ lies in the kernel. The other summand $V^-$
is irreducible and maps nontrivially, because an odd theta gradient is not
identically zero. Hence it maps isomorphically onto $S_g$.
For $g=1$, $W^-=0$ and the same conclusion holds directly.
To establish the asserted kernel inclusion we use Fay's theta relations. We apply Theorem 4.3 for $m_{1}$ = $m_{2}$ = 0.
\[
\sum _{m\in \{ 0,1/2\} ^{2g},2m\text{ odd}}w_{m}\vartheta [m](\tau ,z_{1}+z_{2}+z_{3})\vartheta [m](\tau ,z_{1})\vartheta [m](\tau ,z_{2})\vartheta [m](\tau ,z_{3})=0,
\]

with three independent variables $z_{1},z_{2},z_{3}$. We take the gradient with respect
to $z_{3}$ and then set $z_{3}$ = 0. Since $\vartheta [m](\tau ,0)$ = 0 for odd $m$, we obtain
\[
\sum _{m\text{ odd}}w_{m}\vartheta [m](\tau ,z_{1}+z_{2})\vartheta [m](\tau ,z_{1})\vartheta [m](\tau ,z_{2})J(\vartheta [m])(\tau )=0.
\]

Taking the gradient with respect to $z_{2}$ gives
\[
\sum _{m\text{ odd}}w_{m}\vartheta [m](\tau ,z_{1})(\vartheta [m](\tau ,z_{1})J(\vartheta [m](\tau ))\otimes J(\vartheta [m])(\tau ))=0.
\]

Differentiating twice with respect to $z_{1}$ and then setting $z_{1}$ = 0 yields
\[
\sum _{m\text{ odd}}w_{m}S(\vartheta [m])=0.
\]

Thus we obtain non-trivial linear relations among the $S(\vartheta [m])$.

\phantomsection\label{stmt:IV:6.4}
\textbf{6.4 Theorem.} The dimension of the space spanned by the tensors $S(\vartheta [m])$ is
\[
(2^{2g}- 1)/3.
\]

\section{Some combinatorics}
\phantomsection\label{idx:20}

\phantomsection\label{idx:91}
\phantomsection\label{idx:105}
We consider the space $\mathbb{F}_{2}^{2g}$ endowed with its symplectic pairing. A subspace
$U\subset \mathbb{F}_{2}^{2g}$ is called isotropic if the symplectic pairing vanishes on $U\times U$ . In
particular, every subspace of dimension $\le $ 1 is isotropic. The group Sp$(g,\mathbb{F}_{2})$
acts via its natural linear action on the set of isotropic subspaces of fixed
dimension. This action is transitive, as follows easily from Proposition \hyperref[stmt:III:3.5]{III.3.5}.
The subspace of all $\binom ab$ with $b$ = 0 is a maximal isotropic subspace. Hence
every isotropic subspace satisfies dim $U\le g$.

\phantomsection\label{idx:125}
Besides $U$ , we also consider its orthogonal complement
\[
U^{\ast }=\left\{ x\in \mathbb{F}_{2}^{2g};\langle x,y\rangle =0forally\in U\right\}.
\]

Clearly $U\subset U^{\ast }$. The symplectic pairing factors through a pairing
\[
\langle \cdot ,\cdot \rangle :U^{\ast }/U\times U^{\ast }/U\to \mathbb{F}_{2}.
\]

We compute the dimension of $U^{\ast }/U$ . For this purpose, we may assume that $U$
consists of all $\binom a0$ such that $a_{k+1}$ = $\cdot \cdot \cdot $ = $a_{g}$ = 0. Then $U^{\ast }$ consists of all $\binom\alpha\beta$
such that $\beta _{1}$ = $...$ = $\beta _{k}$ = 0. Hence dim $U^{\ast }$ = $2g- k$. Since dim $U$ = $k$, we
obtain
\[
\operatorname{dim}(U^{\ast }/U)=2(g- k).
\]

\phantomsection\label{idx:146}
Let $U$ be an isotropic subspace. We consider its cosets $m+U$ . Such a coset is
called even (respectively odd) if all its elements are even (respectively odd). It
is called pure if it is either even or odd.

\phantomsection\label{stmt:IV:7.1}
\textbf{7.1 Lemma.} Let $U$ be an isotropic subspace of dimension $k$.
2) The number of even (respectively odd) cosets is
\[
\nu _{k}^{\pm }=2^{g- k- 1}(2^{g- k}\pm 1).
\]

\phantomsection\label{idx:50}
Proof. We may assume that $U$ is the subspace consisting of all characteristics
$\binom a0$ such that the last $g- k$ entries of $a$ vanish. An even coset $m+U$ is characterized by the condition that $m_{g- k+1}$ = $...$ = $m_{g}$ = 0. The entries $m_{1},...,m_{g- k}$
are arbitrary. Hence the number of even cosets is $k_{g- k}^{+}$ = $2^{g- k- 1}(2^{g- k}$ + 1).
\[
\square 
\]

\phantomsection\label{stmt:IV:7.2}
\textbf{7.2 Lemma.} The number of isotropic subspaces $U\subset \mathbb{F}_{2}^{2g}$ of dimension $k$ is
\[
\mu _{k}=\prod _{i=1}^{k}\frac{(2^{2(g- i+1)}- 1)}{(2^{k- i+1}- 1)}.
\]

Proof. We proceed by induction on $k$. The case $k$ = 1 is clear, since every
one-dimensional subspace is isotropic. Hence $\mu _{1}$ = $2^{2g}- 1$. Assume that the
statement holds for $k- 1$. We prove it for $k$.

Let $U$ be an isotropic subspace of dimension $k- $ 1. We first count the
isotropic subspaces of dimension $k$ containing $U$ . Their number equals
\[
\#(U^{\ast }/U)=2^{2(g- k+1)}- 1.
\]

Let $V$ be a vector space of dimension $k$. The number of $(k- $ 1)-dimensional
subspaces of $V$ is $2^{k}- 1$. Hence
\[
\begin{gathered}\mu _{k}=\mu _{k- 1}\frac{2^{2(g- k+1)}- 1}{2^{k}- 1}. \\ \square \end{gathered}
\]

\section{Monomials of degree 4 in the theta nullwerte}

This section rests on the paper \cite{SM1} of the second author.

We consider the theta nullwerte $\vartheta [m]$, $m\in \mathbb{F}_{2}^{2g}$. In Chapt. 3, Sect. 5 we
determined the relations between their fourth powers. We now extend this
to arbitrary 4-products. Let $M$ = $(m_{1},m_{2},m_{3},m_{4})$ be a set of four even
characteristics from $\mathbb{F}_{2}^{2g}$. We define
\[
P(M)=\vartheta [m_{1}]\vartheta [m_{2}]\vartheta [m_{3}]\vartheta [m_{4}].
\]

This modular form is not identically zero. It is independent of the ordering of the
$m_{i}$. In the following we identify two $M$ if they agree up to ordering. Thus we
consider
\[
M\in (\mathbb{F}_{2,\text{even }}^{2g})/S_{4}.
\]

We study relations of the form
\[
\sum _{M\in (\mathbb{F}_{2,\text{even }}^{2g})/S_{4}}C_{M}P(M)=0.
\]

The support of such a relation is
\[
\mathcal{M}=\left\{ M;C_{M}\ne 0\right\}.
\]

\phantomsection\label{idx:106}
We call a relation minimal if its support is non-empty and if there is no proper
non-empty subset $\mathcal{N}\subset \mathcal{M}$ such that $\sum _{M\in \mathcal{N}}C_{M}P(M)$ = 0. Clearly each
relation is a sum of minimal ones with disjoint supports.

We know that the $P(M)$ are modular forms of weight two on $\Gamma _{g}[2]$ with
respect to a character $\chi _{M}$ that is trivial on $\Gamma _{g}[4,8]$. In a minimal relation all
$P(M)$ with $M$ in the support must have the same character. We studied these
characters in Chapt. I, Sect. 4.

\phantomsection\label{stmt:IV:8.1}
\textbf{8.1 Lemma.} In a minimal relation between the $P(M)$ two $M,N$ in the support
must satisfy
\[
\sum _{i=1}^{4}m_{i}m_{i}^{\prime }=\sum _{i=1}^{4}n_{i}n_{i}^{\prime },\sum _{i=1}^{4}\operatorname{diag}(m_{i}m_{i}^{\prime })\equiv \sum _{i=1}^{4}\operatorname{diag}(n_{i}n_{i}^{\prime })\bmod 4.
\]

The second relation requires an explanation. The elements of diag$(n_{i}n_{i}^{\prime })$ are
sums of squares. We use that the map
\[
\mathbb{Z}\longrightarrow  \mathbb{Z}/4\mathbb{Z},x\mapsto  x^{2},
\]

factors through $\mathbb{F}_{2}\to \mathbb{Z}/4\mathbb{Z}$.

\phantomsection\label{stmt:IV:8.2}
\textbf{8.2 Proposition.} In the support of a minimal relation there are only $M$ with
the property
\[
m_{1}+\cdot \cdot \cdot +m_{4}=0.
\]

Proof. Let $\sum _{M}C_{M}P(M)$ be a minimal relation. Assume that there exists
an $M$ in the support such that $m_{1}$ + $\cdot \cdot \cdot $ + $m_{4}\ne $ 0. We claim that every
other $N$ in the support equals $M$ . We may assume that $M$ is one of the nine
representatives in Proposition \hyperref[stmt:III:3.8]{III.3.8}. Those with $m_{1}+\cdot \cdot \cdot +m_{4}\ne $ 0 carry the
digits $2,4,5,7,8$. They can be treated case by case. We begin with case 2).
Thus we study tuples $(m_{1},...,m_{4})$ with the property
\[
\sum _{i=1}^{4}m_{i}m_{i}^{\prime }=\left( \begin{matrix}e_{1}e_{1}^{\prime } & 0 & 0 & 0 \\ 0 & 0 & 0 & 0 \\ 0 & 0 & 0 & 0 \\ 0 & 0 & 0 & 0\end{matrix}\right),diag\sum _{i=1}^{4}m_{i}m_{i}^{\prime }\equiv e_{1}\bmod 4.
\]

Notice that the entries in this matrix are $g\times g$ matrices. The diagonal of the
block $e_{1}e_{1}^{\prime }$ is $e_{1}$. From the second relation it follows that
\[
m_{1,1}^2+\cdots+m_{4,1}^2\equiv1\pmod4.
\]

This implies that one of the $m_{i,1}$ equals one and the others are zero. Since
we allow permutations of the $m_{i}$, we may assume that the first entry of $m_{1}$
is one and the first entries of $m_{2},m_{3},m_{4}$ are zero. We now consider in the
matrix $m_{1}m_{1}^{\prime }+\cdot \cdot \cdot m_{4}m_{4}^{\prime }$ the first column. This shows that $m_{1}$ is the first unit
vector. Hence $m_{2}m_{2}^{\prime }+m_{3}m_{3}^{\prime }+m_{4}m_{4}^{\prime }$ = $0.$ For every coordinate other than the first, the retained diagonal
congruence modulo $4$ says that the sum of the three remaining entries
is $0\pmod4$. Each entry is $0$ or $1$, so this sum lies between $0$ and $3$
and must be zero. The first coordinates are already zero. Hence
$m_2=m_3=m_4=0$.
This completes case 2). Here is a uniform argument for the other cases,
which also explains why the diagonal congruences must be retained modulo $4$.
Write the four characteristics as the rows of a binary matrix. Their
nonzero sum gives a column of odd weight. The diagonal congruence fixes
this weight as either $1$ or $3$. In the weight-$1$ case the column
singles out one row, and its scalar products with the other columns
recover that row. In the weight-$3$ case it singles out the unique zero
row position; subtracting the corresponding scalar product from the
parity of each column recovers the row at that position.

After removing this row, each remaining column has a weight in
$\{0,1,2,3\}$ determined exactly by its diagonal congruence modulo $4$.
A nonconstant column of length $3$ is determined by its weight and the
position of its exceptional entry: the unique $1$ for weight $1$, or
the unique $0$ for weight $2$. The pairwise scalar products modulo $2$,
together with the known weights, determine whether any two such columns
have the same exceptional position. Thus all the remaining columns are
determined up to one common permutation of their three row positions.
The multiset of the four original rows is therefore uniquely determined
by the data in Lemma 8.1. No different $N$ can occur in the same minimal
relation, while a single nonzero product cannot be a relation.
This proves the proposition in all cases.\hfill$\square$

We now consider the space
\[
Thet_{g}(4):=\sum \mathbb{C}\vartheta [m_{1}]\vartheta [m_{2}]\vartheta [m_{3}]\vartheta [m_{4}]
\]

generated by arbitrary 4-products of theta nullwerte. We assume, of course,
that all $m_{i}$ are even. We divide this space into four subspaces. They are
characterized by the maximal number of essentially independent elements.

1) $T_{g}^{(1)}$: $\vartheta [m]^{4}$. (This is the van Geemen space $T_{g})$.

2) $T_{g}^{(2)}$: $\vartheta [m]^{2}\vartheta [n]^{2}$ where $m\ne n$.

3) $T_{g}^{(3)}$: $\vartheta [m_{1}]\vartheta [m_{2}]\vartheta [m_{3}]\vartheta [m_{4}]$ where $m_{1}$ + $\cdot \cdot \cdot +m_{4}$ = 0 but three of them

are pairwise different.

4) $T_{g}^{(4)}$: $\vartheta [m_{1}]\vartheta [m_{2}]\vartheta [m_{3}]\vartheta [m_{4}]$ where $m_{1}+\cdot \cdot \cdot +m_{4}\ne $ 0.

Clearly we have
\[
Thet_{g}(4)=T_{g}^{(1)}+T_{g}^{(2)}+T_{g}^{(3)}+T_{g}^{(4)}.
\]

\phantomsection\label{stmt:IV:8.3}
\textbf{8.3 Lemma.} We have a direct sum
\[
Thet_{g}(4)=T_{g}^{(1)}\oplus T_{g}^{(2)}\oplus T_{g}^{(3)}\oplus T_{g}^{(4)}.
\]

Proof. The four spaces belong to different characters. $\square $

We compute the dimensions of the four spaces separately. We recall
\[
\operatorname{dim}T_{g}^{(1)}=\operatorname{dim}T_{g}=(2^{g}+1)(2^{g- 1}+1)/3.
\]

More precisely, the number of terms is $2^{g- 1}(2^{g}+1)$ and the number of relations
is ($2^{2g}- 1)/3$.

Next we compute the dimension of $T_{g}^{(2)}$. We decompose this space into
subspaces. For each nonzero binary vector $u$ we set
\[
T_{g,u}=\sum _{m+n=u}\mathbb{C}\vartheta [m]^{2}\vartheta [n]^{2}.
\]

Then
\[
T_{g}^{(2)}=\sum _{u\ne 0}T_{g,u}.
\]

From the characters we see again that this is a direct sum. Hence
\[
\operatorname{dim}T_{g}^{(2)}=\sum _{u\ne 0}\operatorname{dim}T_{g,u}.
\]

We now compute the dimension of $T_{g,u}$.

\phantomsection\label{stmt:IV:8.4}
\textbf{8.4 Lemma.} We have
\[
\operatorname{dim}T_{g,u}\ge \frac{(2^{g- 1}+1)(2^{g- 2}+1)}{3}.
\]

Proof. First we note that $\sigma \{ m$ + $u\} $ = $\sigma \{ m\} $ + $\sigma u$, where $\sigma u$ denotes the
homogeneous action of Sp$(g,\mathbb{F}_{2})$. Hence $T_{g,u}$ and $T_{g,\sigma u}$ are isomorphic. Since
the group Sp$(g,\mathbb{F}_{2})$ acts transitively on $\mathbb{F}_{2}^{2g}- \{ 0\} $, it suffices to consider one $u$.
We take $u$ = ($0,...,0,1)$. By van Geemen’s result, the right-hand side equals
the dimension of $T_{g- 1}$. Thus it is sufficient to construct a surjective linear map
\[
T_{g,u}\longrightarrow  T_{g- 1}.
\]

\phantomsection\label{idx:176}
This map is the Siegel $\Phi -$operator
\[
(f|\Phi)(\tau)=\lim_{t\to\infty}f\left(\begin{matrix}\tau&0\\0&it\end{matrix}\right)(\tau \in \mathcal{H}_{g- 1}).
\]

It can be applied to theta nullwerte $\vartheta [m]$. We define $\mu \in \mathbb{F}^{2(g- 1)}$ by cancelling
in $m$ the entries $m_{g}$ and $m_{2g}$. A simple calculation gives
\[
\vartheta[m]|\Phi=\begin{cases}\vartheta[\mu]&\text{if }m_g=0,\\0&\text{otherwise}.\end{cases}
\]

Hence
\[
(\vartheta [m]^{2}\vartheta [m+u]^{2})| \Phi =\vartheta [\mu ]^{4}.
\]

This proves the stated inequality. $\square $

We now prove the reverse inequality.

\phantomsection\label{stmt:IV:8.5}
\textbf{8.5 Lemma.} We have
\[
\operatorname{dim}T_{g,u}\le \frac{1}{3}(2^{g- 1}+1)(2^{g- 2}+1).
\]

Proof. We use Fay’s theta relations (Theorem 4.2) for $z_{i}$ = 0 and rewrite them
for characteristics in $\mathbb{F}^{2g}$. They state that for fixed $m_{1},m_{2}$ the relation
\[
\sum _{m\in \mathbb{F}^{2g}}v_{m}\varphi (m,m_{1},m_{2})\vartheta [m]\vartheta [m+m_{1}]\vartheta [m+m_{2}]\vartheta [m+m_{1}+m_{2}]=0
\]

holds with a certain sign $\varphi (m,m_{1},m_{2})$. We determined this sign (Proposition \hyperref[stmt:III:1.4]{III.1.4}), but we do not need it here. We specialize to $m_{1}$ = 0. Then for
fixed $u\ne $ 0 we obtain
\[
\sum _{m+n=u}v_{m}\varphi (m,0,u)\vartheta [m]^{2}\vartheta [n]^{2}=0.
\]

The involved $m$ are even, and also $m$ + $u$ must be even. We determine the
number of such $m$. We may assume that $u$ is the first unit vector in $\mathbb{F}^{2g}$. The
conditions for $m$ = $\left( \begin{matrix}a \\ b\end{matrix}\right)$ are then $a^{\prime }b$ = 0 and $b_{1}$ = 0. Since $m$ and $m+u$ can be
interchanged, there are $2^{g-2}(2^{g-1}+1)$ products.
For $u=e_1$, the allowed characteristics have $b_1=0$; pairing $m$ with
$m+u$ identifies their indices with the even characteristics in genus $g-1$.
For every $w\in V^+(g-1)$, Proposition 3.10(2) gives the genus-$g$
relation vector $[w,0,w,0]$. Here $\varphi(m,0,u)=1$, and pairing the two
terms gives the coefficient vector $2w$. This map is injective, so there
are at least $(2^{2(g-1)}-1)/3$ independent relations. Therefore
\[
\dim T_{g,u}\le 2^{g-2}(2^{g-1}+1)-\frac{2^{2(g-1)}-1}{3}
=\frac{(2^{g-1}+1)(2^{g-2}+1)}3.
\]
For $g=1$ there is just one product and the relation space here is zero.

This proves Lemma 8.5. $\square $

We obtain the following result

\phantomsection\label{stmt:IV:8.6}
\textbf{8.6 Proposition.} We have
\[
\begin{gathered}\operatorname{dim}T_{g}^{(2)}=\frac{1}{3}(2^{2g}- 1)(2^{g- 1}+1)(2^{g- 2}+1), \\ \operatorname{dim}(T_{g}^{(1)}+T_{g}^{(2)})=\left( \begin{matrix}2^{g}+3 \\ 4\end{matrix}\right).\end{gathered}
\]

In a similar way we compute the dimension of $T_{g}^{(3)}$. We consider a twodimensional subspace $U\subset \mathbb{F}_{2}^{2g}$. For each $m\in \mathbb{F}_{2}^{2g}$ we consider the 4-product
\[
\prod _{n\in U}\vartheta [m+n].
\]

We assume that all $m+n$ (in particular $m)$ are even. This implies that $U$ is
isotropic (that is, the symplectic form vanishes on $U\times U)$. We also require

that the coset $m+U$ is even. Then this product lies in $T_{g}^{(3)}$, and this space is
generated by all such 4-products. If we define
\[
T_{g,U}=\sum _{m\in /U}\mathbb{C}\prod _{n\in U}\vartheta [m+n],
\]

for two-dimensional even $U$ , then
\[
T_{g}^{(3)}=\sum _{dimU=2,\text{even }}T_{g,U}.
\]

One checks that the characters of the elements of $T_{g,U}$ determine $U$ . Hence
this is a direct sum and
\[
\operatorname{dim}T_{g}^{(3)}=\sum _{dimU=2,isotropic}\operatorname{dim}T_{g,U}.
\]

Since the group Sp$(g,\mathbb{F}_{2})$ acts transitively on the set of all $U$ , the dimension of $T_{g,U}$ is independent of $U$ . We may take for $U$ the space generated by
($0,...,0,1)^{\prime }$ and ($0,...,0,1,0)^{\prime }$. In this case we apply the $\Phi -$operator twice to
obtain a surjective linear map
\[
\Phi ^{2}:T_{g,U}\longrightarrow  T_{g- 2}.
\]

This yields the following result.

\phantomsection\label{stmt:IV:8.7}
\textbf{8.7 Lemma.} We have
\[
\operatorname{dim}T_{g,U}\ge \frac{1}{3}(2^{g- 2}+1)(2^{g- 3}+1).
\]

For the reverse inequality, take a symplectic change of coordinates with
$U=\langle e_1,e_2\rangle$. The even cosets are indexed by the even
characteristics in genus $g-2$, so their number is
\[\nu_2=2^{g-3}(2^{g-2}+1).\]
Apply the construction $w\mapsto[w,0,w,0]$ of Proposition 3.10(2) twice.
Summing over each four-element coset gives the coefficient vector $4w$;
the correction signs are $1$ because the two generators have zero lower
characteristic. Thus the relation vectors contain an injective copy of
$V^+(g-2)$, of dimension $(2^{2(g-2)}-1)/3$. Subtracting this from $\nu_2$
gives the stated upper bound. For $g=2$ there is one coset and no relation
in this calculation.

\phantomsection\label{stmt:IV:8.8}
\textbf{8.8 Lemma.} We have
\[
\operatorname{dim}T_{g,U}\le \frac{1}{3}(2^{g- 2}+1)(2^{g- 3}+1).
\]

The dimension of $T_{g}^{(3)}$ is the sum of the dimensions of $T_{g,U}$ .

\phantomsection\label{stmt:IV:8.9}
\textbf{8.9 Proposition.} We have
\[
\begin{gathered}\operatorname{dim}T_{g}^{(3)}=\frac{\mu _{2}}{3}(2^{g- 2}+1)(2^{g- 3}+1), \\ \operatorname{dim}T_{g}^{(1)}+\operatorname{dim}T_{g}^{(2)}+\operatorname{dim}T_{g}^{(3)}=\left( \begin{matrix}2^{g}+3 \\ 4\end{matrix}\right)+\frac{\mu _{2}}{3}(2^{g- 2}+1)(2^{g- 3}+1).\end{gathered}
\]

Remember that $\mu _{2}$ denotes the number of two-dimensional isotropic spaces.
\[
\square 
\]

Finally we compute the dimension of $T_{g}^{(4)}$. This is immediate, since in this
space the generators are linearly independent. Hence the dimension of this
space equals the number of all $(m_{1},m_{2},m_{3},m_{4})$ counted up to ordering such
that $m_{1}+\cdot \cdot \cdot +m_{4}\ne $ 0.

We now compute the dimension of $\operatorname{Thet}_{g}(4)$. The number of all 4-products
of theta nullwerte is
\[
\left( \begin{matrix}2^{g- 1}(2^{g}+1)+3 \\ 4\end{matrix}\right).
\]

We subtract the number of relations obtained above. In $T_g^{(1)}$ the relation space has dimension $(2^{2g}-1)/3$. Thus we obtain the following result.

\phantomsection\label{stmt:IV:8.10}
\textbf{8.10 Theorem.} We have
\[
\operatorname{dim}Thet_{g}(4)=\left( \begin{matrix}2^{g- 1}(2^{g}+1)+3 \\ 4\end{matrix}\right)- \frac{1}{3}\sum _{i=0}^{2}\mu _{i}(2^{2(g- i)}- 1).
\]

All relations are consequences of the Riemann relations.

Specializing Theorem 4.2 to $z_1=\cdots=z_4=0$ gives, for
$v\in V^+(g)$ and half-integral $m_1,m_2$,
\[
\sum_{\substack{m\in\{0,1/2\}^{2g}\\2m\text{ even}}}
v_m\vartheta[m]\vartheta[m+m_1]\vartheta[m+m_2]
\vartheta[m-m_1-m_2]=0.
\]

We call this a quartic Fay relation (between theta nullwerte). We derived it
from the classical quartic Riemann relations for theta nullwerte. In the proof of
Theorem 8.10 we used only the quartic Fay relations. This yields the following
result.

\phantomsection\label{stmt:IV:8.11}
\textbf{8.11 Remark.} The quartic Fay relations imply all quartic Riemann relations.

From Proposition \hyperref[stmt:II:3.3]{II.3.3} we know
\[
\vartheta ^{2}\left[ \begin{matrix}a \\ b\end{matrix}\right](\tau ,0)=\sum _{c\in \{ 0,1/2\} ^{g}}(-1)^{4b' c}\vartheta \left[ \begin{matrix}c \\ 0\end{matrix}\right](2\tau ,0)\vartheta \left[ \begin{matrix}a+c \\ 0\end{matrix}\right](2\tau ,0).
\]

In this way we can read the biquadratic Riemann relations ( i.e. those in the
$\vartheta [_{b}^{a}](\tau ,0)^{2})$ as quartic relations in the $\vartheta [_{0}^{c}](2\tau ,0)$. However, the dimensional

count about the dimension of $T_{g}^{(1)}+T_{g}^{(2)}$ gives the following result.

\phantomsection\label{stmt:IV:8.12}
\textbf{8.12 Proposition.} There are no quartic relations between the $\vartheta [_{0}^{a}](2\tau ,0)$, $a$
half integral.

Proof. In fact, the dimension of the space of the quartics in the $\thc a0(2\tau,0)$ is $\binom{2^g+3}{4}$, that is the dimension of the space of quartic polynomials in $2^g$ variables. $\square$

We recall the quadratic Veronese map
\[
\mathbb{C}^{n}\longrightarrow  \mathbb{C}^{N},N=\left( \begin{matrix}n+1 \\ 2\end{matrix}\right).
\]

that is defined by
\[
(x_{1},...,x_{n})\mapsto  (...x_{i}x_{j}...)_{1\le i\le j\le n}.
\]

The image satisfies the (quadratic) Veronese relations

\[
\det\begin{pmatrix}y_{ij}&y_{kj}\\y_{il}&y_{kl}\end{pmatrix}=0\qquad\text{where }y_{ij}=x_ix_j.
\]

We apply this for $n$ = $2^{g}$. The $x_{i}$ we specialize to the $2^{g}$ theta nullwerte
\[
\vartheta \left[ \begin{matrix}a \\ 0\end{matrix}\right](2\tau ,0),a\in \{ 0,1/2\} ^{g}.
\]

The quadratic Veronese relations in the product coordinates become
identically zero quartic polynomials after substituting $y_{ij}=x_ix_j$.
This does not give nonzero quartic relations among the second-order theta
constants. By the inverse addition formula, each product coordinate is
a linear combination of the $\theta[m](\tau,0)^2$. In these coordinates
the Veronese equations give biquadratic relations among ordinary theta
constants.

\phantomsection\label{stmt:IV:8.13}
\textbf{8.13 Proposition.} The biquadratic relations in the $\theta [m](\tau ,0)$, that come from
the Veronese relations between the $\vartheta [_{0}^{a}](2\tau ,0)$, generate the same space as the
biquadratic Riemann relations.
\section{Singular modular forms}

This section follows the lecture notes \cite{Fr2} of the first author.

In the following $g,q,r$ are natural numbers.

\phantomsection\label{stmt:IV:9.1}
\textbf{9.1 Definition.} Let $S$ be a positive definite $r\times r$ matrix such that $S$ and
$q^{2}S^{- 1}$ are integral. An $r\times g$ matrix $V$ is called isotropic for $(S,q)$ if
\[
S^{- 1}[V]andqS^{- 1}V
\]

are integral.

We identify elements of $(\mathbb{Z}^{r})^{g}$ with $r\times g$ matrices. The condition that $V$ is
isotropic is a condition modulo
\[
(q\mathbb{Z}^{r}+S\mathbb{Z}^{r})^{g}.
\]

Hence isotropic matrices define elements of
\[
(\mathbb{Z}^{r}/(q\mathbb{Z}^{r}+S\mathbb{Z}^{r}))^{g}.
\]

We consider theta series
\[
\vartheta _{S,V}(\tau )=\sum _{G\text{ integral}}\operatorname{exp}\frac{\pi i}{q}\operatorname{tr}(S[G]\tau +2G^{\prime }V)
\]

In the notation of Chapter II, Section 1 these are
\[
\vartheta _{S,V}=\vartheta ^{S/q}\left[ \begin{matrix}0 \\ V/q\end{matrix}\right].
\]

One knows (\cite{Fr2}, Corollary II.6.11):

\phantomsection\label{stmt:IV:9.2}
\textbf{9.2 Proposition.} Let $S$ be a positive definite $r\times r$ matrix such that $S$ and
$q^{2}S^{- 1}$ are integral and assume that $V$ is isotropic. The theta series
\[
\vartheta _{S,V}(\tau )=\sum _{G\text{ integral}}\operatorname{exp}\frac{\pi i}{q}\operatorname{tr}(S[G]\tau +2G^{\prime }V)
\]

is a modular form on $\Gamma _{g}[q,2q]$ of weight $r/2$ with a certain multiplier system
$\varepsilon _{S}$ which is independent of $V$ ,
\[
\vartheta _{S,V}\in [\Gamma _{g}[q,2q],r/2,\varepsilon _{S}].
\]

We consider certain spaces of theta series.

\phantomsection\label{stmt:IV:9.3}
\textbf{9.3 Definition.} Let $S$ be a positive definite $r\times r$ matrix such that $S$ and
$q^{2}S^{- 1}$ are integral. The space $\Theta (S,g,q)$ is the span of all theta series $\vartheta _{S,V}$
with isotropic $V$ .

Thus
\[
\Theta (S,g,q)\subset [\Gamma _{g}[q,2q],r/2,\varepsilon _{S}].
\]

A group $L\subset \mathbb{Z}^{r}/(q\mathbb{Z}^{r}+S\mathbb{Z}^{r})$ is called isotropic (with respect to $(S,q))$ if there
exists an isotropic $V$ such that $L$ is generated by the columns of $V$ . A subgroup
of an isotropic group is isotropic.

\phantomsection\label{stmt:IV:9.4}
\textbf{9.4 Definition.} Let $S$ be a positive definite $r\times r$ matrix such that $S$ and
$q^{2}S^{- 1}$ are integral. Let $L\subset \mathbb{Z}^{r}/(q\mathbb{Z}^{r}$ + $S\mathbb{Z}^{r})$ be an isotropic subspace. The
space $\Theta _{L}(S,g,q)$ is the span of all theta series $\vartheta _{S,V}$ such that the columns of
$V$ are contained in $L$.

Hence
\[
\Theta (S,g,q)=\sum _{Lisotropic}\Theta _{L}(S,g,q).
\]

\phantomsection\label{stmt:IV:9.5}
\textbf{9.5 Definition.} We set
\[
[\Gamma _{g}[q,2q],r/2,\varepsilon ]_{\Theta }=\sum _{\varepsilon =\varepsilon _{S}}\Theta (S,g,q)\subset [\Gamma _{g}[q,2q],r/2,\varepsilon ],
\]

where $S$ runs through all $S$ as in Proposition 9.2.

Not all $S$ are needed to generate [$\Gamma _{g}[q,2q],r/2,\varepsilon ]_{\Theta }$.

\phantomsection\label{stmt:IV:9.6}
\textbf{9.6 Lemma.} The space [$\Gamma _{g}[q,2q],r/2,\varepsilon ]_{\Theta }$ is already generated by all $\Theta (S,g,q)$
with $\varepsilon $ = $\varepsilon _{S}$ such that $S$ and $qS^{- 1}$ are integral.

It is known \cite{Fr3} that the spaces [$\Gamma _{g}[q,2q],r/2,\varepsilon ]_{\Theta }$ and [$\Gamma _{g}[q,2q],r/2,\varepsilon ]$ are
in general not equal. However, one may conjecture that [$\Gamma _{g}[q,2q],r/2,\varepsilon ]_{\Theta }$
contains all cusp forms of [$\Gamma _{g}[q,2q],r/2,\varepsilon ]$ if $g$ is sufficiently large compared to
$r$. (We did not introduce the notion of cusp form here. It means roughly that
the form vanshes at “infinity”.)

One result of the theory of singular modular forms is the following theorem.

\phantomsection\label{stmt:IV:9.7}
\textbf{9.7 Theorem.} Let $\varepsilon $ be a multiplier system on $\Gamma _{g}[q,2q]$ such that there exists
a positive definite matrix $S$ such that $S$ and $q^{2}S^{- 1}$ are integral and such that
$\varepsilon $ = $\varepsilon _{S}$. Assume $g\ge 2r$. Then
\[
[\Gamma _{g}[q,2q],r/2,\varepsilon ]=[\Gamma _{g}[q,2q],r/2,\varepsilon ]_{\Theta }.
\]

For the proof we refer to \cite{Fr2}, Theorem \hyperref[stmt:VI:1.5]{VI.1.5} and Theorem \hyperref[stmt:VI:1.6]{VI.1.6}. (See also
Proposition \hyperref[stmt:VI:2.2]{VI.2.2}. It gives a simple proof that Theorem \hyperref[stmt:VI:1.5]{VI.1.5} in \cite{Fr2} implies
Theorem \hyperref[stmt:VI:1.6]{VI.1.6}.) $\square $

The theory of singular modular forms gives more. It allows one to compute
the dimension of [$\Gamma _{g}[q,2q],r/2,\varepsilon ]$. To do this, we consider the space $A(S)$ of
all functions $\varphi $ : $(\mathbb{Z}/q\mathbb{Z})^{r\times g}\longrightarrow  \mathbb{C}$ which are linear combinations of functions
of the form
\[
X\longmapsto\exp\left(\frac{2\pi i}{q}\operatorname{tr}(X'V)\right),\qquad V\text{ is isotropic}.
\]

If we associate to $\varphi $ the theta series

\[\vartheta_{S,\varphi}(\tau)=
\sum_{G\in\mathbb Z^{r\times g}}\varphi(G\bmod q)
\exp\!\left(\frac{\pi i}{q}\operatorname{tr}(S[G]\tau)\right).\]

we obtain a linear surjective map
\[
A(S)\longrightarrow  \Theta (S,g,q).
\]

Now the unit group of $S$,
\[
\mathcal{E}(S)=\left\{ U\in \operatorname{GL}(r,\mathbb{Z});S[U]=S\right\},
\]

comes into play. It acts on $A(S)$, and clearly
\[
A(S)^{\mathcal{E}(S)}\longrightarrow  \Theta (S,g,q)
\]

is still surjective. Now we consider the subset
\[
\mathcal{P}=\mathcal{P}(r,g,q)\subset (\mathbb{Z}/q\mathbb{Z})^{r\times g}
\]

of all primitive matrices. Then we define
\[
\mathcal{B}(S)=\left\{ \varphi | \mathcal{P};\varphi \in A(S)\right\}.
\]

There is a natural surjective linear map $A(S)\to B(S)$ and, since $\mathcal{E}(S)$ is a
finite group, the map
\[
\mathcal{A}(S)^{\mathcal{E}(S)}\longrightarrow  \mathcal{B}(S)^{\mathcal{E}(S)}
\]

is surjective. Now we choose a subspace $\mathcal{A}^{\prime }(S)$ such that
\[
\mathcal{A}^{\prime }(S)\xrightarrow{\sim}  \mathcal{B}(S)^{\mathcal{E}(S)}
\]

is an isomorphism. We denote by $\Theta ^{\prime }(S,g,q)\subset \Theta (S,g,q)$ the image of $\mathcal{A}^{\prime }(S)$.
Now the theory of singular modular forms says:

\phantomsection\label{idx:45}
\phantomsection\label{stmt:IV:9.8}
\textbf{9.8 Theorem.} Assume $g\ge 2r$. The map
$A'(S)\longrightarrow\Theta'(S,g,q)$ is an isomorphism. Moreover
\[
[\Gamma_g[q,2q],r/2,\varepsilon]
=\bigoplus_{\varepsilon_S=\varepsilon}\Theta'(S,g,q).
\]
Here the sum is over the relevant equivalence classes of $S$.
\textbf{Corollary.}
\[\dim[\Gamma_g[q,2q],r/2,\varepsilon]
=\sum_S\dim B(S)^{\mathcal E(S)}.\]

\section{Multiplier systems}

In this section we treat the case $q$ = 4.

\phantomsection\label{stmt:IV:10.1}
\textbf{10.1 Lemma.} Let $S$ be a positive definite $4\times 4$ matrix such that $S$ and 1$6S^{- 1}$
are integral. The multiplier system $\varepsilon _{S}$ is trivial on $\Gamma _{g}[4,8]$ if and only if the
determinant of $S$ is a square.

Proof. Assume that $S$ and 1$6S^{- 1}$ are integral. The determinant of $S$ is a power
of 2. We must show that it is an even power of 2. The multiplier system $\varepsilon _{S}$
can be computed as follows. We may assume $V$ = 0,
\[
\vartheta _{S,0}(\tau )=\sum _{G\text{ integral}}\operatorname{exp}\frac{\pi i}{4}\operatorname{tr}(S[G]\tau ).
\]

Consider first
\[
\vartheta _{4S,0}(\tau )=\sum _{G\text{ integral}}\operatorname{exp}\pi i\operatorname{tr}(S[G]\tau ).
\]

It is known (see \cite{Fr2}, Proposition 7.1) that this is a modular form on the group

$\Gamma _{g,0,\vartheta }[16]$ = $\{M\in \Gamma _{g}$; $C\equiv $ 0 mod 1$6,$ the diagonal of $(CD^{\prime })/16$ is even $\}.$

The multiplier system on this group is
\[
\left(\frac{\det S}{|\det D|}\right)\qquad\text{(generalized Legendre symbol)}.
\]

Now use
\[
\vartheta _{S,0}(\tau )=\vartheta _{4S,0}(\tau /4).
\]

This implies
\[
\vartheta _{S,0}(M\tau )=\vartheta _{4S,0}(M(\tau )/4).
\]

We have
\[
\begin{gathered}M(\tau )/4=\left( \begin{matrix}E/2 & 0 \\ 0 & 2E\end{matrix}\right)M(\tau ) \\ =\left( \begin{matrix}E/2 & 0 \\ 0 & 2E\end{matrix}\right)M\left( \begin{matrix}2E & 0 \\ 0 & E/2\end{matrix}\right)(\tau /4) \\ =\left( \begin{matrix}A & B/4 \\ 4C & D\end{matrix}\right)(\tau /4).\end{gathered}
\]

Assume $M\in \Gamma _{g}[4,8]$. Then
\[
N=\left( \begin{matrix}A & B/4 \\ 4C & D\end{matrix}\right)\in \Gamma _{g,0,\vartheta }[16].
\]

We obtain
\[
\vartheta _{4S,0}(N\tau )=\left( \frac{detS}{| \operatorname{det}D| }\right)\operatorname{det}(C\tau +D)^{2}\vartheta _{4S,0}(\tau /4)
\]

or
\[
\vartheta _{S,0}(M\tau )=\left( \frac{detS}{| \operatorname{det}D| }\right)\operatorname{det}(C\tau +D)^{2}\vartheta _{S,0}(\tau ).
\]

This means
\[
\varepsilon _{S}(M)=\left( \frac{detS}{| \operatorname{det}D| }\right).
\]

We choose an element of $\Gamma_g[4,8]$ such that $\det D=5$. In the case $g=1$ one can take $\left(\begin{smallmatrix}13&8\\8&5\end{smallmatrix}\right)$. This element can be embedded into $\Gamma_g[4,8]$. Since $\left(\frac25\right)=-1$, the determinant of $S$ must be an even power of $2$.

\section{Modular forms of weight 2 and level (4,8)}

\phantomsection\label{idx:69}
We are interested in the space [$\Gamma _{g}[4,8],2]$ of modular forms of weight 2 with
trivial multiplier system on the group $\Gamma _{g}[4,8]$. Recall that
\[
[\Gamma _{g}[4,8],2]_{\Theta }\subset [\Gamma _{g}[4,8],2]
\]

is the subspace generated by theta series of the form $\vartheta _{S,V}$ . We know that this
space contains the products of 4 theta nullwerte.

\phantomsection\label{stmt:IV:11.1}
\textbf{11.1 Theorem.} The space [$\Gamma _{g}[4,8],2]_{\Theta }$ equals the space generated by products
of 4 theta nullwerte. Its dimension equals
\[
\operatorname{dim}[\Gamma _{g}[4,8],2]_{\Theta }=\left( \begin{matrix}2^{g- 1}(2^{g}+1)+3 \\ 4\end{matrix}\right)- \sum _{i=0}^{2}\mu _{i}(\nu _{i}- \pi _{i}),
\]

where $\mu _{i},\nu _{i},\pi _{i}$ are defined in the introduction.

The proof is a consequence of the following lemma.

\phantomsection\label{stmt:IV:11.2}
\textbf{11.2 Lemma.} Let $S$ be a positive definite $4\times 4$ matrix such that $S$ and $4S^{- 1}$
are integral and that the determinant of $S$ is a square. Then for each isotropic
matrix $V$ for $(S,4)$ there exists an integral $4\times 4$ matrix $A$ such that $S$ = $A^{\prime }A$
and such that $4A^{-1}$ and $A^{-t}V$ are integral.

Proof. The proof rests on computer calculations. In \cite{Fr2} one finds a list of
representatives of the unimodular classes of all $S$ such that $S$ and 1$6S^{- 1}$ are
integral and that the determinant of $S$ is a square. This list contains 138
elements. If one singles out those for which $4S^{- 1}$ is already integral, one obtains
16 matrices $S$. For each $S$ one can compute the maximal isotropic subspaces
$L\subset (\mathbb{Z}/4\mathbb{Z})^{4}$. Let $L$ be one of them. It can be described by 4 generators.
We write them as columns $v_{1},...,v_{4}$ and consider the matrix $V$ = $(v_{1},...,v_{4})$.
Then each isotropic matrix related to $L$ is of the form $VG$ with an integral
matrix $G$. Next one computes the set of all integral solutions of $S$ = $A^{\prime }A$. One
shows that this set is not empty and then checks that for each $V$ there exists
an $A$ such that $A$, $4A^{- 1}$, and $A^{\prime - 1}V$ are integral. Instead of reproducing the
program here, we explain it using an example.
\[
S=\left( \begin{matrix}2 & 0 & 1 & 1 \\ 0 & 2 & 1 & - 1 \\ 1 & 1 & 2 & 0 \\ 1 & - 1 & 0 & 2\end{matrix}\right).
\]

There are 3 maximal isotropic groups. Their defining matrices are
\[
V_{1}=\left( \begin{matrix}0 & 0 & 0 & 1 \\ 0 & 0 & 1 & 0 \\ 0 & 1 & 0 & 0 \\ 2 & 1 & 0 & 0\end{matrix}\right),V_{2}=\left( \begin{matrix}0 & 0 & 0 & 1 \\ 0 & 0 & 1 & 0 \\ 0 & 1 & 0 & 0 \\ 2 & 1 & 1 & 1\end{matrix}\right),V_{3}=\left( \begin{matrix}0 & 0 & 0 & 1 \\ 0 & 0 & 2 & 1 \\ 0 & 1 & 0 & 0 \\ 1 & 0 & 0 & 0\end{matrix}\right).
\]

In terms of isotropic subgroups this means
\[
\begin{gathered}L_{1}=\left\{ x\in (\mathbb{Z}/4\mathbb{Z})^{4};x_3+x_4\equiv0\pmod2\right\}, \\ L_{2}=\left\{ x\in (\mathbb{Z}/4\mathbb{Z})^{4};x_1+x_2+x_3-x_4\equiv0\pmod2\right\}, \\ L_{3}=\left\{ x\in (\mathbb{Z}/4\mathbb{Z})^{4};x_1+x_2\equiv0\pmod2\right\}.\end{gathered}
\]

One computes three solutions $A_{1},A_{2},A_{3}$ of the equation $S$ = $A^{\prime }A$ such that
$A_{i}$, $4A_{i}^{- 1}$, and $A_{i}^{\prime - 1}V_{i}$ are integral, namely
\[
A_{1}=\left( \begin{matrix}0 & 1 & 0 & 0 \\ 0 & 1 & 1 & - 1 \\ 1 & 0 & 0 & 0 \\ 1 & 0 & 1 & 1\end{matrix}\right),A_{2}=\left( \begin{matrix}0 & 1 & 0 & - 1 \\ 0 & 1 & 1 & 0 \\ 1 & 0 & 0 & 1 \\ 1 & 0 & 1 & 0\end{matrix}\right),A_{3}=\left( \begin{matrix}0 & 0 & 0 & 1 \\ 0 & 0 & 1 & 0 \\ 1 & 1 & 1 & 0 \\ 1 & - 1 & 0 & 1\end{matrix}\right).
\]

\phantomsection\label{stmt:IV:11.3}
\textbf{11.3 Theorem.} Assume $g\ge $ 8. Then [$\Gamma _{g}[4,8],2]$ equals the space generated
by the fourth products of theta nullwerte.

\section{Modular forms of weight 2 and level 2}

First we describe a variant of the theory of singular modular forms that works
for the principal congruence subgroup $\Gamma _{g}[q]$. We have to modify the matrices
$S$ involved and the notion of isotropy. We will use this variant only in this
section.

Here we consider positive definite $r\times r$ matrices $S$ such that $S$ and $q^{2}S^{- 1}$
are even. This means that they are integral with even diagonal. In this case a
$r\times k$ matrix $V$ is called isotropic if

$S^{- 1}[V]$ is even and $qS^{-1}V$ is integral$.$

We are mainly interested in the case $k$ = $g$. One knows that the theta series
$\vartheta _{S,V}(\tau )$ is a modular form on $\Gamma _{g}[q]$ of weight $r/2$ with a certain multiplier
system $\varepsilon _{S}$ which is independent of $V$ .
\[
\vartheta _{S,V}\in [\Gamma _{g}[q],r/2,\varepsilon _{S}].
\]

We denote the subspace generated by these functions by $\Theta (S,g,q)$ and their
sum by
\[
[\Gamma [q],r/2,\varepsilon ]_{\Theta }=\sum _{\varepsilon _{S}=\varepsilon }\Theta (S,g,q).
\]

Similar to the case of the Igusa group, it is sufficient to restrict to such $S$ that
$qS^{- 1}$ is even. However, we do not need this in the present section.

\phantomsection\label{stmt:IV:12.1}
\textbf{12.1 Theorem.} Let $\varepsilon $ be a multiplier system on $\Gamma _{g}[q]$ such that there exists
a positive matrix $S$ such that $S$ and $q^{2}S^{- 1}$ are even and such that $\varepsilon $ = $\varepsilon _{S}$.
Assume $g\ge 2r$. Then
\[
[\Gamma [q],r/2,\varepsilon ]=[\Gamma [q],r/2,\varepsilon ]_{\Theta }.
\]

As in the case of $\Gamma _{g}[q,2q]$ we consider
\[
\vartheta _{S,V}(\tau )=\sum _{G}\operatorname{exp}\frac{\pi i}{q}\operatorname{tr}\left( S[G]\tau +2G^{\prime }V\right)
\]

but now call the matrix $V$ isotropic if it satisfies the conditions

$S^{- 1}[V]$ is even$,qS^{- 1}V$ is integral$.$

This condition depends only on $V$ mod $q$.

We consider functions
\[
\varphi :(\mathbb{Z}/q\mathbb{Z})^{r\times g}\longrightarrow  \mathbb{C}
\]

which are linear combinations of the characters
\[
X\longmapsto\exp\left(\frac{2\pi i}{q}\operatorname{tr}(X'V)\right),
\qquad V\text{ isotropic}.
\]

We denote the space of all these functions by $\mathcal{A}(S)$ = $\mathcal{A}(S,g)$. The space of all
restrictions to the set of primitive matrices is again denoted by
\[
B(S)=B(S,g)=\left\{ \varphi | \mathcal{P};\varphi \in A(S)\right\},
\]

and $B(S)^{\mathcal{E}(S)}$ is the space of invariants with respect to the unit group. The
analogous result to the case $\Gamma _{g}[q,2q]$ is
\[
\operatorname{dim}[\Gamma [q],2]=\sum _{S}\operatorname{dim}B(S,g)^{\mathcal{E}(S)}\qquad\text{for }g\ge 2r.
\]

One conjectures that it is true for $g\ge r$ + 2. In some cases this has been
proved, for example if for each occurring $S$ the set of isotropic matrices is a
group (\cite{Fr2}, Chapt. V, Sect. 3).

We need positive matrices $S$ such that $S$ and $4S^{- 1}$ are even. We have to
show that the trivial multiplier system is admissible. Therefore we construct
one $S$ such that the multiplier system is trivial on $\Gamma _{g}[2]$. We take the double
of the unit matrix $S$ = $2E$ and we take $V$ = 0. Then we have
\[
\vartheta _{S,V}=\vartheta [0]^{4}.
\]

We have to determine all $S$ with trivial multiplier system on $\Gamma _{g}[2]$.

\phantomsection\label{stmt:IV:12.2}
\textbf{12.2 Lemma.} Let $S$ be a positive definite $4\times 4$ matrix such that $S$ and $4S^{- 1}$
are even. Assume that the multiplier system $\varepsilon _{S}$ is trivial on $\Gamma _{g}[2]$. Then the
determinant of $S$ is a square.

Proof. The determinant of $S$ is a power of 2. We have to show that it is an
even power of 2. By assumption
\[
\vartheta _{S,0}(\tau )=\sum _{G\text{ integral}}\operatorname{exp}\frac{\pi i}{2}\operatorname{tr}(S[G]\tau)
\]

has trivial multiplier system on $\Gamma _{g}[2]$. Then
\[
\vartheta _{S,0}(2\tau )=\sum _{G\text{ integral}}\operatorname{exp}\pi i\operatorname{tr}(S[G]\tau)
\]

\phantomsection\label{idx:94}
is a modular form on $\Gamma _{g}[4]$ with trivial multiplier system. This multiplier
system is given by the quadratic character (see \cite{Fr2})
\[
\left(\frac{\det S}{|\det D|}\right),
\]
where the parentheses denote the generalized Jacobi symbol. Its triviality forces the determinant to be a square, by the same
quadratic-character argument as in Lemma 10.1.

\hfill$\square$

\phantomsection\label{stmt:IV:12.3}
\textbf{12.3 Lemma.} There are three unimodular classes of positive definite 4 $\times $ 4
matrices such that $S$ and $4S^{- 1}$ are even and such that the determinant of $S$ is
a square. They are represented by
\[
S_{1}=\left( \begin{matrix}2 & 0 & 1 & 1 \\ 0 & 2 & 1 & - 1 \\ 1 & 1 & 2 & 0 \\ 1 & - 1 & 0 & 2\end{matrix}\right),S_{2}=\left( \begin{matrix}2 & 0 & 0 & 0 \\ 0 & 2 & 0 & 0 \\ 0 & 0 & 2 & 0 \\ 0 & 0 & 0 & 2\end{matrix}\right),S_{3}=\left( \begin{matrix}4 & 0 & 2 & 2 \\ 0 & 4 & 2 & - 2 \\ 2 & 2 & 4 & 0 \\ 2 & - 2 & 0 & 4\end{matrix}\right).
\]

Notice that $S_{3}$ = $2S_{1}$.

Next we determine for each of the three $S$ the columns $v\in \mathbb{Z}^{4}$ such that
$S^{- 1}[v]$ is even and such that $2S^{- 1}v$ is integral. Since this depends only on
$v$ mod 2, we can consider this as a subset of $(\mathbb{Z}/2\mathbb{Z})^{4}$. A straightforward
calculation shows that these subsets are given by the columns of the following
matrices:
\[
S_{1}:\left( \begin{matrix}0 & 0 & 1 & 1 \\ 0 & 0 & 1 & 1 \\ 0 & 1 & 0 & 1 \\ 0 & 1 & 0 & 1\end{matrix}\right),S_{2}:\left( \begin{matrix}0 & 1 \\ 0 & 1 \\ 0 & 1 \\ 0 & 1\end{matrix}\right),S_{3}:\left( \begin{matrix}0 \\ 0 \\ 0 \\ 0\end{matrix}\right).
\]

In all these cases the subsets of $(\mathbb{Z}/2\mathbb{Z})^{4}$ are groups. This is a very special
situation which simplifies the analysis considerably. The three subgroups are
defined by
\[
S_{1}:v_{1}=v_{2},v_{3}=v_{4},S_{2}:v_{1}=v_{2}=v_{3}=v_{4},S_{3}:v=0.
\]

\phantomsection\label{stmt:IV:12.4}
\textbf{12.4 Lemma.} A matrix $V\in (\mathbb{Z}/2\mathbb{Z})^{4\times g}$ is isotropic if the following holds.

$S_{1}$ : The first two rows and the last two rows agree.
$S_{2}$ : All rows agree.
\[
S_{3}:V=0.
\]

Next we determine the space $A(S)$ in each of the three cases.

\phantomsection\label{stmt:IV:12.5}
\textbf{12.5 Lemma.} A function $\varphi $ : $(\mathbb{Z}/2\mathbb{Z})^{4\times g}$ is contained in the space $A(S)$ if the
following condition is satisfied.

$S_{1}$ It is periodic in the sense that $\varphi (X+Y)$ = $\varphi (X)$ for all $Y$ with the property

that the first two rows agree and that the last two rows agree.

$S_{2}$ It is periodic in the sense that $\varphi (X+Y)$ = $\varphi (X)$ for all $Y$ with the property

that the sum of the four rows is zero.

$S_{3}$ It is constant.

We now study $S_{1}$ in more detail. Let
\[
\psi :(\mathbb{Z}/2\mathbb{Z})^{2\times g}\longrightarrow  \mathbb{C}
\]

be an arbitrary function. Then the function
\[
\varphi (X)=\psi (x_{1}+x_{2},x_{3}+x_{4})
\]

is contained in $A(S_{1})$, and each $\varphi \in A(S_{1})$ is of this form. For an arbitrary set
$X$ we denote the vector space generated freely by the elements of $X$ by $\mathbb{C}[X]$.
We have constructed an isomorphism
\[
\mathbb{C}[(\mathbb{Z}/2\mathbb{Z})^{2\times g}]\xrightarrow{\sim}  A(S).
\]

This shows that dim $A(S_{1})$ = $2^{2g}$. However, we are more interested in $B(S_{1})$.
This means that we consider $\varphi (X)$ only for primitive $X$. We denote the rows
of $X$ by $x_{1},...,x_{4}$,
\[
X=\left( \begin{matrix}x_{1} \\ x_{2} \\ x_{3} \\ x_{4}\end{matrix}\right).
\]

If $X$ is primitive, then also
\[
\left( \begin{matrix}x_{1}+x_{2} \\ x_{3}+x_{4}\end{matrix}\right)
\]

is primitive. Hence we need only the restriction of $\psi $ to primitive matrices.
This gives us an isomorphism
\[
\mathbb{C}[\mathcal{P}(2,g)]\xrightarrow{\sim}  B(S).
\]

In this way one can prove
\[
\operatorname{dim}B(S_{1})=2^{2g}(1- 2^{1- g})(1- 2^{- g}).
\]

We need the dimension of
\[
B(S_{1})^{\mathcal{E}(S_{1})}.
\]

The group $\mathcal{E}(S_{1})$ acts on $\mathcal{P}(4,g)$ by multiplication from the left. The kernel of
the map
\[
\mathcal{P}(4,g)\longrightarrow  \mathcal{P}(2,g),\left( \begin{matrix}x_{1} \\ x_{2} \\ x_{3} \\ x_{4}\end{matrix}\right)\mapsto  \left( \begin{matrix}x_{1}+x_{2} \\ x_{3}+x_{4}\end{matrix}\right),
\]

is invariant under $\mathcal{E}(S_{1})$. Hence there is a homomorphism
\[
q:\mathcal{E}(S_{1})\longrightarrow  \operatorname{GL}(2,\mathbb{Z}/2\mathbb{Z}).
\]

such that
\[
p(Ux)=q(U)p(x)(U\in \mathcal{E}(S)).
\]

Using the above generators one can show that $q$ is surjective. This shows

\phantomsection\label{stmt:IV:12.6}
\textbf{12.6 Lemma.} The dimension of $B(S_{1})^{\mathcal{E}(S_{1})}$ equals the number of $q(\mathcal{E}(S_{1}))-$
orbits with respect to its action on $\mathcal{P}(2,g)$.

\phantomsection\label{idx:28}
\phantomsection\label{idx:101}
A computation with the computer algebra system SAGE shows that $\mathcal{E}(S_{1})$ is
a group of order 1152. It can be generated by the following 6 elements
\[
\begin{gathered}\left( \begin{matrix}- 1 & 0 & 0 & 0 \\ 0 & - 1 & 0 & 0 \\ 0 & 0 & - 1 & 0 \\ 0 & 0 & 0 & - 1\end{matrix}\right)\left( \begin{matrix}0 & 0 & 0 & 1 \\ 0 & 0 & - 1 & 0 \\ 0 & 1 & 1 & - 1 \\ 1 & 0 & 0 & 0\end{matrix}\right)\left( \begin{matrix}- 1 & 0 & 0 & 0 \\ 0 & 1 & 0 & 0 \\ 1 & - 1 & 0 & 1 \\ 1 & 1 & 1 & 0\end{matrix}\right) \\ \left( \begin{matrix}1 & 0 & 0 & 0 \\ 0 & 1 & 0 & 0 \\ 0 & - 1 & 0 & 1 \\ 0 & 1 & 1 & 0\end{matrix}\right)\left( \begin{matrix}1 & 0 & 1 & 0 \\ 0 & 1 & 0 & - 1 \\ 0 & 0 & 0 & 1 \\ 0 & 0 & - 1 & 0\end{matrix}\right)\left( \begin{matrix}1 & 0 & 0 & 1 \\ 0 & 1 & 0 & - 1 \\ 0 & 0 & 1 & 0 \\ 0 & 0 & 0 & - 1\end{matrix}\right)\end{gathered}
\]

By means of these generators one can show that the homomorphism
\[
q:\mathcal{E}(S)\to \operatorname{GL}(2,\mathbb{Z}/2\mathbb{Z})
\]

is surjective.

\phantomsection\label{stmt:IV:12.7}
\textbf{12.7 Lemma.} The dimension of $\Theta (S_{1},g)$ is the number of GL($2,\mathbb{Z}/2\mathbb{Z})-$orbits
in $\mathcal{P}(2,g)$.

Since GL($2,\mathbb{Z}/2\mathbb{Z})$ acts fixed point freely, we obtain that each orbit consists of
6 = \# GL($2,\mathbb{Z}/2\mathbb{Z})$ elements. Hence there are $\#\mathcal{P}(2,g)/6$ orbits.

The case $S_{2}$ is easier. Here one gets the contribution $\#\mathcal{P}(1,g)$ = $2^{g}- $ 1.
The case $S_{3}$ is trivial. Here one gets the contribution one.

\phantomsection\label{stmt:IV:12.8}
\textbf{12.8 Proposition.} One has
\[
\begin{gathered}\operatorname{dim}\widetilde{\Theta }(S_{1},g)=2^{2g- 1}(1- 2^{1- g})(1- 2^{- g})/3, \\ \operatorname{dim}\widetilde{\Theta }(S_{2},g)=2^{g}- 1, \\ \operatorname{dim}\widetilde{\Theta }(S_{3},g)=1.\end{gathered}
\]

Using these formulas, one verifies
\[
\operatorname{dim}\widetilde{\Theta }(S_{1},g)+\operatorname{dim}\widetilde{\Theta }(S_{2},g)+\operatorname{dim}\widetilde{\Theta }(S_{3},g)=(2^{g}+1)(2^{g- 1}+1)/3.
\]

This gives the main result.

\phantomsection\label{stmt:IV:12.9}
\textbf{12.9 Theorem.} For $g>$ 5 one has
\[
\operatorname{dim}[\Gamma _{g}[2],2]=(2^{g}+1)(2^{g- 1}+1)/3.
\]

This space is generated by the fourth powers of the theta nullwerte. The full
modular group acts irreducibly on this space.
\chapter{Abelian and modular varieties}

\phantomsection\label{idx:37}
In this chapter we will not always keep to elementary arguments as in the first 4
chapters. At the beginning of each section, we will explain what prerequisites are
required. Sometimes we will use results which we cannot prove here. In these cases
we will give precise references.
\section{Divisors on complex tori}

\phantomsection\label{idx:131}
\phantomsection\label{idx:175}
\phantomsection\label{idx:209}
From now on, we will assume that the reader is familiar with the basics of complex
analysis in several variables. In particular, we will use the concepts of complex manifolds and holomorphic maps between them. We will also discuss direct consequences
of the Weierstrass preparation theorem, such as the fact that the ring of convergent
power series is a UFD. The section depends heavily on Theorem 1.7 which – in geometric language – describes the Picard group of a torus. We will not prove this result
here.

A subset $L$ of a real vector space $V$ is called a lattice if there exists a basis
$e_{1},...,e_{n}$ such that
\[
L=\mathbb{Z}e_{1}+\cdot \cdot \cdot +\mathbb{Z}e_{n}.
\]

A lattice in a complex vector space is a lattice in the underlying real vector
space.

\phantomsection\label{idx:27}
\phantomsection\label{stmt:V:1.1}
\textbf{1.1 Definition.} A complex torus is a pair $(\mathbb{C}^{g},L)$, where $L\subset \mathbb{C}^{g}$ is a lattice.

\phantomsection\label{idx:9}
\phantomsection\label{idx:26}
\phantomsection\label{idx:103}
We can associate the complex manifold $X$ = $X_{L}$ = $\mathbb{C}^{g}/L$. The projection
$\mathbb{C}^{g}\to X$ is holomorphic and locally biholomorphic. We will frequently write
$X_{L}$ instead of $(\mathbb{C}^{g},L)$. But notice that $X_{L}$ is not only a complex manifold. It
also carries the projection $\mathbb{C}^{g}\to X_{L}$.

\phantomsection\label{idx:36}
\phantomsection\label{stmt:V:1.2}
\textbf{1.2 Definition.} Let $L\subset \mathbb{C}^{g}$ be a lattice. A divisor datum on the complex
torus $X_{L}$ is a non-zero holomorphic function $f$ : $\mathbb{C}^{g}\to \mathbb{C}$ such that
\[
f(z+a)=h_{a}(z)f(z),a\in L,
\]

\phantomsection\label{idx:35}
where $h_{a}$ : $\mathbb{C}^{g}\to \mathbb{C}$ are holomorphic functions without zeros. Two divisor
data $f,g$ are called equivalent if $f(z)$ = $u(z)g(z)$ where $u(z)$ is a holomorphic
function on $\mathbb{C}^{g}$ without zeros.

The equivalence classes of divisor data are called divisors. So each divisor
datum $f$ defines a divisor. The set of zeros of $f$ can be considered as a subset
of the complex manifold $X$. Equivalent divisor data define the same zero set.
Hence one can talk about the zero set of a divisor in $X$. But a divisor contains
more information. It also contains information about “multiplicities”.

Every holomorphic function $h$ : $\mathbb{C}^{g}\to \mathbb{C}$ without zeros can be written in
the form $h(z)$ = $e^{2\pi iH(z)}$ with a holomorphic function $H$ (\cite{Fr1}, Lemma V.5.7).
Hence a divisor datum has the property
\[
f(z+a)=e^{2\pi iH_{a}(z)}f(z)
\]

with holomorphic functions $H_{a}$. These functions satisfy
\[
H_{a+b}(z)\equiv H_{b}(z+a)+H_{a}(z)\bmod 1.
\]

\phantomsection\label{idx:4}
\phantomsection\label{idx:5}
\phantomsection\label{idx:72}
\phantomsection\label{idx:174}
We describe solutions of these equations. A Hermitian form $H$ : $\mathbb{C}^{g}\times \mathbb{C}^{g}$ is a
map that is linear in the first variable and antilinear in the second, and has the
property $H(a,b)$ = $\overline{H(b,a)}$. It is called semipositive if $H(z,z)\ge $ 0 and positive
if, in addition, $H(z,z)$ = 0 implies $z$ = 0. The imaginary part $A$ = Im $H$ is a
real alternating form. We also need the notion of an $A-$character.

\phantomsection\label{idx:212}
\phantomsection\label{stmt:V:1.3}
\textbf{1.3 Definition.} Let $A:L\times L\to\mathbb Z$ be an alternating
$\mathbb Z$-bilinear form. An \emph{$A$-character} is a map
$\chi:L\to\mathbb R/\mathbb Z$ such that
\[\chi(a+b)=\tfrac12A(a,b)+\chi(a)+\chi(b)\quad\text{in }\mathbb R/\mathbb Z.\]
Real representatives are used in exponential formulas. If $A/2$ is integral,
$\chi$ is an ordinary homomorphism into $\mathbb R/\mathbb Z$.
$A$-characters always exist; two of them differ by such a homomorphism.

Let $H$ be a Hermitian form such that $A$ = Im $H$ is integral on $L\times L$. Let
$\chi $ be an $A-$character. Then
\[
H_{a}(z)=\frac{1}{2i}H(z,a)+\frac{1}{4i}H(a,a)+\chi (a)
\]

\phantomsection\label{idx:62}
satisfies the functional equation $H_{a+b}(z)\equiv H_{b}(z+a)+H_{a}(z)$ mod 1.

\phantomsection\label{stmt:V:1.4}
\textbf{1.4 Definition.} Let $H$ be a Hermitian form such that $A$ = Im $H$ is integral
on $L\times L$. Let $\chi $ be an $A-$character. Then we set
\[
H_{a}(z)=\frac{1}{2i}H(z,a)+\frac{1}{4i}H(a,a)+\chi (a).
\]

We denote by $[H,\chi ]$ the space of all holomorphic solutions of
\[
f(z+a)=e^{2\pi iH_{a}(z)}f(z)(a\in L).
\]

\phantomsection\label{stmt:V:1.5}
\textbf{1.5 Theorem.} If the space $[H,\chi ]$ is non-zero, the Hermitian form $H$ is semipositive.

For a proof we refer to \cite{Fr1}, Lemma VI.6.1.

\phantomsection\label{idx:162}
\phantomsection\label{stmt:V:1.6}
\textbf{1.6 Definition.} Let $L\subset \mathbb{C}^{g}$ be a lattice. A Riemannian form on $L$ is a
semipositive Hermitian form $H$ such that the imaginary part $A$ is integral on
$L\times L$. The Riemannian form is called non-degenerate if $H$ is positive.

The starting point in the theory of complex tori is the following theorem.

1.7 Theorem*). Let $L\subset \mathbb{C}^{g}$ be a lattice. Each divisor contains a representative $f$ such that $f\in [H,\chi ]$, where $H$ is a Riemannian form and $\chi $ an
$A-$character.

A proof can be found in \cite{Fr1}, Theorem \hyperref[stmt:VI:4.5]{VI.4.5} and Remark \hyperref[stmt:VI:5.7]{VI.5.7}. $\square $

We shall use the following fact. Let $a_1,\ldots,a_m\in\mathbb C^g$ with
$s=a_1+\cdots+a_m\in L$. For $f\in[H,\chi]$ the function
\[F(z)=e^{-\pi H(z,s)}\prod_{i=1}^m f(z+a_i)\]
belongs to $[mH,m\chi]$. The extra automorphy factor is
$e^{\pi(H(s,a)-H(a,s))}=e^{2\pi iA(s,a)}=1$ for $a\in L$.
In particular, no gauge factor is needed when $s=0$.

\phantomsection\label{stmt:V:1.8}
\textbf{1.8 Lemma.} Let $0\ne f\in[H,\chi]$ and $\ell\ge2$.
For every $a\in\mathbb C^g$ there exists $g\in[\ell H,\ell\chi]$
such that $g(a)\ne0$.

Proof. We consider the function
\[
g(z,a)=f(z+a)f\left( z- \frac{a}{\ell - 1}\right)^{\ell - 1}
\]

on $\mathbb{C}^{g}\times \mathbb{C}^{g}$. The point is that, for fixed $a$, this function is contained in $[\ell H,\ell \chi ]$.
Now we fix $z$ and consider $g(z,a)$ as a function of $a$. This function is not
identically zero. Hence there exists, for each $z$, for example for $z$ = 0, an $a$
such that $g(z,a)\ne $ 0. $\square $

\phantomsection\label{idx:180}
We need some information from complex analysis in several variables. The
reader should know that the ring of convergent power series is a UFD. A holomorphic function in several variables $f$ : $U\to \mathbb{C}$, $U\subset \mathbb{C}^{g}$ open, is called reduced
if the power series of $f$ at any point $a\in U$ is a square-free element of the ring
of power series. Reduced functions have the following property.

*) This is a deep result. It is equivalent to the determination of the Picard group of
a complex torus.

\phantomsection\label{stmt:V:1.9}
\textbf{1.9 Lemma.} Let $U$ be a polydisk (a direct product of disks, including the whole
plane). This includes $\mathbb{C}^{g}$. Let $f$ : $U\to \mathbb{C}$ be a non-zero holomorphic function
and let $g$ : $U\to \mathbb{C}$ be a reduced holomorphic function such that each zero of $g$
is a zero of $f$ . Then $f$ = $gh$, where $h$ : $U\to \mathbb{C}$ is holomorphic.

This follows from \cite{Fr1}, Proposition \hyperref[stmt:V:4.10]{V.4.10}. $\square $

We need another lemma from complex analysis.

\phantomsection\label{stmt:V:1.10}
\textbf{1.10 Lemma.} A non-zero holomorphic function $f$ : $\mathbb{C}^{g}\to \mathbb{C}$ can be written as
a product $f$ = $f_{red}g$, where $f_{red}$ : $\mathbb{C}^{g}\to \mathbb{C}$ is reduced and such that $f$ and $f_{red}$
have the same zero sets.

A proof can be found in \cite{Fr1}, Exercise 4 in Chap. V, Sect. 5 (see the hint).
\[
\square 
\]

Apply the lemma to $0\ne f\in[H,\chi]$, writing $f=f_{\rm red}g$.
For $a\in L$, the reduced functions $f_{\rm red}(z)$ and
$f_{\rm red}(z+a)$ have the same zeros. Lemma 1.9 gives
\[f_{\rm red}(z+a)=u_a(z)f_{\rm red}(z),\]
where $u_a$ is holomorphic without zeros. By Theorem 1.7, after multiplication
by a nowhere-zero holomorphic function we may arrange
\[f_{\rm red}\in[H_{\rm red},\chi_{\rm red}],\]
where $H_{\rm red}$ is a Riemannian form. Then
$g\in[H-H_{\rm red},\chi-\chi_{\rm red}]$, and Theorem 1.5 implies
$H\ge H_{\rm red}$.

If $H$ is positive definite, so is $H_{\rm red}$. Indeed, choose an integer
$M$ at least as large as all multiplicities of the divisor of $f$ on the compact
torus. The quotient $f_{\rm red}^{M}/f$ is holomorphic and nonzero as a
function, so $MH_{\rm red}-H$ is semipositive by Theorem 1.5.
Thus $H_{\rm red}\ge H/M>0$.

\phantomsection\label{stmt:V:1.11}
\textbf{1.11 Lemma.} Let $H$ be a non-degenerate Riemannian form,
$\chi$ an $A$-character, and $0\ne f\in[H,\chi]$. There exist a
\emph{non-degenerate} Riemannian form $H_{\rm red}\le H$, an
$A_{\rm red}$-character $\chi_{\rm red}$, and a reduced element
$f_{\rm red}\in[H_{\rm red},\chi_{\rm red}]$ with the same zero set as $f$.

For Hermitian forms, $H_1\ge H_2$ means $H_1(z,z)\ge H_2(z,z)$ for every
$z$. A non-degenerate Riemannian form $H$ is called \emph{minimal} if every
\emph{non-degenerate} Riemannian form $H_1\le H$ equals $H$.

\phantomsection\label{stmt:V:1.12}
\textbf{1.12 Lemma.} If $H$ is minimal and $\chi$ is an $A$-character,
every nonzero $f\in[H,\chi]$ is reduced.

\phantomsection\label{idx:102}
\emph{Proof.} Lemma 1.11 and minimality give $H=H_{\rm red}$.
Hence $g=f/f_{\rm red}\in[0,\chi-\chi_{\rm red}]$.
Its modulus is $L$-periodic and bounded, so Liouville's theorem implies that
$g$ is a nonzero constant. Therefore $f$ is reduced.\hfill$\square$

\phantomsection\label{idx:98}
Let $H$ be a Riemannian form. We choose a lattice basis,
\[
L=\mathbb{Z}e_{1}+\cdot \cdot \cdot +\mathbb{Z}e_{2g}.
\]

Then we can consider the integral $2g\times 2g$ matrix $M$ = $(A(e_{i},e_{j}))$. We consider
the determinant of $M$ . It is an integer. It is independent of the lattice basis;
hence we can define det $A$ = det $M$ . (One knows more, namely that det $M$ is
the square $d^{2}$ of a natural number $d$, which is called the Pfaffian of $A$. But we
do not need this.)

\phantomsection\label{stmt:V:1.13}
\textbf{1.13 Lemma.} Let $H_{1}\ge H_{2}$ be two Riemannian forms on the lattice $L$. Then
\[
\operatorname{det}A_{1}\ge \operatorname{det}A_{2}.
\]

\emph{Proof.} Put $S=\operatorname{Re}H$, and let $s,a$ be the matrices of
$S,A$ in any fixed real lattice basis. If $J$ is the matrix of multiplication
by $i$ in that basis, then $J^2=-I$ and
$S(ix,y)=-A(x,y)$, hence $J^ts=-a$. Since $\det J=1$, this gives
$\det s=\det a$.

For $H_1\ge H_2$, the corresponding real symmetric matrices satisfy
$s_1\ge s_2\ge0$. Monotonicity of the determinant on positive semidefinite
matrices (by approximation if singular) gives $\det A_1\ge\det A_2$.
\hfill$\square$

\phantomsection\label{stmt:V:1.14}
\textbf{1.14 Corollary.} If $H$ is non-degenerate and $\det A=1$, then
$H$ is minimal.

\emph{Proof.} For non-degenerate $H_1\le H$, the positive integer
$\det A_1$ is at most $1$, hence equals $1$. The eigenvalues of
$s^{-1/2}s_1s^{-1/2}$ lie in $(0,1]$ and their product is $1$.
All equal $1$, so $H_1=H$.\hfill$\square$

\section{Abelian varieties and theta functions}

\phantomsection\label{idx:56}
\phantomsection\label{idx:95}
\phantomsection\label{idx:141}
\phantomsection\label{idx:142}
\phantomsection\label{idx:143}
In this section we will associate a complex torus to each point of the Siegel upper
half-plane. (In Sect. 4 we will see that this construction yields principally polarized
abelian varieties.) We will define a certain ring $R$ of theta functions that is closely
related to this variety. We will use this ring to construct an embedding of this variety
into a projective space. In the rest of the section we explain the deep results of
Mumford and their refinement by Kempf. The first result is that the algebra $R$ is
finitely generated (Theorem 2.8). This allows one to associate a projective algebraic
variety proj$(R)$ to $\tau $ . This variety is the image of the torus in projective space. The
results of Mumford and Kempf give an explicit description of the structure of $R^{(\ell )}$ in
the case where $\ell $ is even and $\ell \ge $ 3. These rings are generated by their elements of
degree one. In the following two sections we will see that certain explicit quadratic
relations coming from the Riemann relations are defining relations.

Let $\tau \in \mathcal{H}_{g}$ be a point of the Siegel upper half-plane. It will be fixed
throughout this section. We denote by $\tau _{1},...,\tau _{g}$ its columns and define
\[
L_{\tau }=\mathbb{Z}e_{1}+\cdot \cdot \cdot +\mathbb{Z}e_{g}+\mathbb{Z}\tau _{1}+\cdot \cdot \cdot +\mathbb{Z}\tau _{g}=\mathbb{Z}^{g}+\tau \mathbb{Z}^{g}
\]

to be the group generated by the unit vectors and the columns of $\tau $ . It is easy
to show that these vectors are $\mathbb{R}-$linearly independent. Hence $L_{\tau }$ is a lattice.
We can consider the complex torus $X$ = $X_{\tau }$ = $\mathbb{C}^{g}/L_{\tau }$ .

\phantomsection\label{stmt:V:2.1}
\textbf{2.1 Definition.} Let $\ell\ge0$ be an integer. A theta function
$f$ of index $\ell$ for $X_\tau$ is a holomorphic function
$\mathbb C^g\to\mathbb C$ satisfying, for $p,q\in\mathbb Z^g$,
\[
f(z+p)=f(z),\qquad
f(z+\tau q)=e^{-\pi i\ell\tau[q]-2\pi i\ell z'q}f(z).
\]
We denote this space by $R_\ell=R^\tau_\ell$.

In previous sections we used ``theta function'' in a modified sense.
To relate the two conventions, for $a=p+\tau q\in L_\tau$ set
\[2H_a(z)=-\tau[q]-2z'q.\]
The transformation law in Definition 2.1 becomes
\[f(z+a)=e^{2\pi i\ell H_a(z)}f(z).\]

We consider the Hermitian form
\[
H(z,w)=H_{\tau }(z,w)=z^{\prime }(Im\tau )^{- 1}\bar{w}.
\]

The corresponding alternating form $A$ is
\[
Im(H(x+\tau y,u+\tau v))=Im\left( (x+\tau y)^{\prime }(Im\tau )^{- 1}(u+\bar{\tau }v)\right)=- x^{\prime }v+y^{\prime }u.
\]

\phantomsection\label{idx:107}
\phantomsection\label{idx:182}
This is a standard alternating form. So $H$ is a non-degenerate Riemann form
with det$(A)$ = 1. Hence $H$ is a minimal Hermitian form. Besides $H$ we consider
the symmetric bilinear form
\[
S(z,w)=z^{\prime }(Im\tau )^{- 1}w
\]

and set
\[
Q=H- S,Q(z,w)=- 2iz^{\prime }(Im\tau )^{- 1}Imw.
\]

This gives
\[
Q(z,a)=- 2iz^{\prime }q(a=p+\tau q).
\]

Put $Y=\operatorname{Im}\tau$ and
\[h(z)=\frac{1}{4i}z'Y^{-1}z.\]
For $a=p+\tau q$, the identities $H=S+Q$ and $Q(z,a)=-2iz'q$ give
\[
\begin{aligned}
\frac{1}{2i}H(z,a)+\frac{1}{4i}H(a,a)
&=-z'q-\frac12a'q
  +\frac{1}{2i}S(z,a)+\frac{1}{4i}S(a,a)\\
&=-z'q-\frac12a'q+h(z+a)-h(z).
\end{aligned}
\]
Define the real representative
\[\chi(a)=\frac12p'q\pmod{\mathbb Z}.\]
It is an $A$-character. Indeed, for $b=u+\tau v$,
\[
\chi(a+b)-\chi(a)-\chi(b)=\frac12(p'v+u'q)
\equiv\frac12(-p'v+q'u)=\frac12A(a,b)\pmod{\mathbb Z}.
\]
Since $a'q=p'q+\tau[q]$, we conclude
\[
\frac{1}{2i}H(z,a)+\frac{1}{4i}H(a,a)+\chi(a)
=H_a(z)+h(z+a)-h(z)\pmod{\mathbb Z}.
\]

\phantomsection\label{stmt:V:2.2}
\textbf{2.2 Lemma.} Let $\tau\in\mathcal H_g$ and put
\[
H_{p+\tau q}(z)=-\frac12\tau[q]-z'q,\qquad
H(z,w)=z'(\operatorname{Im}\tau)^{-1}\overline w.
\]
There exist a holomorphic function $h:\mathbb C^g\to\mathbb C$ and an
$A$-character $\chi$ such that
\[
H_a(z)+h(z+a)-h(z)
\equiv\frac{1}{2i}H(z,a)+\frac{1}{4i}H(a,a)+\chi(a)\pmod{\mathbb Z}.
\]
The choices above give an equality for the indicated real representatives.

\textbf{Corollary.} There is an isomorphism
\[R_\ell\xrightarrow{\ \sim\ }[\ell H,\ell\chi],
\qquad f\longmapsto e^{2\pi i\ell h}f.\]
Its inverse is multiplication by $e^{-2\pi i\ell h}$.

The notion “theta function” in this context is justified by the following proposition.

\phantomsection\label{stmt:V:2.3}
\textbf{2.3 Proposition.} The functions
\[
f_{a}^{(\ell )}(\tau ,z)=\vartheta \left[ \begin{matrix}a/\ell  \\ 0\end{matrix}\right](\ell \tau ,\ell z),a\in \mathbb{Z}^{g},
\]

are contained in $R_{\ell }$. Moreover, those with 0 $\le a_{i}<\ell $ form a basis.

Hence the dimension of $R_{\ell }$ is $\ell ^{g}$.

Proof. It is easy to check that the functions $f_{a}^{(\ell )}(\tau ,z)$ are contained in $R_{\ell }$.
We make use of the fact that a periodic holomorphic function $f$ : $\mathbb{C}^{g}\to \mathbb{C}$,
$f(z+p)$ = $f(z)$ for $p\in \mathbb{Z}^{g}$, admits a complex Fourier expansion
\[
f(z)=\sum _{p\in \mathbb{Z}^{g}}a_{p}e^{2\pi ip^{\prime }z}
\]

\phantomsection\label{idx:58}
with uniquely determined coefficients $a_{p}$. The theta series $f_{a}^{(\ell )}(\tau ,z)$, 0 $\le a_{i}<\ell $,
are Fourier series, and the uniqueness of the Fourier expansion shows that they
are linearly independent. Hence dim$(R_{\ell })\ge \ell ^{g}$. For the reverse inequality we
consider the Fourier series
\[
f(z)=\sum _{p\in \mathbb{Z}^{g}}a_{p}e^{2\pi ip^{\prime }z}
\]

for an arbitrary $f\in R_{\ell }$. Now we use the transformation formula under $z\mapsto  $
$z$ + $\tau h$, $h\in \mathbb{Z}^{g}$. It shows that $a_{p+\ell h}$, $h\in \mathbb{Z}^{g}$, is determined by $a_{p}$. Hence $f$
is determined by those $a_{p}$ where $p$ runs through a system of representatives of
$\mathbb{Z}^{g}/\ell \mathbb{Z}^{g}$. This shows dim$(R_{\ell })\le \ell ^{g}$. $\square $

We need the projective space $P^{N}(\mathbb{C})$. Recall that there exists a surjective
map
\[
\pi :\mathbb{C}^{N+1}- \{ 0\} \longrightarrow  P^{N}(\mathbb{C}),z\mapsto  [z],
\]

such that two points $a,b\in \mathbb{C}^{N+1}- \{ 0\} $ define the same point in projective
space if and only if $\mathbb{C}a$ = $\mathbb{C}b$. Hence $P^{N}(\mathbb{C})$ can also be identified with the set
of one-dimensional subspaces of $\mathbb{C}^{N+1}$. The projective space carries a unique
structure as a complex manifold such that $\pi $ is holomorphic.

We fix $\ell \ge $ 2. We use some ordering of the set of all $a\in \mathbb{Z}^{g}$, 0 $\le a_{i}<\ell $. Let
$N$ = $\ell ^{g}- 1$. Then we can consider the holomorphic map
\[
\mathbb{C}^{g}\longrightarrow  \mathbb{C}^{N+1},z\mapsto  (...,f_{a}^{(\ell )}(\tau ,z),...).
\]

This is a map into $\mathbb{C}^{N+1}- \{ 0\} $. Hence we can compose it with $\pi $ to obtain
a holomorphic map $\mathbb{C}^{g}\longrightarrow  P^{N}(\mathbb{C})$. Since all elements of $R_{\ell }$ have the same
transformation formula under translations by elements of $L_{\tau }$ , this map factorizes through a (holomorphic) map
\[
Th_{\ell }:X_{\tau }\longrightarrow  P^{N}(\mathbb{C})
\]

\phantomsection\label{stmt:V:2.4}
\textbf{2.4 Lemma.} Let $f\in R_{1}$ be a nonzero element. Let $\alpha \in \mathbb{C}^{g}$ such that $f(z$ +
$\alpha )/f(z)$ is holomorphic on $\mathbb{C}^{g}$. Then $\alpha \in L_{\tau }$ .

Proof. We consider the holomorphic function
\[
F(z)=\frac{f(z+\alpha )}{f(z)}.
\]

It has the properties
\[
F(z+p)=F(z),F(z+\tau p)=e^{- 2\pi i\alpha ^{\prime }p}F(z)(p\in \mathbb{Z}^{g}).
\]

We consider the Fourier expansion of $F$ :
\[
F(z)=\sum _{p\in \mathbb{Z}^{g}}a_{p}e^{2\pi ip^{\prime }z}.
\]

Then for $h\in \mathbb{Z}^{g}$ we obtain
\[
F(z+\tau h)=\sum _{p\in \mathbb{Z}^{g}}a_{p}e^{2\pi ip^{\prime }\tau h}e^{2\pi ip^{\prime }z}=e^{- 2\pi i\alpha ^{\prime }h}\sum _{p\in \mathbb{Z}^{g}}a_{p}e^{2\pi ip^{\prime }z}.
\]

The uniqueness of the Fourier expansion gives

$a_{p}e^{2\pi ip^{\prime }\tau h}$ = $a_{p}e^{- 2\pi i\alpha ^{\prime }h}$ for all integral $h.$

Since $F$ is not identically zero, there exists $p\in \mathbb{Z}^{g}$ with $a_{p}\ne $ 0. For this $p$ we
obtain
\[
e^{2\pi i(p^{\prime }\tau h+\alpha ^{\prime }h)}=1.
\]

Hence $p^{\prime }\tau h+\alpha ^{\prime }h$ is integral for all integral $h$. This shows that $p^{\prime }\tau +\alpha $ is integral,
and therefore $\alpha \in L_{\tau }$ . $\square $

\phantomsection\label{stmt:V:2.5}
\textbf{2.5 Lemma.} Let $f$ : $\mathbb{C}^{g}\to \mathbb{C}$ be a reduced holomorphic function. Let $\alpha \in \mathbb{C}^{g}$.
Assume that $f(z+\alpha )/f(z)$ is not holomorphic. Then there exists $c\in \mathbb{C}^{g}$ such
that $f(c)$ = 0 but $f(c+\alpha )\ne $ 0.

Proof. We argue indirectly. For all $z\in \mathbb{C}^{g}$ with $f(z)$ = 0 we have $f(z+\alpha )$ = 0.
Since $f$ is reduced it follows that $f(z+\alpha )/f(z)$ is holomorphic, in contradiction
to the assumption. $\square $

\phantomsection\label{idx:133}
Next we prove a point separation property.

\phantomsection\label{stmt:V:2.6}
\textbf{2.6 Lemma.} Assume $\ell \ge $ 2. Let $a\in \mathbb{C}^{g}$ be a point. Then there exists $f\in R_{\ell }$
such that $f(a)\ne $ 0. Assume $\ell \ge $ 3. Let $a,b\in \mathbb{C}^{g}$ be points whose images in the
torus $X$ are different. Then there exists $f\in R_{\ell }$ such that $f(a)\ne f(b)$.

Proof. We choose a non zero $h\in R_{\ell }$ and consider $f(z)$ = $h(z+b)h(z- b)$ for
some $b$. We can choose $b$ such that $h(b)\ne $ 0 and $h(- b)\ne $ 0. Then $f(0)\ne $ 0.
We can apply this argument to the translate $f(z+a)$ to get an element of $R_{\ell }$
that does not vanish at $a$.

Assume now $\ell \ge $ 3. We choose a nonzero $h\in R_{1}$. We know that $h$ is
reduced. Let $\alpha $ = $b- a$. From Lemma 2.4 it follows that $h(z+\alpha )/h(z)$ is not
holomorphic. Hence there exists $c$ such that $h(c)$ = 0 but $h(c$ + $b- a)\ne $ 0.
Now we choose an extra vector $c_{1}\in \mathbb{C}^{g}$ and define $c_{2}$ such that
\[
c- a+c_{1}+(\ell - 2)c_{2}=0.
\]

Then the function
\[
f(z)=h(z+c- a)h(z+c_{1})h(z+c_{2})^{\ell - 2}
\]

is contained in $R_{\ell }$. It has the property $f(a)$ = 0. We have to show that there
exists $c_{1}$ such that $f(b)\ne $ 0. The alternative would be
\[
h(b+c_{1})h(b+c_{2})^{\ell - 2}=0\quad\text{for all }c_1.
\]

We consider $c_{1}$ as variable. The function $c_{1}\mapsto  h(b+c_{1})$ is not identically zero,
and also $c_{1}\mapsto  h(b+c_{2})^{\ell - 2}$ is not identically zero. Hence their product is not
identically zero. $\square $

We can summarize the discussion in the following basic result.

\phantomsection\label{stmt:V:2.7}
\textbf{2.7 Theorem.} For $\ell \ge $ 3 the map
\[
Th_{\ell }:X\longrightarrow  P^{N}(\mathbb{C})
\]

is injective.

\phantomsection\label{idx:104}
\phantomsection\label{idx:178}
There is a separate tangent-separation assertion: for $\ell\ge3$ the
line bundle $L^{\otimes\ell}$ is very ample. In addition to the point
separation just proved, its sections separate tangent vectors. Thus
$Th_\ell$ is an immersion and, by compactness, a closed embedding with
smooth image. We use this standard very-ampleness theorem without proof
(see \cite{Ig1}, Chapter III, and \cite{Mu1}). This is distinct from normal generation
of the section ring and from generation of its ideal by quadrics.

\phantomsection\label{idx:68}
We consider the graded algebra
\[
R=\bigoplus _{\ell }R_{\ell }.
\]

Closely related to Theorem 2.7 is the following result.

\phantomsection\label{stmt:V:2.8}
\textbf{2.8 Theorem.} The algebra $R$ is finitely generated.

A comparatively elementary proof can be found in \cite{Ig1}, Theorem III.5. $\square $

To understand what this theorem means, we need the notion of a projective
algebraic variety and an explanation of how one can associate such a variety
to a finitely generated graded algebra $A$.

\phantomsection\label{idx:144}
Let $P\in \mathbb{C}[X_{0},...,X_{n}]$ be a homogeneous polynomial. Then $P(z)$ = 0
implies $P(tz)$ = 0 for all $t\in \mathbb{C}$. Hence we can talk about the set of zeros $V(P)$
in the projective space $P^{n}(\mathbb{C})$. A subset $X\subset P^{n}(\mathbb{C})$ is called a projective
variety if there exists a set $M$ of homogeneous polynomials such that $X$ is the
intersection of all $V(P)$, $P\in M$ .

Recall that a graded algebra is a commutative and associative algebra together with a system of subvector spaces $A_{n}$, $n$ = $0,1,...$, such that the following conditions hold
\[
1)A_{0}=\mathbb{C}.
\]

2) Multiplication maps $A_{n}\times A_{m}$ to $A_{m+n}$.
\[
3)A=\bigoplus_{n=0}^{\infty}A_{n}.
\]

We are interested in finitely generated graded algebras. It is rather clear that
a finitely generated graded algebra can be generated by finitely many homogenous elements. (An element is called homogeneous if it is contained in an $A_{n}$.
Then one calls $n$ its degree.) Besides $A$ one can consider for a natural number
$d$ the subalgebra
\[
A^{(d)}=\bigoplus_{n=0}^{\infty}A_{nd}.
\]

This is also a graded algebra. The elements of degree $n$ in $A^{(d)}$ are the elements
of degree $nd$ in $A$. For a finitely generated graded algebra $A$, every Veronese algebra $A^{(d)}$ is finitely generated. We only use this implication; no converse for arbitrary graded algebras is assumed. Another information about graded algebras is. Let $A$ be a finitely
generated algebra. Then there exists $d$ such that $A^{(d)}$ is generated by elements
of degree 1. (They have degree $d$ in $A$.)

Now we continue with the explanation of the geometric background. We
want to proceed as elementary as possible.

Consider now a finitely generated graded algebra $A$ that is generated by
$A_{1}$. Take a basis $f_{0},...,f_{N}$ of $A_{1}$. Consider the natural homomorphism
\[
\mathbb{C}[X_{0},...,X_{N}]\longrightarrow  A,X_{i}\mapsto  f_{i}.
\]

\phantomsection\label{idx:70}
The kernel is a graded ideal $\mathfrak{a}$ in the sense that it is generated by its homogenous
elements. So we can define $V(\mathfrak{a})$ to be the joint set of zeros of all homogeneous
$P\in \mathfrak{a}$. The set $V(\mathfrak{a})$ is called the projective variety associated to $A$. In an
obvious sense it is independent of the choice of a basis. Hence we may write
\[
proj(A)=V(\mathfrak{a}).
\]

Let $A$ be a finitely generated graded algebra, not necessarily generated by
$A_1$. Choose $d>0$ such that the Veronese algebra $A^{(d)}$ is generated
by its degree-one part $A_d$. We can then consider
$\operatorname{proj}(A^{(d)})$.

To compare two such choices, it suffices to treat $d_1\mid d_2$; the general
case follows by taking a common multiple. Put $e=d_2/d_1$ and choose a basis
$f_0,\ldots,f_N$ of $A_{d_1}$. The monomials
\[f_0^{\nu_0}\cdots f_N^{\nu_N},\qquad \nu_0+\cdots+\nu_N=e,\]
\emph{span} $A_{d_2}$, but need not be linearly independent.

\phantomsection\label{idx:215}
The full Veronese embedding is
\[
\nu_e:\mathbb P^N\longrightarrow\mathbb P^{\binom{N+e}{e}-1},
\qquad[z_0:\cdots:z_N]\longmapsto[z_0^{\nu_0}\cdots z_N^{\nu_N}]_\nu.
\]
On $\operatorname{proj}(A^{(d_1)})$, the linear relations between these
monomials place the image in a linear subspace identified, after choosing a
basis of $A_{d_2}$, with $\mathbb P(A_{d_2}^*)$.
In these coordinates it is precisely $\operatorname{proj}(A^{(d_2)})$.
Thus the restricted Veronese map yields the natural isomorphism
\[
\operatorname{proj}(A^{(d_1)})\xrightarrow{\ \sim\ }
\operatorname{proj}(A^{(d_2)}).
\]
Consequently the resulting projective variety is independent of the admissible
choice of $d$, up to this natural identification. We write
\[\operatorname{proj}(A)=\operatorname{proj}(A^{(d)}).\]

We return to the main example $R$. We choose an even $\ell \ge $ 3 such that $R^{(\ell )}$ is
generated by $R_{\ell }$. We take the concrete basis
\[
(f_{a}^{(\ell )}(\tau ,z))_{a},
\]

where $a$ runs through all integral $a\in \mathbb{Z}^{g}$, 0 $\le a_{i}<\ell $, which we order in some
way. Let $N$ = $\ell ^{g}- 1$. We use this basis to define the ideal $\mathfrak{a}$. Remember the
map
\[
Th_{\ell }:X_{L}\longrightarrow  P^{N}(\mathbb{C}),z\mapsto  [...f_{a}^{(\ell )}(\tau ,z)...].
\]

For trivial reasons the image of $X_{L}$ is contained in proj$(R^{(\ell )})$. We can now
formulate a refinement of Theorem 2.7.

\phantomsection\label{stmt:V:2.9}
\textbf{2.9 Theorem.} For $\ell \ge $ 3 the map
\[
Th_{\ell }:X_{L}\longrightarrow  proj(R^{(\ell )}),z\mapsto  [...f_{a}^{(\ell )}(\tau ,z)...],
\]

is bijective.

\phantomsection\label{idx:18}
\phantomsection\label{idx:191}
We indicate a proof that uses some basic facts about projective varieties. By
the theorem of Chow, the image of $X_{L}$ is a projective variety of dimension $g$.
Since $R$ is an integral domain, proj$(R)$ is an irreducible projective variety. An
inspection of the Hilbert function*) shows that its dimension is also $g$. This
yields the desired equality. $\square $

The very-ampleness statement following Theorem 2.7 gives the stronger conclusion that this map is an isomorphism onto its image; bijectivity alone would not establish it.

Before continuing these considerations, we formulate (without proof) a very
deep result of Kempf, which refines fundamental results of Mumford.

2.10 Theorem (Mumford, Kempf). Assume that $\ell \ge $ 3 is a natural number. Then the ring $R^{(\ell )}$ is generated by $R_{\ell }$.

This is still not the end of the story. In the next two sections we determine, in
the case where $\ell $ is even and $\ge $ 3, generators of the kernel of the homomorphism
\[
\mathbb{C}[...F_{a}^{(\ell )}...]\longrightarrow  \mathbb{C}[...f_{a}^{(\ell )}...].
\]

\setcounter{section}{2}
\section{Equations for Abelian varieties}

\phantomsection\label{idx:0}
\phantomsection\label{idx:134}
A complex torus $X_L=\mathbb C^g/L$ is an abelian variety if it admits a
positive definite Hermitian form $H$ whose imaginary part is integral on
$L\times L$. Equivalently, it is projective. For such $H$, let $t(H)$ be
the largest positive integer $t$ for which $H/t$ is again a Riemannian form.
A polarization is such a positive definite integral form; it is called
\emph{primitive} when $t(H)=1$. Every positive definite integral form
$H$ has the primitive form $H/t(H)$. Primitive need not mean principal.

We first recall the period description and then apply the addition formula
of Chapter II to obtain quadratic equations. Their validity follows
elementarily from theta identities; their sufficiency as defining equations
is the separate Mumford--Kempf theorem.

*) For the elementary facts about Hilbert functions and Hilbert polynomials of
graded algebras we refer to Cox, Little and O’Shea \cite{CLO}, Chapt. 9, or to Eisenbud \cite{Eis}, Chapt. 1.

Two polarized tori $(\mathbb C^g/L,H)$ and $(\mathbb C^g/\widetilde L,
\widetilde H)$ are isomorphic if a complex-linear isomorphism carries $L$
to $\widetilde L$ and preserves the forms. A polarization is principal if
the matrix of $A=\operatorname{Im}H$ in a \emph{lattice basis} has
determinant $1$. Let $\mathcal A_g$ denote the corresponding isomorphism classes.

For $\tau\in\mathcal H_g$, the torus $X_\tau$ carries the principal form
$H_\tau(z,w)=z'(\operatorname{Im}\tau)^{-1}\overline w$.

\phantomsection\label{idx:135}
\phantomsection\label{stmt:V:3.1}
\textbf{3.1 Lemma.} Every principally polarized abelian variety is
isomorphic to some $(X_\tau,H_\tau)$. Thus $\mathcal H_g\to\mathcal A_g$
is surjective.

\emph{Proof.} Choose a lattice basis for which
$A$ has matrix $\left(\begin{smallmatrix}0&-I\\I&0\end{smallmatrix}\right)$.
The real span $W$ of the first $g$ vectors is isotropic. If $z\in W\cap iW$,
then $z,iz\in W$, so $H(z,z)=A(iz,z)=0$ and $z=0$.
The first $g$ vectors therefore form a complex basis. Normalize them to the
standard basis and write the remaining columns as $\tau=X+iY$.
The matrix $T=(H(e_i,e_j))_{1\le i,j\le g}$ is real symmetric positive
definite. The identities for $A$ give $TY=I$ and $X=X'$. Hence
$Y=T^{-1}>0$, $\tau=\tau'\in\mathcal H_g$, and $H=H_\tau$.
\hfill$\square$

Fix $\tau$ and an even integer $\ell\ge4$. Put
$K_\ell=(\mathbb Z/\ell\mathbb Z)^g$, $s=\ell/2$, and
$G=(\mathbb Z/2\mathbb Z)^g$. For any positive integer $d$ write
\[f_a^{(d)}(z)=\vartheta\!\left[\begin{smallmatrix}a/d\\0\end{smallmatrix}\right]
(d\tau,dz),\qquad t_a=f_a^{(\ell)}(0).\]
Theorem 2.9 embeds $X_\tau$ by the coordinates $f_a^{(\ell)}(z)$,
$a\in K_\ell$. For $c\in G$ define
\[
\begin{aligned}
Q_c(a,b;F)&=\sum_{\mu\in G}(-1)^{c'\mu}F_{a+s\mu}F_{b+s\mu},\\
U_c(t;z)&=\sum_{\nu\in G}(-1)^{c'\nu}f_{t+\ell\nu}^{(2\ell)}(z).
\end{aligned}
\]
Indices of $F$ are read modulo $\ell$. The addition formula II.3.4 gives
\[f_a^{(\ell)}(z)f_b^{(\ell)}(z)=
\sum_{\nu\in G}f_{a+b+\ell\nu}^{(2\ell)}(z)
f_{a-b+\ell\nu}^{(2\ell)}(0).\]
Apply this with $(a+s\mu,b+s\mu)$, multiply by $(-1)^{c'\mu}$,
and sum. Reindexing by $\kappa=\mu+\nu$ yields the useful factorization
\[\boxed{Q_c(a,b;f(z))=U_c(a+b;z)\,U_c(a-b;0).}\]

Suppose $a,b,\alpha,\beta,d\in\mathbb Z^g$ and
\[a+b=\alpha+\beta.\]
For $c\in G$ form the quadratic polynomial
\[
\begin{aligned}
\mathcal Q_{a,b,\alpha,\beta,d,c}(F)
={}&Q_c(d+\alpha,d+\beta;t)\,Q_c(a,b;F)\\
&-Q_c(d+a,d+b;t)\,Q_c(\alpha,\beta;F).
\end{aligned}
\]
The entries $t_a=f_a^{(\ell)}(0)$ are coefficients, whereas the $F_a$ are
homogeneous coordinates. This notation avoids evaluating a theta function
at $\ell\tau$ twice.

\emph{Why the quadric vanishes.} After substituting $F=f(z)$, the first
product factors, by the identity on the preceding page, as
\[
U_c(\alpha+\beta+2d;0)\,U_c(\alpha-\beta;0)
U_c(a+b;z)\,U_c(a-b;0).
\]
The second product is the same, because $a+b=\alpha+\beta$.
Thus $\mathcal Q(f(z))=0$. No division by a theta constant is involved;
the argument remains valid when some coefficients vanish.
This is the scaled quadratic form of the Mumford relations of Chapter II,
with the required sum condition written explicitly.

\phantomsection\label{stmt:V:3.2}
\textbf{3.2 Theorem (Mumford, Kempf).} Let $\ell\ge4$ be even and
$\tau\in\mathcal H_g$. With the Veronese grading, the section ring
$R^{(\ell)}=\bigoplus_{k\ge0}R_{k\ell}$ is generated by $R_\ell$.
The surjective homomorphism
\[
\mathbb C[F_a:a\in K_\ell]\longrightarrow R^{(\ell)},
\qquad F_a\longmapsto f_a^{(\ell)},
\]
has kernel generated by the quadrics $\mathcal Q$ above. Equivalently,
\[X_\tau\simeq\operatorname{Proj}
\bigl(\mathbb C[F_a:a\in K_\ell]/(\mathcal Q)\bigr).\]
If variables are instead indexed by all of $\mathbb Z^g$, one also includes
$F_{a+\ell n}-F_a$. There is no general relation $F_a=F_{-a}$ here:
$f_{-a}^{(\ell)}(z)=f_a^{(\ell)}(-z)$.

The addition formula proves that these polynomials belong to the kernel.
The assertion that they generate the entire kernel is the deep defining-equations
theorem; it does not follow merely by specializing a theta identity.
For the defining-equations theory, see \cite{Mu4}, Section 4, and
\cite{Ke}, Chapter 6, \emph{The Algebra of the Theta Functions}, pp.~45--53.

\medskip\setcounter{section}{3}
\section{Equations for modular varieties}

In the preceding section we constructed the surjection
$\mathcal H_g\to\mathcal A_g$. We now let $\tau$ vary and use the theta
nullwerte themselves as projective coordinates. The quadratic equations
with fixed coefficients then lead to quartic relations among these coordinates.

\phantomsection\label{idx:110}
\phantomsection\label{stmt:V:4.1}
\textbf{4.1 Theorem.} Two points $\tau _{1},\tau _{2}$ have the same image in $\mathcal{A}_{g}$ if and only if
there exists a modular substitution $\sigma \in \Gamma _{g}$ such that $\tau _{2}$ = $\sigma (\tau _{1})$. This means
that we have a bijection
\[
\mathcal{H}_{g}/\Gamma _{g}\xrightarrow{\sim}  \mathcal{A}_{g}.
\]

\phantomsection\label{idx:112}
\phantomsection\label{idx:113}
For this reason one calls $\mathcal{H}_{g}/\Gamma _{g}$ the moduli space of principally polarized abelian
varieties.

Proof of Theorem 4.1(sketch). We denote the associated lattices by $L_{1}.L_{2}$
and the associated Riemannian forms by $H_{1},H_{2}$. We recall that $H_{i}(z,w)$ =
$z^{\prime }$ Im$(\tau _{i})^{- 1}w$. An isomorphism
\[
R:(\mathbb{C}^{g},L_{1},H_{1})\longrightarrow  (\mathbb{C}^{g},L_{2},H_{2})
\]

is given by an invertible matrix $R$ with the properties
\[
\begin{gathered}a)RL_{1}=L_{2}, \\ b)z^{\prime }Im(\tau _{1})^{- 1}w=(Rz)^{\prime }Im(\tau _{2})^{- 1}(Rw).\end{gathered}
\]

Condition a) implies
\[
(\tau _{2},E)=R(\tau _{1},E)M
\]

with an integral matrix $M$ . This equations implies
\[
M\left( \begin{matrix}0 & E \\ - E & 0\end{matrix}\right)M^{\prime }=\left( \begin{matrix}0 & E \\ - E & 0\end{matrix}\right).
\]

So $M$ is in the modular group. The inverse is clear. $\square $

\phantomsection\label{idx:111}
Let $\Gamma \subset \Gamma _{g}$ be a subgroup of finite index. Then we also call $\mathcal{H}_{g}/\Gamma $ a modular
variety. We fix a natural number $r$ and a multiplier system $v$ of weight $r/2$ on
$\Gamma $. We consider the space [$\Gamma ,r/2,v]$ of modular forms and let $V\subset $ [$\Gamma ,r/2,v]$
be a subspace.

Assumption. For any $\tau \in \mathcal{H}_{g}$ there exists $f\in V$ such that $f(\tau )\ne $ 0.

Let $f_{0},...,f_{N}$ be a system of generators of $V$ . Then we obtain a holomorphic
map
\[
\mathcal{H}_{g}\to \mathbb{C}^{N+1}- \{ 0\} ,\tau \mapsto  (f_{0}(\tau ),...,f_{N}(\tau )).
\]

This map factors through a map
\[
\mathcal{H}_{g}/\Gamma \to P^{N}(\mathbb{C}).
\]

As in the case of abelian varieties, one may ask under which conditions this
map is injective and whether the image can be described algebraically.

Assume that a starting weight $r_{0}$ and a multiplier system $v_{0}$ have been
chosen. Then we define the graded algebra
\[
A(\Gamma ,r_{0},v_{0})=\bigoplus _{r=0}^{\infty }[\Gamma ,r_{0}r,v_{0}^{r}].
\]

\phantomsection\label{stmt:V:4.2}
\textbf{4.2 Theorem.} Let $\Gamma \subset \Gamma _{g}$ be a subgroup of finite index and let $r_{0}$ be a positive
half-integer and $v_{0}$ a finite-order multiplier system of weight $r_{0}$. Then the graded algebra
\[
A(\Gamma ,r_{0},v_{0})=\bigoplus _{r=0}^{\infty }[\Gamma ,r_{0}r,v_{0}^{r}]
\]

is finitely generated.

We choose a natural number $d$ such that
\[
A^{(d)}(\Gamma ,r_{0},v_{0})
\]

is generated by elements of degree 1. These are precisely the elements of
\[
[\Gamma ,r_{0}d,v_{0}^{d}].
\]

\phantomsection\label{stmt:V:4.3}
\textbf{4.3 Theorem.} Let $\tau \in \mathcal{H}_{g}$. For suitable $d$ there exists a modular form
$f\in $ [$\Gamma ,r_{0}d,v_{0}^{d}]$ with the property that $f(\tau )\ne $ 0.

If we now take a system of generators $f_{0},...,f_{N}$ of [$\Gamma ,r_{0}d,v_{0}^{d}]$, we obtain, as
described above, a holomorphic map $\mathcal{H}_{g}/\Gamma \to P^{N}(\mathbb{C})$.

\phantomsection\label{stmt:V:4.4}
\textbf{4.4 Theorem.} The map
\[
\mathcal{H}_{g}/\Gamma \to P^{N}(\mathbb{C})
\]

is injective.

We consider the projective variety
\[
X_{\Gamma }=proj(A^{(d)}(\Gamma ,r_{0},v_{0}))
\]

(with respect to the chosen system of generators). Then the image of $\mathcal{H}_{g}/\Gamma $ is
contained in this projective variety:
\[
\mathcal{H}_{g}/\Gamma \to X_{\Gamma }\subset P^{N}(\mathbb{C}).
\]

From the theory of abelian varieties one might expect that $\mathcal{H}_{g}/\Gamma \to X_{\Gamma }\subset $
$P^{N}(\mathbb{C})$ is surjective. However, this is not the case. The reason is that $X_{\Gamma }$
is closed 115gin projective space and hence compact, whereas $\mathcal{H}_{g}/\Gamma $ is not
compact. We briefly indicate the argument. One can show that the image of
the sequence i$E,2$i$E,3$i$E,...$ in $\mathcal{H}_{g}$ is not convergent. Thus the situation is
more complicated than in the case of abelian varieties.

\phantomsection\label{stmt:V:4.5}
\textbf{4.5 Theorem.} Let $\Gamma \subset \Gamma _{g}$ be a subgroup of finite index and let $r_{0}$ be a positive
half-integer and $v_{0}$ a finite-order multiplier system of weight $r_{0}$. Choose a natural number $d$
such that
\[
A^{(d)}(\Gamma ,r_{0},v_{0})
\]

is generated by elements from [$\Gamma ,r_{0}d,v_{0}^{d}]$ and select a system of generators of
this space. Then the image of $\mathcal{H}_{g}/\Gamma $ in proj([$\Gamma ,r_{0}d,v_{0}^{d}])$ is open and dense in
$X_{\Gamma }$. The complement is also a projective algebraic variety.

\phantomsection\label{idx:25}
Thus we may regard $X_{\Gamma }$ as a compactification of $\mathcal{H}_{g}/\Gamma $. The “boundary”
$X_{\Gamma }- \mathcal{H}_{g}/\Gamma $ is again a projective variety. At first glance it seems that $X_{\Gamma }$
depends on the choice of the starting weight $r_{0}$ and the multiplier system $v_{0}$ of
this weight. However, this is not the case. The reason is that a suitable power
of the multiplier system is trivial. Hence one may start the construction with
integral $r_{0}$ and trivial multiplier system.

\phantomsection\label{stmt:V:4.6}
\textbf{4.6 Remark.} The variety $X_{\Gamma }$ is essentially independent of the choice of a
starting pair $(r_{0},v_{0})$ and of the system of generators.

What we have seen is that the structure of a modular variety $\mathcal{H}_{g}/\Gamma $ is closely
related to the structure of a graded algebra of modular forms. In the next three
sections we study some examples of such algebras.

We now specialize to theta nullwerte. Throughout the remainder of this
section let $\ell\ge4$ be even, put $K_\ell=(\mathbb Z/\ell\mathbb Z)^g$,
and write
\[t_a(\tau)=f_a^{(\ell)}(\tau,0)=
\vartheta\!\left[\begin{smallmatrix}a/\ell\\0\end{smallmatrix}\right](\ell\tau),
\qquad a\in K_\ell.\]
These functions span a finite-dimensional space $V_\ell$. At the nullwert,
unlike at a variable $z$, we have $t_{-a}=t_a$.

\phantomsection\label{stmt:V:4.7}
\textbf{4.7 Lemma.} The following modularity and nonvanishing statements also hold for $\ell=2$. There is a common multiplier system $v_{\ell,\vartheta}$
of weight $1/2$ on $\Gamma_g[\ell,2\ell]$ such that
\[t_a\in[\Gamma_g[\ell,2\ell],1/2,v_{\ell,\vartheta}]
\quad(a\in K_\ell).\]
These theta nullwerte have no common zero in $\mathcal H_g$.

The common multiplier gives projective invariance. Nonvanishing also follows
from the base-point-free statement of Lemma 1.8, applied at $z=0$ to the
theta basis of $R_\ell$ in Proposition 2.3. Consequently the map
\[
\Theta_\ell:\mathcal H_g/\Gamma_g[\ell,2\ell]
\longrightarrow\mathbb P^{\ell^g-1},\qquad
\tau\longmapsto[t_a(\tau)]_{a\in K_\ell},
\]
is defined everywhere. Its image lies in the linear subspace $Y_a=Y_{-a}$.
One may equivalently choose a basis of $V_\ell$ and use the corresponding
smaller projective space.

\phantomsection\label{idx:150}
\phantomsection\label{stmt:V:4.8}
\textbf{4.8 Theorem.} For the even levels $\ell\ge4$ under consideration,
$\Theta_\ell$ is injective. Its image is a smooth quasiprojective variety,
and the map from $\mathcal H_g/\Gamma_g[\ell,2\ell]$ to that image is
biholomorphic.

The level subgroup acts freely since it is contained in $\Gamma_g[\ell]$
with $\ell\ge3$. The embedding assertion is a geometric theorem, distinct
from the identities below. We next obtain its explicit quartic equations
from Chapter II and prove the equivalence of their different presentations.

Put $s=\ell/2$, $G=(\mathbb Z/2\mathbb Z)^g$, and
\[\mathcal P_\ell=\mathbb C[Y_a:a\in K_\ell].\]
For an integral index, $Y_a$ means $Y_{a\bmod\ell}$.
Consider the evaluation homomorphism into the graded ring generated by
the theta nullwerte,
\[\operatorname{ev}_\ell:\mathcal P_\ell\longrightarrow
\mathbb C[t_a:a\in K_\ell],\qquad Y_a\longmapsto t_a.\]
Its kernel contains the linear relations $Y_a-Y_{-a}$.
If one uses all integral indices instead, one must also impose
$Y_{a+\ell n}-Y_a$.

\phantomsection\label{stmt:V:4.9}
\textbf{4.9 Definition.} Let $I_g^{(\ell)}\subset\mathcal P_\ell$ be the
ideal generated by $Y_a-Y_{-a}$ and the quartics
\[
\begin{aligned}
M(a,b,\alpha,\beta,d)
={}&\sum_{\mu\in G}
Y_{a+s\mu}Y_{b+s\mu}Y_{\alpha+s\mu}Y_{\beta+s\mu}\\
&-\sum_{\mu\in G}
Y_{a+d+s\mu}Y_{b+d+s\mu}Y_{\alpha+d+s\mu}Y_{\beta+d+s\mu},
\end{aligned}
\]
where $a,b,\alpha,\beta,d\in\mathbb Z^g$ satisfy
$a+b+\alpha+\beta=-2d$.

\emph{Vanishing from Chapter II.} In Theorem \hyperref[stmt:II:2.2]{II.2.2} set $z=0$, replace
$\tau$ by $\ell\tau$, and divide $a,b,\alpha,\beta,d$ by $\ell$.
Each shift $\mu/2$ becomes the index shift $s\mu$. This gives
$M(a,b,\alpha,\beta,d)(t)=0$, hence
\[I_g^{(\ell)}\subseteq\ker\operatorname{ev}_\ell.\]
This inclusion, by itself, does not assert equality of the ideals or of
their projective zero sets.

For the alternative presentations it is convenient to use half-integral
$x,y,u,v$ with
\[x\equiv y\equiv u\equiv v\pmod{\mathbb Z^g}.\]
Then all indices $x\pm y$, $x\pm u$, $v\pm u$, $v\pm y$ are integral.
Define the quadratic expressions
\[
P_\mu(x,y)=Y_{x+y+s\mu}Y_{x-y+s\mu},\qquad
\widehat P_c(x,y)=\sum_{\mu\in G}(-1)^{c'\mu}P_\mu(x,y).
\]
The latter are exactly $Q_c(x+y,x-y;Y)$ in the notation of Section 3.
Thus the same Fourier sums govern both the quadratic equations of a fixed
abelian variety and the quartic equations for its theta null point.

\phantomsection\label{stmt:V:4.10}
\textbf{4.10 Theorem.} The ideal $I_g^{(\ell)}$ is also generated by
$Y_a-Y_{-a}$ and the quartics
\[
E_c(x,y,u,v)=
\widehat P_c(x,y)\widehat P_c(v,u)
-\widehat P_c(x,u)\widehat P_c(v,y),\qquad c\in G,
\]
for the half-integral quadruples specified on the preceding page.

\phantomsection\label{stmt:V:4.11}
\textbf{4.11 Theorem.} The same ideal is generated by $Y_a-Y_{-a}$ and
\[
R_0(x,y,u,v)=\sum_{\mu\in G}P_\mu(x,y)P_\mu(v,u)
-\sum_{\mu\in G}P_\mu(x,u)P_\mu(v,y).
\]

\emph{First step: Definition 4.9 and Theorem 4.11.}
Given an admissible quadruple, put
\[
a=x+y,\quad b=x-y,\quad\alpha=v+u,\quad\beta=v-u,
\quad d=-x-v.
\]
These are integral and $a+b+\alpha+\beta=-2d$.
The first sum in $M$ is the first sum in $R_0$. In its second sum use
$Y_{-w}=Y_w$ and $s\mu\equiv-s\mu\pmod\ell$; its four factors become
\[Y_{v-y+s\mu}Y_{v+y+s\mu}Y_{x-u+s\mu}Y_{x+u+s\mu}.\]
They give the second sum in $R_0$.

Conversely, starting from a generator $M$, choose
\[
x=\frac{a+b}{2},\qquad y=\frac{a-b}{2},\qquad
v=\frac{\alpha+\beta}{2},\qquad u=\frac{\alpha-\beta}{2}.
\]
The sum condition ensures that these four vectors have the same class
modulo $\mathbb Z^g$. Thus the two families generate the same ideal modulo
the trivial linear relations.

\emph{Second step: Theorems 4.10 and 4.11.}
For $\delta\in G$ introduce the translated relation
\[
\begin{aligned}
R_\delta(x,y,u,v)={}&
\sum_{\mu\in G}P_\mu(x,y)P_{\mu+\delta}(v,u)\\
&-\sum_{\mu\in G}P_\mu(x,u)P_{\mu+\delta}(v,y).
\end{aligned}
\]
It belongs to the family of Theorem 4.11, because
\[R_\delta(x,y,u,v)=R_0(x,y,u,v+s\delta).\]
The shift is integral and preserves admissibility. This precise shift is
essential; it is $s\delta=(\ell/2)\delta$, not an unscaled shift of an
unrelated parameter. We now apply the finite Fourier transform used in
Chapter II, Section 2.

Character orthogonality on $G$ gives
\[
\boxed{\quad E_c=\sum_{\delta\in G}(-1)^{c'\delta}R_\delta,
\qquad R_\delta=2^{-g}\sum_{c\in G}(-1)^{c'\delta}E_c.\quad}
\]
For the first identity, expand the two products defining $E_c$ and write
$\nu=\mu+\delta$. The inverse follows from
$\sum_{c\in G}(-1)^{c'(\delta+\eta)}=2^g\mathbf1_{\delta=\eta}$.
These are polynomial identities, before any theta specialization.
Every $E_c$ is a linear combination of translated $R_0$'s, and each $R_0$
is $2^{-g}\sum_cE_c$. Together with the preceding substitutions, this proves
the equality of the three generated ideals.\hfill$\square$

\textbf{Connection with the Riemann presentation.}
For $\ell=r^2$ with $r$ even, the finite Fourier changes of coordinates
$\Psi,\Psi'$ of Chapter II, Definition 5.4, respect evaluation at theta
nullwerte. Theorem \hyperref[stmt:II:5.11]{II.5.11} gives inverse isomorphisms
\[
\mathbb C[X[m]]/J_g^{(r)}
\ \underset{\Psi'}{\overset{\Psi}{\rightleftarrows}}\
\mathbb C[Y_a]/I_g^{(\ell)}.
\]
Here the countable-index notation includes the respective trivial relations.
Thus the Riemann and Mumford quartic presentations define the same
projective scheme after this linear change of coordinates. This conclusion
uses the even-square hypothesis; it is not asserted for arbitrary even
$\ell$. It does not identify either quartic ideal with the full evaluation
kernel.

Put $Z_\ell=\operatorname{Proj}(\mathcal P_\ell/I_g^{(\ell)})$.
The inclusion proved after Definition 4.9 gives
\[\overline{\Theta_\ell(\mathcal H_g/\Gamma_g[\ell,2\ell])}\subseteq Z_\ell.\]
Determining the relevant component is an additional geometric problem.

\phantomsection\label{stmt:V:4.12}
\textbf{4.12 Theorem (Mumford, Kempf).} If $\ell\ge6$ is even, the closure
of the theta-null image is an irreducible component of the projective variety
defined by $I_g^{(\ell)}$.

An irreducible component is a maximal irreducible closed subvariety;
there are finitely many, and their union is the whole variety.
Theorem 4.12 is the geometric input retained here. The identities of
Chapter II prove vanishing and equivalence of the presentations, but do
not eliminate additional components or establish that the quartic ideal is
the full homogeneous ideal of the image. This is the distinction from
Theorem 3.2 for a fixed abelian variety.

\section{A bigraded algebra}
\phantomsection\label{idx:8}

A bigraded algebra is a commutative and associative algebra together with
a system of subvector spaces $A_{n,m}$, $n,m$ = $0,1,...$, such that the following
conditions hold
\[
1)A_{0,0}=\mathbb{C}.
\]

2) Multiplication maps $A_{n,m}\times A_{p,q}$ to $A_{n+p,m+q}$.
\[
3)A=\bigoplus _{n,m}A_{n,m}.
\]

\phantomsection\label{idx:7}
\phantomsection\label{idx:10}
The elements of $A_{m,n}$ are called bihomogeneous of bidegree $(m,n)$. We are
mainly interested in finitely generated bigraded algebras $A$. Then $A$ can be
generated by finitely many bihomogeneous elements. A basis example is the
polynomial ring
\[
\mathbb{C}[X_{0}....,X_{n},Y_{0},...,Y_{m}].
\]

The elements $X_{i}$ have bidegree ($0,1)$ and the $Y_{i}$ have bidegree ($1,0)$. Let $P$ be
a bihomogeneous polynomial, then the set
\[
N(P)=\left\{ (x,y)\in P^{n}(\mathbb{C})\times P^{m}(\mathbb{C});P(x,y)=0\right\}
\]

is well defined.

From now on let $r$ be even and put $\ell=r^2$ and $s=\ell/2$.
The two sets of variables have bidegrees
\[
\deg X[m]=\deg Y_a=(1,0),\qquad
\deg\widetilde X[m]=\deg\widetilde Y_a=(0,1).
\]
The Riemann indices $m$ belong to $\mathbb Z^{2g}$; the Mumford indices
$a$ belong to $\mathbb Z^g$. Evaluation is
\[
\begin{aligned}
X[m]&\mapsto\vartheta[m/r](\tau,0),&
\widetilde X[m]&\mapsto\vartheta[m/r](\tau,rz),\\
Y_a&\mapsto f_a^{(\ell)}(\tau,0),&
\widetilde Y_a&\mapsto f_a^{(\ell)}(\tau,z).
\end{aligned}
\]

\textbf{The Riemann ideal.} The ideal $\widetilde{\mathcal J}_g^{(r)}$
is generated by the following bihomogeneous polynomials.
For $m=(a,b)$, $n=(\alpha,\beta)$ with $m\equiv n\pmod r$, use
\[
\begin{aligned}
\mathrm{R1:}&\quad X[m]-X[-m],\\
\mathrm{R2:}&\quad X[n]-e^{2\pi i a'(\beta-b)/r^2}X[m],\\
\mathrm{R3:}&\quad\widetilde X[n]-e^{2\pi i a'(\beta-b)/r^2}\widetilde X[m].
\end{aligned}
\]
There is no relation $\widetilde X[m]=\widetilde X[-m]$: changing $m$ to
$-m$ also changes $z$ to $-z$.

Let $m_i=(a_i,b_i)\in\mathbb Z^{2g}$ have even sum and put
\[
\begin{aligned}
2n_1&=m_1+m_2+m_3+m_4,&2n_2&=m_1+m_2-m_3-m_4,\\
2n_3&=m_1-m_2+m_3-m_4,&2n_4&=m_1-m_2-m_3+m_4.
\end{aligned}
\]
For $\mu=(\mu^{(1)},\mu^{(2)})\in\{0,1\}^{2g}$ set
$c_\mu=\exp\bigl(-\pi i(a_1+a_2+a_3+a_4)'\mu^{(2)}/r\bigr)$.
The two further families are
\[
\begin{aligned}
\mathrm{R4:}\quad&2^g\prod_{i=1}^4X[n_i]
-\sum_\mu c_\mu\prod_{i=1}^4X[m_i+(r/2)\mu],\\
\mathrm{R5:}\quad&2^g\widetilde X[n_1]\widetilde X[n_2]X[n_3]X[n_4]\\
&-\sum_\mu c_\mu\widetilde X[m_1+(r/2)\mu]
\widetilde X[m_2+(r/2)\mu]X[m_3+(r/2)\mu]X[m_4+(r/2)\mu].
\end{aligned}
\]
Theorem II.1.6 with characteristics $m_i/r$ proves R4; specializing its
arguments to $(rz,rz,0,0)$ proves R5, since the Hadamard transformation
fixes this argument tuple. The bidegrees are $(4,0)$ and $(2,2)$.

\textbf{The Mumford ideal.} Write $G=(\mathbb Z/2\mathbb Z)^g$.
The ideal $\widetilde{\mathcal I}_g^{(\ell)}$ contains
\[
\mathrm{M1:}\ Y_a-Y_{-a},\qquad
\mathrm{M2:}\ Y_{a+\ell u}-Y_a,\qquad
\mathrm{M3:}\ \widetilde Y_{a+\ell u}-\widetilde Y_a
\quad(u\in\mathbb Z^g).
\]
For half-integral $x,y,u,v$ with the same residue modulo $\mathbb Z^g$,
define
\[
P_\mu(x,y)=Y_{x+y+s\mu}Y_{x-y+s\mu},\qquad
\widetilde P_\mu(x,y)=\widetilde Y_{x+y+s\mu}Y_{x-y+s\mu}.
\]
Every index here is integral. The remaining generators are
\[
\begin{aligned}
\mathrm{M4:}\quad&\sum_{\mu\in G}P_\mu(x,y)P_\mu(v,u)
-\sum_{\mu\in G}P_\mu(x,u)P_\mu(v,y),\\
\mathrm{M5:}\quad&\sum_{\mu\in G}\widetilde P_\mu(x,y)\widetilde P_\mu(v,u)
-\sum_{\mu\in G}\widetilde P_\mu(x,u)\widetilde P_\mu(v,y).
\end{aligned}
\]
M4 is Theorem 4.11. For M5 one retains the arguments $(z,0,z,0)$
in the corresponding addition-formula calculation. Equivalently, finite
Fourier transformation in $\mu$ gives the quadratic equations of Section 3,
with the untilded variables as coefficients. Both families have the stated
bidegrees, and no symmetry is imposed on the tilded variables.

The coordinate changes are, for $m=(a,b)$,
\[
\begin{aligned}
\widetilde\Psi(X[m])&=\sum_{\nu\in\{0,\ldots,r-1\}^g}
 e^{2\pi i(\nu'b/r+a'b/\ell)}Y_{a+r\nu},\\
\widetilde\Psi'(Y_a)&=r^{-g}\sum_{b\in\{0,\ldots,r-1\}^g}
 e^{-2\pi ia'b/\ell}X[a;b].
\end{aligned}
\]
The same formulas, with both variable symbols tilded, define their action
on $\widetilde X$ and $\widetilde Y$. They preserve the bigrading.

\phantomsection\label{stmt:V:5.1}
\textbf{5.1 Theorem.} We have
\[
\widetilde{\Psi }(\widetilde{\mathcal J}_{g}^{(r)})=\widetilde{\mathcal{I}}_{g}^{(\ell )},\widetilde{\Psi }^{\prime }(\widetilde{\mathcal{I}}_{g}^{(\ell )})=\widetilde{\mathcal J}_{g}^{(r)}.
\]

The induced homomorphisms
\[
\begin{aligned}
\widetilde\Psi:\mathbb C[\ldots X[m]\ldots\widetilde X[n]\ldots]/\widetilde{\mathcal J}_g^{(r)}
&\longrightarrow\mathbb C[\ldots Y_a\ldots\widetilde Y_b\ldots]/\widetilde{\mathcal I}_g^{(\ell)},\\
\widetilde\Psi':\mathbb C[\ldots Y_a\ldots\widetilde Y_b\ldots]/\widetilde{\mathcal I}_g^{(\ell)}
&\longrightarrow\mathbb C[\ldots X[m]\ldots\widetilde X[m]\ldots]/\widetilde{\mathcal J}_g^{(r)}
\end{aligned}
\]

are isomorphisms, inverse to each other.

\emph{Proof.} Apply the Fourier calculation of Theorem \hyperref[stmt:II:5.11]{II.5.11} separately
to the two types of variables. The identity
\[
\sum_{b\in(\mathbb Z/r\mathbb Z)^g}e^{2\pi ib'(u-v)/r}
=r^g\mathbf1_{u\equiv v\pmod r}
\]
shows that the two changes are inverse modulo R2--R3 and M2--M3.
The untilded symmetry and quartics correspond as in Theorem \hyperref[stmt:II:5.11]{II.5.11}.
For the mixed generators, retain the four argument labels in the same
calculation: the Riemann argument tuple is $(rz,rz,0,0)$, and the sum and
difference substitutions in the Mumford presentation give the two factors
with argument $z$ and two with argument $0$ in M5. The finite character
sum imposes the same parity condition as in the untilded calculation;
its phases and normalizing factors are unchanged. Consequently R5 maps
into the ideal generated by M5 and the trivial relations, and the inverse
calculation gives the reverse inclusion. This proves the two ideal
inclusions; invertibility modulo the trivial relations proves the claimed
isomorphisms.\hfill$\square$

\subsection*{Universal abelian variety}
\phantomsection\label{idx:211}

For the construction below assume that $A$ is a finitely generated
\emph{standard bigraded} algebra, generated by $A_{1,0}$ and $A_{0,1}$.
This holds for the quotients considered here. Choosing bases of these
spaces gives a surjective bigraded homomorphism
\[
\mathbb{C}[X_{0}....,X_{n},Y_{0},...,Y_{m}]\longrightarrow  A
\]

such that bihomogeneous elements are sent to bihomogeneous elements of the
same bidegree. The kernel of this homomorphism is then generated by finitely
many bihomogeneous elements. So we can define
\[
Biproj(A)=\{(x,y)\in P^{n}(\mathbb{C})\times P^{m}(\mathbb{C});P(x,y)=0
\]

for all bihomogeneous $P$ in the kernel $\}.$

Clearly this definition depends not only on the abstract algebra but on its
presentation. We allow this notations since one can show (similar to the case
of graded algebras) that this dependence is inessential.

\phantomsection\label{idx:3}
\phantomsection\label{idx:173}
In algebraic geometry the Segre embedding
\[
P^{n}(\mathbb{C})\times P^{m}(\mathbb{C})\longrightarrow  P^{(n+1)(m+1)- 1}(\mathbb{C}).
\]

is well known. It is induced by the map
\[
(x,y)\longmapsto(x_i y_j)_{0\le i\le n,\ 0\le j\le m}.
\]

It is known that it is injective. We associate to a bigraded algebra $A$ a simple
graded algebra
\[
A^{\sharp }=\bigoplus _{d}A_{d,d}.
\]

A presentation
\[
\mathbb{C}[X_{0}....,X_{n},Y_{0},...,Y_{m}]\longrightarrow  A
\]

induces a presentation
\[
\mathbb{C}[...X_{i}Y_{j}...]\longrightarrow  A^{\sharp }.
\]

We use this realization to define proj$(A^{\sharp })$. Then the Segre embedding induces
a bijection
\[
Biproj(A)\xrightarrow{\sim}  proj(A^{\sharp }).
\]

In this way the biprojective variety gets a structure as projective variety.

We want to study the algebra
\[
\widetilde{C}=\mathbb{C}[...Y_{a}...\widetilde{Y}_{b}...]/\widetilde{\mathcal{I}}_{g}^{(\ell )}.
\]

This is a finitely generated graded algebra. So we can investigate its Biproj.
There is a small point, since the defining polynomial ring is not finitely generated. Therefore we consider the restricition
\[
\mathbb C[Y_a,\widetilde Y_b:a,b\in\{0,\ldots,\ell-1\}^g] \longrightarrow  \widetilde{C}.
\]

Since this is still surjective, we can use it as presentation and define Biproj$(\widetilde{C})$
in this way. We recall the graded algebra
\[
C=\mathbb{C}[...Y_{a}...]/\mathcal{I}_{g}^{(\ell )}.
\]

We define proj$(C)$ also with the help of the presentation
\[
\mathbb C[Y_a:a\in\{0,\ldots,\ell-1\}^g] \longrightarrow  C.
\]

There is a natural homomorphism $C\to \widetilde{C}$ that induces in an obvious way
\[
Biproj(\widetilde{C})\to proj(C).
\]

Recall that we have an embedding
\[
\mathcal{H}_{g}/\Gamma _{g}[\ell ,2\ell ]\longrightarrow  proj(C).
\]

Let $\tau \in \mathcal{H}$ and $x$ its image in proj$(C)$. Recall that proj$(C)\subset P^{N}(\mathbb{C})$ where
$N=\ell^g-1$ and the coordinates of $x$ are $t_a=f_a^{(\ell)}(\tau,0)$. From
Theorem 3.2 we obtain the following result.

\phantomsection\label{stmt:V:5.2}
\textbf{5.2 Theorem.} The map
\[
Biproj(\widetilde{C})\longrightarrow  proj(C)
\]

\phantomsection\label{idx:158}
is a regular map with the following property. Let $x\in $ proj$(C)$ be a point that
belongs to a $\tau \in \mathcal{H}$. Then the fibre can be identified with the abelian variety
\[
X_{\tau }.
\]

To identify the fibre, specialize $Y_a$ to the theta null coordinates of
$x$. M5 becomes the system of quadratic equations of Section 3; its
Fourier-equivalent presentations generate the defining ideal by Theorem 3.2.
Hence the fibre is the embedded $X_\tau$. The assertion concerns this
interior locus, not boundary fibres.

This is the Mumford picture. The Riemann picture is
\[
\widetilde{D}=\mathbb{C}[...X[m]...\widetilde{X}[n]...]/\widetilde{\mathcal J}_{g}^{(r)}.
\]

and
\[
D=\mathbb{C}[...X[m]...]/\mathcal{J}_{g}^{(r)}.
\]

The natural inclusion induces
\[
Biproj(\widetilde{D})\longrightarrow  proj(D)
\]

with the same properties as in Theorem 5.2.

\phantomsection\label{stmt:V:5.3}
\textbf{5.3 Theorem.} (Equivalence of the Riemann and the Mumford picture in the case $\ell=r^2$.) There are natural commutative diagrams
\[
\xymatrix@C=22pt{\widetilde C\ar[r]&\widetilde D\\C\ar[r]\ar[u]&D\ar[u]}
\qquad
\xymatrix@C=22pt{\operatorname{Biproj}(\widetilde C)\ar[r]\ar[d]&\operatorname{Biproj}(\widetilde D)\ar[d]\\\operatorname{proj}(C)\ar[r]&\operatorname{proj}(D)}
\]
where the horizontal maps are isomorphisms.

What has this to do with the universal abelian variety? Roughly speaking, the universal abelian variety is the family of all abelian varieties of a fixed type. For every point
$\tau \in \mathcal{H}_{g}$ we considered the lattice $L_{\tau }$ = $\mathbb{Z}^{g}+\tau \mathbb{Z}^{g}\subset \mathbb{C}^{g}$ and its quotient $A_{\tau }$ = $\mathbb{C}^{g}/L_{\tau }$
which is a principally polarized abelian variety. The universal abelian variety over
$\mathcal{H}_{g}$ is the family of all these abelian varieties, It is defined as the quotient
\[
\mathcal{X}_{g}=(\mathcal{H}_{g}\times \mathbb{C}^{g})/\mathbb{Z}^{g}\times \mathbb{Z}^{g},
\]

where $\mathbb{Z}^{g}\times \mathbb{Z}^{g}$ acts by
\[
(\tau ,z)\mapsto  (\tau ,z+m+\tau n).
\]

The projection
\[
\pi :\mathcal{X}_{g}\longrightarrow  \mathcal{H}_{g}
\]

is induced by
\[
(\tau ,z)\mapsto  \tau .
\]

Its fiber over $\tau $ is
\[
\pi^{-1}(\tau)\cong \mathbb{C}^{g}/(\mathbb{Z}^{g}+\tau \mathbb{Z}^{g})=A_{\tau }.
\]

The action of the modular group Sp$(g,\mathbb{Z})$ on $\mathcal{H}_{g}$ lifts to the universal family via
\[
(\tau ,z)\mapsto  \left( (A\tau +B)(C\tau +D)^{- 1},(C\tau +D)^{\prime - 1}z\right).
\]

Passing to the quotient by the full symplectic group does \emph{not} give a
universal family of abelian varieties over the coarse moduli space.
The element $-I$ fixes $\tau$ and acts by $z\mapsto-z$; the generic fibre
of that quotient is therefore $A_\tau/\{\pm1\}$.

A universal abelian scheme exists after imposing full symplectic level
$N\ge3$, or over the moduli stack. Comparisons with the biprojective
construction must specify this moduli interpretation and the open locus
being considered. No assertion that boundary fibres are abelian varieties
is intended here.

\section{Graded algebras of modular forms}

\phantomsection\label{idx:22}
\phantomsection\label{idx:120}
In this section we make use of several results from commutative algebra. in particular the notion of a normal ring and the basic properties of normalization. These
results can be found in \cite{AM}. We formulate Igusa’s fundamental theorem on the normalization of the ring generated by theta nullwerte without proof and discuss some
examples.

\phantomsection\label{idx:83}
\phantomsection\label{idx:151}
Let $A$ be an integral graded algebra. One can associate two fields to $A$, the
quotient field $Q(A)$ and the homogeneous quotient field $K(A)\subset Q(A)$. The
latter consists of all quotients $f/g$ where $f,g$ are homogeneous elements of $A$
of the same degree. Clearly
\[
K(A)=K(A^{(d)}).
\]

Let $A$ be an integral domain and $Q(A)$ its quotient field. The normalization $\bar{A}$
of $A$ is the set of all elements of $Q(A)$ which are integral over $A$. This means
that they are zeros of polynomials in $A[X]$ with highest coefficient 1. Now
suppose that $A$ is graded. It can be shown that $\bar{A}$ is graded again. Its degree-$r$ part is
\[
\bar A_r=\{u\in\bar A:u\text{ is homogeneous of degree }r\}.
\]
A nonzero element of this set can be represented as $f/g$ with $f,g$
homogeneous in $A$ and $\deg f-\deg g=r$, but it must also be integral
over $A$. Arbitrary homogeneous fractions need not belong to $\bar A$.

\phantomsection\label{idx:81}
Let $A$ be an integral graded algebra. Let $f$ be a homogeneous element of
positive degree. Then one defines the homogeneous localization

$A_{(f)}$ = $\{a/f^{n}\in K(A)$; degree$(a)$ = degree$(f^{n})\}\subset K(A).$

\phantomsection\label{idx:82}
For a normal graded algebra the homogeneous localizations are normal; however, the converse is usually false.

For readers familiar with algebraic geometry we note that the homogeneous
localizations of a finitely generated integral graded algebra $A$ are normal if and
only if the projective variety proj$(A)$ is normal.

Let $\Gamma \subset \Gamma _{g}$ be a subgroup of finite index. We fix a multiplier system $v_0$ of
weight $r_0$ on $\Gamma $. We introduced the graded algebra (Theorem 4.2)
\[
A(\Gamma,r_0,v_0)=\bigoplus_{r=0}^\infty[\Gamma,rr_0,v_0^r].
\]

We now turn to the case $\Gamma _{g}[\ell ,2\ell ]$ for even $\ell $. The function $\vartheta [0](\ell \tau )$ is a modular
form of weight $1/2$ with respect to this group. We denote its multiplier system
by $v_{\ell,\vartheta}$. Products of $r$ such forms have multiplier
$v_{\ell,\vartheta}^{,r}$ and weight $r/2$, on the same group.
No equality with a multiplier at a different level is assumed.

We use the notation
\[
A_{g}(\ell ,2\ell ):=A(\Gamma _{g}[\ell ,2\ell ],1/2,v_{\ell ,\vartheta })=\bigoplus _{r=0}^{\infty }[\Gamma ,r/2,v_{\ell ,\vartheta }^{r}].
\]

We know that the space generated by the theta nullwerte $\vartheta \left[ \begin{matrix}a/\ell  \\ 0\end{matrix}\right](\ell \tau )$ for integral
$a$ (they depend only on $a$ mod $\ell )$ is contained in $A_{g}(\ell ,2\ell )$. Hence we may
consider the subring
\[
B(\ell ,2\ell )=\mathbb{C}\left[ ...\vartheta \left[ \begin{matrix}a/\ell  \\ 0\end{matrix}\right](\ell \tau )...\right].
\]

\phantomsection\label{stmt:V:6.1}
\textbf{6.1 Theorem.} The algebra $A_{g}(\ell ,2\ell )$ is the normalization of $B_{g}(\ell ,2\ell )$.

This theorem was first proved by Jun-Ichi Igusa in \cite{Ig4}, Theorem 5, in the
case where $\ell $ is a square, and for $\ell \ge $ 4 by Mumford. The most general version
(including abelian varieties with arbitrary polarization) can be found in Igusa’s
book \cite{Ig1}, Chapter V, Theorem 9. We will not provide the details of the proof
here; instead, we outline the method by which the result is established.

1. Step. It remains to show that $A$ is integral over $B$. This follows from a
result of Hilbert \cite{Hi}. It states the following.

Let $A$ be a finitely generated graded algebra and $B\subset A$ a finitely generated
graded subalgebra. Assume that for every point $a\in X$ = proj$(A)$ there exists a
homogeneous element $f\in B$ of positive degree such that $f(a)\ne0$. Then $A$ is integral over $B$.

A major problem arises in applying this result. In the case where $a$ is
in the image of $\mathcal{H}_{g}/\Gamma _{g}[\ell ,2\ell ]$, we can use the fact that the $\thc{a/\ell}{0}(\ell \tau )$ have
no common zero in $\mathcal{H}_{g}$. This follows from the fact that the $\vartheta [m]$, $m$ half
integral, have no common zero in $\mathcal{H}_{g}$. This shows that we have a natural
map $\mathcal{H}_{g}/\Gamma _{g}[2,4]\to $ proj$(A_{g}(2,4))$. We need this map to extend naturally to a
regular map
\[
proj(A_{g}(2,4))\longrightarrow  proj(B_{g}(2,4)).
\]

\phantomsection\label{idx:168}
For this one needs the theory of the Satake compactification, which relates the
boundary points to points in $\mathcal{H}_{\nu }$ , $\nu <g$. In this book we do not wish to treat
this subject.

2. Step. One has to show that the two algebras $A,B$ have the same quotient
field. In this application $B$ contains a nonzero element $t$ of degree one.
For every homogeneous $a\in A_d$, the quotient $a/t^d$ belongs to $K(A)$.
Thus $Q(A)=K(A)(t)$ and $Q(B)=K(B)(t)$, so equality $K(A)=K(B)$ suffices.
Without the common degree-one element that implication would not be valid.
For the degree-zero fields we use the following criterion.

\phantomsection\label{idx:154}
First we explain what it means that, for an arbitrary finitely generated
graded algebra $A$ that is an integral domain, the elements of the homogeneous
quotient field are rational functions. One says that $\varphi \in K(A)$ is defined at
a point $a\in X$ = proj$(A)$ if it can be written as $\varphi $ = $f/g$ with homogeneous
elements of the same degree such that $g(a)\ne $ 0. Then the value $\varphi (a)$ =
$f(a)/g(a)$ is independent of the chosen representation.

\phantomsection\label{idx:132}
A subfield $K\subset K(A)$ is called point separating if for any two different
points $a,b\in $ proj$(A)$ there exists an $f\in K$ that is defined at $a$ and $b$ and such
that $f(a)$ = 0 and $f(b)$ = 1. It is known that each point-separating subfield
$\mathbb{C}\subset K\subset K(A)$ agrees with $K(A)$.

That the field $K(B)\subset K(A)$ is point separating in this sense is, in the case
$\ell >$ 3, a consequence of Theorem 4.8. The case $\ell $ = 2 requires an additional
argument. In fact, the following theorem holds. The proof can be found in the
papers \cite{SM3}, \cite{SM4}, \cite{Ru1}.

\phantomsection\label{stmt:V:6.2}
\textbf{6.2 Theorem.} The map
\[
proj(A_{g}(2,4))\longrightarrow  proj(B_{g}(2,4))
\]

\phantomsection\label{idx:66}
is generic injective. It is biregular if and only if $g\le $ 3.

Generic injective means that there exists an open dense subset of proj$(A_{g}(2,4))$
such that the restriction of the map to this subset is injective. We will discuss
the cases $g\le $ 3 in Chapt. V, Sect. 2 in detail.

\phantomsection\label{idx:109}
The elements of $K(A_{g}(\ell ,2\ell ))$ are called modular functions with respect to
\[
\Gamma _{g}[\ell ,2\ell ].
\]

In Definition 4.9 we introduced the the ideal of the Mumford quartic relations $\mathcal{I}_{g}$ which is contained in kernel of this homomorphism.
\[
\mathbb{C}[...Y_{a}...]\longrightarrow  \mathbb{C}\left[ ...\vartheta \left[ \begin{matrix}a/\ell  \\ 0\end{matrix}\right](\ell \tau )...]...\right].
\]

\phantomsection\label{idx:51}
We denote the factor ring by
\[
C_{g}(\ell ,2\ell )=\mathbb{C}[...Y_{a}...]/\mathcal{I}_{g}.
\]

Thus we obtain the diagram
\[
C_{g}(\ell ,2\ell )\longrightarrow  B_{g}(\ell ,2\ell )\longrightarrow  A_{g}(\ell ,2\ell ).
\]

Not much is known about the algebra $C_{g}(\ell ,2\ell )$. The following result can be
found in \cite{SM3}.

\phantomsection\label{stmt:V:6.3}
\textbf{6.3 Theorem.} Assume that $\ell $ is not a power of 2. Then the projective variety
associated to $C_{g}(\ell ,2\ell )$ is not irreducible.

In the next chapter we will study this for small $g$ and $\ell $.
\chapter{Examples of modular varieties}

\section{The level (4,8)-case}

\phantomsection\label{idx:23}
\phantomsection\label{idx:96}
\phantomsection\label{idx:184}
We have to use some simple facts about Krull dimension (see \cite{AM}). Recall that the
Krull dimension dim$(A)$ of a commutative ring $A$ with unit is the supremum of all $n$
such that there exists a chain of pairwise distinct prime ideals
\[
\mathfrak{p}_{0}\subset \cdot \cdot \cdot \subset \mathfrak{p}_{n}.
\]

For finitely generated algebras over a field it is finite, and for the polynomial ring in
$n$ variables over a field it is $n$. The Krull dimension does not change under normalization. Let $f$ : $A\to B$ be a surjective homomorphism of finitely generated algebras
over a field. Assume that $A$ is an integral domain. Assume also that $f$ is not an
isomorphism. Then dim$(B)<$ dim$(A)$.

From the general theory of modular forms one knows that the Krull dimension of
an algebra $A(\Gamma ,r_{0},v_{0})$ is always 1 $+g(g+1)/2$.

In this section we will treat the case $\Gamma $ = $\Gamma _{g}[4,8]$, hence $l$ = 4 and $r$ = 2.
Recall

$B_{g}(4,8)$ = $\mathbb{C}[...\vartheta [m/2]...],m$ integral$.$

From Proposition \hyperref[stmt:II:5.3]{II.5.3} we know that
\[
B_{g}(4,8)=\mathbb{C}\left[ ...\vartheta \left[ \begin{matrix}a/4 \\ 0\end{matrix}\right]...\right],a\in \mathbb{Z}^{g}.
\]

But now we prefer to use the $\vartheta [m]$ as generators. We need the classical Riemann
quartic relations.

Recall the homomorphism
\[
\mathbb{C}[...X[m]...]\longrightarrow  B_{g}(4,8)(m\in \{ 0,1\} ^{2g}).
\]

Its kernel contains all $X[m]$, $m$ odd, and the Riemann quartic relations. Both
generate the ideal $\mathcal{J}_{g}$, and $C_{g}(4,8)$ is the factor ring,
\[
C_{g}(4,8)\longrightarrow  B_{g}(4,8)\longrightarrow  A_{g}(4,8).
\]

\phantomsection\label{stmt:VI:1.1}
\textbf{1.1 Theorem.} In the cases $g\le $ 2 we have
\[
C_{g}(4,8)\xrightarrow{\sim}  B_{g}(4,8)=A_{g}(4,8).
\]

\emph{Proof of Theorem 1.1.} In this section use binary theta notation
\[\theta\!\binom ab:=\vartheta\!\binom{a/2}{b/2},
\qquad a,b\in\{0,1\}^g.\]
Thus $X[a;b]$ maps to $\theta[a;b]$, not to the theta function with the
integral characteristic $(a,b)$.

\phantomsection\label{idx:93}
For $g=1$ there are three even characteristics $(0,0),(0,1),(1,0)$.
The Jacobi relation gives
\[J=X[0;0]^4-X[0;1]^4-X[1;0]^4.\]
The quotient
\[\mathbb C[X[0;0],X[0;1],X[1;0]]/(J)\]
is a normal integral domain of dimension two. For example, its projective
plane quartic is smooth, and the affine cone has only its vertex as a singular
point, of codimension two. The theta image has dimension two. The induced
surjection onto the theta ring is therefore injective as well. Normality and
the normalization theorem then identify the theta ring with the full modular
form ring. See also \cite{Fr1}, Theorem VI.6.3.

For genus two the ten even binary characteristics are the columns of
\[
(m_1,\ldots,m_{10})=\begin{pmatrix}
0&0&0&0&0&0&1&1&1&1\\
0&0&0&0&1&1&0&0&1&1\\
0&0&1&1&0&1&0&0&0&1\\
0&1&0&1&0&0&0&1&0&1
\end{pmatrix}.
\]
The relevant homomorphism is
\[\mathbb C[X_1,\ldots,X_{10}]
\longrightarrow\mathbb C[\vartheta[m_1/2],\ldots,\vartheta[m_{10}/2]],
\qquad X_i\longmapsto\vartheta[m_i/2].\]
The quartics displayed on the next page use this ordering. Igusa's result
identifies their quotient as a normal ring of dimension four, which gives
the genus-two assertion by the same dimension and normalization argument.

The following table contains the Riemann relations in Fay’s version (Theorem \hyperref[stmt:IV:4.2]{IV.4.2}).
\[
\begin{gathered}X_{6}^{2}X_{8}^{2}- X_{4}^{2}X_{9}^{2}+X_{1}^{2}X_{10}^{2},X_{5}^{2}X_{8}^{2}- X_{2}^{2}X_{9}^{2}+X_{3}^{2}X_{10}^{2},X_{7}^{4}- X_{8}^{4}- X_{9}^{4}+X_{10}^{4}, \\ X_{6}^{2}X_{7}^{2}- X_{3}^{2}X_{9}^{2}+X_{2}^{2}X_{10}^{2},X_{5}^{2}X_{7}^{2}- X_{1}^{2}X_{9}^{2}+X_{4}^{2}X_{10}^{2},X_{4}^{2}X_{7}^{2}- X_{3}^{2}X_{8}^{2}- X_{5}^{2}X_{10}^{2}, \\ X_{3}^{2}X_{7}^{2}- X_{4}^{2}X_{8}^{2}- X_{6}^{2}X_{9}^{2},X_{2}^{2}X_{7}^{2}- X_{1}^{2}X_{8}^{2}- X_{6}^{2}X_{10}^{2},X_{1}^{2}X_{7}^{2}- X_{2}^{2}X_{8}^{2}- X_{5}^{2}X_{9}^{2}, \\ X_{5}^{4}- X_{6}^{4}- X_{9}^{4}+X_{10}^{4},X_{4}^{2}X_{5}^{2}- X_{2}^{2}X_{6}^{2}- X_{7}^{2}X_{10}^{2},X_{3}^{2}X_{5}^{2}- X_{1}^{2}X_{6}^{2}- X_{8}^{2}X_{10}^{2}, \\ X_{2}^{2}X_{5}^{2}- X_{4}^{2}X_{6}^{2}- X_{8}^{2}X_{9}^{2},X_{1}^{2}X_{5}^{2}- X_{3}^{2}X_{6}^{2}- X_{7}^{2}X_{9}^{2},X_{3}^{4}- X_{4}^{4}- X_{6}^{4}+X_{10}^{4}, \\ X_{2}^{2}X_{3}^{2}- X_{1}^{2}X_{4}^{2}+X_{9}^{2}X_{10}^{2},X_{1}^{2}X_{3}^{2}- X_{2}^{2}X_{4}^{2}- X_{5}^{2}X_{6}^{2},X_{2}^{4}- X_{4}^{4}- X_{8}^{4}+X_{10}^{4}, \\ X_{1}^{2}X_{2}^{2}- X_{3}^{2}X_{4}^{2}- X_{7}^{2}X_{8}^{2},X_{1}^{4}- X_{4}^{4}- X_{6}^{4}- X_{8}^{4}- X_{9}^{4}+X_{10}^{4}.\end{gathered}
\]

All that one has to show is that the ring

$\mathbb{C}[...X[m]...]/$Riemann relations

is a normal ring of dimension 4. Igusa proved this in \cite{Ig3}. A different simple
proof can be given with the help of computer algebra. $\square $

We rephrase Theorem 1.1 in the following two theorems.

\phantomsection\label{stmt:VI:1.2}
\textbf{1.2 Theorem.} The ring of modular forms $A(\Gamma _{1}[4,8],1/2,v_{\vartheta })$ is generated by
the three theta nullwerte. The defining relation is Jacobi’s relation.

1.3 Theorem (Igusa). The ring $A(\Gamma _{2}[4,8],1/2,v_{\vartheta })$ is generated by the 10
theta nullwerte. The defining relations are the Riemann relations,
\[
C_{2}(4,8)\xrightarrow{\sim}  B_{2}(4,8)=A_{2}(4,8).
\]

The situation for the cases $g\ge $ 3 is not so easy. For example, it is unknown
whether
\[
C(4,8)\longrightarrow  B(4,8)
\]

is an isomorphism.

We collect some results for the general case without proofs.

\phantomsection\label{stmt:VI:1.4}
\textbf{1.4 Remark.} The ring $B_{g}(4,8)$ is not normal for $g\ge $ 3. Hence it differs from
$A_{g}(4,8)$ in this case.

A proof can be found in \cite{Ig5}. $\square $

Nevertheless the following weaker result is true.

\phantomsection\label{stmt:VI:1.5}
\textbf{1.5 Theorem.} In the case $g$ = 3 the homogeneous localizations of $B_{g}(4,8)$ are
normal. Hence the natural map
\[
proj(A_{g}(4,8))\longrightarrow  proj(B_{g}(4,8))
\]

is biregular.

For a proof we refer to \cite{FS3}. $\square $

For higher genus the following result is known \cite{Ig6}.

\phantomsection\label{idx:78}
\phantomsection\label{stmt:VI:1.6}
\textbf{1.6 Theorem.} The natural map
\[\operatorname{proj}(A_g(4,8))\longrightarrow\operatorname{proj}(B_g(4,8))\]
is bijective, hence homeomorphic, for all $g$, but not biregular for $g\ge6$
\cite{Ig6}.

\medskip\setcounter{section}{1}
\section{Graded algebras of modular forms, the (2,4)-case}

\phantomsection\label{idx:166}
The results below are due to Runge \cite{Ru1}, \cite{Ru2}. Put
\[f_a(\tau)=\thc{a/2}{0}(2\tau)
=\sum_{p\in\mathbb Z^g}e^{2\pi i\tau[p+a/2]},\qquad a\in\mathbb F_2^g.\]
These $2^g$ functions generate $B_g(2,4)$. They have the common multiplier
$v_\Theta=v_{2,\vartheta}$ on $\Gamma_g[2,4]$; its square is trivial.
Write
\[A_g(2,4)=\bigoplus_{k\in\mathbb Z}
[\Gamma_g[2,4],k/2,v_\Theta^k].\]
The normalization theorem identifies $A_g(2,4)$ as the normalization of
$B_g(2,4)$. We treat genera one, two and three in this section.

\phantomsection\label{stmt:VI:2.1}
\textbf{2.1 Lemma (low-genus form).} For $g\le3$, the kernel of
\[\mathbb C[Y_a:a\in\mathbb F_2^g]\longrightarrow B_g(2,4),
\qquad Y_a\longmapsto f_a,\]
is generated by elements of even degree.

\emph{Proof.} Theorems 2.2 and 2.4, whose proofs do not use this lemma,
show that the kernel is zero for $g\le2$ and principal of degree 16 for
$g=3$.\hfill$\square$

\emph{Scope.} No assertion for all genera is deduced here merely from
$\deg P$ being even: an even-degree polynomial in the $f_a$ need not be
invariant under $\tau\mapsto\tau+2S$. The earlier minimal-length argument
used that invalid inference. The low-genus statement is sufficient for
the results of this section.

\phantomsection\label{idx:114}
For an integral symmetric $S$ the transformation is
\[f_a(\tau+S)=i^{S[a]}f_a(\tau),\qquad
f_a(\tau+2S)=(-1)^{S[a]}f_a(\tau).\]
These factors act on every monomial, not just its total degree. For example,
in genus one $f_0f_1$ has degree two but changes sign under $\tau\mapsto\tau+2$.

\phantomsection\label{stmt:VI:2.2}
\textbf{2.2 Theorem.} For $g\le2$,
\[A_g(2,4)=\mathbb C[f_a:a\in\mathbb F_2^g],\]
and the homomorphism from the polynomial ring in the $2^g$ variables $Y_a$
is an isomorphism.

\emph{Proof.} For $g=1$ the polynomial ring in two variables and its theta
image have dimension two. Since the source is a domain, the kernel is zero.
The image is therefore normal and equals its normalization $A_1(2,4)$.
For $g=2$ the same argument uses four variables and dimension four.
\hfill$\square$

For $g=3$ the polynomial ring has dimension eight and the theta image has
dimension seven, so the kernel is nonzero. The degree-four Mumford relations
are identically zero in this case (Proposition \hyperref[stmt:IV:8.12]{IV.8.12}); a higher-degree
relation is required.

Use binary characteristic notation
$\theta[a;b]=\vartheta[a/2;b/2](\tau)$. Proposition \hyperref[stmt:II:3.3]{II.3.3} gives
\[
\theta[a;b]^2=\sum_{c\in\mathbb F_2^g}(-1)^{b'c}f_cf_{a+c},
\qquad
f_af_b=2^{-g}\sum_{c\in\mathbb F_2^g}(-1)^{a'c}\theta[a+b;c]^2.
\]
The first character depends on the lower characteristic $b$. These two
formulas are inverse finite Fourier transforms.

For genus three abbreviate products of binary-characteristic theta constants
and put
\[
\begin{aligned}
A&=\theta[000;000]\theta[000;001]\theta[000;010]\theta[000;011],\\
B&=\theta[100;000]\theta[100;001]\theta[100;010]\theta[100;011],\\
C&=\theta[000;111]\theta[000;110]\theta[000;101]\theta[000;100].
\end{aligned}
\]
A Riemann relation gives $A=B+C$, and consequently
\[A^4+B^4+C^4-2(A^2B^2+A^2C^2+B^2C^2)=0.\]

\phantomsection\label{stmt:VI:2.3}
\textbf{2.3 Remark.} Replacing each $\theta[a;b]^2$ by its quadratic
expression in the $f_a$ produces a homogeneous polynomial $R$ of degree 16
in eight variables whose theta evaluation is zero. The polynomial is large,
but can be treated exactly by computer algebra.

\phantomsection\label{stmt:VI:2.4}
\textbf{2.4 Theorem (Runge).} The ring
\[A(\Gamma_3[2,4],1/2,v_\Theta)\]
is generated by the eight $f_a$ and has the single defining relation $R$
of degree 16.

For the defining-equations and normality result see \cite{Ru2} and \cite{FH}. In
particular the hypersurface defined by $R$ has dimension seven and singular
locus of dimension five. The resulting normal ring is identified with the
modular form ring by the normalization theorem. The level is $(2,4)$,
not $(4,8)$.

\medskip The next section combines the ordinary theta constants with these
second-order theta constants. Throughout, an index in $\mathbb F_2^{2g}$
for $\theta$ means a half-integral characteristic in the notation of Chapter I;
an index for $f_a$ belongs to $\mathbb F_2^g$.

\setcounter{section}{2}
\section{Graded algebras of modular forms, the (2,4,8)-case}

Write $\theta[m]=\vartheta[m/2]$ for binary characteristics
$m\in\mathbb F_2^{2g}$. The algebra considered here is
\[B_g(2,4,8)=\mathbb C[\theta[m],f_a:
 m\in\mathbb F_2^{2g},\ a\in\mathbb F_2^g].\]
Both families are modular on $\Gamma_g[4,8]$, with multipliers
$v_\vartheta$ and $v_\Theta$. Their squares are trivial on this group, so
$\chi=v_\vartheta/v_\Theta$ is a character with values in $\{\pm1\}$.
It is also the multiplier of the product
\[
\vartheta[0](\tau)\vartheta[0](2\tau)
=\sum_{G\in\mathbb Z^{2\times g}}
 e^{\pi i\operatorname{tr}(S[G]\tau)},\qquad
 S=\begin{pmatrix}1&0\\0&2\end{pmatrix}.
\]
By \cite{Fr2}, Proposition II.7.1(2), this multiplier on $\Gamma_g[4,8]$ is
\[v_S(\sigma)=\operatorname{sgn}(\det D)
\left(\frac{-2}{|\det D|}\right).\]
Set $d=\det D$. Since $d\equiv1\pmod4$, the Jacobi symbol satisfies
\[\left(\frac{-1}{|d|}\right)=(-1)^{(|d|-1)/2}=\operatorname{sgn}(d).\]
Therefore
\[v_S(\sigma)=\left(\frac2{|d|}\right)=(-1)^{(d-1)/4}.\]

\phantomsection\label{stmt:VI:3.1}
\textbf{3.1 Lemma.} The character is
\[\chi(\sigma)=(-1)^{(\det D-1)/4},\qquad\sigma\in\Gamma_g[4,8],\]
and is nontrivial.

\emph{Proof.} In genus one take
$\sigma=\left(\begin{smallmatrix}5&8\\8&13\end{smallmatrix}\right)$,
whose determinant is one and whose character is $-1$. Embed this matrix
in one symplectic coordinate pair for higher genus.\hfill$\square$

Within $\Gamma_g[4,8]$, the condition $\det D\equiv1\pmod8$ is equivalent
to $\operatorname{tr}(D-E)\equiv0\pmod8$.

\phantomsection\label{stmt:VI:3.2}
\textbf{3.2 Definition.} The group $\Gamma_g[2,4,8]$ is the index-two
subgroup of $\Gamma_g[4,8]$ defined by
$\operatorname{tr}(D-E)\equiv0\pmod8$, equivalently the kernel of $\chi$.
Put
\[A_g(2,4,8)=\bigoplus_{k\in\mathbb Z}
[\Gamma_g[2,4,8],k/2,v_\vartheta^k].\]
Then $B_g(2,4,8)\subseteq A_g(2,4,8)$.

\phantomsection\label{stmt:VI:3.3}
\textbf{3.3 Theorem.} The algebra $A_g(2,4,8)$ is the normalization of
$B_g(2,4,8)$. The argument is the normalization argument of Theorem \hyperref[stmt:V:6.1]{V.6.1}.

Now let $g=2$. Order the binary theta constants by
\[
\begin{array}{lllll}
\theta_1=\theta[00;00],&\theta_2=\theta[00;01],&\theta_3=\theta[00;10],&
\theta_4=\theta[00;11],&\theta_5=\theta[01;00],\\
\theta_6=\theta[01;10],&\theta_7=\theta[10;00],&\theta_8=\theta[10;01],&
\theta_9=\theta[11;00],&\theta_{10}=\theta[11;11].
\end{array}
\]
Use $f_0=f_{00}$, $f_1=f_{01}$, $f_2=f_{10}$, $f_3=f_{11}$, where
$f_a(\tau)=\vartheta[a/2;0](2\tau)$. The duplication formulas give
\[
\begin{aligned}
\theta_1^2&=f_0^2+f_1^2+f_2^2+f_3^2,&
\theta_2^2&=f_0^2-f_1^2+f_2^2-f_3^2,\\
\theta_3^2&=f_0^2+f_1^2-f_2^2-f_3^2,&
\theta_4^2&=f_0^2-f_1^2-f_2^2+f_3^2,\\
\theta_5^2&=2f_1f_0+2f_3f_2,&\theta_6^2&=2f_1f_0-2f_3f_2,\\
\theta_7^2&=2f_2f_0+2f_3f_1,&\theta_8^2&=2f_2f_0-2f_3f_1,\\
\theta_9^2&=2f_3f_0+2f_2f_1,&\theta_{10}^2&=2f_3f_0-2f_2f_1.
\end{aligned}
\]
Consider the natural homomorphism
\[\mathbb C[X_1,\ldots,X_{10},F_0,\ldots,F_3]\longrightarrow B_2(2,4,8),
\qquad X_i\mapsto\theta_i,\quad F_j\mapsto f_j.\]

The kernel contains 10 polynomials such as
\[
X_{1}^{2}- F_{0}^{2}- F_{1}^{2}- F_{2}^{2}- F_{3}^{2},...,
\]

which express the above relations and generate an ideal $\mathfrak{A}$. This ideal is easy
to describe. One verifies, for example by computer algebra, that the quotient
\[
\mathbb{C}[X_{1},...,X_{10},F_{0},...,F_{3}]/\mathfrak{A}
\]

is an integral domain of Krull dimension 4. The same holds for $B_{2}(2,4,8)$,
since $A_{2}(2,4,8)$ is an integral extension of $B_{2}(2,4,8)$ with the same property.
Hence the natural homomorphism
\[
\mathbb{C}[X_{1},...,X_{10},F_{0},...,F_{3}]/\mathfrak{A}\xrightarrow{\sim}  B_{2}(2,4,8)
\]

is an isomorphism. One further verifies, again by computer algebra, that the
ring on the left-hand side is normal. Consequently, $B_{2}(2,4,8)$ is normal. We
obtain the following result.

\phantomsection\label{stmt:VI:3.4}
\textbf{3.4 Theorem.} The algebra $A_{2}(2,4,8)$ is generated by the 14 functions
\[
\vartheta \left[ \begin{matrix}a \\ b\end{matrix}\right],f_{a}.
\]

The defining relations are the 10 quadratic relations above.
\section{Siegel Calabi-Yau manifolds}

It can happen that a Siegel modular variety $\mathcal{H}_{g}/\Gamma $ is of Calabi–Yau type, that is, that
it is birationally equivalent to a projective Calabi–Yau manifold. In this section we
describe examples. We omit detailed proofs; these can be found in \cite{FS1}, \cite{FS2}.

\phantomsection\label{idx:156}
We need a little more algebraic geometry, which we keep as elementary as
possible. A good reference is the book \cite{Sh}. Remember that a quasiprojective
variety is a pair $(X,P^{n}(\mathbb{C}))$ where $X$ is a subset of $P^{n}(\mathbb{C})$ that can be defined
by finitely many polynomial equalities and inequalities. On a quasiprojective
variety one can define the notion of a regular function $f$ : $X\to \mathbb{C}$. This
means that for each point $a\in X$ one can find two homogeneous polynomials
$P,Q\in \mathbb{C}[X_{0},...,X_{n}]$ of the same degree such that $Q(a)\ne $ 0 and such that
$f(x)$ = $P(x)/Q(x)$ in a small neighborhood of $a\in X$. In a similar way the
notion of a regular map $f$ : $X\to Y$ between quasiprojective varieties can be
defined. So one can talk about the category of quasiprojective varieties.

Remember that we already explained what it means that a subset $Y$ of
a complex manifold $X$ is smooth. Topologically, a smooth subset is locally

closed, i.e. closed in an open subset of $X$. A smooth subset carries a natural
structure as a complex manifold.

A quasiprojective variety $X\subset P^{n}(\mathbb{C})$ is called smooth if it is smooth in
the sense of complex manifolds. Hence each smooth quasiprojective variety
carries a structure as a complex manifold. Regular maps between smooth
quasiprojective varieties are holomorphic in the sense of complex manifolds.

\phantomsection\label{idx:179}
A compact complex manifold $X$ is called projective if it is biholomorphically
equivalent to a smooth projective variety. This means that there exists a map
$j$ : $X\to P^{n}(\mathbb{C})$, $n$ suitable, such that it is biholomorphic onto a smooth
projective variety. A subset $Y$ of $X$ is called a projective subset if it is so in
$P^{n}(\mathbb{C})$. One knows that this is independent of the choice of $j$. It is helpful to
have the theorem of Chow in mind. It says (see, for example, \cite{Sh}, Chapt. I,
Sect. 5):

1) Let $X$ be a compact complex manifold and $f$ : $X\to P^{n}(\mathbb{C})$ a holomorphic
map. Then the image is projective algebraic.

2) Let $X\subset P^{n}(\mathbb{C})$, $Y\subset P^{m}(\mathbb{C})$ be smooth projective varieties. Then every
holomorphic map $f$ : $X\to Y$ is regular.

\phantomsection\label{idx:73}
\phantomsection\label{idx:192}
We explain the notion of a smooth compactification of a smooth quasiprojective variety $X\subset P^{n}(\mathbb{C})$. This is a smooth projective variety $\bar{X}\subset P^{N}(\mathbb{C})$ (in
a possibly different projective space) together with a map $j$ : $X\to \bar{X}$ such that
its image is quasiprojective, open, and dense in $\bar{X}$ and such that $X\to j(X)$ is
biregular.\footnote{A deep theorem of Hironaka states that a smooth compactification always exists.}

Finally we explain when two quasiprojective varieties $X,Y$ are birationally
equivalent. This means that there exist open and dense quasiprojective subsets
$U\subset X$ and $V\subset Y$ and a biregular map $U\to V$ .

In this section we will also use the notion of an alternating holomorphic
differential form of degree $p$ on a complex manifold $X$. We denote the space of
such forms by $\Omega^p(X)$.

We introduce the notion of a Calabi-Yau manifold.

\phantomsection\label{stmt:VI:4.5}
\textbf{4.5 Definition.} A connected complex manifold of dimension $n$ is a Calabi-Yau
manifold if the following conditions hold.

1) $X$ is projective.
2) $\Omega^p(X)$ = 0 for 0 $<p<n$.
3) There exists an element in $\Omega^n(X)$ without zeros.

For $p$ = $0,n$ the space $\Omega^p(X)$ then is one-dimensional.

\phantomsection\label{idx:19}
The above definition agrees with a commonly used algebraic-geometric characterization of Calabi–Yau manifolds, in which the triviality of the canonical
bundle is expressed by the existence of a nowhere vanishing holomorphic volume form, together with suitable vanishing conditions for the cohomology.

Examples of Calabi-Yau manifolds

Dimension 1. The Calabi-Yau manifolds of dimension 1 are exactly the complex
tori $\mathbb{C}/L$.

Dimension 2. The Calabi-Yau manifolds of dimension 2 are the K3-surfaces.

\phantomsection\label{idx:21}
Now we consider a subgroup $\Gamma \subset $ Sp$(g,\mathbb{R})$ that is commensurable with $\Gamma _{g}$. This
means that $\Gamma \cap \Gamma _{g}$ has finite index in both subgroups. This is true if $\Gamma \subset \Gamma _{g}$ is
a subgroup of finite index. Although we could restrict to this case, one should
not \qquad\text{for }get the more general case. In that case we proved that $\mathcal{H}_{g}/\Gamma $ carries
the structure of a quasiprojective variety. We take this for granted in the more
general case. (The proof is the same.)

\phantomsection\label{stmt:VI:4.6}
\textbf{4.6 Definition.} Let $\Gamma \subset $ Sp$(n,\mathbb{R})$ be commensurable with the Siegel modular
group. One calls $\Gamma $ of Calabi-Yau type if $\mathcal{H}_{g}/\Gamma $ is birationally equivalent to a
Calabi-Yau manifold.

We call two $\Gamma _{1},\Gamma _{2}$ conjugate if they are conjugate inside Sp$(g,\mathbb{R})$. Then the
quotients $\mathcal{H}_{g}/\Gamma _{i}$ are biregular. A very bold conjecture states that for each $g$
there exist only finitely many conjugacy classes of groups $\Gamma $ that are of CalabiYau type. The case $g$ = 1 is known \cite{Ta}.

\phantomsection\label{idx:74}
\phantomsection\label{idx:76}
We conclude with some hints concerning the classification of Calabi-Yau
manifolds. For this we have to make use of the Hodge numbers
\[
h^{pq}=\operatorname{dim}H^{p}(X,\Omega ^{q}),p,q\le n.
\]

\phantomsection\label{idx:33}
\phantomsection\label{idx:75}
One can visualize them in the Hodge diamond
\[
\begin{array}{ccccccc}&&&h^{00}\\&&h^{01}&&h^{10}\\&h^{02}&&h^{11}&&h^{20}\\h^{03}&&h^{12}&&h^{21}&&h^{30}\\&h^{13}&&h^{22}&&h^{31}\\&&h^{23}&&h^{32}\\&&&h^{33}\end{array}
\]

\phantomsection\label{idx:77}
It is known from Hodge theory that
\[
h^{p,q}=h^{q,p}=h^{n- p,n- q}.
\]

This says that the Hodge diamond has a horizontal and a vertical symmetry.
One always has $h^{00}$ = $h^{nn}$ = 1. The Hodge diamond of a one-dimensional complex torus is
\[
\begin{array}{ccc}&1\\1&&1\\&1\end{array}
\]

The Hodge diamond of a K3-surface is known to be

\[
\begin{array}{ccccc}&&1\\&0&&0\\1&&20&&1\\&0&&0\\&&1\end{array}
\]

\phantomsection\label{idx:203}
The Hodge diamond of a Calabi-Yau threefold is

\[
\begin{array}{ccccccc}&&&1\\&&0&&0\\&0&&h^{11}&&0\\1&&h^{12}&&h^{12}&&1\\&0&&h^{11}&&0\\&&0&&0\\&&&1\end{array}
\]

Hence there are two open parameters\footnote{They have geometric meaning, $h^{11}$ is the rank of the Picard group and $h^{12}$ is the number of moduli.} Both numbers are non-negative.

It has been conjectured that only finitely many $(h^{11},h^{12})$ occur.

Examples of modular groups of Calabi-Yau type

Remember that there is an action of $\Gamma _{2}$ on the 6 odd theta characteristics. This
gives a homomorphism
\[
\Gamma _{2}\longrightarrow  S_{6}
\]

where $S_{6}$ is the permutation group of 6 elements. It is easy to check that this
homomorphism is surjective. We know that $\Gamma _{2}[2]$ is contained in the kernel
of this homomorphism. The index of $\Gamma _{2}[2]$ in $\Gamma _{2}$ is 720 (Lemma \hyperref[stmt:VII:2.1]{VII.2.1}), the
same as the order of $S_{6}$. Hence we have an isomorphism
\[
\Gamma _{2}/\Gamma _{2}[2]\xrightarrow{\sim}  S_{6}.
\]

The sign character of $S_{6}$ induces a character
\[
\chi _{1}:\Gamma _{2}\longrightarrow  \mathbb{C}^{\ast }.
\]

\phantomsection\label{idx:71}
We have to introduce some more congruence groups, so-called Hecke groups.
\[
\Gamma _{g,0}[q]:=\left\{ M\in \Gamma _{g};C\equiv 0\bmod q\right\}
\]

and their theta variant
\[
\Gamma _{g,0,\vartheta }[q]:=\left\{ M\in \Gamma _{g,0}[q];(A^{\prime }C)_{0}/q\equiv 0\bmod 2\right\}.
\]

We restrict the character $\chi _{1}$:
\[
\chi _{1}:\Gamma _{2,0}[2]\longrightarrow  \{ \pm 1\} .
\]

There is another character on this group,
\[
\chi _{2}:\Gamma _{2,0}[2]\longrightarrow  \{ \pm 1\} .
\]

It is defined by

\[
\chi_2(\sigma)=(-1)^{\alpha+\beta+\gamma}\quad\text{where }CD'=2\begin{pmatrix}\alpha&\beta\\\beta&\gamma\end{pmatrix}.
\]

Both characters are quadratic. We are interested in the product
\[
\chi =\chi _{1}\chi _{2}:\Gamma _{2,0}[2]\longrightarrow  \{ \pm 1\} .
\]

We consider the matrix
\[
J=\begin{pmatrix}0&E/\sqrt2\\-\sqrt2E&0\end{pmatrix}.
\]

It is in the normalizer of $\Gamma _{2,0}[2]$, and its square is the negative unit matrix. It
follows that
\[
\widehat{\Gamma }_{2,0}[2]:=\Gamma _{2,0}[2]\cup J\Gamma _{2,0}[2]
\]

\phantomsection\label{idx:60}
is a group extension (a so-called Fricke extension). It contains $\Gamma _{2,0}[2]$ as a
subgroup of index two. There is a second subgroup of index two. First one can
show that the character $\chi $ extends to a character
\[
\chi :\widehat{\Gamma }_{2,0}[2]\longrightarrow  \mathbb{C}^{\ast }
\]

by $\chi (J)$ = 1. The kernel of this character is another subgroup of index two,
\[
\widehat{\Gamma }_{2,0}[2]_{\chi }\subset \widehat{\Gamma }_{2,0}[2].
\]

Actually this is a group of Calabi-Yau type. But there is still a better result. To
formulate it, we have to introduce a certain group $\Gamma _{0}\subset \widehat{\Gamma }_{2,0}[2]_{\chi }$. Its definition
is somewhat tedious.

\phantomsection\label{stmt:VI:4.7}
\textbf{4.7 Definition.} The group $\Gamma ^{\prime \prime }$ is generated by $\Gamma _{2,0,\vartheta }[4]\cap \Gamma _{2}[2,4]$ and by the
two elements
\[
\left( \begin{matrix}1 & 0 & 2 & 0 \\ 0 & 1 & 0 & 0 \\ 0 & 0 & 1 & 0 \\ 0 & 4 & 0 & 1\end{matrix}\right),\left( \begin{matrix}1 & 0 & 0 & 0 \\ 0 & 1 & 0 & 2 \\ 4 & 0 & 1 & 0 \\ 0 & 0 & 0 & 1\end{matrix}\right).
\]

One can show that
\[
\Gamma _{2,0,\vartheta }[4]\cap \Gamma _{2}[2,4]\subset \Gamma ^{\prime \prime }\subset \Gamma _{2,0}[4]\cap \Gamma _{2}[2]
\]

where both indices are 4. The basic result of \cite{FS2} is the following theorem.

\phantomsection\label{idx:12}
\phantomsection\label{idx:13}
\phantomsection\label{stmt:VI:4.8}
\textbf{4.8 Theorem.} The group $\Gamma ^{\prime \prime }$ is a subgroup of $\widehat{\Gamma }_{2,0}[2]_\chi$ of index $2^9\cdot3$. Each group between these two groups is of Calabi--Yau type; see \cite{FS2}, Corollary 8.4.

\phantomsection\label{idx:164}
The Hodge numbers for $\Gamma ^{\prime \prime }$ are $(h^{1,1},h^{1,2})$ = (4$0,0)$. So this gives a rigid
Calabi-Yau manifold. (Rigid means $h^{1,2}$ = 0.) There is an interesting subgroup
$\Gamma ^{\prime }\subset \Gamma ^{\prime \prime }$. It is defined as
\[
\Gamma ^{\prime }=\left\{ M\in \Gamma _{2}[2,4]\cap \Gamma _{2,0,\vartheta }[4];\operatorname{det}D\equiv \pm 1\bmod 8\right\}.
\]

Not all groups between $\Gamma ^{\prime }$ and $\Gamma ^{\prime \prime }$ are of Calabi-Yau type. But there are several
examples where this is the case. A basic example is the group $\Gamma ^{\prime }$ itself. The
Hodge numbers are (3$2,0)$.

We treat the group $\Gamma ^{\prime }$ in more detail. The algebra of modular forms
\[
A(\Gamma ^{\prime }):=\bigoplus [\Gamma ^{\prime },r/2,v_{\vartheta }^{r}]
\]

has been determined \cite{GN}, \cite{FS2}.

\phantomsection\label{stmt:VI:4.9}
\textbf{4.9 Theorem.} The algebra $A(\Gamma ^{\prime })$ is generated by 8 theta nullwerte
\[
\begin{gathered}
\thc{00}{00}(Z),\quad\thc{00}{10}(Z),\quad\thc{00}{01}(Z),\quad\thc{00}{11}(Z),\\
\thc{00}{00}(2Z),\quad\thc{10}{00}(2Z),\quad\thc{01}{00}(2Z),\quad\thc{11}{00}(2Z).
\end{gathered}
\]

If we denote them by $Y_{0},...,Y_{3},X_{0},...,X_{3}$, then
\[
\begin{gathered}Y_{0}^{2}=X_{0}^{2}+X_{1}^{2}+X_{2}^{2}+X_{3}^{2}, \\ Y_{1}^{2}=X_{0}^{2}- X_{1}^{2}+X_{2}^{2}- X_{3}^{2}, \\ Y_{2}^{2}=X_{0}^{2}+X_{1}^{2}- X_{2}^{2}- X_{3}^{2}, \\ Y_{3}^{2}=X_{0}^{2}- X_{1}^{2}- X_{2}^{2}+X_{3}^{2}\end{gathered}
\]

These are the defining relations.

We denote the projective variety in $P^{7}(\mathbb{C})$ that is generated by these equations
by $\mathcal{X}$ .

\phantomsection\label{stmt:VI:4.10}
\textbf{4.10 Theorem.} The graded algebra $A(\Gamma ^{\prime })$ and its generators of weight $1/2$
induce a biregular map
\[
proj(A(\Gamma ^{\prime }))\xrightarrow{\sim}  \mathcal{X}.
\]

The group $\Gamma _{2,0}[2]$ is generated by matrices of the form
\[
\begin{pmatrix}E&S\\0&E\end{pmatrix},\quad
\begin{pmatrix}U'&0\\0&U^{-1}\end{pmatrix},\quad
\begin{pmatrix}E&0\\2S&E\end{pmatrix}\qquad(S=S'\text{ integral}).
\]

Let $M\in\widehat\Gamma_{2,0}[2]$. For $f\in[\Gamma',1/2,v_\vartheta]$ we set
\[
f|M(Z)=\bigl(\sqrt{\det(CZ+D)}\bigr)^{-1}f(MZ).
\]

The map $f\mapsto  f| M$ is an automorphism $\varphi _{M}$ of the 8-dimensional space spanned
by the 8 generators of [$\Gamma ^{\prime },1/2,v_{\vartheta }]$. Actually only the pair $\pm \varphi _{M}$ is well-defined;
the sign depends on the choice of the square root. Since the 8 generators are
linearly independent, they induce automorphisms of the vector space generated
by $Y_{0},...,X_{3}$ (also determined up to sign). We encode such an automorphism
by the action on the generators,
\[
(Y_{0},...,X_{3})\longrightarrow  (L_{0},...,L_{7}).
\]

Using standard theta transformation formulas we can compute these automorphisms for the generators. It is sufficient to take the following four.

\[
\begin{array}{c|l}
\text{matrix}&\text{corresponding transformation}\\[5pt]
\begin{pmatrix}U'&0\\0&U^{-1}\end{pmatrix},\ U=\begin{pmatrix}1&1\\0&1\end{pmatrix}
 &(Y_0,Y_1,Y_3,Y_2,X_0,X_3,X_2,X_1)\\[12pt]
\begin{pmatrix}U^t&0\\0&U^{-1}\end{pmatrix},\ U=\begin{pmatrix}1&0\\1&1\end{pmatrix}
 &(Y_0,Y_3,Y_2,Y_1,X_0,X_1,X_3,X_2)\\[12pt]
\begin{pmatrix}E&0\\S&E\end{pmatrix},\ S=\begin{pmatrix}2&0\\0&0\end{pmatrix}
 &(Y_0,-iY_1,Y_2,-iY_3,X_1,X_0,X_3,X_2)\\[12pt]
J\ \text{(Fricke involution)}&\sqrt2\,(X_0,X_1,X_2,X_3,Y_0/2,Y_1/2,Y_2/2,Y_3/2)
\end{array}
\]

\phantomsection\label{stmt:VI:4.11}
\textbf{4.11 Lemma.} The group $\Gamma'$ is normal in $\widehat\Gamma_{2,0}[2]$. The group $\mathcal{G}$ generated by
the transformations $\pm \varphi _{M}$ , $M\in \widehat{\Gamma }_{2,0}[2]$, is already generated by the above four
transformations. It has order 98 304 = $2^{15}\cdot 3$. The map $M\mapsto  \pm \varphi _{M}$ defines a
homomorphism
\[
\widehat{\Gamma }_{2,0}[2]\longrightarrow  \mathcal{G}/\pm .
\]

The group $\mathcal{G}$ contains the subgroup $\mathcal{Z}$ of order 4 which is generated by multiplication with i. The above homomorphism induces an isomorphism

$\widehat{\Gamma }_{2,0}[2]/\Gamma'\xrightarrow{\sim}  \mathcal{G}/\mathcal{Z}$ (order 24 576 = $2^{13}\cdot 3).$

Proof. The theta transformation formulas identify the kernel of the
projective action on $\mathcal X$ with $\Gamma'$; this kernel
calculation, including the indices, is given in \cite{FS2}, Section 3.
Normality follows from the kernel description. The four displayed
transformations generate the image, and comparison of the indices gives
the stated orders. $\square $

So we see that the groups between $\Gamma ^{\prime }$ and $\widehat{\Gamma }_{2,0}[2]$ are in one-to-one correspondence with the groups $G$,
\[
\mathcal{Z}\subset G\subset \mathcal{G}.
\]

Since $G$ is a finite group, the quotient $\mathcal{X}/G$ carries a natural structure as
a projective variety. If $\Gamma $ is the corresponding modular group, we have that
proj$(A(\Gamma ))$ and $\mathcal{X}/G$ are biregularly equivalent. Hence the problem has been
transformed to finding groups such that $\mathcal X/G$ is birationally equivalent to a
Calabi--Yau manifold. A first restriction for $G$ comes from the holomorphic
three-form on the Calabi-Yau threefold. One can show that on $\mathcal{X}$ it corresponds
to
\[
\frac{X_{2}^{4}}{Y_{0}Y_{1}Y_{2}Y_{3}}d(X_{0}/X_{2})\wedge d(X_{1}/X_{2})\wedge d(X_{3}/X_{2}).
\]

This is a holomorphic three-form on the non-singular locus of $\mathcal{X}$ . A Calabi-Yau
model for $G$ can exist only if this three-form is invariant under $G$. One can
show that there exists a largest subgroup $\mathcal{H}\subset \mathcal{G}$ with this property, and it has
index two in $\mathcal{G}$. More precisely, the following holds.

\phantomsection\label{stmt:VI:4.12}
\textbf{4.12 Proposition.} The group generated by
\[
U_{1}U_{2},U_{1}T,U_{2}T,J
\]

is a subgroup of index two of $\mathcal{G}$. It leaves the holomorphic three-form invariant.
It also contains $\mathcal{Z}$, and $\mathcal{H}/\mathcal{Z}$ is a group of order 12 288 = $2^{12}\cdot $ 3. There are
4 117 conjugacy classes of subgroups of $\mathcal{H}/\mathcal{Z}$.

In the paper \cite{FS1} several examples were found, and Hodge numbers were
computed. Actually, we found 786 groups among the 4 117 cases which have a
Calabi-Yau model. The Hodge pairs $(h^{11},h^{1,2})$ which we found are
\[
\begin{gathered}(4,0),(6,2),(8,0),(7,3),(8,2),(10,0),(9,2),(10,2),(13,0),(12,2),(14,0),(14,1), \\ (12,4),(15,1),(16,0),(15,2),(14,4),(16,2),(19,0),(12,8),(14,6),(18,2),(20,0), \\ (22,0),(16,8),(20,4),(22,2),(26,0),(26,1),(28,0),(32,0),(34,0),(40,0),(44,0), \\ (70,0)\end{gathered}
\]

\section{Schottky relations}
\phantomsection\label{idx:170}

We construct a certain subset $\mathcal{S}_{g}$ of $\mathcal{H}_{g}$. We will explain its geometric meaning
at the end of this section. We recall from Chap. II, Sect. 1 the notation
\[
\iota :\mathbb{F}_{2}\longrightarrow  (1/2)\mathbb{Z},0_{\mathbb{F}_{2}}\mapsto  0_{\mathbb{Q}},1_{\mathbb{F}_{2}}\mapsto  1/2\in \mathbb{Q}.
\]

We extend it to vectors componentwise. Remember that we originally introduced theta functions $\vartheta [m]$ for arbitrary complex characteristics. We then
introduced theta functions for $m\in \mathbb{F}_{2}^{2g}$. They are related as
\[
\vartheta [m]=\vartheta [\iota (m)].
\]

Let $m$ = $\left( \begin{matrix}a \\ b\end{matrix}\right)$ be an integral 2 $\times g$ matrix with entries in $\mathbb{C}$ or $\mathbb{F}_{2}$. So $a,b$ are
rows of length $g$. We will also use the notation
\[
\vartheta \left[ \begin{matrix}a_{1}...a_{g} \\ b_{1}...b_{g}\end{matrix}\right]=\vartheta \left[ \begin{matrix}a^{\prime } \\ b^{\prime }\end{matrix}\right].
\]

\phantomsection\label{idx:169}
\phantomsection\label{stmt:VI:5.1}
\textbf{5.1 Definition.} A point $\tau \in \mathcal{H}_{g}$ is called of Schottky-Jung type if there exist
$\pi \in \mathcal{H}_{g- 1}$ and a constant $\lambda \in \mathbb{C}^{\ast }$ such that for all $a_{i},b_{i}\in \mathbb{F}_{2}$ one has
\[
\begin{gathered}\vartheta \left[ \begin{matrix}a_{1} & ... & a_{g- 1} \\ b_{1} & ... & b_{g- 1}\end{matrix}\right](\pi )^{2}= \\ \lambda \vartheta \left[ \begin{matrix}\alpha  & a_{1} & ... & a_{g- 1} \\ 0 & b_{1} & ... & b_{g- 1}\end{matrix}\right](\tau )\vartheta \left[ \begin{matrix}\alpha  & a_{1} & ... & a_{g- 1} \\ 1 & 1+b_{1} & ... & 1+b_{g- 1}\end{matrix}\right](\tau )\end{gathered}
\]

where $\alpha $ = $a_{1}+\cdot \cdot \cdot +a_{g- 1}$.

Let $R_{1},R_{2}$ be two complex numbers. We choose two square roots $\sqrt{R_1},\sqrt{R_2}$.
Then
\[
(\sqrt{R_{1}}+\sqrt{R_{2}})(\sqrt{R_{1}}- \sqrt{R_{2}})=R_{1}- R_{2}
\]

is independent of the choice of a square root and, moreover, it is a (linear)
polynomial in $R_{1},R_{2}$.

More generally, let $n\ge2$ and choose square roots of $R_1,\ldots,R_n$.
Then
\[
\prod_{\substack{s\in\{1,-1\}^n\\s_1=1}}
\left(s_1\sqrt{R_1}+\cdots+s_n\sqrt{R_n}\right)
\]
is independent of the square-root choices and is homogeneous of degree
$2^{n-2}$ \emph{in the $R_i$}. For $n=3$ it is
\[R_1^2+R_2^2+R_3^2-2R_1R_2-2R_1R_3-2R_2R_3.\]
If each $R_i$ is of degree $8$ in theta constants, this expression has degree
$16$ in those constants.

Our goal is to construct a modular form that vanishes at all points of SchottkyJung type in the case $g\ge $ 4. We start with $g$ = 4. The starting point is a form
in genus 3 that we already considered in Remark 2.3. A variant of it is the
following relation.

\phantomsection\label{stmt:VI:5.2}
\textbf{5.2 Lemma.} In the case $g$ = 3 the relation
\[
\begin{gathered}\vartheta \left[ \begin{matrix}000 \\ 000\end{matrix}\right]\vartheta \left[ \begin{matrix}011 \\ 100\end{matrix}\right]\vartheta \left[ \begin{matrix}100 \\ 001\end{matrix}\right]\vartheta \left[ \begin{matrix}111 \\ 101\end{matrix}\right] \\ - \vartheta \left[ \begin{matrix}010 \\ 000\end{matrix}\right]\vartheta \left[ \begin{matrix}001 \\ 100\end{matrix}\right]\vartheta \left[ \begin{matrix}110 \\ 001\end{matrix}\right]\vartheta \left[ \begin{matrix}101 \\ 101\end{matrix}\right] \\ +\vartheta \left[ \begin{matrix}000 \\ 011\end{matrix}\right]\vartheta \left[ \begin{matrix}011 \\ 111\end{matrix}\right]\vartheta \left[ \begin{matrix}100 \\ 010\end{matrix}\right]\vartheta \left[ \begin{matrix}111 \\ 110\end{matrix}\right]=0\end{gathered}
\]

holds for the theta nullwerte.

Proof. We need an extension of the Riemann relations for nullwerte. We start
with the version of Theorem \hyperref[stmt:II:1.9]{II.1.9} specialized to the nullwert.
\[
\begin{gathered}\vartheta [m]\vartheta [m+m_{1}]\vartheta [m+m_{2}]\vartheta [m- m_{1}- m_{2}]= \\ 2^{- g}\sum _{n\in \{ 0,1/2\} ^{2g}}(- 1)^{4\langle m,n\rangle }\vartheta [n]\vartheta [n+m_{1}]\vartheta [n+m_{2}]\vartheta [n- m_{1}- m_{2}].\end{gathered}
\]

The characteristics are half-integral. Let $A\subset\mathbb F_2^{2g}$ have
order $2^{g-\mu}$, where $0\le\mu\le g$, and put $B=A^\perp$;
then $|B|=2^{g+\mu}$. Writing $F(m)$ for the four-theta product above,
character orthogonality gives
\[
\sum_{m\in\iota(A)}(-1)^{4\langle m,n\rangle}
=\begin{cases}2^{g-\mu},&n\in\iota(B),\\0,&n\notin\iota(B).
\end{cases}
\]
Summing the preceding relation over $\iota(A)$ therefore gives
\[2^g\sum_{m\in\iota(A)}F(m)=2^{g-\mu}\sum_{n\in\iota(B)}F(n).\]

We apply this formula in the case $g$ = 3 to the vectors
\[
m_{1}=\left( \begin{matrix}011 \\ 100\end{matrix}\right),m_{2}=\left( \begin{matrix}100 \\ 001\end{matrix}\right)
\]

and to the group $A$ generated by both. Thus the order of $A$ is $2^{2}$. This means
$\mu $ = 1. The order of $B$ is $2^{4}$. $\square $

Let now $\tau \in \mathcal{H}_{4}$ be a point of Schottky-Jung type and $\pi \in \mathcal{H}_{3}$ a related
point. We evaluate the formula in Lemma 5.2 at $\pi $ and then apply the SchottkyJung relation.

\phantomsection\label{stmt:VI:5.3}
\textbf{5.3 Theorem.} With the definition $R_{1},R_{2},R_{3}$ =
\[
\begin{gathered}\vartheta \left[ \begin{matrix}0000 \\ 0000\end{matrix}\right]\vartheta \left[ \begin{matrix}0000 \\ 1111\end{matrix}\right]\vartheta \left[ \begin{matrix}0011 \\ 0100\end{matrix}\right]\vartheta \left[ \begin{matrix}0011 \\ 1011\end{matrix}\right]\vartheta \left[ \begin{matrix}1100 \\ 0001\end{matrix}\right]\vartheta \left[ \begin{matrix}1100 \\ 1110\end{matrix}\right]\vartheta \left[ \begin{matrix}1111 \\ 0101\end{matrix}\right]\vartheta \left[ \begin{matrix}1111 \\ 1010\end{matrix}\right] \\ \vartheta \left[ \begin{matrix}1010 \\ 0000\end{matrix}\right]\vartheta \left[ \begin{matrix}1010 \\ 1111\end{matrix}\right]\vartheta \left[ \begin{matrix}1001 \\ 0100\end{matrix}\right]\vartheta \left[ \begin{matrix}1001 \\ 1011\end{matrix}\right]\vartheta \left[ \begin{matrix}0110 \\ 0001\end{matrix}\right]\vartheta \left[ \begin{matrix}0110 \\ 1110\end{matrix}\right]\vartheta \left[ \begin{matrix}0101 \\ 0101\end{matrix}\right]\vartheta \left[ \begin{matrix}0101 \\ 1010\end{matrix}\right] \\ \vartheta \left[ \begin{matrix}0000 \\ 0011\end{matrix}\right]\vartheta \left[ \begin{matrix}0000 \\ 1100\end{matrix}\right]\vartheta \left[ \begin{matrix}0011 \\ 0111\end{matrix}\right]\vartheta \left[ \begin{matrix}0011 \\ 1000\end{matrix}\right]\vartheta \left[ \begin{matrix}1100 \\ 0010\end{matrix}\right]\vartheta \left[ \begin{matrix}1100 \\ 1101\end{matrix}\right]\vartheta \left[ \begin{matrix}1111 \\ 0110\end{matrix}\right]\vartheta \left[ \begin{matrix}1111 \\ 1001\end{matrix}\right]\end{gathered}
\]

the relation
\[
\begin{gathered}(\sqrt{R_{1}}+\sqrt{R_{2}}+\sqrt{R_{3}})(\sqrt{R_{1}}+\sqrt{R_{2}}- \sqrt{R_{3}}) \\ (\sqrt{R_{1}}- \sqrt{R_{2}}+\sqrt{R_{3}})(\sqrt{R_{1}}- \sqrt{R_{2}}- \sqrt{R_{3}})=0\end{gathered}
\]

or, equivalently,
\[
S=R_{1}^{2}+R_{2}^{2}+R_{3}^{2}- 2R_{1}R_{2}- 2R_{1}R_{3}- 2R_{2}R_{3}=0
\]

holds for all $\tau $ of Schottky-Jung type.

One can show that the modular form $S$ is a modular form that is not identically zero, on
the full Siegel modular group with trivial character and of weight 8.

Without proof we formulate a completely different presentation of this form.
In Chapter II, Section 1 we introduced the theta series
\[
\vartheta ^{S}(\tau )=\sum _{N}e^{\pi i\operatorname{tr}(S[N]\tau )}
\]

where $S$ is a real positive definite symmetric $m\times m$ matrix and $\tau \in \mathcal{H}_{g}$.

\phantomsection\label{stmt:VI:5.4}
\textbf{5.4 Lemma.} Let $S$ be an even integral positive definite symmetric
$m\times m$ matrix with $\det S=1$ (in particular, $m$ is divisible by $8$).
Then $\vartheta^S(\tau)$ is a Siegel modular form of weight $m/2$ for the
full modular group with trivial multiplier system.

Two matrices $S_{1},S_{2}$ as in the lemma are called equivalent if there exists a
matrix $U\in $ GL$(m,\mathbb{Z})$ such that $S_{1}$ = $U^{\prime }S_{2}U$ . Equivalent matrices lead to the
same theta series (for all $g)$.

\phantomsection\label{stmt:VI:5.5}
\textbf{5.5 Lemma.} In rank $16$ there are exactly two equivalence classes
as in Lemma 5.4, represented by $E_8\oplus E_8$ and $D_{16}^{+}$.

\phantomsection\label{stmt:VI:5.6}
\textbf{5.6 Theorem.} Let $g$ = 4 and $S_{1},S_{2}$ be as in Lemma 5.5. Then the modular
form $\vartheta ^{S_{1}}- \vartheta ^{S_{2}}$ is a constant multiple of $S$ in Theorem 5.3.

Generalization to higher genus

The construction of $S$ admits a remarkable generalization to higher genus $g>$ 4.
For this we generalize the group $A$ to the case $g>$ 3. It is generated by the
following elements
\[
\begin{gathered}1)\left( \begin{matrix}0 & 0 & 0 & \varepsilon _{4} & ... & \varepsilon _{g} \\ 0 & 0 & 0 & 0 & 0\end{matrix}\right),\varepsilon _{i}\in \mathbb{F}_{2}. \\ 2)\left( \begin{matrix}... \\ 0 & 1 & 1 & 0 & ... & 0 \\ 0 & 0 & 0 & 0 & ... & 0\end{matrix}\right) \\ 3)\left( \begin{matrix}1 & 0 & 0 & 0 & ... & 0 \\ 0 & 1 & 1 & 0 & ... & 0\end{matrix}\right)\end{gathered}
\]

The straightforward generalization of Lemma 5.2 reads as follows.

\phantomsection\label{stmt:VI:5.7}
\textbf{5.7 Lemma.} In the case $g\ge $ 3 the relation
\[
\begin{gathered}\sum _{\varepsilon \in \mathbb{F}_{2}^{g- 3}}\Bigl(\vartheta \left[ \begin{matrix}000\varepsilon  \\ 0000\end{matrix}\right]\vartheta \left[ \begin{matrix}011\varepsilon  \\ 1000\end{matrix}\right]\vartheta \left[ \begin{matrix}100\varepsilon  \\ 0010\end{matrix}\right]\vartheta \left[ \begin{matrix}111\varepsilon  \\ 1010\end{matrix}\right] \\ - \vartheta \left[ \begin{matrix}010\varepsilon  \\ 0000\end{matrix}\right]\vartheta \left[ \begin{matrix}001\varepsilon  \\ 1000\end{matrix}\right]\vartheta \left[ \begin{matrix}110\varepsilon  \\ 0010\end{matrix}\right]\vartheta \left[ \begin{matrix}101\varepsilon  \\ 1010\end{matrix}\right] \\ +\vartheta \left[ \begin{matrix}000\varepsilon  \\ 0110\end{matrix}\right]\vartheta \left[ \begin{matrix}011\varepsilon  \\ 1110\end{matrix}\right]\vartheta \left[ \begin{matrix}100\varepsilon  \\ 0100\end{matrix}\right]\vartheta \left[ \begin{matrix}111\varepsilon  \\ 1100\end{matrix}\right]\Bigr)=0\end{gathered}
\]

holds for the theta nullwerte. The 0 below $\varepsilon $ denotes the zero vector in $\mathbb{F}_{2}^{g- 3}$.
All other zeros are digits.

For $\varepsilon\in\mathbb F_2^{g-4}$ and $a,b\in\mathbb F_2^3$, put
$*=-\sum a_j-\sum\varepsilon_j$ in $\mathbb F_2$, and define
\[
T_\varepsilon(a,b)=
\thc{*\,a\,\varepsilon}{0\,b\,\mathbf0}
\thc{*\,a\,\varepsilon}{1\,(\mathbf1+b)\,\mathbf1}.
\]
Here the final bold vectors have length $g-4$, and $\mathbf1+b$ means the
coordinatewise complement of the three entries of $b$. Each $T_\varepsilon$
is a product of two theta constants, evaluated at $\tau$.

The three monomials of degree $8$ are
\[
\begin{aligned}
R_1(\varepsilon)&=T_\varepsilon(000,000)T_\varepsilon(011,100)\\
&\qquad\cdot T_\varepsilon(100,001)T_\varepsilon(111,101),\\[3pt]
R_2(\varepsilon)&=T_\varepsilon(010,000)T_\varepsilon(001,100)\\
&\qquad\cdot T_\varepsilon(110,001)T_\varepsilon(101,101),\\[3pt]
R_3(\varepsilon)&=T_\varepsilon(000,011)T_\varepsilon(011,111)\\
&\qquad\cdot T_\varepsilon(100,010)T_\varepsilon(111,110).
\end{aligned}
\]
There is no minus sign inside $R_2$: the sign of the second term in the
quartic relation is a sign of its square root.

\phantomsection\label{stmt:VI:5.8}
\textbf{5.8 Theorem.} Assume $g\ge4$, put $N=3\cdot2^{g-4}$, and fix
the sign $\sigma_{1,\mathbf0}=1$. Then
\[
S=\prod_{\substack{\sigma_{i,\varepsilon}=\pm1\\\sigma_{1,\mathbf0}=1}}
\left(\sum_{i=1}^{3}\ \sum_{\varepsilon\in\mathbb F_2^{g-4}}
\sigma_{i,\varepsilon}\sqrt{R_i(\varepsilon)}\right)
\]
is a homogeneous polynomial of degree $2^{N+1}$ in the theta nullwerte.
It vanishes on all $\tau$ of Schottky--Jung type. The fixed-sign convention
gives $2^{N-1}$ factors of degree $4$, and removes dependence on the choices
of square roots. The theta transformation formula shows that it is a modular form on
a sufficiently small finite-index subgroup (one may take a subgroup on
which all theta constants have a common multiplier). Its weight is
$2^N$. We do not assert that this single polynomial is invariant under
the full modular group; its modular translates are used below.

Jacobians

\phantomsection\label{idx:129}
A Riemann surface is a connected complex manifold of dimension 1. We also
call it a complex curve. Let $X$ be a compact Riemann surface. We know that
the dimension $g$ = $\Omega$$(X)$ of holomorphic differentials is finite. It is called the
genus of $X$. We denote the set of isomorphism classes of compact Riemann
surfaces of genus $g$ by $\mathcal{M}_{g}$ and call this the modular variety of curves of genus
$g$. A continuous map $\alpha $ : [$0,1]\to X$ is called a curve on $X$. One can define
the integral $\int _{\alpha }\omega $ for $\omega \in $ $\Omega$$(X)$. Let $\omega _{1},...,\omega _{g}$ be a basis of $\Omega$$(X)$. An element
$m\in \mathbb{C}^{g}$ is called a period if there exists a closed curve $\alpha $ on $X$ such that
\[
m=\left( \int _{\alpha }\omega _{1},...,\int _{\alpha }\omega _{g}\right).
\]

It can be shown that the set $L$ of all periods is a lattice. This means that we
can associate to $X$ a complex torus
\[
J(X)=\mathbb{C}^{g}/L.
\]

\phantomsection\label{idx:138}
This torus carries a natural principal polarization. Choose a symplectic
basis $\alpha_1,\ldots,\alpha_g$ and $\beta_1,\ldots,\beta_g$ of integral
homology and then replace the basis of holomorphic differentials by its
normalized dual. The resulting periods satisfy
\[
\int_{\alpha_i}\omega_j=\delta_{ij},\qquad
\int_{\beta_i}\omega_j=\tau_{ij},\qquad \tau\in\mathcal H_g.
\]
The Riemann bilinear relations give symmetry and positivity. This
normalization requires changing the differential basis; it is not a
condition that arbitrary preselected differentials satisfy.

The point $\tau $ is well defined up
to a transformation of the Siegel modular group. Thus we obtain a well-defined
point in $\mathcal{A}_{g}$. In other words, we have constructed a map
\[
t:\mathcal{M}_{g}\to \mathcal{A}_{g}.
\]

\phantomsection\label{idx:204}
The fundamental Theorem of Torelli states that this map is injective. One can
show that the image $t(\mathcal{M}_{g})$ is an irreducible quasi-projective subvariety. It is
not closed. The closure of $t(\mathcal{M}_{g})$ in $\mathcal{A}_{g}$ is denoted by $\bar{\mathcal{M}}_{g}$. This is also an
irreducible quasi-projective variety. The dimensions are
\[
\dim\mathcal M_g=\begin{cases}1,&g=1,\\3g-3,&g\ge2,\end{cases}
\qquad \dim\mathcal A_g=\frac{g(g+1)}2.
\]

So we have $\bar{\mathcal{M}}_{g}$ = $\mathcal{A}_{g}$ if and only if $g\le $ 3.

Since $\bar{\mathcal{M}}_{g}$ is a quasiprojective variety, there exist finitely many Siegel modular forms $f_{1},...,f_{n}$ whose joint zero set, considered in $\mathcal{A}_{g}$, coincides with $\bar{\mathcal{M}}_{g}$.
It is sufficient to construct modular forms $f_{1},...,f_{n}$ with respect to some subgroup $\Gamma \subset \Gamma _{g}$ such that their joint zero set is invariant under $\Gamma _{g}$ and, considered
as a subset of $\mathcal{A}_{g}$, equals $\bar{\mathcal{M}}_{g}$.

\phantomsection\label{idx:183}
The strong Schottky problem asks to construct explicitly polynomials in the
theta nullwerte $\vartheta [m_{1}],...,\vartheta [m_{n}]$ with half-integral $m_{i}$ such that their joint zero
set is $\Gamma _{g}-$invariant and, considered in $\mathcal{A}_{g}$, coincides with $\bar{\mathcal{M}}_{g}$. This problem is
solved only for $g$ = 4. There is a weakened form of the problem.

\phantomsection\label{idx:216}
The weak Schottky problem asks to construct explicitly polynomials in the
theta nullwerte $\vartheta [m_{1}],...,\vartheta [m_{n}]$ with half-integral $m_{i}$ such that their joint
zero set is $\Gamma _{g}-$invariant and, considered in $\mathcal{A}_{g}$, contains $\bar{\mathcal{M}}_{g}$ as an irreducible
component.

We fix a point $a\in X$. Then we can define the Jacobi map
\[
j:X\to J(X),x\mapsto  \left( \int _{a}^{x}\omega _{1},...,\int _{a}^{x}\omega _{g}\right),
\]

where the integral is taken along an arbitrary curve from $a$ to $x$. One knows
that this is an injective holomorphic map. Let $X\to Y$ be a holomorphic
surjective map between compact Riemann surfaces of genus $g\ge $ 1. Then there
exists a natural commutative diagram
\[
\xymatrix{X\ar[r]\ar[d]&Y\ar[d]\\J(X)\ar[r]&J(Y)}
\]

Hence the Jacobi map is functorial.

\subsection*{Prym varieties}
\phantomsection\label{idx:145}

\phantomsection\label{idx:63}
There is a second way to associate to a compact Riemann surface $X$ of genus
$g\ge $ 1 abelian varieties. For this we need the fundamental group $\pi _{1}(X,a)$ of $X$
with respect to some base point $a\in X$. One can choose the curves $\alpha _{1},...,\beta _{g}$
above such that they start and end at $a$. One knows that they generate the
fundamental group. Even more, the quotient
\[
H_{1}(X,a):=\pi _{1}(X,a)^{ab}
\]

by the commutator subgroup is the free abelian group of rank $2g$ generated
by the images of the $\alpha _{1},...,\beta _{g}$. It follows that $H_{1}(X,a)$ admits subgroups of
index two. Hence also $\pi _{1}(X,a)$ admits subgroups of index two. So we obtain
the following result.

\phantomsection\label{stmt:VI:5.9}
\textbf{5.9 Remark.} Every compact Riemann surface of genus $g\ge $ 1 admits twofold
unramified coverings $\widetilde{X}\to X$. The genus of $\widetilde{X}$ is $2g- 1$.

\phantomsection\label{idx:153}
\phantomsection\label{idx:161}
This means that $\widetilde{X}$ is a compact Riemann surface, $\widetilde{X}\to X$ is a locally biholomorphic map, and each point of $X$ has two inverse images. The formula for the
genus is an application of the Riemann-Hurwitz ramification formula (a quick
introduction is in \cite{DS}.) $\square $

We can consider the induced map $J(\widetilde{X})\to J(X)$. The kernel is a complex
manifold. Its connected component
\[
P=kernel(J(\widetilde{X})\to J(X))_{0}
\]

is a complex torus of dimension $g- $ 1. One can equip $P$ with a principal
polarization. Thus $P$ defines a point in $\mathcal{A}_{g- 1}$. We denote by $\pi \in \mathcal{H}_{g- 1}$ a
representative.

\phantomsection\label{idx:92}
\phantomsection\label{stmt:VI:5.10}
\textbf{5.10 Theorem.} Let $\tau \in \mathcal{H}_{g}$ be a point such that its image in $\mathcal{A}_{g}$ lies in the
Jacobian locus. Then $\tau $ is of Schottky-Jung type.

We obtain from Theorem 5.8.

\phantomsection\label{stmt:VI:5.11}
\textbf{5.11 Theorem.} The modular form $S$ from Theorem 5.8 vanishes on the
Jacobian locus.

An even better result has been proved in \cite{FG}.

\phantomsection\label{stmt:VI:5.12}
\textbf{5.12 Theorem.} Let $g\ge4$. Starting from the polynomial $S=S_{34}$
of Theorem 5.8, define $S_{jk}$, $3\le j<k\le g$, by simultaneously
permuting columns $3,j$ and $4,k$ in its theta characteristics. Then the
common zero locus of the $S_{jk}$ contains the Jacobian locus as an
irreducible component. This is \cite{FG}, Theorem 1.1.

To obtain a system invariant under the full modular group, take the
finite-dimensional span of all modular translates of these forms and
choose a basis. Each translate still vanishes on the Jacobian locus,
which is invariant under the group. The enlarged zero locus is contained
in the original one and still contains that locus, so the irreducible-component
conclusion is preserved. One may add further equations only if they also
vanish on the Jacobian locus; invariance of their span alone is insufficient.

\chapter{Appendices}

\section{Generators of some modular groups}

We give a quick introduction to the Siegel modular group, including generators of
some subgroups and their indices. We follow \cite{Fr1}, Chapt. VII.

Let $R$ be a commutative ring with unit. The symplectic group Sp$(g,R)$
of degree $g$ consists of all $2g\times 2g$ matrices $\sigma $ with entries in $R$ and with the
property
\[
I[\sigma ]=I,I=\left( \begin{matrix}0 & E \\ - E & 0\end{matrix}\right),
\]

where $E$ denotes the unit matrix and 0 the zero matrix. It is often useful to
decompose a symplectic matrix into four $g\times g$ blocks:
\[
\sigma =\left( \begin{matrix}A & B \\ C & D\end{matrix}\right).
\]

\phantomsection\label{stmt:VII:1.1}
\textbf{1.1 Remark.} 1) A matrix
\[
\sigma =\left( \begin{matrix}A & B \\ C & D\end{matrix}\right)\in \operatorname{GL}(2g,R)
\]

is in Sp$(g,R)$ if and only if the relations
\[
A^{\prime }D- C^{\prime }B=E,A^{\prime }C=C^{\prime }A,B^{\prime }D=D^{\prime }B
\]

hold.

2) One has $I^{- 1}$ = $- I.$ Therefore the transpose $\sigma ^{\prime }$ of a matrix $\sigma $ in Sp$(g,R)$ is
again in Sp$(g,R)$, i.e.
\[
AD^{\prime }- BC^{\prime }=E,AB^{\prime }=BA^{\prime },CD^{\prime }=DC^{\prime }.
\]

3) The inverse of a symplectic matrix is
\[
\sigma ^{- 1}=I^{- 1}\sigma ^{\prime }I=\left( \begin{matrix}D^{\prime } & - B^{\prime } \\ - C^{\prime } & A^{\prime }\end{matrix}\right).
\]

4) Some examples of elements of Sp$(g,R)$ are
\[
\begin{gathered}a)\left( \begin{matrix}E & S \\ 0 & E\end{matrix}\right),S=S^{\prime }, \\ b)\left( \begin{matrix}U^{\prime } & 0 \\ 0 & U^{- 1}\end{matrix}\right),U\in \operatorname{GL}(g,R), \\ c)I=\left( \begin{matrix}0 & E \\ - E & 0\end{matrix}\right).\end{gathered}
\]

\phantomsection\label{stmt:VII:1.2}
\textbf{1.2 Proposition.} Let $R$ be a factor ring of $\mathbb{Z}$. The group Sp$(g,R)$ is generated
by the matrices
\[
\left( \begin{matrix}A & B \\ C & D\end{matrix}\right),B=0\text{ or }C=0.
\]

\phantomsection\label{idx:99}
Proof. We treat the case $R$ = $\mathbb{Z}$. The general case can be proved along the
same lines. The proof rests on a simple variant of a classical lemma of Gauss.

\phantomsection\label{stmt:VII:1.3}
\textbf{1.3 Lemma.} For each vector $p\in \mathbb{Z}^{2g}$, there exists a matrix $\sigma \in $ Sp$(g,\mathbb{Z})$ such
that
\[
\sigma p=\left( \begin{matrix}a_{1} \\ 0 \\ \vdots \\ 0\end{matrix}\right).
\]

Furthermore, $\sigma $ can be found in the subgroup that is generated by the special
matrices “$B=0$ or $C=0$”.

Proof. We denote the subgroup of Sp$(g,\mathbb{Z})$ that is generated by the expected
generators by $G$. The formulae
\[
\left( \begin{matrix}U^{t} & 0 \\ 0 & U^{- 1}\end{matrix}\right)\left( \begin{matrix}a \\ b\end{matrix}\right)=\left( \begin{matrix}U^{t}a \\ U^{- 1}b\end{matrix}\right),\left( \begin{matrix}0 & E \\ - E & 0\end{matrix}\right)\left( \begin{matrix}a \\ b\end{matrix}\right)=\left( \begin{matrix}b \\ - a\end{matrix}\right)
\]

show that we can find a $\sigma \in G$ such that the first component of $\sigma p$ is different
from 0. We choose $\sigma $ such that the first entry of $\sigma p$ is different from 0 and has
minimal modulus. If we replace $\sigma $ by
\[
\left( \begin{matrix}E & 0 \\ S & E\end{matrix}\right)\left( \begin{matrix}U^{t} & 0 \\ 0 & U^{- 1}\end{matrix}\right)\sigma ,
\]

the claim can be obtained by means of the Euclidean algorithm. $\square $

Proof of Proposition 1.2. Let $\sigma \in $ Sp$(g,\mathbb{Z})$ be given. By the above lemma, there
exists a matrix $\tau $ in the group $G$ which is generated by the special matrices
such that
\[
\tau \sigma =\left( \begin{matrix}1 & \ast  & \ast  & \ast  \\ 0 & A_{1} & \ast  & B_{1} \\ 0 & \ast  & \ast  & \ast  \\ 0 & C_{1} & \ast  & D_{1}\end{matrix}\right).
\]

We can easily check that the matrix $\begin{pmatrix}A_1&B_1\\C_1&D_1\end{pmatrix}$ is symplectic. By the induction hypothesis, this matrix is contained in $G_{g- 1}$. We obtain the result
that
\[
\widetilde{\sigma }_{1}=\left( \begin{matrix}1 & 0 & 0 & 0 \\ 0 & A_{1} & 0 & B_{1} \\ 0 & 0 & 1 & 0 \\ 0 & C_{1} & 0 & D_{1}\end{matrix}\right)
\]

is contained in $G$. A simple calculation shows that
\[
\widetilde{\sigma }_{1}^{- 1}\tau \sigma =\left( \begin{matrix}\widetilde{A} & \widetilde{B} \\ \widetilde{C} & \widetilde{D}\end{matrix}\right),\widetilde{A}=\left( \begin{matrix}1 & \ast  \\ 0 & E\end{matrix}\right),\widetilde{C}=\left( \begin{matrix}0 & \ast  \\ 0 & 0\end{matrix}\right).
\]

From the symplectic relations $\widetilde{A}^{t}\widetilde{C}$ = $\widetilde{C}^{t}\widetilde{A}$, $\widetilde{A}\widetilde{D}^{t}$ = $E$, we obtain $\widetilde{C}$ = 0 and
hence $\widetilde{\sigma }_{1}^{- 1}\tau \sigma \in G$. This implies $\sigma \in G$. $\square $

The principal congruence group of level $q$ is defined as
\[
\Gamma _{g}[q]=kernel(\operatorname{Sp}(g,\mathbb{Z})\to \operatorname{Sp}(g,\mathbb{Z}/q\mathbb{Z})).
\]

An analogous result as in Proposition 1.2 holds for the congruence subgroup of
level two $\Gamma _{g}[2]$.

\phantomsection\label{stmt:VII:1.4}
\textbf{1.4 Proposition.} The principal congruence subgroup of level two, $\Gamma _{g}[2]$, is
generated by the special matrices
\[
\sigma =\left( \begin{matrix}A & B \\ C & D\end{matrix}\right),B=0\text{ or }C=0.
\]

The same proof as in the case of the full modular group applies, provided one
has the following variant of Gauss’s lemma.

\phantomsection\label{stmt:VII:1.5}
\textbf{1.5 Lemma.} Let $G[2]$ be the subgroup of $\Gamma _{g}[2]$ generated by the special matrices
\[
\sigma =\left( \begin{matrix}A & B \\ C & D\end{matrix}\right),B=0\text{ or }C=0.
\]

For each column $m\in \mathbb{Z}^{2n}$ whose first entry is odd and whose other entries are
even, there exists a matrix $\sigma \in G_{n}[2]$ with
\[
\sigma m=\left( \begin{matrix}a_{1} \\ 0 \\ \vdots \\ 0\end{matrix}\right).
\]

We leave the proof as an exercise to the reader. $\square $

Since
\[
\left( \begin{matrix}A & B \\ 0 & D\end{matrix}\right)=\left( \begin{matrix}U & 0 \\ 0 & U^{\prime - 1}\end{matrix}\right)\left( \begin{matrix}E & S \\ 0 & E\end{matrix}\right),U=A,S=A^{- 1}B
\]

we obtain the following system of generators for $\Gamma _{g}$ and $\Gamma _{g}[2]$.

\phantomsection\label{stmt:VII:1.6}
\textbf{1.6 Theorem.} The groups $\Gamma _{g}$ and $\Gamma _{g}[2]$ are generated by the special matrices
\[
\left( \begin{matrix}E & S \\ 0 & E\end{matrix}\right),\left( \begin{matrix}U & 0 \\ 0 & U^{\prime - 1}\end{matrix}\right),\left( \begin{matrix}E & 0 \\ S & E\end{matrix}\right).
\]

Here $S$ is symmetric integral and $U\in\operatorname{GL}_g(\mathbb Z)$.
For $\Gamma_g[2]$ impose $S\equiv0\pmod2$ and $U\equiv I\pmod2$.
For the full modular group the result can be reformulated as follows.

\phantomsection\label{stmt:VII:1.7}
\textbf{1.7 Remark.} The full modular group is generated by the matrices
\[
\left( \begin{matrix}E & S \\ 0 & E\end{matrix}\right),\left( \begin{matrix}U & 0 \\ 0 & U^{\prime - 1}\end{matrix}\right),\left( \begin{matrix}0 & E \\ - E & 0\end{matrix}\right).
\]

Proof. Use
\[
\left( \begin{matrix}E & 0 \\ - S & E\end{matrix}\right)=\left( \begin{matrix}0 & E \\ - E & 0\end{matrix}\right)\left( \begin{matrix}E & S \\ 0 & E\end{matrix}\right)\left( \begin{matrix}0 & E \\ - E & 0\end{matrix}\right)^{- 1}.\square 
\]

We mention that the second matrix in the remark is not necessary, but we shall
not use this.
\section{Computation of some indices}

Let $q$ be a natural number. From the previous section we know that
\[
\operatorname{Sp}(g,\mathbb{Z})\to \operatorname{Sp}(g,\mathbb{Z}/q\mathbb{Z})
\]

is surjective. Hence
\[
\#\operatorname{Sp}(g,\mathbb{Z}/q\mathbb{Z})=[\operatorname{Sp}(g,\mathbb{Z}):\Gamma _{g}[q]].
\]

We now compute this index and begin with the case where $q$ = $p$ is a prime
number. We determine the order of the group. From the previous section we
know that Sp$(g,\mathbb{Z}/p\mathbb{Z})$ acts transitively on $(\mathbb{Z}/p\mathbb{Z})^{2g}- \{ 0\} $. Let
\[
P_{g}\subset \operatorname{Sp}(g,\mathbb{Z}/p\mathbb{Z})
\]

be the subgroup that stabilizes the first unit vector. Then
\[
\#\operatorname{Sp}(g,\mathbb{Z}/p\mathbb{Z})=\left( p^{2g}- 1\right)\#P_{g}.
\]

We know that
\[
\begin{gathered}P_{n}\longrightarrow  \operatorname{Sp}(g- 1,\mathbb{Z}/p\mathbb{Z}), \\ \left( \begin{matrix}1&&&\\&A_1&&B_1\\&&1&\\&C_1&&D_1\end{matrix}\right)\mapsto  \left( \begin{matrix}A_{1} & B_{1} \\ C_{1} & D_{1}\end{matrix}\right)\end{gathered}
\]

is a surjective homomorphism. We denote its kernel by $K_{g}$. Thus
\[
\#P_{g}=\#\operatorname{Sp}(g- 1,\mathbb{Z}/p\mathbb{Z})\cdot \#K_{g}.
\]

The elements of $K_{g}$ are of the form
\[
\left( \begin{matrix}A & B \\ 0 & D\end{matrix}\right),A=\left( \begin{matrix}1 & \ast  \\ 0 & A_{1}\end{matrix}\right),B=\left( \begin{matrix}\ast  & \ast  \\ \ast  & 0\end{matrix}\right),
\]

where the symplectic relations $D$ = $A^{\prime-1}$ and $AB^{\prime }$ = $BA^{\prime }$ must hold. This
shows that
\[
\#K_{g}=p^{2g- 1}.
\]

We have therefore proved the inductive formula
\[
\#\operatorname{Sp}(g,\mathbb{Z}/p\mathbb{Z})=p^{2g- 1}\left( p^{2g}- 1\right)\#\operatorname{Sp}(g- 1,\mathbb{Z}/p\mathbb{Z}).
\]

Induction on $g$ yields the following lemma.

\phantomsection\label{stmt:VII:2.1}
\textbf{2.1 Lemma.} Let $p$ be a prime. We have
\[
[\Gamma_g:\Gamma_g[p]]=\#\operatorname{Sp}(g,\mathbb Z/p\mathbb Z)
=p^{g(2g+1)}\prod_{\nu=1}^g\left(1-\frac1{p^{2\nu}}\right).
\]

\phantomsection\label{idx:137}
We now consider the case of a power of a prime $q$ = $p^{m}$. The idea is to study
the natural homomorphism
\[
\operatorname{Sp}(g,\mathbb{Z}/p^{m}\mathbb{Z})\longrightarrow  \operatorname{Sp}(g,\mathbb{Z}/p^{m- 1}\mathbb{Z}),m>1.
\]

Its kernel consists of all matrices of the form
\[
E+p^{m- 1}M,M\in (\mathbb{Z}/p^{m}\mathbb{Z})^{(2g,2g)}.
\]

Since $m>$ 1, we have modulo $p^{m}$
\[
(E+p^{m- 1}M)(E+p^{m- 1}N)=E+p^{m- 1}(M+N).
\]

Hence the kernel is abelian. We also observe that $E$ + $p^{m- 1}M$ is invertible
for all $M\in \mathbb{Z}/p^{m}\mathbb{Z}$. The inverse is obtained by replacing $M$ by $- M$ . The
condition
\[
p^{m- 1}a=p^{m- 1}bfora,b\in \mathbb{Z}/p^{m}\mathbb{Z}
\]

simply means that the images of $a$ and $b$ in $\mathbb{Z}/p\mathbb{Z}$ coincide. Hence the groups
\[
p^{m- 1}(\mathbb{Z}/p^{m}\mathbb{Z})\text{and }\mathbb{Z}/p\mathbb{Z}
\]

are isomorphic. We thus obtain the following lemma.

\phantomsection\label{stmt:VII:2.2}
\textbf{2.2 Lemma.} For $m>1$, the kernel of
\[
\operatorname{Sp}(g,\mathbb Z/p^m\mathbb Z)\longrightarrow
\operatorname{Sp}(g,\mathbb Z/p^{m-1}\mathbb Z)
\]
is additively isomorphic to $\operatorname{Sym}_{2g}(\mathbb F_p)$ and
has order $p^{g(2g+1)}$.

\emph{Proof.} Write a kernel element as $E+p^{m-1}M$, where $M$ is
uniquely determined modulo $p$. Modulo $p^m$ its symplectic condition is
\[
p^{m-1}(M^tI+IM)=0,
\]
which is equivalent to $M^tI+IM=0\pmod p$. Since $I^t=-I$, this says
that $IM$ is symmetric over $\mathbb F_p$. Conversely every such $M$
gives a symplectic kernel element. Multiplication adds the matrices $M$
modulo $p$. A symmetric matrix of size $2g$ has $g(2g+1)$ free entries,
which proves the order.\hfill$\square$

\phantomsection\label{idx:17}
If $q$ = $q_{1}q_{2}$ is the product of two coprime natural numbers, then, by the
Chinese remainder theorem, a number $a\in \mathbb{Z}$ is determined modulo $q$ by its
remainders modulo $q_{1}$ and $q_{2}$. This means that the natural homomorphism
\[
\mathbb{Z}/q\mathbb{Z}\longrightarrow  \mathbb{Z}/q_{1}\mathbb{Z}\times \mathbb{Z}/q_{2}\mathbb{Z}
\]

is an isomorphism. Consequently, we obtain an isomorphism
\[
\operatorname{Sp}(g,\mathbb{Z}/q\mathbb{Z})\xrightarrow{\sim}  \operatorname{Sp}(g,\mathbb{Z}/q_{1}\mathbb{Z})\times \operatorname{Sp}(g,\mathbb{Z}/q_{2}\mathbb{Z}).
\]

\phantomsection\label{idx:86}
We now obtain the general index formula.

\phantomsection\label{stmt:VII:2.3}
\textbf{2.3 Proposition.} We have
\[
[\Gamma_g:\Gamma_g[q]]=\#\operatorname{Sp}(g,\mathbb Z/q\mathbb Z)
=q^{g(2g+1)}\prod_{p\mid q}\prod_{\nu=1}^g\left(1-\frac1{p^{2\nu}}\right).
\]

Igusa’s congruence subgroup $\Gamma _{g}[q,2q](q\in \mathbb{N})$ is defined by
\[
\Gamma _{g}[q,2q]=\left\{ \sigma \in \Gamma _{g}[q];(AB^{\prime })_{0}\equiv (CD^{\prime })_{0}\equiv 0\bmod 2q\right\}.
\]

It is easy to verify that this defines a group.

\phantomsection\label{stmt:VII:2.4}
\textbf{2.4 Remark.} Assume that $q$ is even. The map
\[
\eta :\Gamma _{g}[q]\longrightarrow  (\mathbb{Z}/2\mathbb{Z})^{2g},\left( \begin{matrix}A & B \\ C & D\end{matrix}\right)\mapsto  \frac{1}{q}\left( \begin{matrix}B_{0} \\ C_{0}\end{matrix}\right).
\]

is a surjective homomorphism. Its kernel is $\Gamma _{g}[q,2q]$.

Corollary. We have the index formula
\[
[\Gamma _{g}[q]:\Gamma _{g}[q,2q]]=2^{2g}.
\]

The homomorphism property $\eta (MN)$ = $\eta (M)+\eta (N)$ follows easily from $q^{2}\equiv $
0 mod $2q$. For surjectivity, we use special matrices with $A$ = $D$ = $E$ and
$B$ = 0, or $C$ = 0. $\square $

\phantomsection\label{stmt:VII:2.5}
\textbf{2.5 Remark.} Let $q$ be even. The group $\Gamma _{g}[q,2q]$ is a normal subgroup of the
full modular group.

For the proof, it suffices to show that $M\Gamma _{g}[q,2q]M^{- 1}\subset \Gamma _{g}[q,2q]$ for the generators of the modular group. The straightforward computation is omitted.
\[
\square 
\]

\renewcommand{\bibname}{References}

\chapter*{Index}
\addcontentsline{toc}{chapter}{Index}
\begin{multicols}{2}\small\setlength{\parindent}{0pt}
Abelian variety \pageref{idx:0}\par
addition formula \pageref{idx:1}\par
affine action \pageref{idx:2}\par
algebraic geometry \pageref{idx:3}\par
alternating \pageref{idx:4}\par
— form \pageref{idx:5}\par
azygetic \pageref{idx:6}\par
Bidegree \pageref{idx:7}\par
bigraded \pageref{idx:8}\par
biholomorphic \pageref{idx:9}\par
bihomogeneous \pageref{idx:10}\par
bilinear form \pageref{idx:11}\par
Calabi \pageref{idx:12}\par
Calabi-Yau manifold \pageref{idx:13}\par
category \pageref{idx:14}\par
character \pageref{idx:15}\par
characteristic \pageref{idx:16}\par
Chinese remainder theorem \pageref{idx:17}\par
Chow \pageref{idx:18}\par
cohomology \pageref{idx:19}\par
combinatorics \pageref{idx:20}\par
commensurable \pageref{idx:21}\par
commutative algebra \pageref{idx:22}\par
— ring \pageref{idx:23}\par
commutator subgroup \pageref{idx:24}\par
compactification \pageref{idx:25}\par
complex manifold \pageref{idx:26}\par
— torus \pageref{idx:27}\par
computer algebra \pageref{idx:28}\par
congruence subgroup \pageref{idx:29}\par
correction factor \pageref{idx:30}\par
coset \pageref{idx:31}\par
Decomposition \pageref{idx:32}\par
diamond \pageref{idx:33}\par
direct sum \pageref{idx:34}\par
divisor data \pageref{idx:35}\par
— datum \pageref{idx:36}\par
divisors \pageref{idx:37}\par
double coset \pageref{idx:38}\par
dual representation \pageref{idx:39}\par
— vector space \pageref{idx:40}\par
Eigenspace \pageref{idx:41}\par
eigenvalue \pageref{idx:42}\par
eigenvector \pageref{idx:43}\par
entire function \pageref{idx:44}\par
equivalence class \pageref{idx:45}\par
equivalent \pageref{idx:46}\par
essentially independent \pageref{idx:47}\par
even \pageref{idx:48}\par
— characteristic \pageref{idx:49}\par
— coset \pageref{idx:50}\par
Factor ring \pageref{idx:51}\par
Fay’s theta relations \pageref{idx:52}\par
Fay \pageref{idx:53}\par
field of two elements \pageref{idx:54}\par
finite group \pageref{idx:55}\par
finitely generated \pageref{idx:56}\par
Fourier expansion \pageref{idx:57}\par
— series \pageref{idx:58}\par
Frame \pageref{idx:59}\par
Fricke extension \pageref{idx:60}\par
Frobenius reciprocity \pageref{idx:61}\par
functional equation \pageref{idx:62}\par
fundamental group \pageref{idx:63}\par
Generalized theta groups \pageref{idx:64}\par
generators \pageref{idx:65}\par
generic injective \pageref{idx:66}\par
genus \pageref{idx:67}\par
graded algebra \pageref{idx:68}\par
— — of modular forms \pageref{idx:69}\par
— ideal \pageref{idx:70}\par
Hecke group \pageref{idx:71}\par
Hermitian form \pageref{idx:72}\par
Hironaka \pageref{idx:73}\par
Hodge \pageref{idx:74}\par
— diamond \pageref{idx:75}\par
— numbers \pageref{idx:76}\par
— theory \pageref{idx:77}\par
homeomorphic \pageref{idx:78}\par
homogeneous \pageref{idx:79}\par
— action \pageref{idx:80}\par
— localization \pageref{idx:81}\par
— localizations \pageref{idx:82}\par
— quotient field \pageref{idx:83}\par
Igusa’s subgroup \pageref{idx:84}\par
index \pageref{idx:85}\par
— formula \pageref{idx:86}\par
indices \pageref{idx:87}\par
invariance group \pageref{idx:88}\par
inversion formula \pageref{idx:89}\par
irreducible \pageref{idx:90}\par
isotropic \pageref{idx:91}\par
Jacobian \pageref{idx:92}\par
Jacobi relation \pageref{idx:93}\par
— symbol \pageref{idx:94}\par
Kempf \pageref{idx:95}\par
Krull dimension \pageref{idx:96}\par
Lattice \pageref{idx:97}\par
— basis \pageref{idx:98}\par
lemma of Gauss \pageref{idx:99}\par
linear action \pageref{idx:100}\par
— algebra \pageref{idx:101}\par
Liouville’s theorem \pageref{idx:102}\par
locally biholomorphic \pageref{idx:103}\par
— closed \pageref{idx:104}\par
Maximal isotropic subspace \pageref{idx:105}\par
minimal \pageref{idx:106}\par
— Hermitian form \pageref{idx:107}\par
modular form \pageref{idx:108}\par
— function \pageref{idx:109}\par
— substitution \pageref{idx:110}\par
— variety \pageref{idx:111}\par
moduli \pageref{idx:112}\par
— space \pageref{idx:113}\par
monomial \pageref{idx:114}\par
multiplicities \pageref{idx:115}\par
multiplier \pageref{idx:116}\par
Mumford \pageref{idx:117}\par
Non-degenerate \pageref{idx:118}\par
normalization \pageref{idx:119}\par
normal ring \pageref{idx:120}\par
Odd \pageref{idx:121}\par
— characteristic \pageref{idx:122}\par
— coset \pageref{idx:123}\par
ordering \pageref{idx:124}\par
orthogonal complement \pageref{idx:125}\par
— group \pageref{idx:126}\par
Pairing \pageref{idx:127}\par
parity \pageref{idx:128}\par
period \pageref{idx:129}\par
— characteristic \pageref{idx:130}\par
Picard group \pageref{idx:131}\par
point separating \pageref{idx:132}\par
— separation \pageref{idx:133}\par
polarization \pageref{idx:134}\par
polarized abelian variety \pageref{idx:135}\par
positive definite \pageref{idx:136}\par
power of a prime \pageref{idx:137}\par
principal \pageref{idx:138}\par
— congruence group \pageref{idx:139}\par
— — subgroup of level two \pageref{idx:140}\par
principally polarized \pageref{idx:141}\par
projective algebraic variety \pageref{idx:142}\par
— space \pageref{idx:143}\par
— variety \pageref{idx:144}\par
Prym variety \pageref{idx:145}\par
pure \pageref{idx:146}\par
Quadratic character \pageref{idx:147}\par
— form \pageref{idx:148}\par
— space \pageref{idx:149}\par
quasiprojective \pageref{idx:150}\par
quotient field \pageref{idx:151}\par
Radical \pageref{idx:152}\par
ramification formula \pageref{idx:153}\par
rational function \pageref{idx:154}\par
reduced \pageref{idx:155}\par
regular function \pageref{idx:156}\par
regularity condition \pageref{idx:157}\par
regular map \pageref{idx:158}\par
representation \pageref{idx:159}\par
— theory \pageref{idx:160}\par
Riemann-Hurwitz \pageref{idx:161}\par
Riemannian form \pageref{idx:162}\par
Riemann theta function \pageref{idx:163}\par
rigid \pageref{idx:164}\par
root of unity \pageref{idx:165}\par
Runge \pageref{idx:166}\par
Sasaki \pageref{idx:167}\par
Satake compactification \pageref{idx:168}\par
Schottky-Jung type \pageref{idx:169}\par
Schottky relation \pageref{idx:170}\par
Schur’s lemma \pageref{idx:171}\par
Schwartz function \pageref{idx:172}\par
Segre embedding \pageref{idx:173}\par
semipositive \pageref{idx:174}\par
several variables \pageref{idx:175}\par
Siegel operator \pageref{idx:176}\par
— upper half-plane \pageref{idx:177}\par
smooth \pageref{idx:178}\par
— projective variety \pageref{idx:179}\par
square-free \pageref{idx:180}\par
stabilizer \pageref{idx:181}\par
standard alternating form \pageref{idx:182}\par
strong Schottky problem \pageref{idx:183}\par
supremum \pageref{idx:184}\par
symplectic group \pageref{idx:185}\par
— pairing \pageref{idx:186}\par
— relation \pageref{idx:187}\par
system of generators \pageref{idx:188}\par
systems of characteristics \pageref{idx:189}\par
Tensor \pageref{idx:190}\par
theorem of Chow \pageref{idx:191}\par
— — Hironaka \pageref{idx:192}\par
theta characteristic \pageref{idx:193}\par
— constant \pageref{idx:194}\par
— function \pageref{idx:195}\par
— group \pageref{idx:196}\par
— inversion formula \pageref{idx:197}\par
— multiplier system \pageref{idx:198}\par
— nullwert \pageref{idx:199}\par
— nullwerte \pageref{idx:200}\par
— relation \pageref{idx:201}\par
— transformation formula \pageref{idx:202}\par
threefold \pageref{idx:203}\par
Torelli \pageref{idx:204}\par
trace \pageref{idx:205}\par
transformation formula \pageref{idx:206}\par
transitive \pageref{idx:207}\par
translation \pageref{idx:208}\par
UFD \pageref{idx:209}\par
unimodular transformation \pageref{idx:210}\par
universal abelian variety \pageref{idx:211}\par
usual character \pageref{idx:212}\par
Van Geemen \pageref{idx:213}\par
vector-valued \pageref{idx:214}\par
Veronese embedding \pageref{idx:215}\par
Weak Schottky problem \pageref{idx:216}\par
\end{multicols}

\end{document}